\documentclass[11pt,letterpaper]{article}
\usepackage[T1]{fontenc}
\usepackage{lmodern}
\usepackage[letterpaper,top=1in,bottom=1in,left=1.08in,right=1.08in]{geometry}
\usepackage{amsmath,amssymb,mathtools,amsthm}
\usepackage{mathrsfs}
\usepackage{microtype}
\usepackage{xcolor}

\definecolor{refblue}{RGB}{35,67,99}

\usepackage[colorlinks=true,linkcolor=refblue,citecolor=refblue,urlcolor=refblue,bookmarksnumbered=true]{hyperref}
\usepackage{enumitem}
\usepackage{fancyhdr}
\setlist{nosep}
\fancypagestyle{plain}{\fancyhf{}\fancyfoot[C]{\small\thepage}}
\newtheorem{theorem}{Theorem}[section]
\newtheorem{proposition}[theorem]{Proposition}
\newtheorem{lemma}[theorem]{Lemma}

\theoremstyle{remark}
\newtheorem{remark}[theorem]{Remark}
\newcommand{\R}{\mathbb R}

\newcommand{\Ric}{\operatorname{Ric}}
\newcommand{\tr}{\operatorname{tr}}
\newcommand{\diver}{\operatorname{div}}
\newcommand{\osc}{\operatorname{osc}}
\newcommand{\Vol}{\operatorname{Vol}}
\newcommand{\Per}{\operatorname{Per}}
\newcommand{\Dg}{\mathcal D}
\newcommand{\Res}{\mathcal R}
\newcommand{\dd}{\mathrm d}
\newcommand{\eps}{\varepsilon}
\newcommand{\norm}[1]{\left\lVert #1\right\rVert}

\theoremstyle{plain}
\newtheorem{corollary}[theorem]{Corollary} 

\numberwithin{equation}{section}
\allowdisplaybreaks[2]
\hypersetup{pdftitle={Optical Resolution of Bartnik's Cosmological Splitting Conjecture},pdfauthor={Afiny Akdemir},pdfsubject={Optical equations and Lorentzian splitting in arbitrary finite spatial dimension}}
\title{Optical Resolution of Bartnik's Cosmological Splitting Conjecture}
\author{Afiny Akdemir}
\date{14 December 2026}
\theoremstyle{plain}

\newcommand{\avg}[1]{\langle #1\rangle_\pi}
\newcommand{\Bop}{B}
\newcommand{\OptS}{\mathcal S}
\newcommand{\Div}{\operatorname{div}}
\newcommand{\supp}{\operatorname{spt}}

\begin{document}
\maketitle
\begin{abstract}
We prove Bartnik's cosmological splitting conjecture in arbitrary finite spatial dimension using an optical formulation of Jang's equation. The splitting theorem states that a smooth, globally hyperbolic spacetime with compact Cauchy hypersurfaces, timelike geodesic completeness in both time directions and nonnegative timelike Ricci curvature is isometric to a static Lorentzian product. Restricting the wave operator to the unit timelike eikonal equation gives a weighted form of Jang's equation. In spatial dimensions $2\leq n\leq6$, the positive regularization is analyzed through classical perimeter compactness, Allard regularity, comparison of stationary measures and a nonnegative Raychaudhuri defect. For arbitrary finite spatial dimension, a monotone Plateau regularization selects a single optical cap. Classical perimeter transmission and the geometric maximum principle yield smooth inverse collars at its causally marked boundary points. Principal eigenfunctions and a quantitative longitudinal estimate on whole critical ends give a deformation with a depth-uniform positive optical margin. A lower-relaxed distance contact argument excludes proper caps. In both constructions, a smooth global zero-optical height on a compact Cauchy hypersurface gives a complete timelike line through future and past Cauchy Busemann comparison.
\end{abstract}
\medskip

\tableofcontents
\medskip
\section{Introduction}\label{sec:intro}
\subsection{The main theorem}
Let $(M^{n+1},g)$ be a smooth, connected, time-oriented Lorentzian manifold. We use signature $(-,+,\ldots,+)$. Throughout, the Bartnik hypotheses mean the following three conditions:
\begin{enumerate}[label=\textup{(B\arabic*)},ref=B\arabic*]
\item\label{hyp:gh} $(M,g)$ is globally hyperbolic and admits a connected smooth compact spacelike Cauchy hypersurface $\Sigma$ without boundary.
\item\label{hyp:complete} $(M,g)$ is timelike geodesically complete in both time directions: every inextendible timelike geodesic, parametrized by proper time, has parameter domain $\R$.
\item\label{hyp:tcc} The timelike convergence condition holds:
\begin{equation}\label{eq:tcc}
\Ric_g(V,V)\geq0\qquad\text{for every timelike }V\in TM.
\end{equation}
\end{enumerate}
Bartnik's cosmological splitting conjecture \cite{Bartnik} asks whether these hypotheses force a static isometric splitting. The first optical regularization is treated in spatial dimensions $2\leq n=\dim\Sigma\leq6$, corresponding to spacetime dimensions three through seven. The final section uses a different regularization to address all finite spatial dimensions $1\leq n<\infty$. We impose neither null completeness nor any Einstein field equation or matter model.

\begin{theorem}[Bartnik splitting]\label{thm:main}
Let $(M^{n+1},g)$ satisfy \ref{hyp:gh}--\ref{hyp:tcc}, with $1\leq n<\infty$. Then $(M,g)$ is globally isometric to
\[
 (\R\times\Sigma,-\dd t^2+h_*),
\]
where $h_*$ is a smooth Riemannian metric on $\Sigma$, independent of $t$, and $\Ric_{h_*}\geq0$.
\end{theorem}

The proof is organized around the regularized optical equation on a compact Gaussian normal neighbourhood of a Cauchy hypersurface. Theorem~\ref{thm:existence} gives the actual smooth regularized family. Proposition~\ref{lem:geom} establishes uniform intrinsic graph regularity, including the relative angle estimates, by classical geometric measure theory in the stated dimensions. Theorem~\ref{thm:channel-comparison} uses this geometry and the transverse estimates of Section~\ref{sec:stat} to establish the uniform stationary comparison \eqref{eq:stat}. In Section~\ref{sec:evolution}, vanishing capillarity and the nonnegative Lorentzian evolution identity yield Proposition~\ref{prop:global}, which produces a global smooth solution of the zero-optical equation on a compact Cauchy hypersurface. Proposition~\ref{prop:single-slice} constructs a complete timelike line through Cauchy Busemann comparison and applies the Lorentzian splitting theorem. The proof in the range $2\leq n\leq6$ is assembled in Section~\ref{sec:assembly}.

The scalar optical restriction, Lorentzian evolution and single-slice Busemann criterion are dimension-independent. Section~\ref{sec:plateau} develops the monotone Plateau regularization in arbitrary finite spatial dimension. Proposition~\ref{plat:cert:marked} derives the requisite local regularity directly from the selected component of the actual discounted family and its causal marking. Proposition~\ref{plat:hyp:deformation} constructs the global retained-domain deformation from the principal-state and critical-end estimates. The proper-cap obstruction then yields global optical solvability, and Theorem~\ref{plat:thm:unrestricted} applies the dimension-independent single-slice splitting criterion. This is the unrestricted argument for Theorem~\ref{thm:main}; it does not use the low-dimensional full-boundary or stationary-comparison estimates.

\subsection{Relation to the classical splitting problem}
The differentiable product decomposition supplied by global hyperbolicity \cite{Bernal} is not an isometric product decomposition. In an orthogonal temporal splitting one has
\[
 g=-N(t,x)^2\dd t^2+h_t,
\]
with a positive lapse $N$ and generally time-dependent spatial metrics $h_t$. The classical Lorentzian splitting theorem provides a product conclusion under the timelike convergence condition, appropriate completeness hypotheses, and the existence of a timelike line; see, for example, \cite{Galloway}. The difficulty of the cosmological conjecture is precisely that a globally maximizing timelike line is not supplied by the hypotheses.

A second natural route seeks a compact hypersurface of constant mean curvature. Raychaudhuri comparison and completeness place severe restrictions on its expansion. Instead of assuming such a hypersurface exists, we work on arbitrary compact Cauchy slices. We seek a global optical height on one compact Cauchy hypersurface, ultimately encoding the vanishing of an entire deformation tensor. The scalar operator obtained from this requirement is closely related to Jang's equation, which has a well-developed geometric theory \cite{Jang,SchoenYau,Eichmair,Zhao}. Related connections between spacetime harmonic functions and Jang-type equations are discussed in \cite[Section 5.1]{BrayEtAl}. Here its particular normalization is chosen for its Lorentzian evolution, rather than for a scalar-curvature estimate on the Jang graph.

Recent work provides several complementary reductions of the cosmological splitting problem. The elliptic method of Braun--Gigli--McCann--Ohanyan--S\"amann \cite{EllipticSplitting} and Ohanyan's global $p$-harmonic temporal-function reduction \cite{Ohanyan} make the role of temporal ellipticity explicit. Braun's local $p$-harmonic gauge \cite{BraunGauge} concerns spacetime temporal coordinates, not solvability of the spatial optical equation considered here. Takahashi \cite{Takahashi} instead characterizes splitting using the coarse geometry of the space of Cauchy hypersurfaces. Minguzzi \cite{MinguzziBusemann} studies Cauchy Busemann functions and their finiteness domains. Our distance argument uses local smooth supports for the distance to fixed remote Cauchy hypersurfaces. The stationary-measure estimate concerns the spatial linearization of the regularized optical equation.

\subsection{The parallel-gradient mechanism}
The final objective is a smooth global function $U:M\to\R$ with
\begin{equation}\label{eq:goal}
 g(\nabla^gU,\nabla^gU)=-1,\qquad \nabla_g^2U=0.
\end{equation}
If such a function exists with past-directed gradient, the field $V=-\nabla^gU$ is a future-directed parallel unit timelike vector field. Its integral curves are complete timelike geodesics by \ref{hyp:complete}. Moreover $V(U)=1$ and $\mathcal L_Vg=0$. Thus its flow carries one level hypersurface of $U$ isometrically onto every other level, and gives the desired global product. Compactness of the spatial factor follows because every flow line crosses the original compact Cauchy hypersurface exactly once. Section~\ref{sec:splitting} supplies the precise argument.

To motivate the elliptic equation, let $F=U|_\Sigma$, let $h$ be the induced metric, $\nu$ the future unit normal, and $K(X,Y)=g(\nabla_X^g\nu,Y)$. The eikonal equation forces $\nu(U)=W_F=\sqrt{1+|DF|_h^2}$. The spatial part of the Hessian is $D^2F-W_FK$. Therefore \eqref{eq:goal} requires the tensor equation
\begin{equation}\label{eq:intro-tensor}
 D^2F=W_FK.
\end{equation}
Solving this overdetermined nonlinear system directly is not realistic. We instead trace it using the effective Riemannian metric $\bar h=h+\dd F\otimes\dd F$. The choice of trace is forced by Lorentzian orthogonal projection onto the spacelike complement of the eikonal gradient; it is not an arbitrary weighting.

For a general function $G$ on a slice set $W=\sqrt{1+|DG|_h^2}$, $\beta=W^{-1}$, $P=\beta DG$, and $A=h^{-1}-P\otimes P$. The trace gives the optical operator
\[
 B_KG=A:(D^2G-WK).
\]
Its zero set is Jang's equation with our sign convention for $K$. We introduce a positive regularization $B_KG_\tau=\tau G_\tau$, solving a scalar elliptic equation for each $\tau>0$. The challenge is to recover the full tensor equation in the singular limit, since $G_\tau$ and $DG_\tau$ need not remain bounded.

\subsection{Organization of the argument}
The low-dimensional argument proceeds in five stages. The final stage treats arbitrary finite spatial dimension by the Plateau regularization.
\begin{enumerate}[label=\textup{\arabic*.}]
\item \textbf{Optical elliptic theory.} Section~\ref{sec:optical} derives the optical restriction identity, the angle equation $J\beta=0$, and the ground-state representation $L=\beta^{-1}J(\beta\,\cdot)$. A height-to-gradient estimate gives existence, uniqueness and smooth dependence of the regularized solutions for fixed $\tau>0$.
\item \textbf{Intrinsic graph geometry.} Section~\ref{sec:geom} treats the epigraphs as almost-minimizing boundaries in an auxiliary Riemannian product. In the range $2\leq n\leq6$, the auxiliary ambient dimension is at most seven. Proposition~\ref{lem:geom} establishes uniform translated-graph regularity and relative angle estimates using intrinsic compactness and multiplicity-one regularity.
\item \textbf{Stationary comparison.} Section~\ref{sec:stat} establishes the comparison of the stationary density $\rho_\tau$ of $L$ with the reference density $m_\tau=\beta_\tau e^{\tau G_\tau^2/2}$. The analysis separates bounded cores from low-angle channels, and the principal transverse amplitude from the transverse shape. The stationary-current comparison reduces the global estimate to quantitative estimates on the moving fibers and conservation of current on a finite network.
\item \textbf{Tensor calibration.} Section~\ref{sec:evolution} combines the vanishing of the capillarity term $\tau G_\tau$ with a nonnegative evolution identity in Gaussian normal time. The geometric defect of a local eikonal extension is
\[
 Q=|D^2G-WK|_{\bar h}^2+\Ric_g(W\nu-DG,W\nu-DG).
\]
Using the uniform estimates of Propositions~\ref{lem:geom} and \ref{prop:stat}, the weighted defect and the gradient-degeneration barrier give a smooth solution of the unregularized equation on a compact Cauchy hypersurface. 
\item \textbf{Lorentzian splitting.} Section~\ref{sec:splitting} uses the unregularized optical equation to construct a complete timelike line by Cauchy Busemann comparison. 
\item \textbf{The Plateau regularization.} Section~\ref{sec:plateau} uses a monotone plateau reaction, classical perimeter compactness at marked points, a principal-state deformation on stable regions and a stopped-height deformation on critical components. Lower-relaxed distance contact excludes proper caps and yields the dimension-independent splitting theorem.
\end{enumerate}
The dimension restriction in the first graph regularity analysis arises from the classical theory of minimizing boundaries. In auxiliary ambient dimension eight the Simons cone illustrates the limitation of that theory. The Lorentzian restriction and evolution identities and the single-slice splitting criteria do not introduce any additional dimension restriction.

\subsection{Notation and conventions}\label{sec:notation}
We write $D$ for the Levi-Civita connection of a spatial metric $h$, using the same notation for the gradient when there is no ambiguity; indices are raised with $h$ unless otherwise indicated.The notation $A:S$ denotes the full contraction of a
contravariant symmetric two-tensor $A$ with a covariant
symmetric two-tensor $S$, namely
$ A:S=\sum_{i,j=1}^n A^{ij}S_{ij}.$
 The wave operator is $\Box_g=\tr_g\nabla_g^2$. Curvature is taken with the convention in which the timelike geodesic Raychaudhuri equation is $V(\Theta)=-|\nabla^gV|_g^2-\Ric_g(V,V)$ for a hypersurface-orthogonal unit geodesic field. All graph curvatures are calculated with the downward-pointing normal and the convention $II(Y,Z)=\langle\widehat\nabla_Y\mathcal N,Z\rangle$. Constants may change between lines. In statements uniform in $\tau$, constants may depend on the compact smooth family of background data and fixed cutoffs, but not on the length of a degenerating channel. Unless specified otherwise, $0<\tau\le1$.

\section{The optical equation and its regularization}\label{sec:optical}

In this section, we develop an elliptic approach to the Lorentzian
splitting problem through the classical Jang equation \cite{Jang}. Our objective is to construct a smooth function $T$ whose
gradient is unit timelike and whose spacetime Hessian vanishes,
namely
\[
 g(\nabla^gT,\nabla^gT)=-1,\qquad \nabla_g^2T=0.
\]
The function $T$ that we eventually construct will, up to an
additive constant and with the appropriate sign convention,
coincide with a Lorentzian Busemann function.

The direct solvability of the above system is not immediate,
since the vanishing of the full spacetime Hessian constitutes
an overdetermined system of differential equations. This
motivates the study of the weaker scalar system
\begin{equation}\label{eq: scalar system}
   g(\nabla^gT,\nabla^gT)=-1,\qquad \Box_gT=0.
\end{equation}

The advantage of this formulation is that the unit timelike
eikonal equation allows us to express the restriction of the
wave operator to a spacelike hypersurface entirely in terms
of spatial data, thereby reducing the problem on each
hypersurface to a scalar elliptic equation. We will then
exploit the Raychaudhuri equation to recover the tensorial
information lost in passing from the full Hessian to its trace.

In Section~2.1, we derive the spatial formulation of \eqref{eq: scalar system}. We first establish that every smooth
spatial function admits a local unit timelike eikonal extension,
and express its spacetime Hessian, together with its Lorentzian
trace and squared norm along the hypersurface, entirely in terms
of the spatial data. Through these restriction identities, we
recover the classical Jang equation with a particular
normalization of its differential operator, which we refer to
as the optical operator. We then introduce the auxiliary
Riemannian graph construction of Jang \cite{Jang} and Schoen--Yau \cite{SchoenYau}, whose
induced metric we identify with the metric obtained from the
spacelike orthogonal complement of the timelike gradient.

The difficulty in this formulation is that Jang's equation
on an individual hypersurface requires only the vanishing
of the Lorentzian trace of the spacetime Hessian.
To recover the full tensorial condition, we study the
evolution of the wave operator along the timelike geodesic
congruence associated with the local eikonal extension.
Through the Raychaudhuri equation, we relate this evolution
to the squared norm of the spacetime Hessian and the timelike
Ricci curvature. Under the timelike convergence condition,
both contributions are nonnegative, which provides the
geometric mechanism for recovering the vanishing of the
full spacetime Hessian.

In Section~2.2, we address the solvability of the resulting
spatial equation. Since the classical Jang equation need not
admit a smooth solution on the entire receiving hypersurface,
we introduce a positive regularization of the optical
operator. Our regularization differs from the classical
capillarity regularization of Jang's equation, in that its
normalization is dictated by the Lorentzian evolution
identity established in Section~2.1. We derive the Jacobi equation satisfied by the angle function
of the auxiliary graph, through which we obtain a ground-state
representation of the linearized optical operator. The
equations for the angle and height functions allow us to
establish a priori height and gradient estimates, which in
turn yield existence, uniqueness and smooth dependence of
the regularized solutions on the receiving geometry through
the classical continuity method. Finally, we study the variation of the regularized solutions
under deformations of the receiving hypersurfaces and
introduce the positive resolvent of the linearized operator.
The significance of this resolvent is that it will allow us
to relate the variation of solutions of separate spatial
elliptic equations to the evolution of the Lorentzian wave
operator along the timelike congruence. Through this relation,
we will subsequently recover the nonnegative tensorial
information supplied by the Raychaudhuri equation.

\subsection{Geometric setup and the optical equation}\label{sec:geom setup}

We first introduce Gaussian normal coordinates in a
neighbourhood of a smooth compact spacelike Cauchy
hypersurface $\Sigma$,
with future-directed unit normal $\nu_0$. By compactness of $\Sigma$, the normal
exponential map
\[
 (s,x)\longmapsto \exp_x(s\nu_0(x)).
\]
 defines Gaussian normal
coordinates on a neighbourhood of $\Sigma$, with a common
parameter interval containing $I=[-s_0,s_0]$ for sufficiently
small $s_0>0$. Denote by $\Sigma_s$ the corresponding family
of hypersurfaces. In these coordinates, we have
\begin{equation}\label{eq:gaussian}
 g=-\dd s^2+h_s,\qquad
 \nu_s=\partial_s,\qquad
 K_s=\tfrac12\partial_s h_s,\qquad
 \vartheta_s=\tr_{h_s}K_s.
\end{equation}

These Gaussian normal coordinates are particularly useful for us, since the lapse is identically
one and the shift vanishes. Thus $s$ measures proper time
along the normal geodesics, and the induced metric evolves
according to $\partial_s h_s=2K_s$.

We first establish that the Gaussian normal construction
preserves the Cauchy property of the original hypersurface.

\begin{lemma}[Cauchy property of nearby Gaussian normal hypersurfaces]
\label{lem:gaussian-cauchy}
Let $\Sigma$ be a smooth compact spacelike Cauchy hypersurface
in a globally hyperbolic spacetime $(M,g)$, and let $\Sigma_s$
be the family of hypersurfaces obtained through the normal
exponential map as in \eqref{eq:gaussian}. Then, for sufficiently
small $|s|$, each $\Sigma_s$ is itself a smooth compact
spacelike Cauchy hypersurface in $(M,g)$.
\end{lemma}

\begin{proof}
By \cite[Theorem 1.2]{BernalPrescribed}, we choose a smooth
Cauchy temporal splitting $M=\R\times\Sigma$ with temporal
coordinate $t$, such that the original hypersurface is
$t^{-1}(0)$. In this splitting, the spacetime metric takes
the form
\[
 g=-N(t,x)^2\dd t^2+k_t,
\]
where $N>0$ is smooth.

Since the spatial projection of the Gaussian normal embedding
is the identity at $s=0$, smooth dependence of the normal
exponential map and compactness of $\Sigma$ imply that this
projection remains a diffeomorphism for sufficiently small
$|s|$. Consequently, we may express the nearby Gaussian
normal hypersurfaces as graphs
\[
 \Sigma_s=\{(f_s(x),x):x\in\Sigma\},
 \qquad
 \|f_s\|_{C^1(\Sigma,k_0)}\longrightarrow0
 \quad\text{as }s\to0.
\]
Here, $f_s$ denotes the height of $\Sigma_s$ in the global
temporal coordinate $t$, rather than the Gaussian proper-time
parameter $s$. In particular, both $f_s$ and its spatial
differential converge uniformly to zero.

To establish the Cauchy property of $\Sigma_s$, we construct
a modification of the original Cauchy temporal function whose
zero level is precisely $\Sigma_s$. To that end, fix $a>0$ and choose a
smooth cutoff function $\chi:\R\to[0,1]$ such that
\[
 \chi(t)=1\quad\text{for }|t|\leq a,
 \qquad
 \chi(t)=0\quad\text{for }|t|\geq2a.
\]
We modify the original temporal function by first setting

$ T_s(t,x)=t-\chi(t)f_s(x),$ whereby
differentiating gives
\[
 \dd T_s=(1-\chi'(t)f_s)\,\dd t-\chi(t)\,\dd f_s.
\]
Consequently, we have
\[
 g(\nabla^gT_s,\nabla^gT_s)
 =-\frac{(1-\chi'f_s)^2}{N^2}
 +\chi^2|\dd f_s|_{k_t}^2.
\]
Since $\Sigma$ is compact, the temporal slab
$[-2a,2a]\times\Sigma$ is compact. On this slab, the lapse
$N$ is bounded above by a constant $N_*>0$, and the spatial
metrics $k_t$ are uniformly equivalent to the reference
metric $k_0$. In particular, there exists a constant
$C\geq1$ such that
\[
 |\dd f_s|_{k_t}\leq C|\dd f_s|_{k_0}.
\]
The $C^1$ convergence of $f_s$ therefore allows us to shrink
$I$ so that
\[
 \|\chi'\|_\infty\|f_s\|_\infty\leq\frac12,
 \qquad
 C\|\dd f_s\|_{\infty,k_0}\leq\frac{1}{4N_*}.
\]
It follows that throughout the compact temporal slab,
\[
 g(\nabla^gT_s,\nabla^gT_s)
 \leq-\frac{1}{4N_*^2}+\frac{1}{16N_*^2}
 =-\frac{3}{16N_*^2}<0.
\]
Moreover, $\partial_tT_s=1-\chi'f_s\geq1/2$, and since
$\partial_t$ is future-directed timelike, the gradient of
$T_s$ is past-directed timelike. Outside the slab, we have
$T_s=t$, so the same properties hold throughout $M$.
Thus $T_s$ is a smooth temporal function.

We next identify the zero level set of $T_s$. Shrinking
$I$ further if necessary, we may assume that
$\|f_s\|_\infty<a$. Since $\chi=1$ on $[-a,a]$, we have
\[
 T_s(f_s(x),x)=f_s(x)-f_s(x)=0.
\]
On the other hand, for each fixed $x\in\Sigma$, the map
$t\mapsto T_s(t,x)$ is strictly increasing, since
$\partial_tT_s>0$. Consequently, $t=f_s(x)$ is its unique
zero, and hence
\[
 T_s^{-1}(0)=\{(f_s(x),x):x\in\Sigma\}=\Sigma_s.
\]

We now establish that $T_s$ is Cauchy temporal.
Let $\gamma$ be any inextendible future-directed causal
curve. Since $t$ is Cauchy temporal, $t\circ\gamma$ ranges
from $-\infty$ to $+\infty$. The modified function $T_s$
agrees with $t$ whenever $|t|\geq2a$, and hence
$T_s\circ\gamma$ has the same limiting behaviour at both
ends of the curve. Furthermore, since $\nabla^gT_s$ is
past-directed timelike, we have that $T_s\circ\gamma$ is strictly
increasing. It follows that every inextendible causal curve
intersects $T_s^{-1}(0)=\Sigma_s$ exactly once. Since the
hypersurfaces $\Sigma_s$ are smooth, compact and spacelike
by the Gaussian normal construction, this completes the proof.
\end{proof}

Through Lemma~\ref{lem:gaussian-cauchy}, we obtain
a smooth local family of compact spacelike Cauchy hypersurfaces
on which we will formulate the optical equation. This construction allows us to vary the induced metric
$h_s$ and second fundamental form $K_s$ while preserving
the Cauchy property of the hypersurfaces $\Sigma_s$. In particular,
the Gaussian normal parametrization allows us to study the
evolution of the elliptic solutions, while the Cauchy property
allows us to apply global Lorentzian distance comparisons
on the same family of hypersurfaces.
In the following calculations, we fix a member of this family,
denote it by $\Sigma$, and suppress the subscript $s$. We will
restore the dependence on $s$ when studying the evolution of
the optical equation.

To express the spacetime Hessian of a function in terms of the
intrinsic Hessian of its restriction to $\Sigma$, we first
recall the relation between the spacetime and induced
Levi-Civita connections. With the sign convention
\[
 K(X,Y)=g(\nabla_X^g\nu,Y),
\]
the Gauss formula for $X,Y\in T\Sigma$ gives
\begin{equation}\label{eq:gauss}
 \nabla_X^gY=D_XY+K(X,Y)\nu,
\end{equation}
since $g(\nabla_X^gY,\nu)=-K(X,Y)$ and $g(\nu,\nu)=-1$.
The difference between  thespacetime connection $\nabla^g$ and the intrinsic
connection $D$ is thus determined
by the second fundamental form, which will enter explicitly
into our expression for the spatial restriction of the
wave operator.

Our ultimate objective is to construct a smooth global
function $T:M\to\R$ whose gradient is a parallel unit
timelike vector field. We begin by imposing only the
unit timelike condition, leaving the vanishing of the
spacetime Hessian to be established subsequently.
To this end, let $T$ be a smooth function defined in
a neighbourhood of $\Sigma$, with past-directed gradient,
satisfying the unit timelike eikonal equation
\begin{equation}\label{eq:eikonal}
 g(\nabla^gT,\nabla^gT)=-1,
\end{equation}
 The unit timelike eikonal equation ensures that
the integral curves of $-\nabla^gT$ are unit-speed timelike
geodesics, as we establish below. It therefore provides the
geometric setting in which we will apply the Raychaudhuri
equation.

Writing $G=T|_\Sigma$ and decomposing the gradient tangentially
and normally along $\Sigma$, we obtain
\[
 \nabla^gT=DG-\nu(T)\nu,\qquad
 -1=|DG|_h^2-\nu(T)^2.
\]
Since $\nabla^gT$ is past-directed and $\nu$ is future-directed,
we have $\nu(T)=g(\nabla^gT,\nu)>0$, and hence
\[
 \nu(T)=\sqrt{1+|DG|_h^2},
\]
which shows that the normal derivative of $T$ is completely
determined by the spatial gradient of its restriction $G$.
We set
\begin{equation}\label{eq:basic}
 \begin{gathered}
 W=\sqrt{1+|DG|_h^2},\qquad
 \beta=W^{-1},\qquad P=\beta DG,\\
 V=-\nabla^gT=W\nu-DG=W(\nu-P)
 \quad\text{along }\Sigma.
 \end{gathered}
\end{equation}
Here, $W=-g(V,\nu)$ is the relative Lorentz factor of the
two future-directed unit timelike vectors $\nu$ and $V$.
The normalized spatial gradient $P$ satisfies
\[
 |P|_h^2=\frac{|DG|_h^2}{1+|DG|_h^2}=1-\beta^2.
\]
Consequently, $0<\beta\leq1$ and $|P|_h<1$, with
$\beta\to0$ precisely when $|DG|_h\to\infty$.

The introduction of $P$ and $\beta$ allows us to describe
the possible divergence of the spatial gradient through
bounded quantities, even when the relative Lorentz factor
$W$ becomes arbitrarily large. The function $\beta$, which
we shall refer to as the \emph{angle function}, plays a
central role in our analysis. As we shall see below, it
coincides with the negative vertical component of the
unit normal to the auxiliary Riemannian graph. Thus the
degeneration of ellipticity of the spatial equation
acquires a geometric interpretation through the inclination
of the auxiliary graph, with $\beta\to0$ corresponding
to the graph becoming nearly vertical.

We now record the geometric consequences of the eikonal
equation that will enter our derivation of the spatial
elliptic operator.

\begin{lemma}[Geometric properties of the eikonal gradient]
\label{lem:eikonal-properties}
Let $T$ satisfy \eqref{eq:eikonal} on an open spacetime
neighbourhood, with past-directed gradient. The vector field
$V=-\nabla^gT$ is a future-directed unit timelike vector field
satisfying
\begin{equation}\label{eq:hess-annihilate}
 \nabla_g^2T(V,\cdot)=0,\qquad
 \nabla_V^gV=0.
\end{equation}
In particular, $V$ defines a hypersurface-orthogonal timelike
geodesic congruence, and the spacetime Hessian of $T$ has only
spacelike components in an orthonormal frame adapted to $V$.
\end{lemma}

\begin{proof}
Differentiating \eqref{eq:eikonal} in an arbitrary spacetime
direction $Y$ and using metric compatibility of the
Levi-Civita connection gives
\[
 0=Y\bigl(g(\nabla^gT,\nabla^gT)\bigr)
 =2g(\nabla_Y^g\nabla^gT,\nabla^gT)
 =-2\nabla_g^2T(Y,V).
\]
The  symmetry of the Hessian then gives
$\nabla_g^2T(V,Y)=0$. On the other hand, since
$V=-\nabla^gT$, we have
\[
 g(\nabla_V^gV,Y)=-\nabla_g^2T(V,Y)=0,
\]
and since $Y$ is arbitrary and the metric is nondegenerate,
we obtain $\nabla_V^gV=0$. Finally, $V$ is orthogonal to
the level sets of $T$, which are spacelike by the
eikonal condition.
\end{proof}

The first identity in \eqref{eq:hess-annihilate} is
particularly important for our purposes. Although the
spacetime Hessian is a tensor on a Lorentzian manifold,
it annihilates the timelike direction $V$ and may therefore
be regarded as a symmetric tensor on the spacelike
orthogonal complement $V^\perp$. This observation will
allow us to express both its Lorentzian trace and its
squared norm entirely in terms of spatial data.

This is the principal way our  approach differs from that of
Schoen--Yau \cite{SchoenYau}, who extend the initial data
to an auxiliary Riemannian product and seek a hypersurface
satisfying a prescribed mean curvature equation. We
instead begin by extending the spatial function $G$
into the original Lorentzian spacetime as a solution
of the unit timelike eikonal equation. The purpose of
this construction is to retain the relation between the
spatial elliptic equation and the Lorentzian wave operator,
thereby making the Raychaudhuri equation available to
our analysis.

The following lemma establishes that every smooth spatial
function $G$ admits such a local eikonal extension.
\begin{lemma}[Local extension of spatial data]\label{lem:eikonal}
Let $\Sigma$ be a smooth compact spacelike Cauchy hypersurface.
For every $G\in C^\infty(\Sigma)$, there exists an open
neighbourhood $\mathcal U$ of $\Sigma$ in $M$ and a smooth
function $T\in C^\infty(\mathcal U)$ satisfying
\[
 T|_\Sigma=G,\qquad g(\nabla^gT,\nabla^gT)=-1,
\]
with $\nabla^gT$ past-directed throughout $\mathcal U$.
\end{lemma}

\begin{proof}
We prescribe along $\Sigma$ the future-directed unit timelike
vector field
\[
 V_G=W\nu-DG,\qquad W=\sqrt{1+|DG|_h^2}.
\]
By \eqref{eq:basic}, this is precisely the initial vector field
required by a unit timelike eikonal extension of $G$. We
extend the initial data through the geodesic map
\[
 \Phi(r,x)=\exp_x(rV_G(x)).
\]
At $r=0$, the differential of $\Phi$ sends the parameter
direction to $V_G$ and restricts to the identity on
$T\Sigma$. Since $V_G$ is transverse to $\Sigma$, this
differential is invertible. Compactness of $\Sigma$ gives
a common interval $(-\varepsilon,\varepsilon)$ on which
$\Phi$ is a local diffeomorphism.

After reducing $\varepsilon$, the map is also injective.
Indeed, otherwise there would be sequences of distinct pairs,
with parameters tending to zero, having the same image under
$\Phi$. By compactness and the identity $\Phi(0,x)=x$, these
pairs would converge, after passing to a subsequence, to the
same point of $\{0\}\times\Sigma$, contradicting local
injectivity there. Thus $\Phi$ defines a diffeomorphism from
$(-\varepsilon,\varepsilon)\times\Sigma$ onto an open
neighbourhood $\mathcal U$ of $\Sigma$.

We define $T$ on $\mathcal U$ by setting
\[
 T(\Phi(r,x))=G(x)+r.
\]
In particular, $T|_\Sigma=G$, and $T$ increases at unit rate
along the geodesics generated by $V_G$. To verify that its
gradient satisfies the eikonal constraint, let $Y_0$ be a
spatial vector field on $\Sigma$ and let $Y=\Phi_*Y_0$
denote the corresponding variation field, obtained by
extending $Y_0$ independently of $r$ on the product.
The geodesic equation and commutation of the variation
fields give
$$ \partial_r g(\partial_r\Phi,Y)
 =g(\partial_r\Phi,\nabla_Y^g\partial_r\Phi)
=\tfrac12Y\bigl(g(\partial_r\Phi,\partial_r\Phi)\bigr)
 =0,
$$
where the last equality follows from the unit-speed
parametrization of the geodesics. At $r=0$, we have
\[
 g(V_G,Y_0)=-\dd G(Y_0),
\]
and consequently
\[
 g(\partial_r\Phi,Y)=-\dd G(Y_0)
\]
along the geodesics. On the other hand, by construction,
\[
 \dd T(Y)=\dd G(Y_0),\qquad
 \dd T(\partial_r\Phi)=1.
\]
Since the variation fields together with $\partial_r\Phi$
span the tangent space, and since
$g(\partial_r\Phi,\partial_r\Phi)=-1$, we obtain
\[
 \dd T=-g(\partial_r\Phi,\cdot),\qquad
 \nabla^gT=-\partial_r\Phi.
\]
The field $\partial_r\Phi$ is future-directed unit timelike,
so $T$ has the required past-directed unit timelike gradient.
\end{proof}
The significance of Lemma~\ref{lem:eikonal} is that it
allows us to apply the Lorentzian geometric identities
to arbitrary smooth spatial data without assuming the
existence of a globally defined eikonal potential.
Moreover, we do not require the neighbourhood on which
the local extension exists to be uniform in $G$.
This distinction is particularly important when considering
families of regularized solutions whose spatial gradients
may become unbounded as the regularization parameter tends
to zero. Although the spatial gradient $DG$
 may become unbounded with respect to the  induced spatial metric $h$,   the gradient with respect to the auxiliary graph metric \(\bar h=h+dG\otimes dG\) satisfies 

\begin{equation}\label{eq:graph-gradient-bound}
 |\nabla_{\bar h}G|_{\bar h}^2
 =\frac{|DG|_h^2}{1+|DG|_h^2}
 =1-\beta^2\leq1.
\end{equation}
Thus, the divergence of the gradient with respect to $h$
does not entail divergence with respect to $\bar h$.
We shall now see how this latter metric arises naturally
from the Lorentzian geometry of the local eikonal extension.

We now express the spacetime Hessian along $\Sigma$ in terms
of the spatial data $(h,K,G)$. For spatial tangent vectors
$Y,Z$,  Gauss formula \eqref{eq:gauss} gives
\begin{align}
 \nabla_g^2T(Y,Z)
 &=Y(ZG)-(D_YZ)G-K(Y,Z)\nu(T)\notag\\
 &=D^2G(Y,Z)-WK(Y,Z).
 \label{eq:spatial-hessian}
\end{align}
We call this quantity the \emph{tensor-calibration defect}
\[
 \mathcal E_G:=D^2G-WK,
\]
which measures the failure of the local eikonal
potential $T$ to have vanishing spacetime Hessian along
$\Sigma$.
Indeed, since $V$ is transverse to $\Sigma$ and the spacetime
Hessian annihilates $V$ by \eqref{eq:hess-annihilate}, the full spacetime Hessian
vanishes at a point of $\Sigma$ if and only if
$\mathcal E_G$ vanishes there.

To express the Lorentzian trace of the spacetime Hessian
in terms of the tensor-calibration defect $\mathcal E_G$,
we must account for the fact that the tangent space of
$\Sigma$ does not, in general, coincide with the spacelike
orthogonal complement $V^\perp$ of the timelike gradient.
We therefore introduce the orthogonal projection
\[
 \Pi_VY=Y+g(Y,V)V=Y-\dd G(Y)V,
 \qquad Y\in T\Sigma.
\]Since $V$ is transverse to $\Sigma$, this projection restricts
to an isomorphism from $T\Sigma$ to $V^\perp$. Pulling back the
positive metric on $V^\perp$, we obtain
\begin{align*}
 g(\Pi_VY,\Pi_VZ)
 &=g(Y,Z)+g(Y,V)g(Z,V)\\
 &=h(Y,Z)+\dd G(Y)\dd G(Z).
\end{align*}
We thus obtain the \emph{effective metric} and its inverse, respectively, as
\begin{equation}\label{eq:effective}
 \bar h=h+\dd G\otimes\dd G,\qquad
 A=\bar h^{-1}=h^{-1}-P\otimes P,
\end{equation}
where the second identity follows from the rank-one inverse
formula.

The appearance of $\bar h$ reflects the distinction
between the intrinsic geometry of the Cauchy hypersurface
$\Sigma$ and the geometry of the spacelike orthogonal
complement $V^\perp$ of the timelike gradient.
Although $\mathcal E_G$ is defined on $\Sigma$, its trace
with respect to $h$ does not in general agree with the
Lorentzian trace of the spacetime Hessian.
Through the projection $\Pi_V$, we pull back the positive
definite metric on $V^\perp$ to $T\Sigma$, obtaining the
effective metric $\bar h$ with respect to which the trace
of $\mathcal E_G$ recovers the Lorentzian wave operator.
In particular, the correction $\dd G\otimes\dd G$ arises
from the Lorentzian geometry itself, rather than being
introduced as an auxiliary modification of the spatial
metric.

Our aim is to express the restriction of the Lorentzian
wave operator as a scalar elliptic operator on $\Sigma$.
As we shall see below, the inverse metric $A=\bar h^{-1}$
determines the principal coefficient tensor of this
operator. We first examine its eigenvalues relative
to the spatial metric $h$, in order to understand how
ellipticity may degenerate as the spatial gradient of $G$
becomes unbounded.

At a noncritical point of $G$, the eigenvalues of $A$
relative to $h^{-1}$ are $1$ in the directions orthogonal
to $\dd G$ and $1-|P|_h^2=\beta^2$ in the direction of
$\dd G$. At a critical point, we have that $A=h^{-1}$ and $\beta=1$.
Consequently, as quadratic forms on covectors, we have that
\begin{equation}\label{eq:ellipticity}
 \beta^2h^{-1}\leq A\leq h^{-1}.
\end{equation}
which shows that $A$ is positive definite for every smooth spatial
function $G$, and the possible degeneration of its
ellipticity is measured precisely by the angle
function $\beta$.

We now use the isometric identification
\[
 \Pi_V:(T\Sigma,\bar h)\longrightarrow
 (V^\perp,g|_{V^\perp})
\]
to express the Lorentzian trace and squared norm of
the spacetime Hessian in terms of spatial data.
Since the spacetime Hessian annihilates $V$ by
\eqref{eq:hess-annihilate}, both quantities can be
computed on $V^\perp$ and transferred through $\Pi_V$
to the hypersurface $\Sigma$ equipped with the
effective metric $\bar h$. This yields the following
restriction identities.

\begin{proposition}[Optical restriction]\label{prop:restriction}
Let $T$ be a local unit timelike eikonal extension of $G$
with past-directed gradient, as in Lemma~\ref{lem:eikonal}.
Then
\begin{equation}\label{eq:restriction}
 \Box_gT|_\Sigma=A:(D^2G-WK),\qquad
 |\nabla_g^2T|_g^2\big|_\Sigma=|D^2G-WK|_{\bar h}^2,
\end{equation}
where $:$ denotes the full tensor contraction. In particular, we have
\[
 \nabla_g^2T\big|_\Sigma=0
 \quad\Longleftrightarrow\quad
 D^2G=WK.
\]
\end{proposition}

\begin{proof}
Take a Lorentzian orthonormal frame consisting of $V$ and
an orthonormal basis of $V^\perp$. By
\eqref{eq:hess-annihilate}, the components of the Hessian
involving $V$ vanish, so its Lorentzian trace and squared
norm are computed entirely on $V^\perp$. Moreover, since
the projections of spatial vectors differ from the original
vectors by multiples of $V$, we have
\[
 \nabla_g^2T(\Pi_VY,\Pi_VZ)=\nabla_g^2T(Y,Z)
\]
for $Y,Z\in T\Sigma$. By \eqref{eq:spatial-hessian}, the
pullback of the spacetime Hessian under $\Pi_V$ is precisely
$D^2G-WK$. The two identities follow by taking its trace
and squared norm with respect to $\bar h$. Since $\bar h$
is positive definite, the squared norm vanishes if and
only if the tensor itself vanishes.
\end{proof}

The restriction identities \eqref{eq:restriction}
reveal a remarkable connection between the Lorentzian geometry
and the classical construction of Jang and Schoen--Yau.
In particular, the effective metric
$\bar h=h+\dd G\otimes\dd G$, which arises naturally from
the spacelike orthogonal complement of the timelike gradient,
is precisely the induced metric on the auxiliary Riemannian
graph. Although the principal coefficient tensor $A$ may
degenerate relative to the original spatial metric $h$ as
the gradient of $G$ becomes unbounded, it is simply the
inverse of the induced metric $\bar h$ on the auxiliary graph.
Since $A$ also determines the principal part of the linearized
optical operator, this identification allows us to study
the degeneration of the elliptic equation through the
intrinsic geometry of the auxiliary graph. 

We will now use  \eqref{eq:restriction}
to relate the Lorentzian wave equation to the classical
Jang equation. To that end, define the \emph{optical operator} by
\begin{equation}\label{eq:optical}
 B_KG=A:(D^2G-WK)
 =W\{\diver_hP-\vartheta+K(P,P)\}.
\end{equation}
where the divergence formulation follows by differentiating $W$,
giving $D_iW=G^jD_{ij}G/W$, and using $P=DG/W$ to obtain
$$
 \diver_hP=D_i(G^i/W)=\frac{\Delta_hG}{W}
   -\frac{G^iG^jD_{ij}G}{W^3}=\beta A:D^2G.$$
   Furthermore, recalling that $\vartheta=\tr_h K$ by
\eqref{eq:gaussian}, the expression
$A=h^{-1}-P\otimes P$ gives
 $A:K=\vartheta-K(P,P)$, 
which establishes the second equality in
\eqref{eq:optical} by combining these identities with
$\beta=W^{-1}$.

By Proposition~\ref{prop:restriction}, the wave equation
$\Box_gT=0$, restricted to $\Sigma$ for a unit timelike
eikonal extension of $G$ is equivalent to the spatial
equation $B_KG=0$. Dividing by the positive function $W$
and substituting the expression for $P$, we obtain
\begin{equation}\label{eq:jang}
 \diver_h\left(\frac{DG}{\sqrt{1+|DG|_h^2}}\right)
 =\tr_hK-\frac{K(DG,DG)}{1+|DG|_h^2}.
\end{equation}
This is the classical Jang equation with our convention for
the second fundamental form $K$ \cite{Jang,SchoenYau}.
Equivalently, in nondivergence form, Jang's equation becomes
\[
 \left(h^{ij}-\frac{G^iG^j}{1+|DG|_h^2}\right)
 \left(\frac{D_{ij}G}{\sqrt{1+|DG|_h^2}}-K_{ij}\right)=0.
\]
We thus recover Jang's equation directly from the restriction
of the Lorentzian wave equation under the unit timelike
eikonal constraint.

Although the positive factor $W$ in the divergence formulation of \eqref{eq:optical}
does not change the solutions of Jang's equation, we retain
it to preserve the exact identity
\[
 B_KG=\Box_gT|_\Sigma.
\]
This distinction will determine our
subsequent choice of regularization.

We now give a geometric interpretation of the optical
operator $B_KG=A:(D^2G-WK)$ and the tensor-calibration
defect $\mathcal E_G=D^2G-WK$ through the classical
auxiliary graph construction of Jang and Schoen--Yau
\cite{Jang,SchoenYau}. Our aim is to express these
quantities in terms of the mean curvature and second
fundamental form of the auxiliary graph, respectively.
Consider therefore the Riemannian product
$(\Sigma\times\R,\widehat h)$, where
\[
 \widehat h=h+\dd z^2.
\]
We associate to $G$ its graph $\Gamma_G$, defined by
the graph embedding
\[
\iota_G:\Sigma\longrightarrow\Sigma\times\R,
 \qquad \iota_G(x)=(x,G(x)).
\]

We extend $K$ to the auxiliary product by setting
$\widehat K=\pi_\Sigma^*K$, where $\pi_\Sigma$ denotes
the projection onto the spatial factor. Thus, $\widehat K$
is independent of the vertical coordinate and has zero
vertical components.

We first record the geometric properties of the auxiliary graph.

\begin{lemma}[Geometry of the auxiliary graph]
\label{lem:auxgraph-geometry}
The auxiliary graph $\Gamma_G$ has the following properties.

\begin{enumerate}
 \item Its induced metric is the effective metric
 \[
  \iota_G^*\widehat h=h+\dd G\otimes\dd G=\bar h.
 \]
 Its downward-pointing unit normal is
 \[
  \mathcal N=P-\beta\partial_z,
  \qquad -\widehat h(\mathcal N,\partial_z)=\beta,
 \]
 which is also the outward normal of the epigraph
 $E_G=\{(x,z):z>G(x)\}$.

 \item Identifying tensors on the graph with their pullbacks
 to $\Sigma$, its second fundamental form and mean curvature
 satisfy
 \begin{equation}\label{eq:graph-ii}
  II_\Gamma=\beta D^2G,\qquad
  H_\Gamma=\tr_{\bar h}II_\Gamma=\diver_hP.
 \end{equation}
 Moreover, we have
 \[
  \tr_{\Gamma_G}\widehat K=\vartheta-K(P,P),
  \qquad
  B_KG=W(H_\Gamma-\tr_{\Gamma_G}\widehat K).
 \]

 \item Identifying $\Gamma_G$ with $\Sigma$ through the graph
embedding $\iota_G$, the intrinsic gradient of the height
function is given by
 \[
  X=\nabla_\Gamma G=A\,\dd G=\beta P.
 \]
 Its squared norm and the volume measures satisfy
 \begin{equation}\label{eq:graph-volume}
  |X|_{\bar h}^2=|P|_h^2=1-\beta^2,\qquad
  \dd V_\Gamma=W\dd V_h,\qquad
  \dd V_h=\beta\dd V_\Gamma,
 \end{equation}
 where the volume measures are identified through
 the graph embedding.
\end{enumerate}
\end{lemma}

\begin{proof}
For a spatial tangent vector $Y$, the differential of the
graph embedding is
\[
 \iota_{G*}Y=Y+\dd G(Y)\partial_z.
\]
Consequently, for $Y,Z\in T\Sigma$, we have
\[
 \widehat h(\iota_{G*}Y,\iota_{G*}Z)
 =h(Y,Z)+\dd G(Y)\dd G(Z),
\]
which gives the asserted expression for the induced metric.
To verify the expression for the normal, we use
$|P|_h^2+\beta^2=1$ to obtain
\[
 \widehat h(\mathcal N,\mathcal N)=1,
 \qquad
 \widehat h(\mathcal N,\iota_{G*}Y)
 =h(P,Y)-\beta\dd G(Y)=0.
\]
Since $\beta>0$, the normal points downwards, and hence
outwards from the epigraph $E_G$. Its vertical component
is $-\beta$, establishing the first assertion.

For the second assertion, we compute the second fundamental
form with the convention
\[
 II_\Gamma(Y,Z)
 =\widehat h(\widehat\nabla_{\iota_{G*}Y}\mathcal N,
 \iota_{G*}Z).
\]
Metric compatibility and the orthogonality of $\mathcal N$
to the graph give
\[
 II_\Gamma(Y,Z)
 =-\widehat h(\mathcal N,
 \widehat\nabla_{\iota_{G*}Y}\iota_{G*}Z).
\]
Using the product connection, we have
\[
 \widehat\nabla_{\iota_{G*}Y}\iota_{G*}Z
 =D_YZ+Y(ZG)\partial_z,
\]
and consequently
\begin{align*}
 II_\Gamma(Y,Z)
 &=-h(P,D_YZ)+\beta Y(ZG)\\
 &=\beta\bigl(Y(ZG)-(D_YZ)G\bigr)\\
 &=\beta D^2G(Y,Z).
\end{align*}
Taking the trace with respect to the induced metric $\bar h$
and using the divergence identity derived above yields
\[
 H_\Gamma=\beta A:D^2G=\diver_hP.
\]
Furthermore, since $\iota_G^*\widehat K=K$ and the induced
metric on the graph is $\bar h$, we obtain
\[
 \tr_{\Gamma_G}\widehat K
 =A:K=\vartheta-K(P,P),
\]
whereby substituting into \eqref{eq:optical} gives
\[
 B_KG=W(H_\Gamma-\tr_{\Gamma_G}\widehat K).
\]

Finally, identifying the graph $\Gamma_G$ with the hypersurface
$\Sigma$ through the graph embedding $\iota_G$,  we regard its height function as $G$. By the
definition of the gradient with respect to $\bar h$, we have
\[
 X=\nabla_\Gamma G=A\,\dd G.
\]
Using the expression for $A$, we get
\[
 X=DG-(PG)P
 =(1-|P|_h^2)DG=\beta^2DG=\beta P,
\]
and consequently, we have
\[
 |X|_{\bar h}^2
 =\dd G(X)=\beta^2|DG|_h^2=1-\beta^2.
\]
The rank-one determinant formula gives
\[
 \det\bar h=(1+|DG|_h^2)\det h=W^2\det h,
\]
from which the volume identities in
\eqref{eq:graph-volume} follow.
\end{proof}

Through Lemma~\ref{lem:auxgraph-geometry}, we see that Jang's
equation is equivalent to the scalar mean curvature prescription
\[
 H_\Gamma=\tr_{\Gamma_G}\widehat K,
\]
whereas the stronger tensor identity $D^2G=WK$ corresponds
to equality of the second fundamental forms, in the sense
that
\[
 II_\Gamma=\iota_G^*\widehat K
\]
under the identification of tensors with their pullbacks.
The distinction between scalar and tensor calibration is
therefore also reflected in the geometry of the auxiliary
Riemannian graph.

There are several consequences of Lemma~\ref{lem:auxgraph-geometry}
that will be fundamental in our analysis of the regularized
optical equation. First, by assertion~(1) of the lemma,
the downward-pointing unit normal satisfies
\[
 \mathcal N=P-\beta\partial_z,\qquad
 -\widehat h(\mathcal N,\partial_z)=\beta.
\]
Since $\beta=(1+|DG|_h^2)^{-1/2}$, the possible divergence
of the spatial gradient is encoded by the vanishing of
the angle function. As $\beta$ approaches zero, the graph
normal becomes horizontal, or equivalently, the tangent
space of the graph approaches one containing the vertical
direction. It is important to distinguish this phenomenon
from a loss of intrinsic geometric regularity: a sequence
of auxiliary graphs may converge smoothly to a vertical
cylinder even though the corresponding spatial gradients
become unbounded.

Secondly, through the graph embedding $\iota_G$,
the gradient $\nabla_{\bar h}G$ in
\eqref{eq:graph-gradient-bound} is identified with
the intrinsic gradient $\nabla_\Gamma G$ of the height
function, as in assertion~(3) of
Lemma~\ref{lem:auxgraph-geometry}. Thus, although
$|DG|_h$ may become unbounded, we have
\[
 |\nabla_\Gamma G|_{\bar h}^2
 =\frac{|DG|_h^2}{1+|DG|_h^2}
 =1-\beta^2\leq1.
\]
In particular, on regions where $\beta\leq\varepsilon<1$,
this identity gives
\[
 \sqrt{1-\varepsilon^2}
 \leq|\nabla_\Gamma G|_{\bar h}\leq1,
\]
which shows that $|\nabla_\Gamma G|_{\bar h}\to1$ as $\beta\to0$.
On such regions, the height function has no critical
points and therefore provides a natural local
longitudinal coordinate on the auxiliary graph.

Finally, the angle function $\beta$ determines the
relation between the volume measures on $\Gamma_G$
and $\Sigma$. By \eqref{eq:graph-volume}, we have
$\dd V_h=\beta\,\dd V_\Gamma$, so that a region of
large volume with respect to the graph metric $\bar h$
may correspond to a region of small volume with respect
to the spatial metric $h$ when $\beta$ is small.
This change of volume measure will play an important
role in our comparison of stationary densities in
Section~\ref{sec:stat}. Indeed, identifying $\Gamma_G$
with $\Sigma$ through the graph embedding $\iota_G$,
we have
\[
 \rho\,\dd V_h=(\beta\rho)\,\dd V_\Gamma.
\]
Thus, if $\rho$ denotes the stationary density with
respect to $\dd V_h$, then $\beta\rho$ is the density
of the same stationary measure with respect to the
graph volume measure $\dd V_\Gamma$.

The auxiliary graph construction of
Lemma~\ref{lem:auxgraph-geometry} provides a Riemannian
geometric interpretation of the optical equation
$B_KG=0$. To relate this scalar equation to the full
tensor-calibration defect $\mathcal E_G=D^2G-WK$,
we return to the Lorentzian geometry of the local
unit timelike eikonal extension constructed in
Lemma~\ref{lem:eikonal}. Applying the Raychaudhuri
equation to the associated timelike geodesic congruence,
we obtain the following evolution identity.
\begin{proposition}[Lorentzian evolution of the optical quantity]
\label{prop:optical-raychaudhuri}
Let $G$ be a smooth spatial function on $\Sigma$, and let
$T$ be a local unit timelike eikonal extension of $G$ as
in Lemma~\ref{lem:eikonal}. For $V=-\nabla^gT$, we have
\begin{equation}\label{eq:raychaudhuri}
 V(\Box_gT)\big|_\Sigma
 =|D^2G-WK|_{\bar h}^2+\Ric_g(V,V)
 =:Q_G.
\end{equation}
Under the timelike convergence condition \eqref{eq:tcc},
we have $Q_G\geq0$, with equality precisely when
\[
 D^2G=WK,\qquad \Ric_g(V,V)=0.
\]\end{proposition}

\begin{proof}
By Lemma~\ref{lem:eikonal-properties}, the vector field
$V=-\nabla^gT$ defines a hypersurface-orthogonal unit timelike
geodesic congruence. Its expansion is given by
\[
 \Theta=\diver_gV=-\Box_gT.
\]
Since the acceleration and vorticity both vanish, the timelike
Raychaudhuri equation gives
\[
 V(\Theta)=-|\nabla^gV|_g^2-\Ric_g(V,V).
\]
Using $V=-\nabla^gT$, we obtain
\[
 V(\Box_gT)=|\nabla_g^2T|_g^2+\Ric_g(V,V).
\]
Restricting this identity to $\Sigma$ and applying
Proposition~\ref{prop:restriction} gives
\eqref{eq:raychaudhuri}. Under \eqref{eq:tcc}, both terms
on the right-hand side are nonnegative, from which the
remaining assertions follow.
\end{proof}

We refer to the quantity
$ Q_G=|\mathcal E_G|_{\bar h}^2+\Ric_g(V,V)$
in \eqref{eq:raychaudhuri} as the \emph{geometric defect}.
 The significance
of \eqref{eq:raychaudhuri} is that, although the optical
operator is a scalar trace of the tensor-calibration defect,
its evolution along the timelike geodesic congruence
detects the squared norm of the entire tensor.
Consequently, if a unit timelike eikonal potential satisfies
the wave equation throughout an open spacetime region,
then $Q_G$ vanishes on each spacelike hypersurface in
that region, whereby both the spacetime Hessian and the Ricci
contraction in the direction of the timelike gradient
must therefore vanish.

The difficulty is that solving the optical equation
$B_KG=0$ on an individual hypersurface $\Sigma_s$ does
not imply that the associated local eikonal extension
satisfies the wave equation away from $\Sigma_s$.
Furthermore, solutions obtained separately on the
hypersurfaces $\Sigma_s$ need not arise as restrictions
of a single spacetime potential.

Our objective is now to recover the information contained
in the geometric defect $Q_G$ through the variation
of the spatial elliptic solutions with respect to $s$.
To this end, we introduce a positive regularization
of the weighted optical operator, for which we can
establish smooth solvability on each $\Sigma_s$ and
smooth dependence on the parameter $s$.

\subsection{Regularization and elliptic estimates}

The direct solution of Jang's equation \eqref{eq:jang}
on a compact spatial manifold presents a difficulty:
in general, the geometric data do not provide a priori
bounds sufficient to guarantee global smooth solvability.
Following the classical regularization approach to Jang's
equation of Schoen--Yau and Eichmair, we introduce a positive
parameter $\tau$ \cite{SchoenYau,Eichmair}. However, in order to preserve the exact
identification of the optical operator with the restriction
of the Lorentzian wave operator established in
Proposition~\ref{prop:restriction}, namely
\[
 B_KG=\Box_gT|_\Sigma,
\]
we apply the regularization directly to the weighted
optical operator $B_K$ defined in \eqref{eq:optical}.

For $\tau>0$,  we consider therefore the \emph{regularized optical equation}
\begin{equation}\label{eq:reg}
 B_KG_\tau=\tau G_\tau=:u.
\end{equation}
Throughout the subsequent uniform analysis, we restrict to
$0<\tau\leq1$.

In deriving the differential identities and a priori estimates,
we will consider the more general equation
\[
 B_KG=\mathcal F(G),\qquad
 u=\mathcal F(G),\qquad a=\mathcal F'(G)\geq0,
\]
where $\mathcal F$ is smooth. The regularized optical equation then
corresponds to $\mathcal F(G)=\tau G$ and $a=\tau$.

By Lemma~\ref{lem:auxgraph-geometry}, the equation takes the
prescribed mean curvature form
\begin{equation}\label{eq:graph-pmc}
 H_\Gamma=\vartheta-K(P,P)+u\beta.
\end{equation}
In particular, for the regularized optical equation, we have
\[
 H_{\Gamma_\tau}-\tr_{\Gamma_\tau}\widehat K
 =\tau G_\tau\beta_\tau.
\]

In contrast to the usual capillarity
regularization of the unweighted Jang equation
\cite{SchoenYau,Eichmair,Zhao}, the right-hand side of the
prescribed mean curvature equation is $\tau G_\tau\beta_\tau$,
rather than $\tau G_\tau$.
The additional angle factor $\beta_\tau$ reflects
the distinction between the Lorentzian and graphical
interpretations of the regularization. The quantity
$\tau G_\tau$ represents the restriction of the Lorentzian
wave operator to the receiving hypersurface, while
$\tau G_\tau\beta_\tau$ represents its contribution to
the mean curvature prescription on the auxiliary graph.
In regions where the graph becomes nearly vertical, the
latter contribution is attenuated by the small angle
function. Thus a bound for the Lorentzian optical quantity
also gives a bound for its contribution to the mean
curvature, without requiring a bound for the original
spatial gradient. This is precisely the normalization
compatible with the Lorentzian evolution identity that
we will develop in Section~\ref{sec:evolution}.

We first study the differential equation satisfied by the
angle function $\beta$. Recall from \eqref{eq:ellipticity}
that the smallest eigenvalue of the principal coefficient
tensor $A$ of the optical operator, relative to $h^{-1}$,
is $\beta^2$. An equation for the angle function will
therefore provide a means of controlling the spatial
gradient of solutions. Furthermore, we will see that
the same equation gives a representation of the
linearized optical operator in terms of the intrinsic
geometry of the auxiliary graph $\Gamma_G$.

We begin by introducing the operators that enter these
identities. For a smooth solution of $B_KG=\mathcal F(G)$,
we first recall from
Lemma~\ref{lem:auxgraph-geometry} that
$X=\nabla_\Gamma G=\beta P$, and we set 
\begin{align*}
 b&:=uX+2K(P,\cdot)^{\sharp_{\bar h}},\\
 \Dg&:=\Delta_\Gamma+b\cdot\nabla_\Gamma,\\
 c&:=|II_\Gamma|_{\bar h}^2+\Ric_h(P,P)+P\vartheta
 -(D_PK)(P,P)+a|P|_h^2.
\end{align*}
Here, tensors on $\Gamma_G$ are identified with their
pullbacks to $\Sigma$ through the graph embedding
$\iota_G$, and $\sharp_{\bar h}$ denotes the operation
of raising a covector index with respect to the metric
$\bar h$. In particular, $K(P,\cdot)$ is a covector
on $\Sigma$, and its associated vector field with
respect to $\bar h$ is given by
\[
 K(P,\cdot)^{\sharp_{\bar h}}
 =A\,K(P,\cdot).
\]
The contraction $b\cdot\nabla_\Gamma$ is taken with
respect to the graph metric $\bar h$.

We define the \emph{optical Jacobi operator} by
\[
 J=\Dg+c,
\]
and denote by
\[
 L=DB_K(G)
\]
the linearization of the optical operator with the background
data $(h,K)$ held fixed.

The angle function $\beta$, the graph height function $G$
and the linearized optical operator $L$ satisfy the
following identities.

\begin{lemma}[Angle, height and linearization]\label{lem:angle}
Let $G$ be a smooth solution of $B_KG=\mathcal F(G)$, with
$\mathcal F'\geq0$, and let $J$ and $L$ be as above.

\begin{enumerate}
 \item The angle function is a positive solution of the
 optical Jacobi equation, and the linearized optical
 operator has the ground-state representation
 \begin{equation}\label{eq:angle}
  J\beta=0,\qquad
  L=\beta^{-1}J(\beta\,\cdot)
  =\Dg+2\nabla_\Gamma\log\beta\cdot\nabla_\Gamma.
 \end{equation}

 \item The expression for the linearized operator on the
 original spatial hypersurface is
 \begin{equation}\label{eq:physical-linear}
  Lv=\beta^{-1}\diver_h(\beta A\,\dd v)
  +u\beta P(v)+2K(P,A\,\dd v).
 \end{equation}
 In particular, $L1=0$, and its principal coefficient
 tensor is $A=\bar h^{-1}$.

\item Let $z$ denote the vertical coordinate function on
the auxiliary product $\Sigma\times\R$. Identifying its
restriction to $\Gamma_G$ with $G$ through the graph
embedding $\iota_G$, so that $z\circ\iota_G=G$, the graph
height function satisfies
\begin{equation}\label{eq:height}
 \Dg G=u+\beta(\vartheta+K(P,P)),\qquad
 |X|_{\bar h}^2=|P|_h^2,\qquad
 \dd V_h=\beta\,\dd V_\Gamma.
\end{equation}\end{enumerate}
\end{lemma}

\begin{proof}
We first establish the equation for the angle function.
To this end, we record two identities involving the spatial
derivatives of $\beta$ and $P$:
\begin{equation}\label{eq:angle-diff}
 D\log\beta=-\beta D^2G(P,\cdot),\qquad
 D_PP=-A\,\dd\log\beta.
\end{equation}
Indeed, differentiating $W$ gives $D_iW=P^jD_{ij}G$, and
since $\beta=W^{-1}$, we obtain
\[
 D_i\log\beta=-\beta P^jD_{ij}G.
\]
For the second identity, differentiation of $P=\beta DG$
along $P$ gives
\[
 D_PP=(P\log\beta)P+\beta D_PDG.
\]
By the first identity in \eqref{eq:angle-diff}, we have
\[
 \beta D_PDG=-(D\log\beta)^{\sharp_h},
\]
and consequently
\[
 D_PP=-(D\log\beta)^{\sharp_h}
 +(P\log\beta)P=-A\,\dd\log\beta.
\]

The equation for the angle function arises from the vertical
translation symmetry of the auxiliary Riemannian product.
Consider the variation of $\Gamma_G$ generated by the vector
field $\partial_z$. Its normal speed is
\[
 \widehat h(\partial_z,\mathcal N)=-\beta,
\]
while its tangential component is the intrinsic gradient
$X$ of the height function. Although the prescribed mean
curvature equation need not be invariant under vertical
translations, these translations are isometries of the
auxiliary product. Consequently, the mean curvature of the
translated graph, pulled back by the variation, is unchanged.

With our convention for the second fundamental form, the
first variation formula for mean curvature under a variation
with normal speed $\varphi$ and tangential component $Y$ is
\[
 \delta H=-\Delta_\Gamma\varphi
 -\bigl(|II_\Gamma|^2+
 \Ric_{\widehat h}(\mathcal N,\mathcal N)\bigr)\varphi
 +Y(H).
\]
Substituting $\varphi=-\beta$ and $Y=X$, and using the
invariance of mean curvature under vertical translations,
we obtain
\begin{equation}\label{eq:translation-jacobi}
 (\Delta_\Gamma+|II_\Gamma|^2+\Ric_h(P,P))\beta
 =-XH_\Gamma,
\end{equation}
where we have used the product structure of the auxiliary
metric to obtain
\[
 \Ric_{\widehat h}(\mathcal N,\mathcal N)=\Ric_h(P,P).
\]

To express the right-hand side of
\eqref{eq:translation-jacobi}, we differentiate the
prescribed mean curvature equation \eqref{eq:graph-pmc}
in the direction $X$. Since $X=\beta P$ under the
identification of the graph with the spatial base, we
have $Xf=\beta Pf$ for functions $f$ on $\Sigma$.

Using \eqref{eq:angle-diff}, we obtain
\begin{align*}
 X\vartheta
 &=\beta P\vartheta,\\
 X(K(P,P))
 &=\beta(D_PK)(P,P)+2\beta K(P,D_PP)\\
 &=\beta(D_PK)(P,P)-2K(P,A\,\dd\beta).
\end{align*}
Furthermore, since $u=\mathcal F(G)$, we have
$Xu=aXG=a|X|_{\bar h}^2$, and consequently
\[
 X(u\beta)=a\beta|X|_{\bar h}^2+uX\beta.
\]
Differentiating \eqref{eq:graph-pmc} and collecting
these identities gives
\begin{equation}\label{eq:mean-curv-derivative}
 \begin{split}
 XH_\Gamma={}&
 \beta\{P\vartheta-(D_PK)(P,P)+a|P|_h^2\}\\
 &+2K(P,A\,\dd\beta)+uX\beta.
 \end{split}
\end{equation}
Substituting this expression into
\eqref{eq:translation-jacobi}, we obtain
\[
 \begin{aligned}
 0={}&\Delta_\Gamma\beta
 +\bigl(uX+2K(P,\cdot)^{\sharp_{\bar h}}\bigr)(\beta)\\
 &+\bigl(
 |II_\Gamma|^2+\Ric_h(P,P)+P\vartheta
 -(D_PK)(P,P)+a|P|_h^2
 \bigr)\beta.
 \end{aligned}
\]
Through the definitions of $b$, $\Dg$ and $c$, this is
precisely the equation $J\beta=0$.

We next establish the expression for the linearization
of the optical operator. For a variation $G+\eps v$,
differentiation at $\eps=0$ gives
\[
 \delta W=P(v),\qquad
 \delta\beta=-\beta^2P(v),\qquad
 \delta P=\beta A\,\dd v.
\]
Indeed, the last identity follows from
\[
 \delta P=\beta Dv-\beta^2P(v)DG
 =\beta\bigl(Dv-P(v)P\bigr).
\]
Differentiating the divergence formulation
\eqref{eq:optical} and using $B_KG=u$, we obtain
\begin{align*}
 Lv
 &=P(v)\{\diver_hP-\vartheta+K(P,P)\}\\
 &\quad+W\{\diver_h(\beta A\,\dd v)
       +2\beta K(P,A\,\dd v)\}\\
 &=u\beta P(v)+\beta^{-1}\diver_h(\beta A\,\dd v)
       +2K(P,A\,\dd v).
\end{align*}
This proves \eqref{eq:physical-linear}. In particular,
$L1=0$, which also follows from the invariance of $B_K$
under addition of constants. The principal coefficient
tensor of $L$ is $A=\bar h^{-1}$.

To relate this expression to the intrinsic graph geometry,
we use the volume identity \eqref{eq:graph-volume}.
Since $\dd V_\Gamma=\beta^{-1}\dd V_h$, the intrinsic
graph Laplacian satisfies
\[
 \Delta_\Gamma v
 =\beta\diver_h(\beta^{-1}A\,\dd v).
\]
Comparing this expression with the divergence term in
\eqref{eq:physical-linear} gives
\[
 \beta^{-1}\diver_h(\beta A\,\dd v)
 =\Delta_\Gamma v+2A(\dd\log\beta,\dd v).
\]
Moreover, since $X=\beta P$ by Lemma \ref{lem:auxgraph-geometry}, the remaining first-order
terms in \eqref{eq:physical-linear} satisfy
\[
 u\beta P(v)+2K(P,A\,\dd v)=b\cdot\nabla_\Gamma v.
\]
Consequently,
\[
 L=\Dg+2\nabla_\Gamma\log\beta\cdot\nabla_\Gamma.
\]

We recognize this expression as the ground-state transformation
of the optical Jacobi operator. Indeed, applying the product
rule to $J(\beta v)$ and using $J\beta=0$ gives
\begin{align*}
 J(\beta v)
 &=\beta\Dg v
 +2\langle\nabla_\Gamma\beta,\nabla_\Gamma v\rangle_{\bar h}
 +vJ\beta\\
 &=\beta\bigl(\Dg v+
 2\nabla_\Gamma\log\beta\cdot\nabla_\Gamma v\bigr)\\
 &=\beta Lv.
\end{align*}
This completes the proof of \eqref{eq:angle}.

We now establish the equation for the graph height.
Let $z$ denote the vertical coordinate function on the
auxiliary Riemannian product $(\Sigma\times\R,\widehat h)$.
Its restriction to $\Gamma_G$ is identified with $G$
through the graph embedding $\iota_G$, since
$z\circ\iota_G=G$. By the product structure of $\widehat h$,
the vertical vector field $\partial_z$ is parallel, and
hence $\widehat\nabla^2 z=0$. The restriction formula for
the Laplacian on a hypersurface therefore gives
\[
 \Delta_\Gamma G
 =-H_\Gamma\widehat h(\mathcal N,\partial_z)
 =\beta H_\Gamma.
\]
Substituting the prescribed mean curvature equation
\eqref{eq:graph-pmc}, we obtain
\[
 \Delta_\Gamma G
 =\beta(\vartheta-K(P,P))+u\beta^2.
\]
On the other hand, the expression for the drift vector
field $b$ gives
\[
 b(G)=u|X|_{\bar h}^2+2K(P,X)
 =u(1-\beta^2)+2\beta K(P,P).
\]
Adding these expressions yields
\[
 \Dg G=u+\beta(\vartheta+K(P,P)),
\]
as required. The remaining identities follow from
Lemma~\ref{lem:auxgraph-geometry}.
\end{proof}

The equation for the angle function arises naturally
from the vertical translation symmetry of the auxiliary
product. The normal speed of the translation field
$\partial_z$ is $-\beta$, while its tangential component
is the intrinsic height gradient $X=\nabla_\Gamma G$.
The first variation identity \eqref{eq:translation-jacobi},
together with \eqref{eq:mean-curv-derivative}, thus relates
the mean curvature of $\Gamma_G$ to the derivatives of
the angle and height functions.

For the regularized optical equation \eqref{eq:reg},
we have $a=\tau$, so that the regularization contributes
the nonnegative term $+\tau|P|_h^2$ to the zeroth-order
coefficient $c$ of the Jacobi operator $J$. Furthermore,
by \eqref{eq:physical-linear}, the principal coefficient
tensor of the linearized optical operator $L$ is
$A=\bar h^{-1}$. The ellipticity bounds
\eqref{eq:ellipticity},
\[
 \beta^2h^{-1}\leq A\leq h^{-1},
\]
show that $L$ is elliptic for every fixed smooth graph,
although its ellipticity relative to the spatial metric
$h$ may degenerate as $\tau\downarrow0$.

An important feature of the Jacobi equation $J\beta=0$
in \eqref{eq:angle} is that it is homogeneous in $\beta$,
and its coefficients, when expressed in terms of the
geometry of $\Gamma_G$ and the background data $(h,K)$,
contain no explicit negative powers of the angle function.
Once uniform local geometric estimates for the auxiliary
graphs have been established, this homogeneity will allow
us to normalize the positive solution $\beta$ locally
and apply Harnack inequalities and interior elliptic
estimates, even when $\beta$ becomes arbitrarily small.
In Section~\ref{sec:geom}, we will use this observation
to obtain estimates for the intrinsic derivatives of
$\beta$ relative to its magnitude, namely
\[
 |\nabla_\Gamma^j\beta|_{\bar h}\leq C_j\beta,
\]
rather than merely absolute derivative estimates.

The significance of \eqref{eq:angle} is that the angle
function $\beta$, which measures the degeneration of
ellipticity relative to $h$, is also the positive solution
that conjugates the Jacobi operator $J$ to the linearized
optical operator $L$. More precisely, the ground-state
transformation
\[
 L=\beta^{-1}J(\beta\,\cdot)
\]
removes the zeroth-order term of $J$ and produces a
diffusion operator satisfying $L1=0$. This representation
relates the analysis of the linearized optical equation
directly to the intrinsic geometry of the auxiliary
graph $\Gamma_G$.

One should distinguish this ground-state representation
from that of a selfadjoint Schr\"odinger operator. The
drift term $2K(P,\cdot)^{\sharp_{\bar h}}$ need not be
the gradient of a scalar potential with respect to
$\bar h$, and the corresponding diffusion need not be
reversible. Consequently, the positive solution $\beta$
does not by itself determine the stationary density of
$L$. Nevertheless, the relation between $J$ and $L$
in \eqref{eq:angle} provides the starting point for
our comparison of stationary densities in
Section~\ref{sec:stat}.

The principal difficulty in establishing this comparison
is that the intrinsic diameter of $\Gamma_G$ may become
unbounded as $\tau\downarrow0$. Although local elliptic
estimates give uniform relative bounds on neighbourhoods
of bounded intrinsic diameter, their iteration along
paths of increasing length does not in general yield
a uniform comparison. To overcome this difficulty, we
will exploit the additional geometric information
contained in the equations for the angle and height
functions, \eqref{eq:angle} and \eqref{eq:height}.

For the moment, we use these two equations to establish
the a priori estimates required for smooth solvability
of the regularized optical equation \eqref{eq:reg}.
Recall from \eqref{eq:ellipticity} that ellipticity
relative to the spatial metric $h$ degenerates as
$|DG|_h$ becomes unbounded. Thus a height bound alone
does not immediately provide the ellipticity bounds
required by the continuity method. Combining the
Jacobi equation $J\beta=0$ with the equation for the
height function in \eqref{eq:height}, we obtain a
gradient estimate in terms of the height oscillation
of $G$.

\begin{lemma}[A priori bounds]\label{lem:grad}
Let $G$ be a smooth solution of $B_KG=\mathcal F(G)$ on a
compact spatial manifold $\Sigma$ without boundary, where
$\mathcal F'\geq0$. Set $u=\mathcal F(G)$ and recall that
$\vartheta=\tr_h K$ by \eqref{eq:gaussian}.
There exists a constant $\Lambda>0$, depending only on
the smooth background data $(h,K)$ and uniform over a
compact smooth family of such data, such that
\begin{equation}\label{eq:grad}
 \begin{split}
 \norm{u}_\infty&\leq\norm{\vartheta}_\infty,\\
 W(x)&\leq\frac{2}{\sqrt3}
 \exp\bigl(\Lambda\min\{G(x)-\min G,\max G-G(x)\}\bigr).
 \end{split}
\end{equation}
\end{lemma}
\begin{proof}
We first establish the bound on $u$. At a maximum or minimum
of $G$, we have
\[
 DG=0,\qquad W=\beta=1,\qquad P=0,\qquad A=h^{-1},
\]
and hence the optical equation reduces to
\[
 \mathcal F(G)=\Delta_hG-\vartheta.
\]
By the sign of the Laplacian at the extrema, we obtain
\[
 \mathcal F(\max G)\leq-\min\vartheta,\qquad
 \mathcal F(\min G)\geq-\max\vartheta.
\]
Since $\mathcal F$ is nondecreasing, it follows that
\[
 -\max\vartheta\leq u\leq-\min\vartheta,
\]
which proves the first estimate in \eqref{eq:grad}.

For the gradient estimate, we set $w=-\log\beta=\log W$.
Since $J\beta=0$ and $\beta=e^{-w}$, we have
\[
 \Dg\beta
 =\beta\bigl(-\Dg w+|\nabla_\Gamma w|_{\bar h}^2\bigr),
\]
and consequently
\begin{equation}\label{eq:log-angle}
 \Dg w=c+|\nabla_\Gamma w|_{\bar h}^2.
\end{equation}
Recall that
\[
 c=|II_\Gamma|^2+\Ric_h(P,P)+P\vartheta
 -(D_PK)(P,P)+a|P|_h^2.
\]
The terms $|II_\Gamma|^2$ and $a|P|_h^2$ are nonnegative.
Since $|P|_h\leq1$, the remaining terms are bounded below
by a constant $-C_0$ depending only on the background
data. Similarly, through \eqref{eq:height} and the
bound on $u$, we obtain
\[
 |\Dg G|\leq C_1
\]
for a constant $C_1$ with the same dependence.

We choose $\Lambda>0$ sufficiently large that
\[
 \frac{\Lambda^2}{4}>C_0+\Lambda C_1,
\]
and consider the auxiliary function $w-\Lambda G$.
Let $x_+$ be a point at which it attains its maximum.
At $x_+$, we have
\[
 \nabla_\Gamma w=\Lambda\nabla_\Gamma G=\Lambda X.
\]
By the maximum principle and \eqref{eq:log-angle},
we obtain
\begin{align*}
 0
 &\geq\Dg(w-\Lambda G)\\
 &\geq|\nabla_\Gamma w|_{\bar h}^2-C_0-\Lambda C_1\\
 &=\Lambda^2|P|_h^2-C_0-\Lambda C_1.
\end{align*}

The quadratic term in $\Lambda$
dominates the adverse terms of orders $\Lambda$ and
one whenever $|P|_h^2\geq1/4$. Thus the maximum of the
auxiliary function must occur at a point where the
spatial gradient is controlled.
By our choice of $\Lambda$, we thus obtain
\[
 |P(x_+)|_h^2<\frac14,
\]
and since $|P|_h^2=1-\beta^2$, this gives
$W(x_+)<2/\sqrt3$. Comparing the maximum value of
$w-\Lambda G$ with its value at an arbitrary point $x$,
we have
$$
 w(x)-\Lambda G(x)
 \leq w(x_+)-\Lambda G(x_+)\leq\log(2/\sqrt3)-\Lambda\min G.$$
Consequently,
\[
 w(x)\leq\log(2/\sqrt3)+\Lambda(G(x)-\min G).
\]
Applying the same argument to $w+\Lambda G$ gives
\[
 w(x)\leq\log(2/\sqrt3)+\Lambda(\max G-G(x)).
\]
Combining the two inequalities and exponentiating proves
the second estimate in \eqref{eq:grad}.
\end{proof}

The preceding estimate controls the spatial
gradient through the distance of the height function
from either of its extrema. The choice of the auxiliary
functions $w\pm\Lambda G$ makes it possible to exploit
the positive quadratic term in the logarithmic angle
equation without requiring an upper bound for the
curvature of the auxiliary graph.
This form of the estimate will be particularly useful
when the regularization parameter tends to zero. Although
the total height oscillation may become unbounded, the
estimate continues to give uniform slope control on
height layers lying within a bounded distance of either
extremum. These regions will provide natural bounded-slope
portions of the regularized graphs.

We now record the consequences of Lemma~\ref{lem:grad} for the
regularized optical equation.

\begin{corollary}[Bounds for regularized solutions]
\label{cor:regularized-bounds}
Let $G_\tau$ be a smooth solution of \eqref{eq:reg}.
Then the following estimates hold, with $\Lambda$ as in
Lemma~\ref{lem:grad}.

\begin{enumerate}
 \item The height satisfies
 \[
  -\max\vartheta\leq\tau G_\tau\leq-\min\vartheta.
 \]
 In particular,
 \[
  \tau\norm{G_\tau}_\infty\leq\norm{\vartheta}_\infty.
 \]

 \item The spatial gradient satisfies the fixed-parameter
 estimate
 \begin{equation}\label{eq:fixed-gradient}
  \norm{W_\tau}_\infty
  \leq\frac{2}{\sqrt3}
  \exp\left(\frac{\Lambda\norm{\vartheta}_\infty}{\tau}\right).
 \end{equation}
 More precisely,
 \[
  \osc G_\tau\leq\frac{\osc\vartheta}{\tau},
  \qquad
  \norm{W_\tau}_\infty
  \leq\frac{2}{\sqrt3}
  \exp\left(\frac{\Lambda\osc\vartheta}{2\tau}\right).
 \]

 \item For every $R>0$, on the extremal height layers
 satisfying
 \[
  \min\{G_\tau-\min G_\tau,\max G_\tau-G_\tau\}\leq R,
 \]
 we have
 \[
  \beta_\tau\geq\frac{\sqrt3}{2}e^{-\Lambda R},
 \]
 independently of $\tau$ and of the total height oscillation.
\end{enumerate}
\end{corollary}

\begin{proof}
The height estimates follow from the first part of the proof
of Lemma~\ref{lem:grad}, with $u=\tau G_\tau$. In particular,
\[
 \osc G_\tau\leq\frac{\osc\vartheta}{\tau}.
\]
Since
\[
 \min\{G_\tau-\min G_\tau,\max G_\tau-G_\tau\}
 \leq\tfrac12\osc G_\tau
 \leq\norm{G_\tau}_\infty,
\]
the gradient estimates follow from \eqref{eq:grad}. Finally,
the estimate on the extremal height layers follows directly
from the same inequality and the identity $\beta_\tau=W_\tau^{-1}$.
\end{proof}

In particular, if $\vartheta=\tr_h K$  is spatially constant, the
height estimate gives the exact constant solution
$G_\tau=-\vartheta/\tau$.

For each fixed positive regularization parameter, the
height and gradient estimates of Lemma~\ref{lem:grad}
allow us to establish existence of smooth solutions
of the regularized optical equation by the method of
continuity. Uniqueness will follow from the maximum principle,
while smooth dependence on the background data follows
from the implicit function theorem, as shown in the following theorem.

\begin{theorem}[Regularized solvability]\label{thm:existence}
Let $(\Sigma,h)$ be a smooth compact connected Riemannian
manifold without boundary, and let $K$ be a smooth symmetric
covariant two-tensor on $\Sigma$. For every $\tau>0$,
equation \eqref{eq:reg} admits a unique smooth solution
$G_\tau$.

Moreover, for a smooth compact family of metrics and tensors,
the solution depends smoothly on the background parameter
at each fixed positive $\tau$.
\end{theorem}

\begin{proof}
We first establish uniqueness. Suppose $G_1,G_2$ solve
\eqref{eq:reg}, and let $x$ be a maximum point of their
difference $G_1-G_2$. At $x$, the gradients of the two
functions agree, so the corresponding values of $A$ and $W$
agree. Moreover,
\[
 D^2G_1-D^2G_2\leq0.
\]
Subtracting the two optical equations at $x$, we obtain
\[
 \tau(G_1-G_2)
 =A:(D^2G_1-D^2G_2)\leq0.
\]
Since $\tau>0$, the maximum of $G_1-G_2$ is nonpositive,
giving $G_1\leq G_2$. Interchanging the two solutions gives
the opposite inequality, and hence $G_1=G_2$.

For existence, we use the continuity path
$K\mapsto\lambda K$, with $\lambda\in[0,1]$, and consider
the family of equations
\[
 B_{\lambda K}G=\tau G.
\]
At $\lambda=0$, the function $G=0$ is a solution.
We denote by $\mathcal I$ the set of parameters
$\lambda\in[0,1]$ for which a smooth solution exists.

At every smooth solution, the linearization of the regularized
equation is $L-\tau I$. By the maximum principle, this
operator has trivial kernel. Moreover, by homotopy invariance of the Fredholm index,
$L-\tau I$ has the same index as the invertible elliptic
operator $\Delta_h-\tau I$, and hence has index zero. Consequently, for $0<\alpha<1$,
\[
 L-\tau I:C^{2,\alpha}(\Sigma)
 \longrightarrow C^{0,\alpha}(\Sigma)
\]
is an isomorphism. The implicit function theorem therefore
gives openness of $\mathcal I$, with smoothness of the
resulting solutions following from elliptic regularity.

To establish closedness, we apply Lemma~\ref{lem:grad} and
Corollary~\ref{cor:regularized-bounds} along the compact
family of tensors $\lambda K$. At fixed $\tau>0$, we obtain
uniform height and gradient bounds, independently of
$\lambda$.

We derive the initial H\"older estimate for $DG$ from the
divergence formulation of the equation. In local spatial
coordinates, it takes the form
\begin{equation}\label{eq:coordinate-divergence}
 \partial_i\mathscr A^i(x,DG)=\mathscr S(x,G,DG).
\end{equation}
where
\[
 \mathscr A^i=\sqrt{\det h}\,\frac{h^{ij}G_j}{W},
 \qquad
 \mathscr S=\sqrt{\det h}
 \bigl(\lambda\vartheta-\lambda K(P,P)+\tau\beta G\bigr).
\]
Differentiating the flux with respect to its gradient
argument gives
\[
 a^{ij}
 =\frac{\partial\mathscr A^i}{\partial G_j}
 =\sqrt{\det h}\,\beta A^{ij}.
\]
The fixed-parameter gradient estimate gives a uniform
positive lower bound for $\beta$, independently of $\lambda$.
Consequently, the coefficient matrices $a^{ij}$ are uniformly
elliptic on the coordinate neighbourhoods. Moreover, the
source $\mathscr S$ and the explicit spatial derivatives
of the flux are bounded on the controlled range of
$(G,DG)$.

To obtain the initial H\"older estimate for the gradient,
we must avoid introducing second derivatives of $G$
into the quantities to be controlled on the right-hand
side of the differentiated equation. The divergence
formulation of the optical equation in \eqref{eq:optical}
is particularly useful here, since the differentiated
source term can itself be retained in divergence form.
Thus, the right-hand side of the resulting equation
for the first derivatives of $G$ involves only quantities
already controlled by the height and gradient estimates
\eqref{eq:grad}.

For $v_k=\partial_kG$, differentiation of the local
divergence equation \eqref{eq:coordinate-divergence}
gives
\[
 \partial_i\bigl(a^{ij}\partial_jv_k+
 \mathscr A^i_{x_k}\bigr)=\partial_k\mathscr S,
\]
where $\mathscr A^i_{x_k}$ denotes differentiation of the
explicit spatial dependence of the flux with its gradient
argument held fixed. Equivalently,
\[
 \partial_i(a^{ij}\partial_jv_k)
 =\partial_i(\delta_k^i\mathscr S-\mathscr A^i_{x_k}).
\]
The vector field on the right-hand side is uniformly
bounded by the fixed-parameter height and gradient estimates,
without requiring control of $D^2G$. The classical interior
H\"older estimates for uniformly elliptic divergence-form
equations \cite[Theorem 8.24; see also Ch.~13]{GT}
therefore give uniform $C^{0,\alpha_0}$ estimates for
$v_k$ on smaller coordinate neighbourhoods, for some
$\alpha_0\in(0,1)$. Applying these estimates on a finite
atlas, with each working neighbourhood compactly contained
in its coordinate chart, gives a uniform $C^{1,\alpha_0}$
bound for $G$.

We now return to the nondivergence formulation of the
optical equation,
\[
 A^{ij}D_{ij}G=\tau G+\lambda WA^{ij}K_{ij}.
\]
The $C^{1,\alpha_0}$ estimate gives H\"older control of
both its principal coefficients and its right-hand side.
Classical Schauder estimates give a uniform
$C^{2,\alpha_0}$ bound, and bootstrapping gives uniform
estimates of all fixed orders.

Compactness in the corresponding H\"older spaces,
using a smaller H\"older exponent when necessary,
establishes closedness of $\mathcal I$. Since $\mathcal I$
is nonempty and both open and closed in $[0,1]$, we obtain
a smooth solution at $\lambda=1$.

Finally, consider a smooth family of background metrics
and tensors. At each fixed positive $\tau$, the derivative
of the regularized equation with respect to $G$ remains
the invertible operator $L-\tau I$. The implicit function
theorem therefore gives smooth local dependence of the
solution on the background parameter. By uniqueness,
these local branches agree on their overlaps. Applying
the same argument in higher H\"older spaces gives joint
smoothness of the solution family.
\end{proof}

The preceding argument uses neither timelike completeness
nor the timelike convergence condition. In particular,
the regularized optical equation \eqref{eq:reg} is
smoothly solvable for arbitrary smooth data $(h,K)$
on a compact spatial manifold $\Sigma$ without boundary.

The distinction between the spatial metric $h$ in
\eqref{eq:gaussian} and the effective metric
$\bar h=h+\dd G\otimes\dd G$ in \eqref{eq:effective}
becomes important at this point. For each fixed positive
$\tau$, the height and gradient estimates \eqref{eq:grad}
give the ellipticity bounds relative to $h$ required
by the method of continuity. However, the gradient
estimate \eqref{eq:fixed-gradient} deteriorates as
$\tau\downarrow0$.

The geometric interpretation of the optical equation
provided by Lemma~\ref{lem:auxgraph-geometry}, however, suggests
a different approach to the limiting problem. Rather
than seeking immediately a uniform bound for $|DG|_h$,
we first study the regularized graphs $\Gamma_{G_\tau}$
as hypersurfaces of the auxiliary Riemannian product
$(\Sigma\times\R,\widehat h)$. In this setting, divergence
of the spatial gradient corresponds to degeneration
of the angle function $\beta$, which may give rise to
vertical tangent spaces without a loss of intrinsic
geometric regularity. At the same time, the prescribed
mean curvature in \eqref{eq:graph-pmc} remains uniformly
bounded by virtue of the height estimate \eqref{eq:grad}
and the bounds $|P|_h<1$ and $0<\beta\leq1$.
This is the starting point of the geometric compactness
argument developed in Section~\ref{sec:geom}.

We conclude this section by examining the variation
of the regularized solutions along the family of
Cauchy hypersurfaces $\Sigma_s$. Restoring the dependence
on the Gaussian normal parameter $s$ introduced in
\eqref{eq:gaussian}, we denote by $G_{\tau,s}$ the unique
smooth solution of
\[
 B_{K_s}G_{\tau,s}=\tau G_{\tau,s},
\]
where the dependence of the optical operator on the
induced metric $h_s$ is understood.
By Theorem~\ref{thm:existence}, the regularized solutions
depend smoothly on $s$ for every fixed positive $\tau$.
Denote by $\dot B_{K_s}(G)$ the derivative of the optical
operator with respect to the background parameter, with
the function $G$ held fixed.
The evolution of the regularized solutions and the
corresponding resolvent have the following properties.

\begin{lemma}[Variation of the solutions and the positive resolvent]
\label{lem:positive-resolvent}
For each fixed $\tau>0$, the family $G_{\tau,s}$ satisfies
\begin{equation}\label{eq:time-linear}
 (\tau-L_{\tau,s})\partial_sG_{\tau,s}
 =\dot B_{K_s}(G_{\tau,s}).
\end{equation}
Moreover, the normalized resolvent
\begin{equation}\label{eq:resolvent}
 \Res_{\tau,s}=\tau(\tau-L_{\tau,s})^{-1}
\end{equation}
has the following properties:
\begin{enumerate}
 \item Positivity, meaning that 
$  \chi\geq0$  implies that $
  \Res_{\tau,s}\chi\geq0.$
 \item Preservation of constants:
$  \Res_{\tau,s}1=1.$
 \item Contraction estimate:
$  \norm{\Res_{\tau,s}\chi}_\infty
  \leq\norm{\chi}_\infty.$
\end{enumerate}
\end{lemma}

\begin{proof}
Differentiating the regularized optical equation with respect
to $s$, we obtain
\[
 \dot B_{K_s}(G_{\tau,s})
 +L_{\tau,s}\partial_sG_{\tau,s}
 =\tau\partial_sG_{\tau,s},
\]
which gives \eqref{eq:time-linear}.

For the remaining assertions, we fix $\tau$ and $s$.
By the invertibility established in
Theorem~\ref{thm:existence}, the resolvent in
\eqref{eq:resolvent} is well defined.

Suppose now that $\chi\geq0$, and let $v=\Res_{\tau,s}\chi$, so that
\[
 (\tau-L_{\tau,s})v=\tau\chi.
\]
If $v$ attained a negative minimum, then at that point
we would have $L_{\tau,s}v\geq0$, and consequently
\[
 (\tau-L_{\tau,s})v\leq\tau v<0,
\]
contradicting $\tau\chi\geq0$. Hence
$\Res_{\tau,s}\chi\geq0$.

Moreover, since $L_{\tau,s}1=0$ by Lemma~\ref{lem:angle},
we have
\[
 (\tau-L_{\tau,s})1=\tau,
\]
which gives $\Res_{\tau,s}1=1$.

Finally, applying the positive resolvent to the inequalities
\[
 -\norm{\chi}_\infty\leq\chi\leq\norm{\chi}_\infty
\]
and using preservation of constants, we obtain
\[
 -\norm{\chi}_\infty
 \leq\Res_{\tau,s}\chi
 \leq\norm{\chi}_\infty,
\]
which proves the contraction estimate.
\end{proof}

The introduction of the resolvent allows us
to relate two different notions of evolution. The
Raychaudhuri identity \eqref{eq:raychaudhuri} describes
the variation of the wave operator along the timelike
geodesic congruence generated by a local eikonal extension.
Equation \eqref{eq:time-linear}, on the other hand, describes
the variation of the elliptic solutions as the receiving
hypersurface is deformed in Gaussian normal time.

These variations are not the same: the first is determined
by the local Lorentzian extension of a fixed spatial
function, while the second is determined by solving a
regularized elliptic equation on each nearby hypersurface.
The linearized operator thus provides the relation between
these two variations.

In Section~\ref{sec:evolution}, we will use its positive
resolvent to transfer the nonnegative tensorial defect
appearing in the Lorentzian evolution identity to the
evolution of the regularized optical quantities. The
positivity of the resolvent is essential here, since
the information supplied by the timelike convergence
condition is a sign condition on the geometric defect.
Neither selfadjointness of the linearized operator nor
reversibility of its associated diffusion is needed
for this argument.

We have thus established the geometric identities and
the fixed-parameter solvability theory for the regularized
optical equation. The remaining difficulty is to control
the behaviour of the corresponding solutions as
$\tau\downarrow0$. We first address this problem at the
level of the intrinsic geometry of the auxiliary graphs,
without assuming a uniform bound for their spatial
gradients.

\section{Compactness and regularity of optical graphs}\label{sec:geom}

In the previous section, we established existence and uniqueness
of smooth solutions $G_{\tau,s}$ of the regularized optical
equation on the family of compact spacelike Cauchy hypersurfaces
$\Sigma_s$. The a priori estimates of that section, however, do
not exclude the divergence of either the height or the spatial
gradient of these solutions as $\tau\downarrow0$. In particular,
the lower ellipticity bound for the optical operator relative
to the original spatial metric may tend to zero.

In this section, we address this difficulty through the geometric
interpretation of the optical equation of  Section~2.1.
Following the approach of Schoen--Yau and Eichmair
\cite{SchoenYau,Eichmair}, we study the regularized solutions
as hypersurfaces of the auxiliary Riemannian product
$(\Sigma\times\R,\widehat h_s)$, where
$\widehat h_s=h_s+\dd z^2$.

The distinction between the regularity of the
auxiliary hypersurface $\Gamma_{G_\tau}$ and the regularity
of its representation as a graph over $\Sigma$ is critical.
By the ellipticity bounds \eqref{eq:ellipticity}, the
degeneration of ellipticity relative to the spatial metric
$h$ is measured by $\beta_\tau^2$. On the other hand, by
Lemma~\ref{lem:auxgraph-geometry}, the angle function
satisfies
\[
 -\widehat h(\mathcal N_\tau,\partial_z)=\beta_\tau.
\]
Consequently, as $\beta_\tau\to0$, the tangent spaces of
the auxiliary graphs approach tangent spaces containing
the vertical direction. Thus the divergence of the spatial
gradient does not necessarily correspond to a geometric
singularity: the auxiliary graphs may converge smoothly
to vertical hypersurfaces in the auxiliary product.
Our first objective is therefore to establish uniform
geometric regularity with respect to the induced graph
metric $\bar h$ defined in \eqref{eq:effective}, without
requiring a uniform positive lower bound for the angle
function $\beta_\tau$.

In Section~\ref{sec:epigraph}, we establish a uniform almost-minimizing
property for the epigraphs of the regularized solutions.
Together with the corresponding density estimates, this
allows us to obtain compactness of the translated epigraphs
and convergence of their perimeter measures. The restriction
to spatial dimensions $2\leq n\leq6$ enters in the
classification of the tangent cones of the resulting limits.

In Section~\ref{sec:allard}, we use this compactness and the classical
regularity theory of almost-minimizing boundaries and
varifolds to obtain uniform local graphical representations
of the regularized hypersurfaces. We then apply elliptic
estimates to the homogeneous Jacobi equation $J\beta=0$
in \eqref{eq:angle} of Lemma~\ref{lem:angle}, obtaining
bounds for the intrinsic derivatives of the angle function
$\beta$ relative to its magnitude. These estimates will
provide the geometric foundations for the stationary-density
comparison in Section~\ref{sec:stat}.

\subsection{Almost-minimizing boundaries and compactness}
\label{sec:epigraph}

Throughout this section, we work on a fixed compact interval
$I$ of Gaussian normal parameters as in \eqref{eq:gaussian}.
We identify the hypersurfaces $\Sigma_s$ with $\Sigma$ through
the Gaussian normal parametrization, and write
$G=G_{\tau,s}$ for a solution of the regularized optical
equation, with $0<\tau\leq1$.

The auxiliary metrics
\[
 \widehat h_s=h_s+\dd z^2
\]
form a smooth family by \eqref{eq:gaussian}, and are invariant under vertical translations. By compactness of $\Sigma$ and the parameter interval $I$,
together with the invariance of $\widehat h_s$ under
vertical translations, the local coordinate bounds,
volume estimates and local isoperimetric constants
of the auxiliary products can be chosen uniformly in
$s$ and independently of the vertical coordinate $z$.

We write $d=n+1$ for the dimension of the auxiliary
product. Throughout this section, the boundary of a
locally finite-perimeter set $E$ is understood in the
sense of the support of its perimeter measure, namely
$\operatorname{supp}|D\mathbf{1}_E|$.

Recall from  Lemma~\ref{lem:auxgraph-geometry}
that the epigraph $E_G$ and its outward unit normal
$\mathcal N$ are given by
\[
 E_G=\{(x,z)\in\Sigma\times\R:z>G(x)\},
 \qquad
 \mathcal N=P-\beta\partial_z.
\]
Since $P$ and $\beta$ depend only on $x\in\Sigma$,
we extend $\mathcal N$ from $\Gamma_G$ to the entire
auxiliary product by setting
\[
 \mathcal N(x,z)=P(x)-\beta(x)\partial_z
 \qquad\text{for all }(x,z)\in\Sigma\times\R.
\]
Here, $P(x)$ is identified with its horizontal lift
to the tangent space of the auxiliary product.
This extension is invariant under vertical translations
and remains a unit vector field, since
\[
 |\mathcal N|_{\widehat h_s}^2
 =|P|_{h_s}^2+\beta^2=1.
\]

The vertically extended unit normal $\mathcal N$ serves
as a calibrating vector field. Its unit norm and uniformly
bounded divergence allow us to establish an almost-minimizing
perimeter comparison for the epigraph $E_G$, following
the classical calibration argument for Jang graphs
\cite[Example~A.1]{Eichmair}.

\begin{lemma}[Uniform intrinsic almost-minimality]
\label{lem:perim}
There exists a constant $C>0$, independent of $\tau$ and $s$,
such that the epigraph $E_G$ satisfies
\begin{equation}\label{eq:perim}
 \Per_{\widehat h_s}(E_G;U)
 \leq \Per_{\widehat h_s}(F;U)
 +C\Vol_{\widehat h_s}(F\triangle E_G)
\end{equation}
for every locally finite-perimeter competitor $F$ whose
symmetric difference with $E_G$ satisfies
$ F\triangle E_G
 \Subset U.$
 
Moreover, the corresponding oriented boundary satisfies the
local integer-current almost-minimizing comparison of
\cite[Definition A.1]{Eichmair}. Both comparisons remain
valid under vertical translations, with the same constant.
\end{lemma}

\begin{proof}
The vertically extended unit normal satisfies
\[
 \diver_{\widehat h_s}\mathcal N
 =\diver_{h_s}P
 =\vartheta-K(P,P)+\tau G\beta.
\]
By the height estimate of Lemma~\ref{lem:grad}, we have
$\tau\|G\|_\infty\leq\|\vartheta\|_\infty$. Together with
$|P|_h\leq1$ and $0<\beta\leq1$, this gives
\[
 |\diver_{\widehat h_s}\mathcal N|
 \leq 2\|\vartheta\|_\infty+\|K\|_\infty.
\]
The right-hand side is uniformly bounded on the fixed
compact family of spatial data.

In an oriented coordinate neighbourhood, consider the
$n$-form
\[
 \omega=\iota_{\mathcal N}\dd V_{\widehat h_s}.
\]
Since $\mathcal N$ is a unit vector field, $\omega$
has pointwise comass one, where the comass is defined by
\[
 \|\omega\|_*=
 \sup_{\substack{e_1,\ldots,e_n\\
                 \widehat h_s\text{-orthonormal}}}
 |\omega(e_1,\ldots,e_n)|.
\]
In particular, the evaluation of $\omega$ on an oriented
$n$-dimensional current is bounded in absolute value by
the mass of that current, whenever the evaluation is
well defined.

Moreover, since $\mathcal N$ agrees with the outward
unit normal along $\Gamma_G$, the restriction of $\omega$
to the oriented boundary of $E_G$ is precisely the
induced volume form. By Cartan's formula, we have
\[
 \dd\omega=
 (\diver_{\widehat h_s}\mathcal N)\dd V_{\widehat h_s},
\]
and the uniform divergence bound therefore gives
\[
 |\dd\omega|_{\widehat h_s}\leq C.
\]
Thus $\omega$ saturates the comass inequality along
the oriented boundary $T=\partial[E_G]$, while its
failure to be closed is uniformly controlled.

Let $X$ be an integral $(n+1)$-current compactly
supported in an oriented neighbourhood $U$, and
denote by $\mathbf M_U$ the mass of a current in $U$,
computed with respect to $\widehat h_s$.
Choose a smooth cutoff $\chi\in C_c^\infty(U)$,
with $0\leq\chi\leq1$, equal to one on a neighbourhood
of the support of $X$. By Stokes' theorem,
\begin{align*}
 T(\chi\omega)
 &=(T+\partial X)(\chi\omega)
   -X(\dd(\chi\omega))\\
 &=(T+\partial X)(\chi\omega)-X(\dd\omega),
\end{align*}
where the last equality follows from $\chi=1$ and
$\dd\chi=0$ on a neighbourhood of the support of $X$.

Since $\omega$ restricts to the induced volume form
on $T$, while its comass is bounded by one, we obtain
\[
 \int_U\chi\,\dd\|T\|
 \leq
 \int_U\chi\,\dd\|T+\partial X\|
 +C\mathbf M_U(X),
\]
where $\|T\|$ and $\|T+\partial X\|$ denote the
corresponding mass measures.
The currents $T$ and $T+\partial X$ agree outside
$\operatorname{supp}X$. Since $\chi=1$ on a
neighbourhood of this support, cancellation of
the unchanged mass gives
\[
 \mathbf M_U(T)
 \leq \mathbf M_U(T+\partial X)+C\mathbf M_U(X).
\]
This is the asserted almost-minimizing comparison
for the oriented boundary $T=\partial[E_G]$.

For a set competitor $F$, take $X=[F]-[E_G]$.
Then
\[
 T+\partial X=\partial[F],
 \qquad
 \mathbf M_U(X)
 =\Vol_{\widehat h_s}(F\triangle E_G).
\]
Consequently, the current comparison yields
the perimeter inequality \eqref{eq:perim}.
The latter can also be obtained directly from the
Gauss--Green formula applied to $\mathcal N$, and
therefore does not require global orientability
of the auxiliary product.

Finally, vertical translations preserve the auxiliary
metric and the extended vector field, so the same
comparison holds for every vertical translate of $E_G$.
\end{proof}

The important feature of Lemma~\ref{lem:perim}
is that its comparison constant is independent of the
height and spatial slope of the regularized solutions.
Indeed, the normalization of the optical operator gives
the contribution $\tau G\beta$ to the mean curvature
prescription, which is bounded through the estimate for
$\tau G$ alone. Consequently, even though the original
spatial ellipticity may degenerate, the epigraphs remain
uniformly almost-minimizing in the auxiliary Riemannian
geometry.

We additionally note that the comparison \eqref{eq:perim} is weaker than perimeter
minimality, since a competitor is allowed an error
proportional to the volume of the symmetric difference.
Under rescaling about a boundary point, however, the
perimeter and volume terms scale with different powers
of the radius. The volume error becomes negligible at
sufficiently small scales, and it is this observation
that will allow us to use the classical regularity
theory of minimizing boundaries.

We next establish the density and perimeter estimates
that will be used in the compactness argument. In addition
to local perimeter bounds, we will need control of the
area of the auxiliary graphs in bounded height intervals,
independently of their total area.

\begin{lemma}[Density and slab estimates]\label{lem:slab}
There exist constants $c,C,r_0>0$, independent of $\tau$
and $s$, with the following properties.

\begin{enumerate}
 \item For every point $p$ in the perimeter support of
 $E_G$ and every $0<r<r_0$, we have
 \begin{equation}\label{eq:phase-density}
 \begin{split}
 \min\bigl\{
 |E_G\cap B_r(p)|,\,
 |B_r(p)\setminus E_G|
 \bigr\}&\geq cr^d,\\
 cr^{d-1}\leq\Per(E_G;B_r(p))&\leq Cr^{d-1}.
 \end{split}
 \end{equation}
 The upper perimeter bound also holds for arbitrary
 centres $p$.

 \item Writing $V_h=\Vol_h(\Sigma)$ and
 $H_0=\|H_\Gamma\|_\infty$, we have, for every $a<b$,
 \begin{equation}\label{eq:slab-effective}
 \Vol_\Gamma(\{a<G<b\})
 \leq [2+H_0(b-a)]V_h.
 \end{equation}
 In particular, the area of the graph in every
 unit-height interval is uniformly bounded.
\end{enumerate}
All balls, perimeters and volumes in the first assertion
are computed in the auxiliary metric.
\end{lemma}

\begin{proof}
The local density estimates follow from the standard
argument for perimeter almost-minimizers
\cite[Ch.~21]{Maggi}. We recall the argument in order to
make the uniformity of the constants explicit.

Fix a point $p$ and put
\[
 v(r)=|E_G\cap B_r(p)|.
\]
Using the competitor obtained by removing $E_G$ from
$B_r(p)$ in \eqref{eq:perim}, we obtain
\[
 \Per(E_G;B_r(p))\leq v'(r)+Cv(r)
\]
for almost every sufficiently small $r$. The corresponding
local isoperimetric inequality applied to $E_G\cap B_r(p)$,
together with the coarea formula, gives
\[
 v(r)^{(d-1)/d}
 \leq C\bigl(v'(r)+v(r)\bigr).
\]
The same argument, using the competitor which fills
$B_r(p)$, applies to the complementary phase.

Since the local geometry of the auxiliary products is
uniformly controlled, the constants in these inequalities
are uniform. Moreover, $v(r)\leq Cr^d$, so by choosing
$r_0$ sufficiently small, the term involving $v(r)$ can
be absorbed into the left-hand side. We consequently
obtain
\[
 v'(r)\geq c\,v(r)^{(d-1)/d}
\]
for almost every $0<r<r_0$.

If $p$ belongs to the perimeter support, both phases
have positive volume in every neighbourhood of $p$.
Integration of the preceding differential inequality
therefore yields
\[
 |E_G\cap B_r(p)|\geq cr^d.
\]
Applying the corresponding inequality to the complement
gives
\[
 |B_r(p)\setminus E_G|\geq cr^d.
\]
The relative isoperimetric inequality in $B_r(p)$ now
gives the lower perimeter bound in \eqref{eq:phase-density}.

For the upper perimeter bound, we use again the comparison
with the competitor obtained by removing the set inside
the ball. The area bound for the boundary of a sufficiently
small ball and the volume bound for the ball give
\[
 \Per(E_G;B_r(p))
 \leq Cr^{d-1}+Cr^d
 \leq C'r^{d-1}.
\]
This argument does not require $p$ to belong to the
perimeter support. The estimates extend to arbitrary radii
in the stated range by approximation.

We now establish the slab estimate. Consider the region
\[
 E_G\cap\{a<z<b\}
\]
and apply the divergence theorem to the vertically
extended unit normal $\mathcal N$. Its boundary consists
of the part of the graph lying in the slab, together
with portions of the horizontal hypersurfaces
$\{z=a\}$ and $\{z=b\}$.

On the graph, the outward flux of $\mathcal N$ is precisely
the graphical volume element. The sum of the absolute
fluxes across the two horizontal portions is bounded by
$2V_h$. Moreover,
\[
 \left|
 \int_{E_G\cap\{a<z<b\}}
 \diver_{\widehat h_s}\mathcal N\,
 \dd V_{\widehat h_s}
 \right|
 \leq H_0(b-a)V_h.
\]
Consequently,
\[
 \Vol_\Gamma(\{a<G<b\})
 \leq 2V_h+H_0(b-a)V_h.
\]
The argument applies initially at regular truncation
heights, and approximation in height gives
\eqref{eq:slab-effective} in general.

Finally, both $H_0$ and $V_h$ are uniformly bounded on
the fixed compact family of data. Taking $b-a=1$
establishes the uniform area bound in unit-height
intervals.
\end{proof}

The slab estimate is particularly useful
because the total area of the auxiliary graph need not
remain bounded as $\tau\downarrow0$. The graph may extend
over an increasingly large interval of heights, but its
area in an interval of fixed length remains controlled.
This gives precisely the local perimeter control needed
to study vertically translated subsequences. The same
estimate will later be used when decomposing the graphs
according to their height functions.

We now study compactness of the epigraphs under vertical
translations. Let $(\tau_i,s_i)$ be an arbitrary sequence
of parameters, and write
\[
 G_i=G_{\tau_i,s_i}.
\]
Choose points $x_i\in\Sigma$, and translate each graph
by the height
$ c_i=G_i(x_i).$
The resulting graphs and epigraphs are then
\[
 \Gamma_i=\{(x,G_i(x)-c_i):x\in\Sigma\},
 \qquad
 E_i=\{(x,z):z>G_i(x)-c_i\}.
\]
In particular, $(x_i,0)$ belongs to the translated graph.

The reason for centring the graphs in this way is that the
height estimates need not control the sequence $c_i$ as
$\tau_i\downarrow0$. Nevertheless, the translated
epigraphs satisfy the same uniform almost-minimizing
comparison and local perimeter estimates.

\begin{lemma}[Compactness in varying product metrics]
\label{lem:bv-transfer}
For every sequence of translated epigraphs as above, there
exists a subsequence and a locally finite-perimeter set
$E\subset\Sigma\times\R$ such that
\[
 \mathbf1_{E_i}\longrightarrow\mathbf1_E
 \qquad\text{in }L^1_{\mathrm{loc}}.
\]
After passing to the subsequence, we have
$s_i\to s_\infty$, and the following properties hold.

\begin{enumerate}
 \item The limiting set satisfies the almost-minimizing
 comparison \eqref{eq:perim} in the metric
 $\widehat h_{s_\infty}$.

 \item The perimeter measures and oriented normal measures
 converge locally. In particular, the associated boundary
 varifolds converge to the multiplicity-one perimeter
 varifold of $E$.

 \item If $(x_i,0)\to(x_\infty,0)$, then
 $(x_\infty,0)$ belongs to the perimeter support of $E$.
 Moreover, compact subsets disjoint from the limiting
 perimeter support are eventually disjoint from the
 approximating supports.
\end{enumerate}

The analogous compactness and perimeter-convergence
statements hold for tangent rescalings, with the
almost-minimizing comparison constant rescaled by
the radius.
\end{lemma}

\begin{proof}
By compactness of the parameter interval and the height
estimate, we may pass to a subsequence such that
\[
 s_i\to s_\infty,\qquad
 \tau_i\to\tau_\infty,\qquad
 \tau_i c_i\to d_\infty.
\]
In particular, the auxiliary metrics converge smoothly
on compact subsets,
\[
 \widehat h_{s_i}\longrightarrow\widehat h_{s_\infty}.
\]
The local perimeter estimates of Lemma~\ref{lem:slab}
and the uniform equivalence of the coordinate metrics
give uniform local $BV$ bounds for $\mathbf1_{E_i}$.
Applying $BV$ compactness on successive bounded height
intervals and taking a diagonal subsequence, we obtain
a locally finite-perimeter set $E$ such that
\[
 \mathbf1_{E_i}\to\mathbf1_E
 \quad\text{in }L^1_{\mathrm{loc}}.
\]

For a fixed ambient metric, the passage of the
almost-minimizing comparison to the limit and the
convergence of perimeter measures are classical
\cite[Theorem 21.14]{Maggi},
\cite[Lemmas A.2--A.3 and Remark A.3]{Eichmair}.
We give the argument in the present setting, where
the metrics vary with $i$.

Work in a common coordinate neighbourhood containing
$\overline{B_R}$, and denote by $P_i$ and $P_\infty$
the perimeter functionals associated with
$\widehat h_{s_i}$ and $\widehat h_{s_\infty}$,
respectively. Set
\[
 \delta_i=\int_{B_R}
 |\mathbf1_{E_i}-\mathbf1_E|\,\dd x.
\]
Then $\delta_i\to0$. For $0<r<R$, the coarea formula
allows us to choose a radius $t_i\in(r,R)$, outside
the exceptional perimeter and trace radii, such that
the trace discrepancy on $\partial B_{t_i}$ is bounded
by
\[
 \int_{\partial B_{t_i}}
 |\mathbf1_{E_i}-\mathbf1_E|\,
 \dd\mathcal H^{d-1}
 \leq\frac{2\delta_i}{R-r}.
\]

Consider the competitor obtained by taking $E$ inside
$B_{t_i}$ and retaining $E_i$ outside $B_{t_i}$.
The additional perimeter introduced along the sphere
is controlled by the preceding trace discrepancy.
Applying the almost-minimizing comparison and cancelling
the identical exterior perimeter gives
\[
 P_i(E_i;B_r)
 \leq P_i(E;B_R)
 +C\delta_i\left(1+\frac{1}{R-r}\right).
\]
Here the first error term controls the volume of the
symmetric difference, while the second controls the
perimeter introduced by gluing.

Since the metrics converge uniformly on the coordinate
neighbourhood, we may pass to the limit in the
perimeter of the fixed set $E$. Thus
\[
 \limsup_{i\to\infty}P_i(E_i;B_r)
 \leq P_\infty(E;B_R).
\]
Letting $R\downarrow r$ at a continuity radius for the
limiting perimeter measure, and combining this estimate
with lower semicontinuity, we obtain
\[
 P_i(E_i;B_r)\longrightarrow P_\infty(E;B_r).
\]

The same construction transfers the almost-minimizing
comparison to $E$. Indeed, let $F$ be a competitor
coinciding with $E$ outside a compact subset of the
working region. Choose the gluing radii in a buffer
where $F=E$, and glue $F$ to $E_i$ across the selected
sphere. The trace discrepancy is again controlled by
$\delta_i/(R-r)$, while the volume error converges to
the volume of $F\triangle E$ in the limiting metric.
Passing to the limit and cancelling the unchanged
perimeter outside the variation gives
\[
 P_\infty(E;U)
 \leq P_\infty(F;U)
 +C\Vol_{\widehat h_{s_\infty}}(F\triangle E).
\]
This proves the first assertion and the local convergence
of the perimeter measures.

We next justify the convergence of the oriented normal
measures and the associated varifolds. In common
coordinates, put
\[
 m_i=-D\mathbf1_{E_i},
 \qquad
 m=-D\mathbf1_E,
\]
and let
\[
 S=\bigl(\det\widehat g_\infty\,
                  \widehat g_\infty^{-1}\bigr)^{1/2},
\]
where $\widehat g_\infty$ is the matrix of the limiting
auxiliary metric in these coordinates.

The coordinate representation of the Riemannian
perimeter and the uniform convergence of the metric
matrices imply that replacing the varying perimeter
integrands by the limiting integrand introduces an
error tending to zero. Indeed, the coordinate perimeter
measures are uniformly bounded on compact subsets.
We therefore obtain
\[
 Sm_i\rightharpoonup Sm,
 \qquad
 |Sm_i|\rightharpoonup|Sm|
\]
locally as vector-valued and scalar measures,
respectively.

Write
\[
 Sm_i=u_i|Sm_i|,
 \qquad
 Sm=u|Sm|,
\]
where $u_i$ and $u$ are the corresponding unit polar
vectors. For a continuous vector field $a$ and a
compactly supported nonnegative cutoff $\chi$, we have
\begin{align*}
 \int\chi|u_i-a|^2\,\dd|Sm_i|
 &=
 \int\chi(1+|a|^2)\,\dd|Sm_i|\\
 &\quad-2\int\chi a\cdot\dd(Sm_i).
\end{align*}
Both terms on the right-hand side converge to the
corresponding expressions for the limiting measure.

Approximating $u$ in $L^2(|Sm|)$ by continuous bounded
vector fields on compact subsets, we obtain convergence
of continuous integrands depending on the position
and the polar direction. Since $S^{-1}$ is continuous
and uniformly bounded, the relations
\[
 \nu_i=\frac{S^{-1}u_i}{|S^{-1}u_i|},
 \qquad
 |m_i|=|S^{-1}u_i|\,|Sm_i|
\]
give the corresponding convergence for the ordinary
coordinate perimeter and oriented normal measures.

The unoriented tangent plane depends continuously on
the unit normal. Consequently, we also obtain convergence
of the associated boundary varifolds, with the limit
given by the multiplicity-one perimeter varifold of
$E$. The same conclusion holds after expressing the
normal and tangent-plane measures in the varying
Riemannian metrics.

Finally, suppose that $(x_i,0)\to(x_\infty,0)$.
By the two-phase density estimates in
\eqref{eq:phase-density}, every sufficiently small
ball centred at $(x_i,0)$ contains definite portions
of both $E_i$ and its complement. Passing to the limit
in a slightly larger fixed ball, using local
$L^1$ convergence and smooth convergence of the
metrics, shows that both limiting phases have positive
volume in every neighbourhood of $(x_\infty,0)$.
Thus $(x_\infty,0)$ belongs to the perimeter support
of $E$.

The same argument applied to any convergent sequence
of points of the approximating supports excludes
points of those supports on compact subsets disjoint
from the limiting support.

Under a dilation by the inverse of a radius $r$, the
perimeter scales by $r^{-n}$ and the volume by
$r^{-(n+1)}$. The rescaled almost-minimizing comparison
therefore has constant $Cr$. The preceding compactness
and gluing arguments apply equally to such rescalings.
\end{proof}

The convergence of the perimeter measures
is an essential part of the preceding lemma. Convergence
of the characteristic functions, or even convergence
of the oriented boundaries as currents, would not
alone exclude the persistence of additional unoriented
boundary mass. For instance, in Euclidean coordinates,
the sets
\[
 E_\varepsilon=\{|x_1|<\varepsilon\}
\]
converge locally in volume to the empty set, while their
unoriented boundaries converge to a plane with
multiplicity two. Such a sequence cannot satisfy a
uniform volume-penalized almost-minimizing comparison:
removing the thin slab in a fixed neighbourhood saves
a definite amount of perimeter at a volume cost tending
to zero.

The almost-minimizing comparison is thus responsible
for the absence of additional limiting multiplicity.
This does not yet exclude folds whose area tends to
zero. The full graphical regularity theorem will be
needed for that purpose.

We finally examine the tangent cones of the translated
limits. This is the step at which the dimension
restriction of the main theorem enters.

\begin{lemma}[Planar tangent cones in the restricted dimensions]
\label{lem:directed}
Suppose that $2\leq n\leq6$. Then every tangent boundary
at a point of the perimeter support of a translated
limit $E$ obtained in Lemma~\ref{lem:bv-transfer} is
a multiplicity-one hyperplane.
\end{lemma}

\begin{proof}
Let $p$ belong to the perimeter support of $E$, and
consider rescalings about $p$ by radii $r_j\downarrow0$.
After a linear normalization at $p$, the rescaled
auxiliary metrics converge locally to the Euclidean
metric.

By the rescaling property in
Lemma~\ref{lem:bv-transfer}, the comparison constant
is bounded by $Cr_j$ and therefore tends to zero.
Any tangent set obtained in the limit minimizes
Euclidean perimeter. By the classical monotonicity
and tangent-cone theory for minimizing boundaries
\cite[Ch.~7]{SimonGMT},
\cite[Lemma A.3]{Eichmair},
\cite[Ch.~28]{Maggi},
the resulting tangent boundary is a minimizing cone.

The two-phase density estimates exclude the empty set
and the full space as tangent sets. Since the auxiliary
ambient dimension is
 $d=n+1\leq7$
classical regularity theory for codimension-one
perimeter-minimizing boundaries implies that the
nontrivial minimizing cone is a half-space.
Its boundary is therefore a hyperplane. The strict
perimeter convergence in Lemma~\ref{lem:bv-transfer}
gives multiplicity one.
\end{proof}

The dimension restriction in this argument
is entirely Riemannian. The auxiliary graph has
dimension $n$ and lies in an auxiliary product of
dimension $n+1$. For $n\leq6$, the classical regularity
theory excludes singular minimizing tangent boundaries.
At $n=7$, the ambient dimension is $d=n+1=7+1=8$, and this
conclusion no longer follows from ordinary minimizing-
boundary regularity, as illustrated by the Simons cone.

The epigraphs possess the additional property of
monotonicity in the vertical direction. In distributional
form,
\[
 D_z\mathbf1_{E_i}\geq0.
\]
This property is preserved under local phase convergence
and isotropic tangent rescalings. We do not need this additional structure in dimensions $n\leq6$.

The compactness results established above identify the
tangent geometry of the translated limits. Our next
objective is to transfer this information back to the
actual regularized hypersurfaces, obtaining uniform
graphical neighbourhoods at their marked points.

\subsection{Uniform geometric regularity and angle estimates}
\label{sec:allard}

We now establish uniform local regularity of the auxiliary
graphs. Although the compactness results of the previous
subsection identify the tangent boundaries of the translated
limits, our subsequent analysis requires estimates on the
actual regularized graphs, with constants independent of
$\tau$ and $s$.

In particular, we need uniform graphical neighbourhoods at
arbitrary points of the regularized hypersurfaces, including
points at which the angle function becomes arbitrarily
small. These graphical representations will be taken in
local coordinates of the auxiliary product, rather than
over the original spatial hypersurface $\Sigma$.

The distinction between these two graphical
representations is important. A uniform representation over
$\Sigma$ would already require a uniform positive lower
bound for the angle function. Such a bound is not available
at this stage of the argument. On the other hand, a
hypersurface which is nearly vertical relative to $\Sigma$
may still admit a uniformly controlled graphical
representation over a different tangent hyperplane in the
auxiliary product. It is this latter form of regularity
that we will establish.

Once these local representations are available, the
prescribed mean curvature equation becomes uniformly
elliptic in the corresponding local coordinates. We may
then apply classical elliptic estimates to the graph
equation and to the Jacobi equation for its angle function.
In particular, the homogeneity of the Jacobi equation
will allow us to obtain relative estimates for $\beta$,
without requiring a positive lower bound for $\beta$
itself.

The following proposition establishes the uniform intrinsic regularity used in Theorem~\ref{thm:main} by perimeter compactness and Allard regularity.

\begin{proposition}[Uniform translated-graph regularity]
\label{lem:geom}
Suppose that $2\leq n\leq6$. Let $G_i=G_{\tau_i,s_i}$
be a sequence of solutions of the regularized optical
equation~\eqref{eq:reg}, and let $\Gamma_i$ denote their auxiliary
graphs translated vertically by the heights
$c_i=G_i(x_i)$ at arbitrary points $x_i\in\Sigma$.
After passing to a subsequence, the following properties
hold.

\begin{enumerate}
 \item The translated graphs converge smoothly locally,
 with multiplicity one, to the perimeter support of a
 vertically monotone, locally finite-perimeter set.

 \item There exist local graphical representations of
 the regularized graphs in the auxiliary product with
 uniformly positive chart radii and uniformly controlled
 derivatives of every fixed order. Moreover, the entire
 graph support in a smaller ambient neighbourhood of
 each marked point is contained in the corresponding
 graphical representation.

 In particular, the second fundamental forms and their
 intrinsic derivatives of every fixed order are uniformly
 bounded. The volumes of sufficiently small intrinsic
 balls satisfy uniform upper and lower volume estimates,
 and the areas of the graphs in unit-height intervals
 are uniformly bounded.

 \item For every integer $j\geq1$, the angle functions
 satisfy
 \begin{equation}\label{eq:relative}
 |\nabla_\Gamma^j\beta|\leq C_j\beta,
 \qquad
 |D_h\beta|\leq C.
 \end{equation}
\end{enumerate}

The constants are independent of $\tau$ and $s$ on the
fixed compact smooth family of spatial data.
\end{proposition}

\medskip
\begin{proof}

We first establish uniform local graphical representations
of the regularized hypersurfaces. The argument combines
the intrinsic compactness and multiplicity-one tangent
boundaries obtained in Lemmas~\ref{lem:bv-transfer}
and \ref{lem:directed} with the classical Euclidean
varifold regularity theorem.

The auxiliary metrics vary with the parameter $s$.
To apply Allard's theorem in a fixed ambient Euclidean
space, we construct a common isometric embedding of
the auxiliary products.

Enlarge the compact Gaussian normal parameter interval
$I$ slightly, and consider the Riemannian metric
\[
 \dd s^2+h_s
\]
on the enlarged product neighbourhood. We extend this
metric to a smooth Riemannian metric on a compact
manifold without boundary. For example, we may embed
the enlarged parameter interval into a circle and
interpolate to a fixed positive spatial metric outside
a neighbourhood of the working interval.

By the smooth Nash isometric embedding theorem
\cite{Nash}, choose an isometric embedding
\[
 \iota:\widetilde M\longrightarrow\R^N
\]
of the resulting compact Riemannian manifold. For
each $s\in I$, define
\[
 \mathcal J_s(x,z)=(\iota(s,x),z)
 \in\R^{N+1}.
\]
By construction,
\[
 \mathcal J_s^*g_{\mathrm{Eucl}}
 =h_s+\dd z^2=\widehat h_s.
\]
Thus all the auxiliary products are isometrically
embedded in the same Euclidean space.

Since the underlying embedding is fixed and smooth,
and the parameter interval and spatial manifold are
compact, the second fundamental forms of the embedded
auxiliary products are uniformly bounded, together
with all their fixed-order derivatives. Furthermore,
these bounds are invariant under translations in the
vertical coordinate.

The use of a common isometric embedding
allows us to compare the varifolds associated with
different members of the family in a single Euclidean
ambient space. In particular, we do not choose separate
Nash embeddings for the individual metrics $h_s$,
since such a choice would not by itself provide
uniform bounds for their extrinsic geometry.

Let $\mathcal V_i$ denote the Euclidean integral
$n$-varifold associated with the embedded translated
graph $\mathcal J_{s_i}(\Gamma_i)$, and let $\mu_i$
be its mass measure.

We first establish the required bound for the Euclidean
mean curvature. Let $e_1,\ldots,e_n$ be an orthonormal
frame tangent to the graph, with respect to its
induced metric. Denoting by $\mathbf H_i^{\rm intr}$
and $\mathbf H_i^{\rm Eucl}$ its mean curvature vectors
in the intrinsic auxiliary product and in the
Euclidean ambient space, respectively, the composition
formula for second fundamental forms gives
\[
 \mathbf H_i^{\rm Eucl}
 =\dd\mathcal J_{s_i}(\mathbf H_i^{\rm intr})
 +\sum_{a=1}^n
 II_{\mathcal J_{s_i}}(e_a,e_a).
\]
Consequently,
\[
 |\mathbf H_i^{\rm Eucl}|
 \leq |\mathbf H_i^{\rm intr}|
 +n\|II_{\mathcal J_{s_i}}\|_\infty
 \leq H_*
\]
for a uniform constant $H_*$. Here we have used the
uniform bound for the intrinsic mean curvature
obtained from the prescribed mean curvature equation.

We emphasize that the trace in the composition formula
is taken with respect to an orthonormal frame for the
induced metric on the graph. Thus the estimate does
not involve a negative power of the angle function.

Since each regularized graph is smooth and without
boundary, its first variation satisfies
\[
 |\delta\mathcal V_i(Y)|
 \leq H_*\int |Y|\,\dd\mu_i
\]
for compactly supported ambient vector fields $Y$.

By Lemma~\ref{lem:bv-transfer}, the translated epigraphs
converge locally in phase, perimeter and tangent-plane
measures. On bounded height intervals, the embeddings
$\mathcal J_{s_i}$ and their differentials converge
smoothly to $\mathcal J_{s_\infty}$. Testing against
continuous compactly supported functions on the
Euclidean Grassmann bundle therefore gives
\[
 \mathcal V_i\rightharpoonup\mathcal V_\infty,
\]
where $\mathcal V_\infty$ is the multiplicity-one
embedded perimeter varifold associated with the
limiting set $E$.

The first variation bound passes to the limit, so
the limiting varifold also has bounded generalized
mean curvature.

Let
\[
 p_i=\mathcal J_{s_i}(x_i,0)
\]
be the actual marked points of the embedded graphs.
Passing to a further subsequence, we may assume
$p_i\to p_\infty$. By the phase-density estimates and
the support convergence in Lemma~\ref{lem:bv-transfer},
the point $p_\infty$ belongs to the limiting perimeter
support.

We now examine the density of $\mathcal V_\infty$
at $p_\infty$. By Lemma~\ref{lem:directed}, the
intrinsic tangent boundaries of the limiting set
are multiplicity-one hyperplanes. The smooth
isometric embedding sends these intrinsic tangent
planes to Euclidean $n$-planes. Consequently, writing
$\mu_\infty$ for the limiting mass measure, we obtain
\[
 \lim_{r\downarrow0}
 \frac{\mu_\infty(B_r(p_\infty))}
      {\omega_n r^n}=1,
\]
where $\omega_n$ denotes the volume of the Euclidean
unit $n$-ball.

Although we apply Allard's theorem in
the higher-dimensional Euclidean space provided by
the common isometric embedding, the classification
of the minimizing tangent cones takes place in the
intrinsic auxiliary product, whose dimension is
$n+1$. In particular, the dimension entering the
minimizing-boundary regularity argument is independent
of the Euclidean embedding dimension. The embedding
is used only to transfer the intrinsic tangent
geometry to a setting in which classical varifold
regularity applies.

Fix $p>n$, and let $\delta>0$ be a smallness threshold
for Allard's regularity theorem
\cite[Section~8]{Allard}; see also
\cite[Ch.~5]{SimonGMT}. By the preceding tangent-cone
argument, we may choose a sufficiently small fixed
radius $r>0$, which is a continuity radius for
$\mu_\infty$, such that
\[
 \frac{\mu_\infty(B_r(p_\infty))}
      {\omega_n r^n}
 <1+\frac{\delta}{4}.
\]
If using the tilt-excess formulation of the regularity
theorem, we also choose this radius so that the
corresponding tilt excess relative to a limiting
tangent plane is below the required threshold.

We next transfer these estimates to balls centred
at the actual marked points $p_i$. For every
$0<\epsilon<r$, the convergence $p_i\to p_\infty$
gives, for sufficiently large $i$,
\[
 B_{r-\epsilon}(p_\infty)
 \subset B_r(p_i)
 \subset B_{r+\epsilon}(p_\infty).
\]
Using weak convergence of the mass measures, and
then letting $\epsilon\downarrow0$, continuity at
the radius $r$ gives
\[
 \mu_i(B_r(p_i))
 \longrightarrow
 \mu_\infty(B_r(p_\infty)).
\]
Consequently, for sufficiently large $i$,
\[
 \frac{\mu_i(B_r(p_i))}
      {\omega_n r^n}
 <1+\frac{\delta}{2}.
\]
The same localization argument transfers the
tilt-excess smallness, when needed, to the
approximating varifolds.

On the other hand, the uniform mean curvature bound
gives
\begin{align*}
 r^{1-n/p}
 \|\mathbf H_i^{\rm Eucl}\|_{L^p(B_r(p_i),\mu_i)}
 &\leq H_*r^{1-n/p}\mu_i(B_r(p_i))^{1/p}\\
 &\leq Cr.
\end{align*}
We may choose the fixed radius $r$ above sufficiently
small that this quantity is below the corresponding
threshold in Allard's theorem.

The important feature of this estimate
is that rescaling makes the prescribed curvature small.
A uniform bound for the mean curvature gives a bound of
order $r$ for its scale-invariant quantity on a ball of
radius $r$. Together with multiplicity-one convergence
and the planar tangent boundaries of the limiting set,
this provides the smallness required by classical
varifold regularity.

Each $\mathcal V_i$ is an integral varifold with density
one on its smooth support. The actual marked point
$p_i$ belongs to this support, and there is no boundary
contribution to its first variation in the working
ball. Allard's theorem therefore gives, for all
sufficiently large $i$, a single $C^{1,\alpha}$ graphical
representation of the support in a smaller neighbourhood
of $p_i$, with uniform scaled bounds, where
\[
 \alpha=1-\frac np>0.
\]
The radius of this neighbourhood is a fixed positive
fraction of $r$. By reducing it further, we may
represent the sheet over its tangent plane at $p_i$.
In particular, the conclusion controls the entire
support in the smaller working neighbourhood, rather
than only an almost-everywhere graphical subset.

It remains to express this graphical representation in
local coordinates of the intrinsic auxiliary product.
Let
\[
 \mathcal P_i
 =T_{p_i}\mathcal J_{s_i}(\Gamma_i),
 \qquad
 \mathcal Q_i
 =T_{p_i}\mathcal J_{s_i}(\Sigma\times\R).
\]
Then
\[
 \mathcal P_i\subset\mathcal Q_i,
 \qquad
 \dim\mathcal P_i=n,\qquad
 \dim\mathcal Q_i=n+1.
\]
The orthogonal projection onto $\mathcal Q_i$,
restricted to a sufficiently small neighbourhood
in the embedded auxiliary product, gives a local
coordinate diffeomorphism.

The coordinate radii and their derivative bounds
can be chosen uniformly. Indeed, the common smooth
embedding has uniformly nondegenerate differential
on the fixed compact family of spatial data. The
inverse function theorem therefore gives uniform
local inverse bounds. Moreover, compactness and
injectivity of the embedding exclude a second
spatial coordinate neighbourhood, separated from
the marked point in the original spatial manifold,
from entering an arbitrarily small ambient ball.
The vertical coordinate is unchanged by the
embedding.

In the Euclidean graphical representation, write
the sheet as
\[
 y\longmapsto p_i+y+U_i(y),
 \qquad y\in\mathcal P_i,
 \qquad U_i(y)\in\mathcal P_i^\perp.
\]
After projection to $\mathcal Q_i$, this becomes
\[
 y\longmapsto y+\operatorname{pr}_{\mathcal Q_i}U_i(y).
\]
Since $\mathcal P_i\subset\mathcal Q_i$ and
$\dim\mathcal Q_i=\dim\mathcal P_i+1$, there is a
unit vector $\eta_i$ spanning
$\mathcal Q_i\cap\mathcal P_i^\perp$ such that
\[
 \operatorname{pr}_{\mathcal Q_i}U_i(y)
 =f_i(y)\eta_i.
\]
Thus the resulting representation is a scalar graph
in the local coordinates of the intrinsic auxiliary
product. After restricting to smaller neighbourhoods,
the scalar functions $f_i$ have uniformly controlled
$C^{1,\alpha}$ norms, and the coordinate metrics have
uniform fixed-order derivative bounds.

Every point of the original graph in the smaller
intrinsic working neighbourhood belongs to this
scalar graphical representation, since its embedded
image lies in the neighbourhood controlled by
Allard's theorem.

The projection used in this argument is
onto a tangent hyperplane of the auxiliary product,
rather than onto the original hypersurface $\Sigma$.
Consequently, it remains nondegenerate even if
$\beta_i(p_i)\to0$. This is precisely what allows
us to recover local graphical regularity without
having first established a uniform bound for the
original spatial gradient.

To obtain a radius uniform over the entire family
of regularized graphs, argue by contradiction.
If no uniform positive radius existed, we could
choose a sequence of graphs and actual marked
points at which the admissible graphical radii
tend to zero. Applying the preceding compactness
argument to this sequence gives a fixed positive
radius at its marked points for all sufficiently
large indices, which is a contradiction.

We have thus obtained uniform buffered scalar
$C^{1,\alpha}$ graphical neighbourhoods at arbitrary
points of the regularized graphs. The higher-order
estimates and the relative angle estimates follow
from the common elliptic argument given below.

\medskip
\noindent\textit{Higher-order and relative angle estimates.}

The buffered scalar graphical representations established above have uniformly controlled radii. We use the prescribed mean curvature equation to improve their regularity.

For a graph translated by the height $c_i$, the
regularized optical quantity takes the form
\[
 u_i=\tau_i z+\tau_i c_i.
\]
Recalling that
$\mathcal N_h=P$ and $\mathcal N_z=-\beta$, where
$\mathcal N_h$ and $\mathcal N_z$ denote the horizontal
and vertical components of the downward-pointing
normal, respectively, the prescribed mean curvature
equation \eqref{eq:graph-pmc} becomes
\begin{equation}\label{eq:translated-curvature}
 H_{\Gamma_i}
 =\vartheta_{s_i}
 -K_{s_i}(\mathcal N_h,\mathcal N_h)
 -(\tau_i z+\tau_i c_i)\mathcal N_z.
\end{equation}
The height estimate gives
\[
 |\tau_i c_i|\leq\|\vartheta_{s_i}\|_\infty.
\]
Consequently, on every bounded height interval,
the right-hand side of \eqref{eq:translated-curvature}
is a smooth function of position and unit normal
with uniformly controlled fixed-order derivatives.

When we express this equation in the scalar graphical
coordinates obtained above, the original vertical
vector field and the original horizontal projection
are retained in the terms involving
$\mathcal N_z$ and $\mathcal N_h$. In particular,
the normal used to orient the local scalar graph
does not replace the optical angle function.

The uniform $C^{1,\alpha}$ estimates for the scalar
graphs give uniform ellipticity of their mean
curvature equations in these local coordinates.
Classical interior Schauder estimates therefore
give uniform $C^{2,\alpha'}$ bounds on smaller
neighbourhoods, for a suitable $\alpha'>0$.
Differentiation of the equation and further
interior estimates give bounds of every fixed
order on successively smaller neighbourhoods.

In particular, for every integer $j\geq0$, we obtain
\[
 \|\nabla_\Gamma^j II_\Gamma\|_\infty\leq C_j,
\]
with constants independent of $\tau$ and $s$ on the
fixed compact smooth family of spatial data.

These local estimates also give the corresponding
uniform intrinsic volume bounds. Indeed, in the
buffered scalar graphical coordinates, the induced
metric is uniformly equivalent to the Euclidean
metric. After choosing a sufficiently small fixed
radius $r_*>0$, intrinsic balls of radius
$0<r<r_*$ remain inside these coordinate neighbourhoods.
The metric and volume comparisons therefore give
\[
 c_*r^n
 \leq\Vol_\Gamma(B_r^\Gamma(p))
 \leq C_*r^n,
 \qquad 0<r<r_*,
\]
uniformly in the point $p$ and the parameters.

The area estimate in unit-height intervals follows
from Lemma~\ref{lem:slab}. Applying the local
graphical estimates on compact subsets of successive
bounded height intervals, and taking a diagonal
subsequence, gives smooth local convergence of the
translated hypersurfaces. The support and multiplicity
conclusions follow from Lemma~\ref{lem:bv-transfer}
and the single-sheet graphical representations.

Moreover, the distributional monotonicity
\[
 D_z\mathbf1_{E_i}\geq0
\]
passes to the local phase limit, so the limiting set
is vertically monotone.

For the principal classical proof, the
constants obtained above may depend on the fixed
smooth compact Gaussian normal neighbourhood and
the chosen common isometric embedding. We do not
assert quantitative bounds for the derivatives of
the Nash embedding solely in terms of a prescribed
finite list of derivatives of the original spatial
metric. Such quantitative dependence is not needed
for the smooth splitting theorem.

Once the scalar chart radius and its ellipticity bounds have been established, the subsequent Schauder estimates are intrinsic to these charts.

We next establish the relative estimates for the
angle function. Recall from Lemma~\ref{lem:angle}
that $\beta$ satisfies the homogeneous Jacobi equation
\[
 J\beta=0,
 \qquad
 J=\Delta_\Gamma+b\cdot\nabla_\Gamma+c.
\]
For the regularized optical equation, the coefficients
are given by 
\[
 b=uX+2K(P,\cdot)^{\sharp_{\bar h}},\quad 
 c=|II_\Gamma|^2+\Ric_h(P,P)+P\vartheta
 -(D_PK)(P,P)+\tau|P|_h^2.
\]

The uniform geometric estimates established above
give uniform bounds for the coefficients of $J$ and
their derivatives of every fixed order in the
buffered scalar graphical neighbourhoods. Indeed,
the induced metric, second fundamental form and unit
normal are uniformly controlled, while the original
spatial data are smooth on a compact family.
Furthermore, in the translated coordinates,
\[
 u=\tau z+\tau c_i
\]
has uniformly bounded intrinsic derivatives of every
fixed order on bounded height intervals.

The same argument gives the corresponding local
coefficient bounds for the formal adjoint of $J$.
In particular, differentiating the drift produces
only terms controlled by the preceding higher-order
geometric estimates.

Fix a point $p$ of a regularized graph and define,
on its buffered graphical neighbourhood,
\[
 \widetilde\beta=\frac{\beta}{\beta(p)}.
\]
Since $\beta>0$ for every regularized graph and the
Jacobi equation is homogeneous, we have
\[
 J\widetilde\beta=0,\qquad
 \widetilde\beta(p)=1.
\]
The local positive-solution Harnack inequality
\cite[Corollary~5.2]{Trudinger}, applied on a fixed
smaller coordinate neighbourhood, gives
\[
 C^{-1}\leq\widetilde\beta\leq C.
\]
The constant depends only on the uniformly controlled
local coefficients and the sizes of the coordinate
neighbourhoods, and is therefore independent of
$\beta(p)$.

Applying interior Schauder estimates to
$J\widetilde\beta=0$ on smaller buffered
neighbourhoods, we obtain, for every fixed $j\geq1$,
\[
 |\nabla_\Gamma^j\widetilde\beta|(p)\leq C_j.
\]
Returning to the original angle function gives
\[
 |\nabla_\Gamma^j\beta|(p)
 \leq C_j\beta(p).
\]
Since $p$ is arbitrary, we obtain the first estimate
in \eqref{eq:relative}. The same estimates and the
chain rule give
\[
 |\nabla_\Gamma^j\log\beta|\leq C_j
 \qquad(j\geq1).
\]

To derive the estimate for the gradient relative to
the original spatial metric, let $Y\in T_x\Sigma$
be an $h$-unit vector. Its lift to the auxiliary
graph is
\[
 \iota_{G*}Y=Y+\dd G(Y)\partial_z,
\]
whose norm satisfies
\[
 |\iota_{G*}Y|_{\widehat h}^2
 =1+|\dd G(Y)|^2
 \leq1+|DG|_h^2
 =\beta^{-2}.
\]
Consequently,
\begin{align*}
 |Y(\beta)|
 &\leq|\nabla_\Gamma\beta|\,
       |\iota_{G*}Y|_{\widehat h}\\
 &\leq C\beta\cdot\beta^{-1}=C.
\end{align*}
Taking the supremum over $h$-unit vectors gives
\[
 |D_h\beta|\leq C,
\]
which proves the second estimate in
\eqref{eq:relative}.

\end{proof}

The relative nature of these estimates
is particularly important. The uniform geometric
regularity of the auxiliary graphs does not imply
that the angle function remains bounded away from
zero. What the Jacobi equation gives instead is
\[
 |\nabla_\Gamma^j\beta|\leq C_j\beta.
\]
Thus, wherever the angle becomes small, its
intrinsic derivatives also become small at a
comparable rate.

For instance, the first-order estimate gives
$|\nabla_\Gamma\log\beta|\leq C$. Along an intrinsic
unit-speed curve $\gamma$ of length $\ell$, we
therefore have
\[
 \left|
 \log\frac{\beta(\gamma(\ell))}
          {\beta(\gamma(0))}
 \right|\leq C\ell.
\]
Equivalently,
\[
 e^{-C\ell}
 \leq
 \frac{\beta(\gamma(\ell))}
      {\beta(\gamma(0))}
 \leq e^{C\ell}.
\]
This controls the relative variation of the angle on
intrinsically bounded regions, even when its absolute
magnitude is arbitrarily small.

On regions whose intrinsic length becomes unbounded,
however, this estimate alone does not yield a uniform
comparison. The additional geometric information
needed to address such regions will be developed in
Section~\ref{sec:stat}.

We record the dependence of the preceding
estimates on the regularity of the background geometry.
Once uniform local $C^{1,\alpha}$ graphical representations
have been established, the assumptions
\[
 h\in C^{k,\eta},\qquad K\in C^{k-1,\eta},
 \qquad k\geq2,
\]
give, through interior Schauder estimates, the following
regularity bounds on smaller coordinate neighbourhoods:
\[
\begin{array}{c|c}
 \text{Quantity} & \text{Regularity}\\ \hline
 \text{Local graph representation} & C^{k+1,\gamma}\\
 \bar h,\ \mathcal N & C^{k,\gamma}\\
 II_\Gamma,\ b & C^{k-1,\gamma}\\
 c,\ \diver_\Gamma b & C^{k-2,\gamma}\\
 \beta/\beta(p) & C^{k,\gamma}
\end{array}
\]
where $0<\gamma<\min\{\alpha,\eta\}$. All bounds are
uniform in the regularization parameter and the marked
point $p$.

For the transverse operator estimates in Section~\ref{sec:stat}, it suffices to take $k=10$. The classical embedding argument gives constants depending on the fixed smooth compact family and its chosen embedding.

We conclude this section by recording a consequence
of the physical gradient estimate for $\beta$.
At an extremum of $G$, the spatial gradient vanishes,
and hence the angle function is equal to one.
The estimate $|D_h\beta|\leq C$ therefore gives a
neighbourhood of uniformly positive spatial radius
on which the angle remains bounded away from zero.

\begin{lemma}[Uniform neighbourhoods of extremal points]
\label{lem:cap-geometry}
Under Proposition~\ref{lem:geom},
there exist constants $r_*,C_*,v_*>0$, independent
of $\tau$ and $s$, such that for every maximum or
minimum point $p$ of $G$, we have
\[
 \beta\geq\frac12
 \qquad\text{on }B^h_{2r_*}(p).
\]
Moreover, on the same ball, we have 
\[
 |DG|_h\leq C_*,
 \qquad
 |G-G(p)|\leq C_*,
\]
and the smaller ball satisfies

$ \Vol_h(B^h_{r_*}(p))\geq v_*.$
\end{lemma}

\begin{proof}
Since $p$ is an extremum of $G$, we have
$DG(p)=0$, and hence
\[
 W(p)=1,\qquad \beta(p)=1.
\]
By Proposition~\ref{lem:geom}, there exists a uniform
constant $C$ such that
\[
 |D_h\beta|\leq C.
\]
Choose $r_*>0$ sufficiently small that
$2Cr_*\leq1/2$, and below a common spatial
injectivity radius for the compact smooth
family of metrics $h_s$.

For every $x\in B^h_{2r_*}(p)$, integrating
the gradient estimate along a minimizing
spatial geodesic from $p$ to $x$ gives
\[
 |\beta(x)-1|
 \leq C d_h(p,x)\leq 2Cr_*\leq\frac12.
\]
Consequently,
\[
 \beta(x)\geq\frac12.
\]
Using the definition of $\beta$, we obtain
\[
 |DG(x)|_h^2=\beta(x)^{-2}-1\leq3.
\]
Integrating this gradient bound along radial
geodesics gives
\[
 |G(x)-G(p)|
 \leq\sqrt3\,d_h(p,x)
 \leq2\sqrt3\,r_*.
\]
Finally, compactness of the smooth family of
metrics $h_s$ gives a uniform lower bound
\[
 \Vol_h(B^h_{r_*}(p))\geq v_*>0.
\]
This proves the asserted estimates.
\end{proof}

Lemma~\ref{lem:cap-geometry} provides
uniformly controlled portions of the auxiliary graphs
on which their representation over the original
spatial hypersurface does not degenerate. In
particular, at every extremum of the height function,
there is a spatial neighbourhood of uniformly
positive volume on which $\beta$ has a positive
lower bound and the height differs from its
extremal value by a bounded amount.

These neighbourhoods will be useful when recovering
information about the tensor-calibration defect.
The difficulty is that a stationary measure of the
linearized optical operator need not, a priori,
assign a uniformly positive mass to these regions.
Although the regions have uniformly positive
spatial volume, the operator may become strongly
anisotropic elsewhere as $\tau\downarrow0$.

We will therefore need to compare the stationary
density of the linearized optical operator with a
geometrically distinguished reference density,
uniformly over the entire graph. The geometric
regularity and relative angle estimates established
in this section are the starting point of that
comparison.

A perfectly smooth limiting
hypersurface may contain a vertical cylinder and
therefore have zero angle. The intrinsic regularity
established in this section does not by itself
exclude this remaining degeneration.

In the next section, we study the stationary measures
of the linearized optical operator and establish
the comparison estimates needed to control their
distribution on the regularized graphs.

\section{Uniform comparison of stationary measures}\label{sec:stat}
We establish the uniform stationary estimate in the geometric setting of Proposition~\ref{lem:geom}. The proof reduces the comparison to quantitative estimates for the transverse shape and the conserved current, culminating in Theorem~\ref{thm:channel-comparison}.

In the preceding section, we obtained uniform local geometric
estimates for the auxiliary graphs, together with relative
estimates for their angle functions. The intrinsic geometry
of these graphs is therefore locally controlled, even though
their total area and their intrinsic diameters may become
arbitrarily large as $\tau\downarrow0$.

We now study the stationary measure of the linearized optical
operator. Recall that the linearization of $B_K$ at a solution
$G=G_{\tau,s}$ is the elliptic operator $L$ of
\eqref{eq:physical-linear}, with $L1=0$. For every fixed
$\tau>0$, there is a unique positive normalized stationary
density $\rho$, characterized by
\[
 L_h^*\rho=0,\qquad \int_\Sigma\rho\,\dd V_h=1.
\]
The existence of this density at a fixed regularization
parameter is classical. The difficulty is to control its
distribution on $\Sigma$ uniformly as $\tau\downarrow0$.

The motivation for studying this measure comes
from the Lorentzian evolution of the regularized optical
quantity. In the next section, the nonnegative tensorial
defect in \eqref{eq:raychaudhuri} will enter the evolution
through the positive resolvent $\Res_\tau=\tau(\tau-L)^{-1}$.
Since integration against the stationary measure leaves this
resolvent invariant, a uniform estimate for the stationary
density will allow us to relate the resulting integral
estimates to the original spatial geometry. In particular,
we need to prevent the stationary mass of the neighbourhoods
of extremal points obtained in Lemma~\ref{lem:cap-geometry}
from tending to zero.

The appropriate density against which to compare $\rho$ is
suggested by the divergence formulation of the linearized
operator. In fact, as we will see in
Section~\ref{sec:stationarity-existence}, the regularization-induced gradient drift
is absorbed by the weight
\[
 m_\tau=\beta\exp\left(\frac{\tau G^2}{2}\right).
\]
Our objective is the following uniform comparison.

\begin{proposition}[Uniform stationary comparison]\label{prop:stat}
Suppose $2\leq n\leq6$ and let $G=G_{\tau,s}$ solve \eqref{eq:reg} on the fixed compact smooth family of spatial data. Let $L=DB_K(G)$, let $\rho>0$ be its stationary
density relative to physical volume, and normalize $\int_\Sigma\rho\,\dd V_h=1$. Define
\[
 m_\tau=\beta\exp(\tau G^2/2),\qquad Z_\tau=\int_\Sigma m_\tau\,\dd V_h.
\]
There is a uniform comparison
\begin{equation}\label{eq:stat}
 C^{-1}\frac{m_\tau}{Z_\tau}\le\rho\le C\frac{m_\tau}{Z_\tau},
\end{equation}
where $C$ is independent of $0<\tau\le1$ and of $s$ on the fixed compact Gaussian normal parameter interval.
\end{proposition}
\begin{proof}
Proposition~\ref{lem:geom} supplies the uniform graph geometry and relative angle estimates. The transverse analysis and current conservation in this section establish Theorem~\ref{thm:channel-comparison}, which gives precisely \eqref{eq:stat}. The proof of that theorem uses the graph estimates of Proposition~\ref{lem:geom}, not the conclusion of the present proposition.
\end{proof}

It might seem that Harnack's inequality
should suffice to compare the stationary densities. The
difficulty is that the number of local Harnack steps may
grow with the length of a channel. Our purpose is to obtain
a comparison for which this length is immaterial.

The geometric observation underlying our argument
is that, where the angle is small, the height function is a
regular coordinate on the auxiliary graph. Its level
hypersurfaces move in the original spatial manifold with
normal speed $\beta/\sqrt{1-\beta^2}$. Although the interval
of heights may become arbitrarily long, the finite spatial
volume will give an integral bound for this motion. We will
use this bound to control the variation of the transverse
elliptic operators, and hence to separate the longitudinal
variation of the angle from its transverse shape.

We first identify the stationary equations and their associated
current, and decompose the auxiliary graphs into regions of
bounded intrinsic diameter and channels parametrized by height.
On each channel, we derive the separated equation for the angle
and estimate the variation of its transverse operator. Through
the principal right and left eigenfunctions of this operator,
we obtain an integrated estimate for the longitudinal variation
of the normalized angle. Finally, conservation of the stationary
current reduces the comparison to a finite connected graph.

Throughout this section, we assume the uniform graphical
geometry of Proposition~\ref{lem:geom}. Neither timelike convergence
nor timelike completeness is used.

\subsection{Stationary densities and the reference measure}\label{sec:stationarity-existence}
\label{sec:stationarity-volumes}
\label{sec:stationarity-current}
\begin{lemma}[Stationary measure of an elliptic diffusion]\label{lem:fixed-diffusion}
Let $(S,k)$ be a connected smooth compact Riemannian manifold without boundary. Suppose $\mathcal L$
is a smooth scalar second-order elliptic operator with positive definite principal tensor $a$ and
$\mathcal L1=0$. Then $\ker\mathcal L$ consists of constants, its formal adjoint with respect to
$\dd V_k$ has a one-dimensional kernel, and there is a unique smooth positive element $\rho$ of that
kernel with $\int_S\rho\,\dd V_k=1$. Moreover for all smooth real $v,w$,
\begin{equation}\label{eq:diffusion-product}
 \mathcal L(vw)=v\mathcal Lw+w\mathcal Lv+2a(\dd v,\dd w),
 \qquad -\int_S v\mathcal Lv\,\rho\,\dd V_k=\int_S a(\dd v,\dd v)\rho\,\dd V_k.
\end{equation}
\end{lemma}
\begin{proof}
Since the manifold is compact and the principal tensor is positive definite, the operator is
uniformly elliptic. The strong maximum principle gives the assertion about the kernel. The index of a scalar second-order
elliptic operator with positive definite principal symbol on a closed manifold is zero, by homotopy
through elliptic operators to the Laplacian and Fredholm theory in H\"older (or Sobolev) spaces.
Thus the cokernel has dimension one; elliptic regularity identifies it with the smooth adjoint
kernel. Let $r$ be a nonzero real generator. If it changes sign, choose two nonnegative smooth bump
functions in regions where its integrals have opposite signs. Adding a small positive constant and
adjusting the two coefficients produces a strictly positive smooth function $f$ satisfying $\int
fr=0$. Fredholm orthogonality gives a smooth solution of $\mathcal Lv=f$. Evaluating at a maximum
contradicts $f>0$. Thus $r$ has one sign. Change the sign if necessary; the local Harnack theorem
for nonnegative solutions of the smooth elliptic adjoint equation makes $r$ strictly positive on the
connected manifold. Normalize its integral. The product rule follows by direct differentiation in
any coordinate chart. Integrating it for $v=w$ and using stationarity proves the energy identity.
\end{proof}
For each fixed $\tau>0$, Theorem~\ref{thm:existence}
ensures that the optical linearization is elliptic. We may
therefore apply Lemma~\ref{lem:fixed-diffusion} to $L$ on
$(\Sigma,h)$ and denote its stationary probability by
$\dd\pi=\rho\,\dd V_h$. In particular, if
$\Res_\tau f=\tau(\tau-L)^{-1}f$, then
\[
 (\tau-L)\Res_\tau f=\tau f.
\]
Integrating against $\dd\pi$ and using stationarity gives
\begin{equation}\label{eq:stationary-resolvent-preserves}
 \int_\Sigma\Res_\tau f\,\dd\pi
 =\int_\Sigma f\,\dd\pi.
\end{equation}
This existence argument alone does not give a uniform bound
for the density, since the lower ellipticity constant of $L$
relative to $h$ may tend to zero.

To obtain uniform local estimates, we return to the geometry
of the auxiliary graph. Recall the relation between the
Jacobi operator $J$ and its ground-state transform is given by
\[
 L=\beta^{-1}J(\beta\,\cdot).
\]
The stationary measure is associated with $L$, rather than
with the linearization $L-\tau$ of the regularized equation.
We distinguish the adjoints $L_h^*$ and $L_\Gamma^*$ with
respect to $\dd V_h$ and $\dd V_\Gamma$, respectively.
The change of volume $\dd V_h=\beta\,\dd V_\Gamma$
then gives the following identities.

\begin{lemma}[Exact density transformations]\label{lem:density-transform}
With the notation above, set $r=\beta\rho$. Then
\begin{equation}\label{eq:densities}
 L_h^*\rho=0,\qquad J_\Gamma^*\rho=0,\qquad L_\Gamma^*r=0,
 \qquad \int_\Gamma r\,\dd V_\Gamma=1.
\end{equation}
\end{lemma}
\begin{proof}
By \eqref{eq:angle} and $\dd V_h=\beta\dd V_\Gamma$, for every smooth $v$,
\[
 0=\int_\Sigma \rho Lv\,\dd V_h
 =\int_\Gamma\rho J(\beta v)\,\dd V_\Gamma.
\]
Multiplication by $\beta$ is invertible on smooth functions for fixed $\tau>0$, so
$J_\Gamma^*\rho=0$. The equality of measures $\rho\dd V_h=r\dd V_\Gamma$ then gives the remaining
claims. The converse implications follow by reversing these calculations.
\end{proof}

By \eqref{eq:angle} and Lemma~\ref{lem:density-transform},
the angle function $\beta$ and the spatial stationary
density $\rho$ satisfy the Jacobi equation and its intrinsic
adjoint equation, respectively,
\[
    J\beta=0,
    \qquad
    J_\Gamma^*\rho=0.
\]
By Proposition~\ref{lem:geom}, both operators are uniformly
elliptic in the local graphical coordinates, with uniform
control of their lower-order coefficients. For the adjoint
equation, this uses also the control of the first derivatives
of the drift. The local Harnack inequalities consequently
give uniform relative bounds for the positive functions
$\beta$ and $\rho$. Iteration along bounded-length intrinsic
paths extends these estimates to fixed-size height
neighbourhoods.

To study stationarity on larger scales, we separate the
gradient and nongradient contributions to the drift.
Recalling that $u=\tau G$, the intrinsic linearization
in \eqref{eq:angle} takes the form
\[
\begin{aligned}
    L
    &=
    \Delta_\Gamma+
    \left(b+2\nabla_\Gamma\log\beta\right)
    \cdot\nabla_\Gamma
    \\
    &=
    \Delta_\Gamma+
    \left(
        \nabla_\Gamma\log
        \left(\beta^2e^{\tau G^2/2}\right)
        +2K(P,\cdot)^{\sharp_{\bar h}}
    \right)\cdot\nabla_\Gamma.
\end{aligned}
\]
Thus the gradient contribution to the drift determines
the natural weight on $\Gamma$,
\[
    w=\beta^2e^{\tau G^2/2}.
\]
The intrinsic stationary equation $L_\Gamma^*r=0$
in \eqref{eq:densities} is equivalent to the conservation law
\begin{equation}\label{eq:current}
    \mathcal I
    =
    \nabla_\Gamma r
    -r\nabla_\Gamma\log w
    -2rK(P,\cdot)^{\sharp_{\bar h}}, \qquad 
    \diver_\Gamma\mathcal I=0.
\end{equation}
Here, stationarity requires only that the current be
divergence-free; no vanishing-current or reversibility
assumption is imposed. Since the intrinsic and spatial volume elements are
related by \eqref{eq:height},
\[
    \dd V_\Gamma=\beta^{-1}\dd V_h,
\]
the corresponding reference density with respect to
the spatial measure is
\[
    m=m_\tau=\beta e^{\tau G^2/2}.
\]
This is precisely the reference density appearing in
Proposition~\ref{prop:stat}. Using
$A\,\dd G=\beta P$ and
\[
    \dd\log m=\dd\log\beta+u\,\dd G,
\]
the physical linearization \eqref{eq:physical-linear}
can be expressed in weighted divergence form as
\begin{equation}\label{eq:reference-div}
    Lv
    =
    m^{-1}\diver_h(mA\,\dd v)
    +2K(P,A\,\dd v).
\end{equation}
In the absence of the $K$-drift, $m$ is itself a
stationary density, up to normalization. In general,
we measure the deviation from this reference density
by introducing the quotient
\[
    \zeta=\frac{\rho}{m}.
\]
By \eqref{eq:reference-div}, the weak stationary equation
$L_h^*\rho=0$ becomes
\[
    0=
    \int_\Sigma
    \left[
        \zeta\diver_h(mA\,\dd v)
        +2m\zeta K(P,A\,\dd v)
    \right]\,\dd V_h
\]
for every smooth test function $v$.
Integration by parts and the symmetry of $A$ yield
\begin{equation}\label{eq:quotient-current}
    \diver_h
    \left[
        mA\left(\dd\zeta-2\zeta K(P,\cdot)\right)
    \right]
    =0.
\end{equation}
Equivalently, since $r=\beta\rho=w\zeta$ by
Lemma~\ref{lem:density-transform}, the intrinsic
stationary current \eqref{eq:current} becomes
\[
    \mathcal I=
    \beta^2e^{\tau G^2/2}
    \left(
        \nabla_\Gamma\zeta
        -2\zeta K(P,\cdot)^{\sharp_{\bar h}}
    \right).
\]
The conservation laws \eqref{eq:current} and
\eqref{eq:quotient-current} are therefore two
representations of the same stationary equation,
with respect to the intrinsic and spatial volume
measures, respectively.

Since $\rho$ is normalized by
$\int_\Sigma m\zeta\,\dd V_h=1$, we have
\[
    \inf_\Sigma\zeta
    \leq Z_\tau^{-1}
    \leq \sup_\Sigma\zeta.
\]
Consequently, the stationary-density comparison
\eqref{eq:stat} in Proposition~\ref{prop:stat}
is equivalent to a uniform oscillation bound
\[
    \osc_\Sigma\log\zeta\leq C,
\]
with the comparison constant adjusted accordingly.
The problem is thus reduced to controlling the
oscillation of the logarithm of a positive solution
of \eqref{eq:quotient-current}, independently of
the length of the optical channel.

\subsection{Geometric decomposition and integrable normal motion}
\label{sec:cores}

The local Harnack inequalities for $\beta$ and $\rho$
can be iterated at a uniformly bounded cost on regions
of bounded intrinsic path diameter. The difficulty in
establishing \eqref{eq:stat} is that the intrinsic diameter
of $\Gamma$ need not remain bounded as $\tau\to0$.
We shall confine the large-angle region to
finitely many pieces of uniformly bounded intrinsic
diameter, leaving between them regions on which the
height function is a regular coordinate.

Fix $\delta=1/2$ and set
\[
    S_\delta=\{x\in\Sigma:\beta(x)\geq\delta\}.
\]
On $S_\delta$, the spatial gradient satisfies
\[
    |DG|_h^2=\beta^{-2}-1\leq\delta^{-2}-1,
\]
whereas on $\Sigma\setminus S_\delta$ we have
\[
    |\nabla_\Gamma G|_{\bar h}^2
    =1-\beta^2>1-\delta^2.
\]
Thus, although the height range of $G$ may be large,
the spatial gradient bound on $S_\delta$, together
with the finite physical volume, suggests that
$G(S_\delta)$ can be confined to a uniformly bounded
number of intervals of bounded length. Outside these
intervals, the nondegeneracy of $\nabla_\Gamma G$
will allow us to use height-flow coordinates.

For a closed height interval $I\subset\mathbb R$, write
\[
    \Gamma_I=\{p\in\Gamma:G(p)\in I\}.
\]
We refer to the intervals $I_j$ selected below as
\emph{height bands}, and to the nonempty connected
components of $\Gamma_{I_j}$ as the associated
\emph{cores}. Each core $\mathcal C$ is equipped with the intrinsic
path metric induced by the graph metric $\bar h$ in
\eqref{eq:effective}, namely,
\begin{equation}\label{eq:core-distance}
    d_{\mathcal C}(p,q)
    =
    \inf_{\substack{
        \gamma:[0,1]\to\mathcal C\\
        \gamma(0)=p,\ \gamma(1)=q}}
    \int_0^1
        |\dot\gamma(t)|_{\bar h}\,\dd t,
\end{equation}
where the infimum is over piecewise smooth paths.
We write
\[
    \operatorname{diam}_{\mathcal C}(\mathcal C)
    =
    \sup_{p,q\in\mathcal C}d_{\mathcal C}(p,q).
\]

The following lemma shows that the height bands can
be chosen so that their associated cores have precisely
the uniform geometry needed for the local Harnack
estimates.

\begin{lemma}[Finite core decomposition]
\label{lem:core-decomposition}
Assume the uniform geometric estimates of
Proposition~\ref{lem:geom}. There exists a finite ordered
collection of disjoint closed height bands
\[
    I_j=[\ell_j,r_j],\qquad 1\leq j\leq m,
\]
with the following properties:
\begin{enumerate}[label=\textup{(\roman*)}]
    \item \emph{Localization of the large-angle region.}
    The bands cover $G(S_\delta)$ and have uniformly
    bounded number and total width:
    \[
        G(S_\delta)\subset\bigcup_{j=1}^m I_j,
        \qquad
        m+\sum_{j=1}^m|I_j|\leq C.
    \]

    \item \emph{Separation and regularity of the endpoints.}
    The bands and the intervening gaps have width at
    least four, and
    \[
        \operatorname{dist}
        \bigl(\partial I_j,G(S_\delta)\bigr)\geq2.
    \]

    \item \emph{Uniform intrinsic geometry of the cores.}
    Every nonempty core boundary consists of regular
    height hypersurfaces, and
    \[
        \sum_{\mathcal C}
        \bigl(1+\operatorname{diam}_{\mathcal C}
        (\mathcal C)\bigr)\leq C,
    \]
    where the sum is over all cores.
\end{enumerate}
The constant $C$ is independent of $\tau$, $s$ and
the height range of $G$.
\end{lemma}
\begin{proof}
By the physical gradient bound in \eqref{eq:relative},
there exists a uniform physical radius $r_0>0$ such that
\[
    \beta\geq\delta/2
    \qquad\text{on }B_h(p,4r_0),
    \qquad p\in S_\delta.
\]
Choose a maximal $r_0$-separated family
$\{p_1,\dots,p_N\}\subset S_\delta$.
The balls $B_h(p_j,r_0/2)$ are disjoint and have uniformly
positive volume. Since the total physical volume is
uniformly bounded, $N\leq C$.
The balls $B_h(p_j,r_0)$ cover $S_\delta$.

On the enlarged balls,
\[
    |DG|_h\leq 2/\delta.
\]
Integration along physical radial geodesics therefore gives
\[
    G(S_\delta)
    \subset
    \bigcup_{j=1}^N
    \left[
        G(p_j)-\frac{2r_0}{\delta},
        G(p_j)+\frac{2r_0}{\delta}
    \right].
\]
Thus the image of the large-angle region is contained in
a uniformly bounded number of intervals of uniformly
bounded length.

Enlarge each interval by two height units at either end,
and successively replace overlapping intervals, or intervals
separated by a gap of length less than four, by their
closed convex hull. Each merging step adds at most four
units of intervening gap to the total width, and at most
$N-1$ such steps are required.
The resulting intervals satisfy \textup{(i)} and \textup{(ii)}.

Since the extrema of $G$ occur at points where $\beta=1$,
the first and last bands contain the minimum and maximum
heights in their interiors. In particular, every intermediate
gap lies in the height range of $G$.

It remains to establish \textup{(iii)}.
Each core is a compact connected manifold with smooth
boundary, whenever the boundary is nonempty.
At every boundary point,
\[
    |\nabla_\Gamma G|_{\bar h}
    \geq\sqrt{1-\delta^2}.
\]
The uniform buffered graphical neighbourhoods of
Proposition~\ref{lem:geom}, together with the quantitative
implicit function theorem, give uniformly controlled
coordinates in which the boundary is a coordinate
hyperplane.

Indeed, in a uniformly controlled graph chart, one
coordinate derivative of $G$ is bounded away from zero
at the boundary point. The uniform second derivative
bound preserves this inequality on a smaller fixed-size
chart. Implicit differentiation then gives uniform bounds
for the level-set coordinates, their inverse maps and
their derivatives of each fixed order.

Since $G$ is intrinsically $1$-Lipschitz and each band has
width at least four, opposite boundary levels cannot
occur in the same sufficiently small chart.
The core consequently admits uniform interior and
boundary charts, the latter being comparable to half-boxes.

In particular, there exist uniform constants
$\epsilon_0,v_0>0$ such that
\[
    \Vol_\Gamma
    \bigl(B_{\mathcal C}(p,\epsilon_0)\bigr)
    \geq v_0
\]
for every core $\mathcal C$ and every $p\in\mathcal C$,
where $B_{\mathcal C}$ denotes the ball for the intrinsic
path metric of $\mathcal C$.
The use of this path metric is justified by the fact that
the local coordinate balls and half-balls can be joined
to their centers by paths of uniformly comparable length
remaining within the core.

On the other hand, the slab estimate of
Lemma~\ref{lem:slab}, together with \textup{(i)}, gives
\[
    \sum_{\mathcal C}\Vol_\Gamma(\mathcal C)\leq C.
\]
Indeed, each band is covered by a number of unit slabs
bounded in terms of its width, and its regular endpoint
levels have zero $n$-dimensional volume.

The lower bound $v_0$ therefore gives a uniform bound
on the number of cores.
To bound their diameters, take a minimizing path in
the intrinsic path metric of a core and place points at
successive distances $3\epsilon_0$ along the path.
The intrinsic $\epsilon_0$-balls about these points are
disjoint, and each has volume at least $v_0$.
Consequently,
\[
    \operatorname{diam}_{\mathcal C}(\mathcal C)
    \leq
    C\Vol_\Gamma(\mathcal C).
\]
This proves \textup{(iii)}.
\end{proof}

Lemma~\ref{lem:core-decomposition} confines the large-angle
region to a uniformly bounded number of height bands whose
total width remains bounded even if the height range of $G$
diverges. The uniform intrinsic diameter bounds on the
associated cores allow us to iterate the local Harnack
inequalities at a uniformly bounded cost. Thus the difficulty
in establishing the stationary-density comparison
\eqref{eq:stat} now lies in controlling the variation of the
densities between successive height bands, where no
corresponding diameter bound is available.
However, we notice that  by \textup{(i)} and \textup{(ii)} of
Lemma~\ref{lem:core-decomposition}, the height function
satisfies
\[
    |\nabla_\Gamma G|_{\bar h}
    \geq\sqrt{1-\delta^2}
\]
throughout these intervening regions and in fixed-width
neighbourhoods of their endpoints. This allows us to use
the height as a regular coordinate and to describe the
geometry in terms of a family of level hypersurfaces.

Let $[a,b]$ be the closure of a gap between successive
height bands of Lemma~\ref{lem:core-decomposition}.
We call each connected component of $\Gamma_{[a,b]}$
a \emph{channel}.

Throughout the channel and its regular endpoint collars,
we set
\[
    q=\sqrt{1-\beta^2},
    \qquad
    \xi=\frac{P}{q},
    \qquad
    q_0=\sqrt{1-\delta^2}.
\]
Thus
\[
    q=|\nabla_\Gamma G|_{\bar h}\geq q_0>0,
    \qquad
    |\xi|_h=1.
\]
In particular, $\xi$ is the physical unit normal to
the level hypersurfaces of $G$, oriented in the direction
of increasing height.

The nondegeneracy of the height function allows us to
describe each channel by a family of hypersurfaces in
$(\Sigma,h)$. For a channel $\mathcal U$, we denote by
$Y_z$ the physical projection of its intersection with
the height level $\{G=z\}$. We write $\gamma_z$ for the
metric induced by $h$ on $Y_z$ and $\dd A_z$ for the
corresponding area measure.

\begin{lemma}[Height-flow parametrization]
\label{lem:height-flow}
Every channel $\mathcal U$ over a closed height
interval $[a,b]$ admits a smooth identification
\[
    \mathcal U\simeq[a,b]\times Y_a
\]
under which each $Y_z$ is a connected closed smooth
hypersurface of $(\Sigma,h)$.

In these coordinates, the graph metric and the
intrinsic and physical volume measures are given by
\begin{equation}\label{eq:fiber}
\begin{aligned}
    \bar h&=q^{-2}\dd z^2+\gamma_z,\\
    \dd V_\Gamma&=q^{-1}\dd A_z\dd z,\\
    \dd V_h&=\beta q^{-1}\dd A_z\dd z.
\end{aligned}
\end{equation}
The corresponding physical hypersurfaces evolve
according to
\begin{equation}\label{eq:fiber-speed}
    \frac{\dd x}{\dd z}=\frac{\beta}{q}\xi.
\end{equation}
\end{lemma}

\begin{proof}
Consider the normalized height-gradient vector field
\[
    \mathcal Z=\frac{\nabla_\Gamma G}{q^2}.
\]
Since $\mathcal Z(G)=1$, its flow transports one height
level to another, with height itself as the flow parameter.
For each fixed $\tau>0$, the preimage of $[a,b]$ is compact,
and the vector field extends smoothly to the regular
endpoint collars. Its flow therefore identifies the
level hypersurfaces throughout the closed interval,
preserving their connected components.

Under the physical projection, the graph gradient
$\nabla_\Gamma G$ is represented by $\beta P$.
Consequently,
\[
    \frac{\dd x}{\dd z}
    =\frac{\beta P}{q^2}
    =\frac{\beta}{q}\xi,
\]
which proves \eqref{eq:fiber-speed}.

Since $\mathcal Z$ is orthogonal to the height
hypersurfaces and satisfies
\[
    |\mathcal Z|_{\bar h}=q^{-1},
\]
the graph metric takes the block diagonal form
\[
    \bar h=q^{-2}\dd z^2+\gamma_z.
\]
Here the transverse metric is precisely $\gamma_z$,
since the height is constant along each fiber.
The graph volume identity follows from this metric
decomposition, and the physical volume identity follows
from $\dd V_h=\beta\dd V_\Gamma$ in \eqref{eq:height}.
\end{proof}
The significance of Lemma~\ref{lem:height-flow} is
that the longitudinal geometry of a channel differs
substantially from the motion of its fibers in the
physical manifold. Indeed,
\[
    |\mathcal Z|_{\bar h}=\frac{1}{q},
    \qquad
    \left|\frac{\dd x}{\dd z}\right|_h
    =\frac{\beta}{q}.
\]
Thus, while the longitudinal graph speed is uniformly
comparable to one, the physical normal speed becomes
small with the angle $\beta$.

To exploit this distinction in the stationary equation,
we need uniform control of the geometry of the individual
fibers, together with precise formulas for their variation
under the height flow.

We denote by $II_{Y_z}$ and $H_{Y_z}$ the second
fundamental form and mean curvature of $Y_z$ with
respect to $\xi$, and write
\[
    \omega_z=\partial_z\log\dd A_z
\]
for the logarithmic variation of its area measure.
All height derivatives are understood after identification
by the height flow of Lemma~\ref{lem:height-flow}.

\begin{proposition}[Uniform transverse geometry]
\label{prop:regular-channels}
Assume the uniform graphical estimates of
Proposition~\ref{lem:geom}. The connected fibers of every
channel have uniformly controlled local geometry.
In particular, there exist constants $a_f,A_f,D_f>0$
such that
\[
    a_f\leq\operatorname{Area}_h(Y_z)\leq A_f,
    \qquad
    \operatorname{diam}_{\gamma_z}(Y_z)\leq D_f.
\]
Moreover, the number of connected components of each
regular gap level is uniformly bounded.

Under the height-flow identification, the metric,
unit normal and area measure satisfy the variation
identities
\begin{equation}\label{eq:variation}
    \partial_z\gamma_z
        =2\frac{\beta}{q}II_{Y_z},\qquad 
    D_z\xi
        =-\nabla_{Y_z}\left(\frac{\beta}{q}\right),\qquad
    \omega_z
        =\frac{\beta}{q}H_{Y_z}.
\end{equation}
All geometric bounds are independent of the channel
length $b-a$.
\end{proposition}

\begin{proof}
Since $|\nabla_\Gamma G|_{\bar h}\geq q_0$,
the quantitative implicit function theorem applied
in the uniform graphical neighbourhoods of
Proposition~\ref{lem:geom} gives uniformly controlled
level-set charts. In particular, the fibers have
uniform metric derivative bounds and uniform lower
area bounds for intrinsic balls of a fixed small radius.

The extrinsic curvature of the fibers is also
uniformly controlled. Indeed, for orthonormal
vectors $e_a,e_b$ tangent to $Y_z$, the horizontal
component of the graph normal is $q\xi$, whence
\[
    II_\Gamma(e_a,e_b)=qII_{Y_z}(e_a,e_b).
\]
Consequently,
\[
    |II_{Y_z}|
    \leq q_0^{-1}|II_\Gamma|
    \leq C.
\]

By \eqref{eq:fiber-speed}, the hypersurfaces $Y_z$
evolve normally with speed $\beta/q$. The standard
normal variation formulas therefore give
\eqref{eq:variation}, where $D_z$ denotes the ambient
physical covariant derivative along the normal flow.
For a normal parametrization $F(z,y)$ with $\partial_zF=v\xi$, set $E_a=\partial_aF$ and $S_{ab}=h(D_{E_a}\xi,E_b)$. Torsion freeness gives $D_zE_a=(\partial_av)\xi+vD_{E_a}\xi$. Differentiating $h(E_a,E_b)$, $h(\xi,E_a)$ and $h(\xi,\xi)=1$ yields the metric and normal variation formulas; differentiating $\sqrt{\det\gamma}$ yields the volume variation formula.

In particular, the curvature bound and
\eqref{eq:variation} imply
\[
    |\omega_z|\leq C\beta\leq C.
\]
After identification by the height flow, the area
measures at two heights therefore satisfy
\[
    e^{-C|z-t|}\dd A_z
    \leq\dd A_t
    \leq e^{C|z-t|}\dd A_z.
\]

Let $F_z=G^{-1}(z)$ denote the entire, possibly
disconnected, physical level hypersurface.
Since each gap has length at least four, for every
$z\in[a,b]$ there exists a one-sided unit-height
interval $J_z\subset[a,b]$ with endpoint $z$.
The preceding area comparison and \eqref{eq:fiber}
give
\[
\begin{aligned}
    \operatorname{Area}_h(F_z)
    &\leq C\int_{J_z}
        \operatorname{Area}_h(F_t)\,\dd t\\
    &\leq C\Vol_\Gamma(\Gamma_{J_z})
    \leq C,
\end{aligned}
\]
where the final inequality follows from the uniform
slab bound of Lemma~\ref{lem:slab}.

Since every connected fiber contains an intrinsic
ball of uniformly positive area, the area bound
for $F_z$ controls the number of its connected
components. It also gives an upper area bound for
each individual fiber.

Finally, the intrinsic packing argument of
Lemma~\ref{lem:core-decomposition}, applied now
to the closed connected hypersurfaces $Y_z$,
gives a uniform bound for their intrinsic diameters.

These estimates concern the geometry of individual
fibers and their local height neighbourhoods.
They do not require uniform control of a single
product parametrization over the entire channel.
\end{proof}
The variation identities \eqref{eq:variation} exhibit
the angle $\beta$ as the factor governing the motion
of the transverse geometry. In particular,
\[
    |\partial_z\gamma_z|_{\gamma_z}+|\omega_z|
    \leq C\beta.
\]
To control the accumulated variation over a channel
whose height length may be arbitrarily large, we must
therefore obtain an integral estimate for $\beta$.

We associate to the decomposition of $\Gamma$ a
finite incidence graph whose vertices are the cores
and whose edges are the channels. Each edge joins
the cores containing its two endpoint fibers.
Let $\mathscr E$ denote the edge set, and for each
$e\in\mathscr E$, write $[a_e,b_e]$ for its height
interval and $Y_{e,z}$ for its connected fiber at
height $z$.

We define the \emph{angle amplitude} of a channel by
\[
    B_e(z)=\max_{y\in Y_{e,z}}\beta(z,y).
\]
When working on a single channel, we suppress the
index $e$ and write $[a,b]$, $Y_z$ and $B(z)$.

The physical volume identity \eqref{eq:fiber},
together with the uniform transverse geometry of
Proposition~\ref{prop:regular-channels}, allows us
to control the integral of $B$ over each channel
by the physical volume of its projection onto
$\Sigma$. Since distinct channel interiors have
disjoint physical projections, the finite volume
of $\Sigma$ provides a bound on the total
accumulated motion across all channels.
\begin{lemma}[Finite incidence graph and integrable angle bound]
\label{lem:channel-package}
Assume the uniform graphical estimates of
Proposition~\ref{lem:geom}. The incidence graph associated
with the core--channel decomposition is connected
and has uniformly bounded numbers of vertices
and edges.

Moreover, the angle amplitudes satisfy
\begin{equation}\label{eq:B}
\begin{gathered}
    C^{-1}B(z)\leq\beta(z,y)\leq B(z),\\
    |\log B(z)-\log B(t)|\leq C|z-t|,\\
    \sum_{e\in\mathscr E}
        \int_{a_e}^{b_e}B_e(z)\,\dd z\leq C.
\end{gathered}
\end{equation}
The constants are independent of $\tau$, $s$,
the channel lengths and the position of the
height origin.
\end{lemma}
\begin{proof}
The decomposition into height bands and gaps covers
the entire height range of $G$.
Each connected endpoint fiber of a channel belongs
to a unique connected core in the adjacent band.
We therefore associate to each channel an edge
joining the cores containing its endpoint fibers.
Parallel edges are allowed.

The number of vertices is uniformly bounded by
Lemma~\ref{lem:core-decomposition}, and the number
of edges is uniformly bounded by
Proposition~\ref{prop:regular-channels} and the
uniform bound on the number of gaps.

The incidence graph is connected. Otherwise, the
unions of the cores and closed channels belonging
to distinct connected components of the incidence
graph would give disjoint nonempty closed subsets
partitioning the connected auxiliary graph.
If there is only one height band, the entire graph
is a single core.

We now prove \eqref{eq:B}.
By the relative derivative estimate
\eqref{eq:relative},
\[
    |\nabla_\Gamma\log\beta|\leq C.
\]
Since the connected fibers have uniformly bounded
intrinsic diameter, integration along fiber paths gives
\[
    \osc_{Y_z}\log\beta\leq CD_f.
\]
Consequently,
\[
    e^{-CD_f}B(z)\leq\beta(z,y)\leq B(z).
\]

Similarly, along a height-flow trajectory,
\[
\begin{aligned}
    |\partial_z\log\beta|
    &=|\mathcal Z(\log\beta)|\\
    &\leq
    |\mathcal Z|_{\bar h}
    |\nabla_\Gamma\log\beta|_{\bar h}
    \leq Cq_0^{-1}.
\end{aligned}
\]
The height flow identifies the fibers bijectively.
Taking suprema in the resulting pointwise comparison,
in both directions, gives
\[
    |\log B(z)-\log B(t)|\leq C|z-t|.
\]
In particular, no differentiability of a maximizing
point in the definition of $B$ is required.

It remains to prove the integral estimate.
By the first inequality of \eqref{eq:B} and the
uniform fiber area lower bound $a_f$,
\[
    \int_{Y_z}\frac{\beta}{q}\,\dd A_z
    \geq
    \int_{Y_z}\beta\,\dd A_z
    \geq
    C^{-1}a_f B(z).
\]
Integrating over a channel and using the physical
volume identity in \eqref{eq:fiber}, we obtain
\[
    \int_a^b B(z)\,\dd z
    \leq
    C\int_a^b\int_{Y_z}
        \frac{\beta}{q}\,\dd A_z\dd z
    =
    C\Vol_h(\Omega_e),
\]
where $\Omega_e$ is the physical projection of the
channel associated to $e$.

The interiors of distinct channels have disjoint
physical projections, since the auxiliary graph
is single-valued over $\Sigma$.
Consequently,
\[
    \sum_{e\in\mathscr E}
        \int_{a_e}^{b_e}B_e(z)\,\dd z
    \leq C\Vol_h(\Sigma).
\]
This proves the final assertion of \eqref{eq:B}.
\end{proof}
The preceding results allow us to quantify the geometric
dependence of the stationary comparison. Write
$V_h=\Vol_h(\Sigma)$, and let $D_v$ denote the intrinsic
path diameter of the core corresponding to the vertex
$v$, and let $D_f$ be a uniform upper bound for the
intrinsic diameters of the connected fibers.
We also write $N_{\rm core}$ for the number of cores.

The packing estimates of Lemma~\ref{lem:core-decomposition}
and Proposition~\ref{prop:regular-channels}, together
with the quantitative slab bound \eqref{eq:slab-effective},
give
\[
    m+\sum_{j=1}^m|I_j|
    \leq C_g(1+V_h),
    \qquad
    \sum_{\mathcal C}\Vol_\Gamma(\mathcal C)
    \leq C_gV_h(1+V_h).
\]
Moreover, if $|\nabla_\Gamma\log\beta|\leq L_\beta$,
then the fiberwise comparison in \eqref{eq:B} gives
$\beta(z,y)\geq e^{-L_\beta D_f}B(z)$.
Consequently, the geometric quantities entering the
stationary comparison satisfy
\begin{equation}\label{eq:budget-sum}
\begin{aligned}
    N_{\rm core}+|\mathscr E|+\sum_v D_v
        &\leq C_gV_h(1+V_h),\\
    D_f
        &\leq C_gV_h,\\
    \mathfrak B:=
    \sum_{e\in\mathscr E}
        \int_{a_e}^{b_e}B_e(z)\,\dd z
        &\leq a_f^{-1}e^{L_\beta D_f}V_h,
\end{aligned}
\end{equation}
where, $a_f$ is the uniform fiber area lower bound of
Proposition~\ref{prop:regular-channels}, and $C_g$
depends only on the finite-order local graphical
and physical metric bounds. The first two estimates in \eqref{eq:budget-sum}
control the cost of local elliptic comparison within
the cores and fibers. The third controls the
accumulated normal motion along the channels.

In the next subsection, we shall translate the geometric
control established in \eqref{eq:budget-sum} into
integrable variation estimates for the transverse
elliptic operators arising from the Jacobi equation.
These estimates will provide the analytical basis
for the stationary-density comparison, independently
of the lengths of the channels.

\subsection{Transverse elliptic operators and their variation}
\label{sec:channelangle}
\label{sec:operator-motion}

The geometric decomposition of the preceding subsection
reduces the stationary-density comparison to the analysis
of individual channels and their interaction through the
cores. We now seek an analytical description of the
Jacobi equation adapted to this decomposition.

On a channel, the height-flow parametrization of
Lemma~\ref{lem:height-flow} distinguishes the longitudinal
direction, parametrized by $z$, from the transverse
hypersurfaces $Y_z$. Our first objective is to express
the Jacobi equation $J\beta=0$ as a second-order
longitudinal equation coupled to a family of elliptic
operators $A_z$ on these hypersurfaces. Our second
objective is to control the variation of $A_z$ under
the height flow.

The relevant estimates must retain the smallness of the
angle. More precisely, we shall obtain an error of order
$B(z)^2$ in the separation of the Jacobi equation, and
bounds of order $B(z)$ for the first two height
derivatives of the transverse operator. In view of
\eqref{eq:budget-sum}, these estimates will remain useful
even when the height length of a channel becomes
arbitrarily large.

Throughout this subsection, height derivatives are
taken in the identification of Lemma~\ref{lem:height-flow}.
Local estimates are made on uniformly controlled
height windows, rather than in a single coordinate
system transported over the entire channel. As in
\eqref{eq:B}, $B(z)$ denotes the angle amplitude on
the connected fiber $Y_z$, and is distinct from the
optical operator $B_K$.

\subsubsection{The Jacobi equation in height-flow coordinates}

We begin by expressing the geometric quantities
entering the Jacobi operator in terms of the
transverse geometry and derivatives of the angle.

Let $\{e_a\}_{a=1}^{n-1}$ be a physical orthonormal
frame tangent to $Y_z$. Its lift to $\Gamma$ is
also orthonormal, since the height is constant on
each fiber. In the auxiliary Riemannian product,
the longitudinal unit tangent and the downward
graph normal are given by
\[
    T=(\beta\xi,q)=q\mathcal Z,
    \qquad
    N=(q\xi,-\beta).
\]
Thus $\{e_1,\dots,e_{n-1},T\}$ is an orthonormal
frame on the channel.

We write $II_{ab}$, $II_{aT}$ and $II_{TT}$ for
the components of $II_\Gamma$ in this frame.

\begin{lemma}[Graph geometry in height-flow coordinates]
\label{lem:channel-frame}
In the height-flow coordinates of
Lemma~\ref{lem:height-flow}, the graph Laplacian
of a smooth function $f$ is
\begin{equation}\label{eq:channel-laplace}
    \Delta_\Gamma f
    ={}
    q^2f_{zz}
    +(qq_z+q^2\omega_z)f_z
    +\Delta_{Y_z}f
    -\langle\nabla_{Y_z}\log q,
          \nabla_{Y_z}f\rangle_{\gamma_z}.
\end{equation}
Moreover, the components of the graph second
fundamental form satisfy
\begin{equation}\label{eq:channel-II}
\begin{aligned}
    II_{ab}=q(II_{Y_z})_{ab},\qquad
    II_{aT}=-q^{-1}e_a(\beta),\qquad
    II_{TT}=-\beta_z.
\end{aligned}
\end{equation}
Consequently,
\begin{equation}\label{eq:channel-II-norm}
    |II_\Gamma|^2
    =
    q^2|II_{Y_z}|^2
    +2q^{-2}|\nabla_{Y_z}\beta|^2
    +\beta_z^2.
\end{equation}
\end{lemma}

\begin{proof}
By the metric and volume identities \eqref{eq:fiber},
the inverse graph metric and its volume density are
\[
    \bar h^{-1}
    =
    q^2\partial_z\otimes\partial_z+\gamma_z^{-1},
    \qquad
    \sqrt{\det\bar h}
    =
    q^{-1}\sqrt{\det\gamma_z}.
\]
The coordinate divergence formula therefore gives
\[
    \Delta_\Gamma f
    ={}
    \frac{q}{\sqrt{\det\gamma_z}}
    \partial_z
    \left(
        q\sqrt{\det\gamma_z}\,f_z
    \right)
    +
    \frac{q}{\sqrt{\det\gamma_z}}
    \partial_a
    \left(
        q^{-1}\sqrt{\det\gamma_z}\,
        \gamma^{ab}\partial_bf
    \right).
\]
Using
   $ \partial_z\log\sqrt{\det\gamma_z}
    =\omega_z,$
as in \eqref{eq:variation}, gives
\eqref{eq:channel-laplace}.

We next use the product connection
$\widehat\nabla$ to compute the second fundamental
form. For the purely transverse components,
\begin{equation}\label{eq:channel-IIab}
    II_{ab}
    =
\langle\widehat\nabla_{e_a}N,e_b\rangle=
    q\langle D_{e_a}\xi,e_b\rangle_h
    =
    q(II_{Y_z})_{ab}.
\end{equation}
Since $|\xi|_h=1$, differentiation of the normal
in the direction $e_a$ gives
\[
\begin{aligned}
    II_{aT}
    &=
    \langle\widehat\nabla_{e_a}N,T\rangle\\
    &=
    \beta e_a(q)-q e_a(\beta)\\
    &=
    -q^{-1}e_a(\beta),
\end{aligned}
\]
where we used
   $ \dd q=-\frac{\beta}{q}\,\dd\beta.$
Similarly, using $T=q\mathcal Z$,
\[
    II_{TT}
=
    \langle\widehat\nabla_TN,T\rangle=
    \beta T(q)-qT(\beta)=
    \beta q q_z-q^2\beta_z
    =
    -\beta_z,
\]
which proves \eqref{eq:channel-II}. Taking the
squared norm in the orthonormal frame yields
\eqref{eq:channel-II-norm}.
\end{proof}

The significance of \eqref{eq:channel-II} is that
the mixed and longitudinal components of the graph
curvature are governed by derivatives of the angle,
rather than by derivatives of the potentially
unbounded physical slope $DG$. In particular, the
relative derivative estimates \eqref{eq:relative}
imply
\[
    |II_{aT}|+|II_{TT}|\leq CB(z).
\]
The transverse component $II_{ab}$ is determined by the second
fundamental form of the transverse hypersurface.

We now apply these identities to the Jacobi operator
$J=\Delta_\Gamma+b\cdot\nabla_\Gamma+c$.
On the regular height channel $u=\tau z$ is constant on each
fiber. Since
\[
    \nabla_\Gamma G=q^2\mathcal Z,
    \qquad
    P=q\xi,
\]
and the physical projection of $\mathcal Z$ is
$(\beta/q)\xi$, the drift satisfies
\begin{equation}\label{eq:channel-drift}
    b(f)
    =
    q^2(u+2\beta k)f_z
    +2qK(\xi,\nabla_{Y_z}f),
    \qquad
    k=K(\xi,\xi).
\end{equation}
Using \eqref{eq:channel-II-norm}, the zeroth-order
coefficient of $J$ takes the form
\begin{align}
    c={}&
    q^2|II_{Y_z}|^2
    +2q^{-2}|\nabla_{Y_z}\beta|^2
    +\beta_z^2
    +q^2\Ric_h(\xi,\xi)
    \notag\\
    &+q\,\xi\vartheta
    -q^3(D_\xi K)(\xi,\xi)
    +\tau q^2.
    \label{eq:channel-potential}
\end{align}
Here $(D_\xi K)(\xi,\xi)$ denotes the contraction
of the physical covariant derivative of $K$,
rather than the derivative of the scalar
$K(\xi,\xi)$.

The expressions \eqref{eq:channel-laplace},
\eqref{eq:channel-drift} and
\eqref{eq:channel-potential} suggest separating
the terms intrinsic to the transverse hypersurfaces
from those involving derivatives of the angle.
Accordingly, we define the transverse elliptic
operator on $Y_z$ by
\begin{align}
    A_zf={}&
    \Delta_{Y_z}f
    +2K(\xi,\nabla_{Y_z}f)
    \notag\\
    &+
    \bigl(
        |II_{Y_z}|^2+\Ric_h(\xi,\xi)
        +\xi\vartheta
        -(D_\xi K)(\xi,\xi)+\tau
    \bigr)f.
    \label{eq:transverse-operator}
\end{align}
The principal tensor of $A_z$ is the inverse
metric $\gamma_z^{-1}$ of the actual moving
fiber. Thus $A_z$ is a family of uniformly elliptic
operators by Proposition~\ref{prop:regular-channels},
but it is generally not selfadjoint with respect
to $\dd A_z$.

The following lemma makes precise the sense in
which \eqref{eq:transverse-operator} governs the
transverse part of the Jacobi equation.

\begin{lemma}[Separated optical Jacobi equation]
\label{lem:separated-angle}
On each channel, the angle function satisfies
\begin{equation}\label{eq:sepangle}
    \beta_{zz}+u\beta_z+A_z\beta=F_0,
    \qquad
    |F_0(z,y)|\leq CB(z)^2.
\end{equation}
The constant $C$ is independent of $\tau$, $s$
and the channel length.
\end{lemma}

\begin{proof}
Substitute \eqref{eq:channel-laplace},
\eqref{eq:channel-drift} and
\eqref{eq:channel-potential} into $J\beta=0$.
For brevity, write
\[
    k=K(\xi,\xi),
    \qquad
    \sigma=\xi\vartheta,
    \qquad
    \ell=(D_\xi K)(\xi,\xi).
\]
Since
\[
    qq_z=-\beta\beta_z,
    \qquad
    \nabla_{Y_z}\log q
    =-\beta q^{-2}\nabla_{Y_z}\beta,
\]
the longitudinal quadratic term
$qq_z\beta_z$ cancels the contribution
$\beta_z^2\beta$ from the potential.
The transverse gradient terms combine to give
$3\beta q^{-2}|\nabla_{Y_z}\beta|^2$.

Dividing the resulting equation by $q^2$ yields
the exact identity
\begin{align}
    0={}&
    \beta_{zz}
    +(u+\omega_z+2\beta k)\beta_z
    +q^{-2}\Delta_{Y_z}\beta
    \notag\\
    &+2q^{-1}K(\xi,\nabla_{Y_z}\beta)
    \notag\\
    &+
    \bigl(
        |II_{Y_z}|^2+\Ric_h(\xi,\xi)
        +\tau+q^{-1}\sigma-q\ell
    \bigr)\beta
    \notag\\
    &+3\beta q^{-4}|\nabla_{Y_z}\beta|^2.
    \label{eq:exact-separated}
\end{align}

By the relative angle estimates \eqref{eq:relative}
and the uniform transverse geometry of
Proposition~\ref{prop:regular-channels},
\[
    |\beta_z|
    +|\nabla_{Y_z}\beta|
    +|\Delta_{Y_z}\beta|
    \leq CB(z).
\]
For the last term, one may use the restriction
formula for the graph Hessian. The second fundamental
form of $Y_z$ as a hypersurface of $\Gamma$ is
uniformly bounded, since
$|\nabla_\Gamma G|\geq q_0$ and the graph derivatives
of the height function are uniformly bounded.

Moreover,
\[
\begin{gathered}
    q\geq q_0,\qquad
    |q-1|+|q^{-1}-1|+|q^{-2}-1|
    \leq C\beta^2,\\
    |\omega_z|\leq C\beta,
\end{gathered}
\]
where the last estimate follows from
\eqref{eq:variation} and the uniform fiber
curvature bound.

The difference between
\eqref{eq:exact-separated} and the left-hand
side of \eqref{eq:sepangle} is therefore given by
\begin{align*}
    -F_0={}&
    (\omega_z+2\beta k)\beta_z\\
    &+(q^{-2}-1)\Delta_{Y_z}\beta\\
    &+2(q^{-1}-1)K(\xi,\nabla_{Y_z}\beta)\\
    &+\bigl((q^{-1}-1)\sigma-(q-1)\ell\bigr)\beta\\
    &+3\beta q^{-4}|\nabla_{Y_z}\beta|^2.
\end{align*}
The first term is $O(B(z)^2)$, while all the
remaining terms are $O(B(z)^3)$. Since
$B(z)\leq\delta$, we conclude that
\[
    |F_0(z,y)|\leq CB(z)^2.
\]
All divisions in this argument are by powers of
$q$, which is uniformly bounded away from zero.
\end{proof}

The quadratic smallness in \eqref{eq:sepangle}
is essential for the subsequent analysis.
By Lemma~\ref{lem:channel-package}, the angle is
comparable to its transverse amplitude $B(z)$.
Consequently,
\[
    \left|\frac{F_0}{\beta}\right|
    \leq CB(z),
\]
and hence
\[
    \int_a^b
        \sup_{Y_z}\left|\frac{F_0}{\beta}\right|
        \,\dd z
    \leq C\int_a^b B(z)\,\dd z.
\]
The right-hand side is uniformly bounded by
\eqref{eq:budget-sum}. An error of order $B(z)$
in the separated equation would not give this
conclusion after normalization by the angle.

\subsubsection{Compatible height-flow charts}

We next turn to the variation of the family $A_z$.
The normal speed identity \eqref{eq:fiber-speed}
shows that the transverse hypersurfaces move
slowly when the angle is small. To transfer this
observation to the coefficients of $A_z$, however,
we must control derivatives of the moving geometry
in coordinate systems that are compatible with
height differentiation.

There are two distinct requirements. First, the
coordinate charts must have uniformly controlled
derivatives and inverse differentials on fixed-size
height windows. Second, the changes of transverse
coordinates between overlapping windows must be
independent of height. The latter condition ensures
that differentiating a pulled-back operator is
consistent on overlapping windows.

The global product identification of
Lemma~\ref{lem:height-flow} supplies the underlying
flow, but does not by itself give these uniform
coordinate estimates.

\begin{lemma}[Compatible height-flow charts]
\label{lem:height-flow-charts}
Assume the uniform smooth graphical estimates of
Proposition~\ref{lem:geom} and the transverse geometry of
Proposition~\ref{prop:regular-channels}.

There exists a uniform height radius $d_*>0$
such that, about every height $z_*$ in a closed
channel, the fibers on
\[
    |z-z_*|\leq d_*
\]
admit a uniformly finite cover by buffered
height-flow charts, with uniform bounds on
their derivatives of each fixed order and on
their inverse differentials.

On overlapping height windows, the changes of
transverse coordinates are independent of height.
The same conclusions hold at channel endpoints,
using their regular height collars.

Moreover, for every fixed integer $k\geq0$ and
$0<\eta<1$, the relative angle estimates take
the form
\begin{equation}\label{eq:relative-heightflow}
    \|\beta\|_{C^{k,\eta}(Y_z)}
    +
    \|\partial_z\beta\|_{C^{k,\eta}(Y_z)}+
    \|\partial_{zz}\beta\|_{C^{k,\eta}(Y_z)}
    \leq C_{k,\eta}B(z),
\end{equation}
where the norms are computed in the compatible
fiber charts.
All constants are independent of the channel
length and the center height $z_*$.
\end{lemma}

\begin{proof}
We first construct a uniform local chart about
a marked point of the fiber $Y_{z_*}$.
In a buffered graphical neighbourhood supplied
by Proposition~\ref{lem:geom}, write
\[
    H=G-z_*.
\]
Since
\[
    |\nabla_\Gamma H|_{\bar h}\geq q_0,
\]
and the chart metric is uniformly comparable
to the Euclidean metric, one coordinate
derivative of $H$ is bounded away from zero.
After permuting and orienting the coordinates,
we may assume at the marked point that
\[
    \partial_{x_n}H\geq c_0>0.
\]
The uniform second derivative bound allows
us to shrink the chart by a fixed amount so
that
   $ \partial_{x_n}H\geq c_0/2$
throughout the smaller neighbourhood.
The quantitative implicit function theorem
then parametrizes the level $H=0$ by
\[
    \iota(y)=(y,\chi(y)),
\]
with uniformly controlled derivatives and a
uniformly nondegenerate transverse differential.

Let $\Phi_\ell$ denote the local flow of
\[
    \mathcal Z=q^{-2}\nabla_\Gamma G.
\]
Since $q\geq q_0$, the uniform graph estimates
control $\mathcal Z$ and its derivatives of
each fixed order. Define
\[
    \Theta(\ell,y)
    =
    \Phi_\ell(\iota(y)),
    \qquad
    \ell=z-z_*.
\]
The identity $\mathcal Z(G)=1$ gives
\[
    H(\Theta(\ell,y))=\ell.
\]
By choosing a uniform $d_*>0$ sufficiently
small, the entire image of the chart for
$|\ell|\leq d_*$ remains in the original
buffered graph neighbourhood.

The differential of the flow satisfies
\[
    \partial_\ell D\Phi_\ell
    =
    D\mathcal Z(\Phi_\ell)D\Phi_\ell.
\]
The uniform coefficient bounds and the
corresponding equation for the inverse
differential give uniform bounds for
$D\Phi_\ell$ and $(D\Phi_\ell)^{-1}$.
Repeated differentiation of the flow equation
gives the required higher-order bounds.

At $\ell=0$, the differential of $\Theta$
is uniformly nondegenerate, since
$\mathcal Z$ is orthogonal to the transverse
directions and $|\mathcal Z|_{\bar h}=q^{-1}$.
This nondegeneracy persists on the window,
as
\[
    D\Theta(\ell,y)(s,\nu)
    =
    D\Phi_\ell
    \bigl(s\mathcal Z+D\iota(y)\nu\bigr).
\]
Injectivity follows from the height identity
and uniqueness of the flow: points with the
same image have the same height and therefore
the same initial point after reversing the
flow.

The uniform area and local noncollapse estimates
of Proposition~\ref{prop:regular-channels}
allow each connected fiber to be covered by a
uniformly bounded number of these charts.
At the channel endpoints, Lemma~\ref{lem:core-decomposition}
ensures that the height function remains regular on
neighbourhoods of uniform width. The same chart
construction therefore applies across the endpoints.

We next verify compatibility between windows.
Suppose two charts are based at heights
$z_1$ and $z_2$, with initial transverse
parametrizations $\iota_1$ and $\iota_2$.
Their transition map on an overlap is
determined by
\[
    \Phi_{z_2-z_1}(\iota_1(y))
    =
    \iota_2(\widetilde y).
\]
By the flow property, this identity implies
\[
    \Phi_{z-z_1}(\iota_1(y))
    =
    \Phi_{z-z_2}(\iota_2(\widetilde y))
\]
at every common height in the overlap.
Thus the change of transverse labels
$y\mapsto\widetilde y$ is independent of $z$.
In particular, height differentiation is
consistent between overlapping windows.

Finally, the coordinate derivatives of $\beta$
are combinations of its intrinsic graph
derivatives, with coefficients controlled by
the chart estimates just established.
The relative estimates \eqref{eq:relative}
therefore imply bounds of the form
\[
    |\partial_z^j\partial_y^\alpha\beta|
    \leq C_{j,\alpha}\beta
\]
for each fixed pair $(j,\alpha)$.

On a fixed-size height window,
the logarithmic comparison of $B$ in
\eqref{eq:B} gives
\[
    B(t)\leq C B(z).
\]
The same relative bound extends into the
endpoint collars by integrating
$\mathcal Z(\log\beta)$ along the height flow.
One further derivative controls the transverse
H\"older seminorm on the smaller buffered
charts. This proves
\eqref{eq:relative-heightflow}.
\end{proof}

Lemma~\ref{lem:height-flow-charts} allows us to
differentiate the actual transverse operators
without introducing uncontrolled derivatives
of a global long-channel parametrization.
In particular, the height derivatives below
are derivatives in the canonical height-flow
identification, rather than derivatives in
coordinate systems independently recentered
at every height.

\subsubsection{Integrable variation of the transverse operators}

We now quantify the variation of the operator
\eqref{eq:transverse-operator} and of the
fiber volume measure. To this end, write
$    v=\frac{\beta}{q}$
for the physical normal speed, and let
$F(z,y)$ denote the physical embedding of
a fiber in one of the compatible charts of
Lemma~\ref{lem:height-flow-charts}.
Thus, by \eqref{eq:fiber-speed},
\[
    \partial_zF=v\xi.
\]
The physical metric $h$ and the background
tensors are fixed during this variation:
$z$ is the auxiliary height, not the physical
time parameter.

We denote the coordinate tangent vectors
and the covariant shape tensor by
\[
    E_a=\partial_aF,
    \qquad
    S_{ab}=h(D_{E_a}\xi,E_b).
\]
All fiber tensors and operators are pulled
back by the height flow on the local window.

For operator derivatives, we use the
H\"older operator norms associated with
the compatible charts of
Lemma~\ref{lem:height-flow-charts}.
These norms are uniformly equivalent to
the corresponding intrinsic fiber norms.

\begin{lemma}[Integrable variation of transverse operators]
\label{lem:transverse-motion}
Assume the uniform smooth graphical estimates of
Proposition~\ref{lem:geom}, the transverse geometry of
Proposition~\ref{prop:regular-channels}, and the
compatible charts of Lemma~\ref{lem:height-flow-charts}.
Then for every fixed integer $k\geq0$ and $0<\eta<1$,
the transverse operators in
\eqref{eq:transverse-operator} satisfy
\begin{equation}\label{eq:operator-motion}
    \|A'_z\|_{C^{k+2,\eta}\to C^{k,\eta}}
    +
    \|A''_z\|_{C^{k+2,\eta}\to C^{k,\eta}}
    \leq C_{k,\eta}B(z).
\end{equation}
Moreover, the logarithmic variation of the
fiber volume measure satisfies
\begin{equation}\label{eq:volume-motion}
    \|\omega_z\|_{C^{k,\eta}}
    +
    \|\partial_z\omega_z\|_{C^{k,\eta}}
    \leq C_{k,\eta}B(z).
\end{equation}
These estimates hold with uniform buffers,
including at the channel endpoints, and their
constants are independent of the channel length.
\end{lemma}

\begin{proof}
We first estimate the normal speed, then the
variation of the transverse geometry, and
finally the coefficients of $A_z$.

\medskip
\noindent
\emph{Normal speed estimates.}
Since
    $v=\frac{\beta}{\sqrt{1-\beta^2}},$
we have
\[
    v_z=\frac{\beta_z}{q^3},
    \qquad
    v_{zz}
    =
    q^{-3}\beta_{zz}
    +3\beta q^{-5}\beta_z^2.
\]
The relative derivative bounds
\eqref{eq:relative-heightflow}, together with
$q\geq q_0$, therefore give
\[
    \|v\|_{C^{k,\eta}}
    +\|v_z\|_{C^{k,\eta}}
    +\|v_{zz}\|_{C^{k,\eta}}
    \leq C_{k,\eta}B(z)
\]
for each fixed $k$ and $\eta$.

The normal $\xi$ is uniformly controlled in
the compatible charts, since $q\xi$ is the
horizontal component of the graph normal.
In particular, no derivative estimate for
$\xi$ requires differentiation of
$DG/|DG|_h$ in degenerating physical
coordinates.

\medskip
\noindent
\emph{Variation of the metric and shape tensor.}
The normal variation identities
\eqref{eq:variation} and the variation of the covariant second fundamental form give
\begin{align}
    \gamma'_{ab}
    &=2vS_{ab},
    \label{eq:fiber-metric-prime}\\
    D_z\xi
    &=-\nabla_{Y_z}v,
    \label{eq:fiber-normal-prime}\\
    S'_{ab}
    &=
    -\nabla^2_{ab}v
    +v\bigl(
        S_a{}^cS_{cb}
        -R_h(E_a,\xi,\xi,E_b)
    \bigr).
    \label{eq:fiber-shape-prime}
\end{align}
For completeness, commuting the ambient covariant derivatives in the derivative of $S_{ab}=h(D_{E_a}\xi,E_b)$ gives
\begin{align*}
 S'_{ab}
 &=h(D_aD_z\xi,E_b)+v h(R_h(\xi,E_a)\xi,E_b)
       +v h(D_a\xi,D_b\xi)\\
 &=-\nabla^2_{ab}v+v\bigl(S_a{}^cS_{cb}-R_h(E_a,\xi,\xi,E_b)\bigr).
\end{align*}
Here $R_h(X,Y,Z,W)=h(R_h(X,Y)Z,W)$ and $R_h(X,Y)=[D_X,D_Y]-D_{[X,Y]}$. Tracing the mixed shape variation requires also differentiating the inverse metric.
Our curvature convention is the one for which
normal variation of the mean curvature satisfies
\[
    H'_{Y_z}
    =
    -\Delta_{Y_z}v
    -\bigl(
        |II_{Y_z}|^2+\Ric_h(\xi,\xi)
    \bigr)v.
\]

In the estimates that follow, $O(B)$ denotes
a bound of order $B(z)$ in any fixed
transverse $C^{k,\eta}$ norm, using sufficiently
many of the uniform higher-order graph estimates.

By \eqref{eq:fiber-metric-prime} and
\eqref{eq:fiber-shape-prime},
\[
    \gamma'_z=O(B),
    \qquad
    S'_z=O(B).
\]
Differentiating the metric variation gives
\[
    \gamma''_z
    =
    2v_zS+2vS'
    =
    O(B).
\]
The corresponding inverse metric variation is
\[
    (\gamma^{-1})'
    =
    -\gamma^{-1}\gamma'\gamma^{-1}.
\]
Since $\gamma^{-1}$ is uniformly controlled,
both its first and second height derivatives
are $O(B)$.

The connection variation is
\begin{equation}\label{eq:christoffel-variation}
    (\Gamma^c_{ab})'
    =
    \frac12\gamma^{cd}
    \bigl(
        \nabla_a\gamma'_{bd}
        +\nabla_b\gamma'_{ad}
        -\nabla_d\gamma'_{ab}
    \bigr).
\end{equation}
Thus the first height derivative of the
connection is $O(B)$. Differentiating
\eqref{eq:christoffel-variation} once more
and using $\gamma''=O(B)$ gives the same
bound for the second derivative.

For the second variation of the shape tensor,
put
\[
    Q_{ab}
    =
    S_a{}^cS_{cb}
    -R_h(E_a,\xi,\xi,E_b).
\]
Differentiating \eqref{eq:fiber-shape-prime}
yields
\[
\begin{aligned}
    S''_{ab}
    ={}&
    -\nabla^2_{ab}v_z
    +(\Gamma^c_{ab})'\partial_cv\\
    &+v_zQ_{ab}
    +v\,\partial_zQ_{ab}.
\end{aligned}
\]
The first three terms are $O(B)$. For the
last term, observe that
\[
    D_zE_a
    =
    D_{E_a}(v\xi)
    =
    (\partial_av)\xi+vD_{E_a}\xi,
\]
and, by \eqref{eq:fiber-normal-prime},
\[
    D_z\xi=-\nabla_{Y_z}v.
\]
Both expressions are $O(B)$. The height
derivative of the ambient curvature tensor
is taken along $v\xi$, and hence
\[
    D_zR_h=D_{v\xi}R_h=O(B).
\]
Together with the bounds for $S'$ and
$(\gamma^{-1})'$, these identities give
\[
    \partial_zQ=O(B).
\]
Consequently,
\[
    S''=O(B).
\]
Differentiating the normal and tangent vector
variation formulas similarly gives
\[
    D_zD_z\xi=O(B),
    \qquad
    D_zD_zE_a=O(B).
\]
In summary, the quantities
\[
\begin{gathered}
    \gamma',\gamma'',\quad
    (\gamma^{-1})',(\gamma^{-1})'',\quad
    \Gamma',\Gamma'',\quad
    S',S'',\\
    D_z\xi,D_z^2\xi,\quad
    D_zE_a,D_z^2E_a
\end{gathered}
\]
are all $O(B(z))$. That is, the first and second height
derivatives of the fiber metric, its inverse, the connection
coefficients, the shape tensor, the unit normal and the
coordinate tangent vectors are controlled by $C_{k,\eta}B(z)$
in every fixed transverse $C^{k,\eta}$ norm.
The constants depend only on the corresponding finite-order
geometric and height-flow chart bounds.

\medskip
\noindent
\emph{Variation of the fiber volume measure.}
By \eqref{eq:variation},
\[
    \omega_z
    =
    \frac12\tr_{\gamma_z}\gamma'_z
    =
    vH_{Y_z}.
\]
The preceding estimates give
\[
    H_{Y_z}=O(1),
    \qquad
    H'_{Y_z}=O(B).
\]
Hence
\[
    \omega_z=O(B),
    \qquad
    \partial_z\omega_z
    =
    v_zH_{Y_z}+vH'_{Y_z}
    =
    O(B).
\]
This proves \eqref{eq:volume-motion}.

\medskip
\noindent
\emph{Variation of the operator coefficients.}
In a compatible transverse chart, write
\[
    A_z
    =
    a_z^{ab}\partial_{ab}
    +d_z^c\partial_c
    +V_z.
\]
By \eqref{eq:transverse-operator}, its
coefficients are
\[
\begin{aligned}
    a_z^{ab}
    &=
    \gamma_z^{ab},\\
    d_z^c
    &=
    -\gamma_z^{ab}\Gamma^c_{ab}
    +2\gamma_z^{cb}K(\xi,E_b),\\
    V_z
    &=
    |S|_{\gamma_z}^2+\Ric_h(\xi,\xi)
    +\xi\vartheta
    -(D_\xi K)(\xi,\xi)
    +\tau.
\end{aligned}
\]
All of these are smooth expressions in the
fiber metric, its connection, the shape
tensor, the physical normal and the fixed
background tensors.

When differentiating a background tensor,
both its physical evaluation point and its
tensor arguments vary. For example,
\[
    \partial_z K(\xi,E_b)
    ={}
    (D_{v\xi}K)(\xi,E_b)
    +K(D_z\xi,E_b)
    +K(\xi,D_zE_b).
\]
Each term is $O(B)$. A second differentiation
uses the corresponding second variation
estimates and produces terms of order
$B$ or $B^2$.

The same argument applies to
$\Ric_h(\xi,\xi)$, $\xi\vartheta$ and
$(D_\xi K)(\xi,\xi)$.
The term $|S|_{\gamma_z}^2$ is controlled
by the variation estimates for $S$ and
$\gamma_z^{-1}$.
The parameter $\tau$ is constant under
height differentiation.

It follows that, for $j=1,2$,
\[
\begin{aligned}
    \|\partial_z^j a_z\|_{C^{k,\eta}}
    &+
    \|\partial_z^j d_z\|_{C^{k,\eta}}\\
    &+
    \|\partial_z^j V_z\|_{C^{k,\eta}}
    \leq C_{k,\eta}B(z).
\end{aligned}
\]
The standard product estimates in
$C^{k,\eta}$ therefore give
\[
    \|\partial_z^j A_z f\|_{C^{k,\eta}}
    \leq
    C_{k,\eta}B(z)
    \|f\|_{C^{k+2,\eta}},
    \qquad j=1,2,
\]
where $f$ is held fixed in the transverse
labels under height differentiation.
This proves \eqref{eq:operator-motion}.
\end{proof}

\subsubsection{Consequences for longitudinal variation}

The estimates of Lemma~\ref{lem:transverse-motion}
are stronger than uniform boundedness of the
transverse coefficients. In particular, they  control the rate
at which the coefficients and the fiber measure
vary with height.

Combining \eqref{eq:operator-motion} and
\eqref{eq:volume-motion} with the geometric
angle bound \eqref{eq:budget-sum}, we obtain
\[
    \sum_{e\in\mathscr E}
    \int_{a_e}^{b_e}
    \Big(
        \|A'_z\|_{C^{k+2,\eta}\to C^{k,\eta}}
        +
        \|A''_z\|_{C^{k+2,\eta}\to C^{k,\eta}}
        +
        \|\omega_z\|_{C^{k,\eta}}
        +
      \|\partial_z\omega_z\|_{C^{k,\eta}}
    \Big)\,\dd z
    \leq C_{k,\eta}\mathfrak B
    \leq C.
\]
Here the norms on each edge are understood on
its connected fibers, as above. The accumulated
variation of the transverse operators is
therefore uniformly bounded, even if the total
height length of the channels diverges.

We emphasize that these conclusions use the
full uniform smooth graph and compatible chart
estimates, rather than merely uniform bounds
for the operator coefficients. In the subsequent
analysis, \eqref{eq:operator-motion} and
\eqref{eq:volume-motion} will serve as the
explicit geometric variation hypotheses.

We have thus reduced the optical Jacobi equation
to a longitudinal equation coupled to a family
of uniformly elliptic transverse operators,
with a quadratically small separation error
and integrable variation of both the operators
and their underlying volume measures.

In the next subsection, we shall study the
positive principal eigenfunctions of $A_z$
and its adjoint. The objective is to transfer
the integrable variation estimates established
above to these eigenfunctions and to the
corresponding reduced inverses. This will
allow us to separate the principal transverse
mode of the angle function from its remaining
transverse variation, with estimates independent
of the channel length.

\subsection{Principal eigenfunctions and transverse elliptic estimates}
\label{sec:eigenpairs}
\label{sec:moving}

The separated Jacobi equation \eqref{eq:sepangle}
suggests decomposing the angle function into a scalar
longitudinal amplitude and a normalized transverse
profile. The natural reference for this decomposition
is the positive principal eigenfunction of the
transverse operator $A_z$.

There are two difficulties in carrying out this
decomposition. First, the principal eigenvalue of
$A_z$ need not remain separated from zero. We shall
therefore seek a coercivity estimate not for $A_z$
itself, but for the restriction of $A_z-\lambda_z$
to the complement of its principal eigenfunction.
Second, since the transverse hypersurfaces vary
with height, we must control the variation of both
the principal eigenfunctions and their normalization
with respect to the moving area measure.

The uniform transverse geometry established in
Proposition~\ref{prop:regular-channels} provides
the first of these estimates, while the operator
and volume variation estimates of
Lemma~\ref{lem:transverse-motion} will allow us
to obtain the second.

\subsubsection{Uniform transverse Poincar\'e inequality}

The connected fibers have uniformly bounded
intrinsic diameters, uniformly controlled local
geometry and upper and lower area bounds.
These properties allow us to pass from local
Poincar\'e inequalities to a global inequality
on each connected fiber, with a constant
independent of the channel length.

We formulate the estimate for weighted probability
measures, since the natural measure associated
with the transverse principal eigenfunctions
will not in general coincide with the normalized
Riemannian area measure.

\begin{lemma}[Uniform connected-fiber Poincar\'e inequality]
\label{lem:fiber-poincare}
Let $Y$ be a connected closed fiber of
Proposition~\ref{prop:regular-channels}, and let
\[
    \dd\nu=w\,\dd A_Y,
    \qquad
    \int_Y\dd\nu=1,
\]
where $w$ is a smooth positive density satisfying
\[
    C^{-1}\leq w\leq C.
\]
There exists a constant $c_P>0$, independent of
the fiber and the channel length, such that
\[
    \int_Y
    \left|f-\int_Yf\,\dd\nu\right|^2\dd\nu
    \leq
    c_P^{-1}\int_Y|\nabla_Y f|^2\,\dd\nu.
\]
The constant depends only on the uniform
transverse geometry and the bounds for $w$.
\end{lemma}

\begin{proof}
By Proposition~\ref{prop:regular-channels},
the fibers admit uniformly controlled local
coordinate neighbourhoods. In particular,
there exists a uniform radius $r_*>0$ such that
the local volume comparison and Poincar\'e
inequalities hold on intrinsic balls of radius
at most $6r_*$.

Indeed, the uniform metric and connection bounds
in these neighbourhoods give, through the geodesic
equation and its differentiated equation, uniform
normal coordinates at sufficiently small scales.
The corresponding metric comparison transfers
the Euclidean volume and Poincar\'e inequalities
to these intrinsic balls.

Choose a maximal $r_*$-separated collection
$\{y_1,\dots,y_{N_f}\}\subset Y$.
The balls $B_Y(y_i,r_*/2)$ are disjoint and have
uniformly positive area. Consequently, the
uniform area upper bound gives
\[
    N_f\leq C.
\]
The balls $B_Y(y_i,2r_*)$ cover $Y$, and their
intersection graph is connected because $Y$
is connected.

Writing
\[
    U_i=B_Y(y_i,5r_*),
    \qquad
    m_i=\frac{1}{\nu(U_i)}
         \int_{U_i}f\,\dd\nu,
\]
we see that the local Poincar\'e inequality and the bounds
for $w$ give
\[
    \int_{U_i}|f-m_i|^2\,\dd\nu
    \leq
    C\int_{U_i}|\nabla_Y f|^2\,\dd\nu.
\]
If $B_Y(y_i,2r_*)$ and $B_Y(y_j,2r_*)$
intersect, then $d_Y(y_i,y_j)\leq4r_*$.
A midpoint of a minimizing geodesic between
their centers therefore determines an intrinsic
ball of radius $r_*/2$ contained in
$U_i\cap U_j$.

The overlap has uniformly positive $\nu$-measure.
Integrating
\[
    |m_i-m_j|^2
    \leq
    2|f-m_i|^2+2|f-m_j|^2
\]
over this overlap gives
\[
    |m_i-m_j|^2
    \leq
    C\int_{U_i\cup U_j}
        |\nabla_Y f|^2\,\dd\nu.
\]

Since the intersection graph is connected,
each center can be joined to a reference center
$y_1$ by a simple chain of at most $N_f-1$
adjacent centers. The Cauchy--Schwarz inequality
applied to the telescoping sum along this chain
gives
\[
    |m_i-m_1|^2
    \leq
    CN_f\int_Y|\nabla_Y f|^2\,\dd\nu.
\]
Here we used the uniform overlap multiplicity
of the enlarged balls $U_i$, which follows
from the local volume comparison and the
separation of the centers.

Summing the local Poincar\'e inequalities and
the estimates for the differences of averages
over the covering yields
\[
    \int_Y|f-m_1|^2\,\dd\nu
    \leq
    C(1+N_f)^2
    \int_Y|\nabla_Y f|^2\,\dd\nu.
\]
Finally, the global mean $\int_Yf\,\dd\nu$
minimizes the squared distance from $f$
among all constants. This proves the desired
inequality.
\end{proof}

The connectedness of each transverse fiber is
essential here. A Poincar\'e inequality with a
single global mean would not hold uniformly
on a disconnected level hypersurface.

We next identify the particular probability
measure for which Lemma~\ref{lem:fiber-poincare}
provides the coercivity estimate associated
with the transverse operator.

\subsubsection{Principal eigenfunctions and their normalization}

Recall that the transverse operator
\eqref{eq:transverse-operator} is uniformly elliptic
but is not necessarily selfadjoint. We must
therefore distinguish its principal eigenfunction
from that of its formal adjoint.

For each height $z$, denote by $\lambda_z$ the
principal eigenvalue of $A_z$, and by $\phi_z$
and $\psi_z$ its positive principal eigenfunction
and positive adjoint principal eigenfunction,
respectively. We use the normalization
\begin{equation}\label{eq:principal-pair}
\begin{gathered}
    A_z\phi_z=\lambda_z\phi_z,
    \qquad
    A_z^*\psi_z=\lambda_z\psi_z,\\
    \int_{Y_z}\phi_z\,\dd A_z=1,
    \qquad
    \int_{Y_z}\phi_z\psi_z\,\dd A_z=1,
\end{gathered}
\end{equation}
where $A_z^*$ is the formal adjoint with respect
to the actual fiber area measure $\dd A_z$.

The second normalization will allow us to
associate an invariant probability measure
with the principal eigenfunctions. Before
doing so, we establish their uniform positive
bounds.

\begin{lemma}[Uniform principal eigenpair estimates]
\label{lem:principal-pair}
Under the uniform transverse geometry of
Proposition~\ref{prop:regular-channels} and
the coefficient bounds established in
Section~\ref{sec:channelangle}, the normalized
principal pair \eqref{eq:principal-pair} exists
and is unique.

The principal eigenvalue is real and simple,
and the principal eigenfunctions satisfy
\begin{equation}\label{eq:principal-bounds}
\begin{gathered}
    |\lambda_z|\leq C,
    \qquad
    C^{-1}\leq\phi_z,\psi_z\leq C,\\
    \|\phi_z\|_{C^k(Y_z)}
    +\|\psi_z\|_{C^k(Y_z)}
    \leq C_k
\end{gathered}
\end{equation}
for every fixed integer $k\geq0$.
The constants are independent of height
and channel length.
\end{lemma}

\begin{proof}
Existence of the positive principal eigenfunction
is a classical consequence of the positive
compact-resolvent theorem. Indeed, for a
sufficiently large positive constant $\mu$,
the resolvent
\[
    (\mu-A_z)^{-1}
\]
is compact and strongly positive by elliptic
regularity and the maximum principle.
The principal eigenvalue is consequently
real and simple. The corresponding adjoint
eigenfunction is also positive, with the
same principal eigenvalue.

To establish the uniform estimates, write
\[
    A_z=\Delta_{Y_z}+d_z\cdot\nabla_{Y_z}+c_z.
\]
At a maximum and a minimum of the positive
eigenfunction $\phi_z$, the eigenfunction
equation gives, respectively,
\[
    \lambda_z\leq\sup_{Y_z}c_z,
    \qquad
    \lambda_z\geq\inf_{Y_z}c_z.
\]
Thus
\[
    \inf_{Y_z}c_z
    \leq\lambda_z
    \leq\sup_{Y_z}c_z,
\]
and the uniform potential bound implies
$|\lambda_z|\leq C$. The Harnack inequality applied to
\[
    (A_z-\lambda_z)\phi_z=0
\]
gives uniform relative estimates on the
local fiber neighbourhoods. Since the
intrinsic fiber diameters are uniformly
bounded, a uniformly bounded number of
Harnack steps suffices to compare any
two points of $Y_z$. Hence
\[
    \sup_{Y_z}\phi_z
    \leq C\inf_{Y_z}\phi_z.
\]
Together with the normalization
$\int_{Y_z}\phi_z\,\dd A_z=1$
and the uniform upper and lower area bounds,
this yields
\[
    C^{-1}\leq\phi_z\leq C.
\]
The higher derivative estimates follow
from the uniform local Schauder estimates.

For the adjoint eigenfunction, observe that
\[
    A_z^*
    =
    \Delta_{Y_z}
    -d_z\cdot\nabla_{Y_z}
    +c_z-\diver_{Y_z}d_z.
\]
The coefficient estimates of
Section~\ref{sec:channelangle} control
this operator as well, including the
additional derivative of $d_z$.

Applying the same Harnack argument to
\[
    (A_z^*-\lambda_z)\psi_z=0
\]
gives
\[
    \sup_{Y_z}\psi_z
    \leq C\inf_{Y_z}\psi_z.
\]
Since $\phi_z$ is uniformly bounded above
and below, the normalization
$\int_{Y_z}\phi_z\psi_z\,\dd A_z=1$
then gives uniform positive bounds for
$\psi_z$. The derivative estimates again
follow from the local Schauder estimates.
\end{proof}

Note that \eqref{eq:principal-bounds}
does not assert a positive lower bound
for $|\lambda_z|$. Such a bound is neither
available from the transverse geometry
alone nor required for the analysis below.

\subsubsection{Transverse coercivity and reduced inverses}

We now remove the zeroth-order term from
$A_z-\lambda_z$ by conjugating with its
positive principal eigenfunction.
Define the transverse diffusion $T_z$ and
the probability measure $\nu_z$ by
\begin{equation}\label{eq:Tz}
    T_z f
    =
    \phi_z^{-1}(A_z-\lambda_z)(\phi_z f),
    \qquad
    \dd\nu_z=\phi_z\psi_z\,\dd A_z.
\end{equation}
By \eqref{eq:principal-pair}, the operator
$T_z$ has no zeroth-order term. In particular,
\[
    T_z1=0.
\]
More explicitly, if
$A_z=\Delta_{Y_z}+d_z\cdot\nabla_{Y_z}+c_z$,
then
\[
    T_zf
    =
    \Delta_{Y_z}f
    +
    \bigl(d_z+2\nabla_{Y_z}\log\phi_z\bigr)
        \cdot\nabla_{Y_z}f.
\]

The measure $\nu_z$ is invariant under $T_z$,
since
\[
\begin{aligned}
    \int_{Y_z}T_zf\,\dd\nu_z
    &=
    \int_{Y_z}
        \psi_z(A_z-\lambda_z)(\phi_z f)
        \,\dd A_z\\
    &=
    \int_{Y_z}
        \phi_z f(A_z^*-\lambda_z)\psi_z
        \,\dd A_z
    =0.
\end{aligned}
\]
The positive bounds \eqref{eq:principal-bounds}
also imply that $\nu_z$ is uniformly comparable
to the fiber area measure.

Thus the weighted Poincar\'e inequality of
Lemma~\ref{lem:fiber-poincare} applies to the
natural invariant measure of the transformed
operator.

The complement of the principal eigenfunction
of $A_z$ is defined by the orthogonality condition
\[
    \int_{Y_z}\psi_zv\,\dd A_z=0.
\]
Under the substitution $v=\phi_z f$, this is
equivalent to the mean-zero condition
\[
    \int_{Y_z}f\,\dd\nu_z=0.
\]
We can therefore use the Poincar\'e inequality
to control the restriction of $A_z-\lambda_z$
to this complement.

\begin{lemma}[Transverse coercivity and uniform reduced inverse]
\label{lem:reduced-inverse}
For every smooth real-valued function $f$
satisfying $\int_{Y_z}f\,\dd\nu_z=0$, we have
\begin{equation}\label{eq:gap}
    -\int_{Y_z}fT_zf\,\dd\nu_z
    =
    \int_{Y_z}|\nabla_{Y_z}f|^2\,\dd\nu_z
    \geq
    c_P\int_{Y_z}|f|^2\,\dd\nu_z.
\end{equation}

Moreover, for every $g\in C^{k,\eta}(Y_z)$
satisfying

$    \int_{Y_z}\psi_zg\,\dd A_z=0,$
there exists a unique solution of
\[
    (A_z-\lambda_z)v=g,
    \qquad
    \int_{Y_z}\psi_zv\,\dd A_z=0.
\]
This solution satisfies
\[
    \|v\|_{C^{k+2,\eta}(Y_z)}
    \leq
    C_{k,\eta}\|g\|_{C^{k,\eta}(Y_z)}.
\]
The analogous estimate holds for $A_z^*-\lambda_z$
on the complement defined by orthogonality
to $\phi_z$. All constants are independent of the principal
eigenvalue, in the sense that no positive lower
bound for $|\lambda_z|$ is required.
\end{lemma}

\begin{proof}
Since $T_z$ is a diffusion with principal part
$\Delta_{Y_z}$, its product rule gives
\[
    T_z(f^2)
    =
    2fT_zf+2|\nabla_{Y_z}f|^2.
\]
Integrating with respect to the invariant
measure $\nu_z$ yields
\[
    -\int_{Y_z}fT_zf\,\dd\nu_z
    =
    \int_{Y_z}|\nabla_{Y_z}f|^2\,\dd\nu_z.
\]
The inequality in \eqref{eq:gap} then follows
from Lemma~\ref{lem:fiber-poincare}.
Note that the identity uses the
invariance of $\nu_z$, rather than
selfadjointness of $T_z$.

Consider now the equation
\[
    (A_z-\lambda_z)v=g,
    \qquad
    \int_{Y_z}\psi_zv\,\dd A_z=0.
\]
By the simplicity of the principal eigenvalue
and the Fredholm alternative, the orthogonality
condition on $g$ gives existence, while the
condition on $v$ gives uniqueness.

Set $f=v/\phi_z$. By \eqref{eq:Tz},
the equation becomes
\[
    T_zf=\frac{g}{\phi_z},
    \qquad
    \int_{Y_z}f\,\dd\nu_z=0.
\]
Applying \eqref{eq:gap} and the
Cauchy--Schwarz inequality gives
\[
    c_P\|f\|_{L^2(\nu_z)}^2
    \leq
    -\int_{Y_z}fT_zf\,\dd\nu_z
    \leq
    \|f\|_{L^2(\nu_z)}
    \left\|\frac{g}{\phi_z}\right\|_{L^2(\nu_z)}.
\]
Consequently,
\[
    \|f\|_{L^2(\nu_z)}
    \leq
    c_P^{-1}
    \left\|\frac{g}{\phi_z}\right\|_{L^2(\nu_z)}.
\]
Using \eqref{eq:principal-bounds}, we obtain
\[
    \|v\|_{L^2(\dd A_z)}
    \leq
    C\|g\|_{L^2(\dd A_z)}.
\]

The uniform local elliptic estimates now yield
\[
    \|v\|_{C^{k+2,\eta}(Y_z)}
    \leq
    C_{k,\eta}
    \left(
        \|g\|_{C^{k,\eta}(Y_z)}
        +\|v\|_{L^2(\dd A_z)}
    \right).
\]
Indeed, on the uniform fiber charts one first
applies the local inhomogeneous $L^2$-to-$L^\infty$
estimate, followed by the Schauder estimate
on a smaller neighbourhood.
The chart bounds and the covering cardinality
are uniform by
Proposition~\ref{prop:regular-channels}.
The preceding $L^2$ estimate and the area upper
bound thus give the claimed reduced-inverse
estimate.

For the adjoint, consider the dual diffusion
\[
    T_z^\dagger f
    =
    \psi_z^{-1}(A_z^*-\lambda_z)(\psi_z f).
\]
Its principal tensor is again $\gamma_z^{-1}$,
and its invariant probability measure is $\nu_z$.
Indeed,
\[
    \int_{Y_z}gT_zf\,\dd\nu_z
    =
    \int_{Y_z}fT_z^\dagger g\,\dd\nu_z.
\]
The same energy identity and Poincar\'e
inequality therefore apply to $T_z^\dagger$.
Repeating the preceding argument, with the
roles of $\phi_z$ and $\psi_z$ interchanged,
proves the adjoint reduced-inverse estimate.
\end{proof}

The significance of Lemma~\ref{lem:reduced-inverse}
is that the transverse modes complementary to
the positive principal mode remain uniformly
controlled, even when the principal eigenvalue
approaches zero.
This is a coercivity estimate on the individual
connected fibers, not on the full auxiliary graph.
In particular, it imposes no bound on the
longitudinal extent of a channel.

We shall use the reduced inverses to estimate
the derivatives of the principal eigenfunctions
under variation of the transverse operators.

\subsubsection{Variation of the formal adjoint}

Before differentiating the principal eigenfunctions,
we must account for the dependence of the formal
adjoint on the moving fiber area measure.

All functions and tensors are identified by the
height flow of Lemma~\ref{lem:height-flow}, using
the compatible charts of
Lemma~\ref{lem:height-flow-charts}.
Recall from \eqref{eq:variation} that
\[
    \partial_z\dd A_z=\omega_z\,\dd A_z.
\]
Consequently, the derivative of the formal
adjoint is not simply the formal adjoint
of the differentiated operator.

For an operator $S$ and a scalar function $w$,
we use the commutator notation
\[
    [S,w]f=S(wf)-wSf.
\]

\begin{lemma}[Variation of the transverse adjoint]
\label{lem:adjoint-motion}
The first and second height derivatives of
the formal adjoint satisfy
\begin{equation}\label{eq:adjoint-motion}
    (A_z^*)'
    =
    (A_z')^*+[A_z^*,\omega_z]
\end{equation}
and
\begin{equation}\label{eq:adjoint-motion2}
    (A_z^*)''
    ={}
    (A_z'')^*
    +[(A_z')^*,\omega_z]
    +[(A_z^*)',\omega_z]
    +[A_z^*,\omega_z'].
\end{equation}
Every adjoint on the right-hand sides is taken
with respect to the area measure at the current
height $z$.

Under the estimates of
Lemma~\ref{lem:transverse-motion}, we have
\[
    \|(A_z^*)'\|_{C^{k+2,\eta}\to C^{k,\eta}}
    +
    \|(A_z^*)''\|_{C^{k+2,\eta}\to C^{k,\eta}}
    \leq C_{k,\eta}B(z).
\]
\end{lemma}

\begin{proof}
For fixed pulled-back functions $f$ and $g$,
the defining identity for the formal adjoint is
\[
    \int_{Y_z}gA_zf\,\dd A_z
    =
    \int_{Y_z}fA_z^*g\,\dd A_z.
\]
Differentiating this identity with respect
to height gives
\[
\begin{aligned}
    \int_{Y_z}
        \bigl(gA_z'f+\omega_zgA_zf\bigr)
        \,\dd A_z
    =
    \int_{Y_z}
        f\bigl((A_z^*)'g+\omega_zA_z^*g\bigr)
        \,\dd A_z.
\end{aligned}
\]
Taking the adjoints on the left-hand side yields
\[
    (A_z^*)'g
    =
    (A_z')^*g
    +A_z^*(\omega_zg)-\omega_zA_z^*g.
\]
This is precisely \eqref{eq:adjoint-motion}. Differentiating once more gives
\eqref{eq:adjoint-motion2}, where we have used
\[
    \bigl((A_z')^*\bigr)'
    =
    (A_z'')^*+[(A_z')^*,\omega_z].
\]

The formal adjoint of a second-order differential operator
involves at most two transverse derivatives of its
coefficients and of the volume density. The coefficient
estimates of Lemma~\ref{lem:transverse-motion}, taken at
sufficiently high transverse orders, therefore imply that
$(A_z')^*$ and $(A_z'')^*$ are both $O(B(z))$ in the
required operator norms.

Moreover, the commutator of a second-order operator with
multiplication by a scalar function is at most first-order,
with coefficients involving at most two derivatives of
the multiplier. By \eqref{eq:volume-motion}, the commutators
$[A_z^*,\omega_z]$ and $[A_z^*,\omega_z']$ are therefore
also $O(B(z))$.
It follows from \eqref{eq:adjoint-motion} that $(A_z^*)'$
is $O(B(z))$. The remaining commutators in
\eqref{eq:adjoint-motion2} involve products of quantities
of order $B(z)$ and are consequently $O(B(z)^2)$.
Since $B(z)\leq\delta$, all terms in
\eqref{eq:adjoint-motion2} are $O(B(z))$, which proves
the asserted estimates.\end{proof}

The commutator terms in
\eqref{eq:adjoint-motion} and
\eqref{eq:adjoint-motion2} are the contributions
of the moving area measure. Their control is
the reason that the volume variation estimate
\eqref{eq:volume-motion} is needed alongside
the operator variation estimate
\eqref{eq:operator-motion}.

\subsubsection{Height variation of the principal eigenfunctions}

We now combine the uniform reduced-inverse
estimates with the variation estimates for
$A_z$ and $A_z^*$.

We claim that the principal pair depends smoothly on height.
To see this, identify the fibers locally
by the height flow and consider the right
eigenfunction equation together with its
normalization in \eqref{eq:principal-pair}.
The derivative of this system with respect
to the eigenfunction and eigenvalue is
\[
    (v,\ell)
    \longmapsto
    \left(
        (A_z-\lambda_z)v-\ell\phi_z,
        \int_{Y_z}v\,\dd A_z
    \right).
\]
This map is invertible by the simplicity
of the principal eigenvalue and the Fredholm
orthogonality condition.
The implicit function theorem therefore
gives smooth dependence of $\phi_z$ and
$\lambda_z$ on height.

The same argument for the adjoint equation,
using the normalization against $\phi_z$,
gives smooth dependence of $\psi_z$.
Uniqueness of the normalized positive
eigenfunctions ensures that these local
branches agree on overlapping height windows.

Smooth dependence alone, however, gives no
estimate independent of the channel length.
For this we need the quantitative reduced
inverses of Lemma~\ref{lem:reduced-inverse}.

Let $k_z$ denote the logarithmic derivative
of the invariant probability measure:
\[
    \partial_z\dd\nu_z=k_z\,\dd\nu_z.
\]
This quantity records the combined variation
of the two principal eigenfunctions and
the underlying fiber area measure.

\begin{lemma}[Motion of normalized principal pairs]
\label{lem:eigenmotion}
Under the uniform transverse geometry and
the variation estimates
\eqref{eq:operator-motion}--\eqref{eq:volume-motion},
the principal pair satisfies
\begin{equation}\label{eq:eigenmotion}
\begin{aligned}
    |\lambda_z'|+|\lambda_z''|
    &+
    \|\phi_z'\|_{C^{k,\eta}}
    +\|\phi_z''\|_{C^{k,\eta}}\\
    &+
    \|\psi_z'\|_{C^{k,\eta}}
    +\|\psi_z''\|_{C^{k,\eta}}
    \leq C_{k,\eta}B(z)
\end{aligned}
\end{equation}
for every fixed $k\geq0$ and $0<\eta<1$.

Moreover, the logarithmic variation of
the invariant probability measure satisfies
\begin{equation}\label{eq:nu-motion}
    k_z
    =
    \frac{\phi_z'}{\phi_z}
    +\frac{\psi_z'}{\psi_z}
    +\omega_z,
    \qquad
    |k_z|+|k_z'|\leq CB(z).
\end{equation}
The constants are independent of the channel
length.
\end{lemma}

\begin{proof}
We first estimate the right principal
eigenfunction and eigenvalue, and then use
the adjoint variation estimates to control
the left principal eigenfunction.

\medskip
\noindent
\emph{First variation of the right eigenfunction.}
Differentiating
$A_z\phi_z=\lambda_z\phi_z$ gives
\[
    (A_z-\lambda_z)\phi_z'
    =
    -(A_z'-\lambda_z')\phi_z,
\]
and pairing this equation with $\psi_z$ in the
area measure at the current height gives
\begin{equation}\label{eq:eigenvalue-prime}
    \lambda_z'
    =
    \int_{Y_z}\psi_zA_z'\phi_z\,\dd A_z,
\end{equation}
where we have used
\[
    (A_z^*-\lambda_z)\psi_z=0,
    \qquad
    \int_{Y_z}\phi_z\psi_z\,\dd A_z=1.
\]
Note that this is a pairing of an already
differentiated equation, not a differentiation
of the pairing itself.

By \eqref{eq:operator-motion} and
\eqref{eq:principal-bounds}, we have
\[
    |\lambda_z'|\leq CB(z).
\]
We decompose the derivative into its principal
and complementary components:
\[
    \phi_z'=v_1+t_1\phi_z,
    \qquad
    \int_{Y_z}\psi_zv_1\,\dd A_z=0.
\]
Since the principal component is annihilated
by $A_z-\lambda_z$, the complementary
component satisfies
\[
    (A_z-\lambda_z)v_1
    =
    -(A_z'-\lambda_z')\phi_z,
\]
and the right-hand side is orthogonal to $\psi_z$
by \eqref{eq:eigenvalue-prime}.
Lemma~\ref{lem:reduced-inverse} therefore gives
   $\|v_1\|_{C^{k,\eta}}
    \leq C_{k,\eta}B(z),$ and 
it remains to control the principal component
$t_1\phi_z$.
Differentiating the normalization
$\int_{Y_z}\phi_z\,\dd A_z=1$ yields
\[
    \int_{Y_z}
        (\phi_z'+\omega_z\phi_z)\,\dd A_z=0,
\]
and substituting the decomposition of $\phi_z'$
gives
\[
    t_1
    =
    -\int_{Y_z}v_1\,\dd A_z
    -\int_{Y_z}\omega_z\phi_z\,\dd A_z.
\]
The estimates for $v_1$, $\omega_z$ and
$\phi_z$ imply
    $|t_1|\leq CB(z),$ and consequently, we have
\[
    \|\phi_z'\|_{C^{k,\eta}}
    \leq C_{k,\eta}B(z).
\]

\medskip
\noindent
\emph{Second variation of the right eigenfunction.}
Differentiating the right eigenfunction equation
a second time gives
\[
    (A_z-\lambda_z)\phi_z''
    ={}
    -(A_z''-\lambda_z'')\phi_z
    -2(A_z'-\lambda_z')\phi_z',
\]
whereby pairing with $\psi_z$ yields
\begin{equation}\label{eq:eigenvalue-second}
    \lambda_z''
    ={}
    \int_{Y_z}\psi_zA_z''\phi_z\,\dd A_z
    +
    2\int_{Y_z}
        \psi_z(A_z'-\lambda_z')\phi_z'
        \,\dd A_z.
\end{equation}
The first term is $O(B(z))$, while the
second is $O(B(z)^2)$.
Thus,
\[
    |\lambda_z''|\leq CB(z).
\]
As before, decompose
\[
    \phi_z''=v_2+t_2\phi_z,
    \qquad
    \int_{Y_z}\psi_zv_2\,\dd A_z=0.
\]
The reduced-inverse estimate gives
    $\|v_2\|_{C^{k,\eta}}
    \leq C_{k,\eta}B(z),$ and
the second derivative of the normalization is
\[
    \int_{Y_z}
    \left(
        \phi_z''
        +2\omega_z\phi_z'
        +(\omega_z'+\omega_z^2)\phi_z
    \right)\,\dd A_z
    =0.
\]
Hence
\[
    t_2
    ={}
    -\int_{Y_z}v_2\,\dd A_z
    -\int_{Y_z}
        \left(
            2\omega_z\phi_z'
            +(\omega_z'+\omega_z^2)\phi_z
        \right)\,\dd A_z.
\]
By the first variation estimates and
\eqref{eq:volume-motion}, the right-hand
side is $O(B(z))$.
It follows that
\[
    \|\phi_z''\|_{C^{k,\eta}}
    \leq C_{k,\eta}B(z).
\]

\medskip
\noindent
\emph{Variation of the left eigenfunction.}
Differentiating the adjoint eigenfunction
equation once and twice gives, respectively,
\[
    (A_z^*-\lambda_z)\psi_z'
    =
    -((A_z^*)'-\lambda_z')\psi_z
\]
and
\[
    (A_z^*-\lambda_z)\psi_z''
    ={}
    -((A_z^*)''-\lambda_z'')\psi_z
    -2((A_z^*)'-\lambda_z')\psi_z'.
\]

The variation estimates of
Lemma~\ref{lem:adjoint-motion}, together
with the already established eigenvalue
estimates, allow us to apply the adjoint
reduced inverse to the complementary
components of these equations.

For the first derivative, write
\[
    \psi_z'=\widetilde v_1+\widetilde t_1\psi_z,
    \qquad
    \int_{Y_z}\phi_z\widetilde v_1\,\dd A_z=0.
\]
Then
\[
    \|\widetilde v_1\|_{C^{k,\eta}}
    \leq C_{k,\eta}B(z).
\]
The normalization
$\int_{Y_z}\phi_z\psi_z\,\dd A_z=1$
has derivative
\[
    \int_{Y_z}\phi_z\psi_z'\,\dd A_z
    =
    -\int_{Y_z}
        (\phi_z'+\omega_z\phi_z)\psi_z
        \,\dd A_z.
\]
Since the left-hand side equals
$\widetilde t_1$, we get

    $|\widetilde t_1|\leq CB(z),$ and 
consequently,
\[
    \|\psi_z'\|_{C^{k,\eta}}
    \leq C_{k,\eta}B(z).
\]
Using this estimate in the twice differentiated
adjoint equation, the reduced inverse gives
the same bound for the complementary
component of $\psi_z''$.

The principal component is determined by
the second derivative of the normalization:
\[
\begin{aligned}
    \int_{Y_z}\phi_z\psi_z''\,\dd A_z
    =
    -\int_{Y_z}\Big(
        &\phi_z''\psi_z
        +2\phi_z'\psi_z'\\
        &+2\omega_z
            (\phi_z'\psi_z+\phi_z\psi_z')\\
        &+(\omega_z'+\omega_z^2)
            \phi_z\psi_z
    \Big)\,\dd A_z.
\end{aligned}
\]
Every term on the right-hand side is
$O(B(z))$ or $O(B(z)^2)$.
It follows that
\[
    \|\psi_z''\|_{C^{k,\eta}}
    \leq C_{k,\eta}B(z),
\]
which completes the proof of
\eqref{eq:eigenmotion}.

\medskip
\noindent
\emph{Variation of the invariant probability measure.}
Finally, differentiating
$\dd\nu_z=\phi_z\psi_z\,\dd A_z$ gives
\[
    \partial_z\dd\nu_z
    =
    \left(
        \frac{\phi_z'}{\phi_z}
        +\frac{\psi_z'}{\psi_z}
        +\omega_z
    \right)\dd\nu_z
    =k_z\,\dd\nu_z.
\]
By \eqref{eq:eigenmotion},
\eqref{eq:principal-bounds} and
\eqref{eq:volume-motion}, we have
\[
    |k_z|\leq CB(z).
\]
Differentiating once more,
\[
    k_z'
    =
    \frac{\phi_z''}{\phi_z}
    -\left(\frac{\phi_z'}{\phi_z}\right)^2
    +
    \frac{\psi_z''}{\psi_z}
    -\left(\frac{\psi_z'}{\psi_z}\right)^2
    +\omega_z',
\]
and the same estimates give
\[
    |k_z'|\leq CB(z),
\]
which proves \eqref{eq:nu-motion}.
\end{proof}

Since $\nu_z$ is a probability measure,
differentiating its total mass gives the
additional identity
\[
    \int_{Y_z}k_z\,\dd\nu_z=0.
\]
Thus the logarithmic variation $k_z$ is
itself a mean-zero function with respect
to the moving invariant probability measure.

The estimates of Lemma~\ref{lem:eigenmotion},
combined with the geometric integral bound
\eqref{eq:budget-sum}, give
\[
\begin{aligned}
    \int_a^b\Big(
        |\lambda_z'|+|\lambda_z''|
        &+\|\phi_z'\|_{C^{k,\eta}}
        +\|\phi_z''\|_{C^{k,\eta}}\\
        &+\|\psi_z'\|_{C^{k,\eta}}
        +\|\psi_z''\|_{C^{k,\eta}}\\
        &+\|k_z\|_{L^\infty}
        +\|k_z'\|_{L^\infty}
    \Big)\,\dd z
    \leq C_{k,\eta}.
\end{aligned}
\]
The accumulated variation of the principal
eigenfunctions and their invariant measure
is therefore uniformly bounded, independently
of the channel length.

We have thus obtained two complementary
estimates: the transverse coercivity
\eqref{eq:gap}, which controls deviations
from the positive principal mode, and
the integrable variation estimates
\eqref{eq:eigenmotion}--\eqref{eq:nu-motion},
which control the motion of that mode.

In the next subsection, we shall apply these
estimates to the actual angle function
satisfying \eqref{eq:sepangle}. By separating
its principal longitudinal amplitude from
its normalized transverse profile, we shall
obtain an integral bound for the longitudinal
variation of the latter, independently of
the length of the channel.

\subsection{Longitudinal control of the normalized angle}
\label{sec:shape}
\label{sec:long-channel}

We now use the transverse spectral estimates of the
preceding subsection to study the angle function along
a channel. The difficulty is that $\beta$ may become
arbitrarily small, and its logarithm may have arbitrarily
large variation over a long height interval.

For the stationary-density comparison, however, it is
not necessary to control the full longitudinal variation
of $\log\beta$. We shall separate from $\beta$ a positive
scalar amplitude $\alpha(z)$ and control the variation
of the normalized angle $\beta/\alpha$. Our objective
is to establish
\[
    \int_a^b\sup_{Y_z}
    \left|
        \partial_z\log\frac{\beta}{\alpha}
    \right|\,\dd z
    \leq C,
\]
independently of the channel length. The importance of this estimate is apparent in
the decomposition
\[
    \partial_z\log\beta
    =
    \frac{\alpha'}{\alpha}
    +
    \partial_z\log\frac{\beta}{\alpha}.
\]
The first term can be absorbed into a longitudinal
reference weight in the stationary equation. The second
must have uniformly bounded integral, so that the
transverse variation of the angle does not introduce
an additional uncontrolled factor into the stationary
comparison.

To establish this estimate, we shall use the separated
Jacobi equation \eqref{eq:sepangle}, the transverse
coercivity \eqref{eq:gap}, and the variation estimates
for the normalized principal pair in
Lemma~\ref{lem:eigenmotion}.

\subsubsection{The principal longitudinal amplitude}

Let $\phi_z$ and $\psi_z$ be the positive principal
eigenfunctions of $A_z$ and $A_z^*$, normalized as
in \eqref{eq:principal-pair}. Define the positive
functional
\[
    \mathcal P_z f
    =
    \int_{Y_z}\psi_z f\,\dd A_z,
\]
and the principal longitudinal amplitude of the
angle by
\[
    \alpha(z)=\mathcal P_z\beta.
\]
Since $\psi_z$ is the adjoint principal eigenfunction,
we have $\mathcal P_z A_z=\lambda_z\mathcal P_z$.

The normalization $\mathcal P_z\phi_z=1$ allows us
to decompose $\beta$ into its principal component
and a complementary transverse component. We write
\begin{equation}\label{eq:angle-shape}
    \beta(z,y)
    =
    \alpha(z)\phi_z(y)(1+w(z,y)),
    \qquad
    \int_{Y_z}w\,\dd\nu_z=0,
\end{equation}
where $\dd\nu_z=\phi_z\psi_z\,\dd A_z$ is the invariant
probability measure defined in \eqref{eq:Tz}. Thus, $\alpha$ describes the scalar magnitude of the
angle, whereas $w$ measures the departure of its
normalized transverse profile from the principal
eigenfunction $\phi_z$.

The following lemma establishes the scalar equation
governing $\alpha$, together with the preliminary
bounds needed to study $w$.

\begin{lemma}[Principal amplitude equation]
\label{lem:amplitude-equation}
Under the conclusions of
Lemmas~\ref{lem:separated-angle},
\ref{lem:height-flow-charts} and
\ref{lem:eigenmotion}, the principal amplitude and
normalized transverse profile satisfy
\begin{equation}\label{eq:amplitude-comparison}
    cB(z)\leq\alpha(z)\leq CB(z),
    \qquad
    c\leq1+w(z,y)\leq C.
\end{equation}
Moreover, $|\alpha'/\alpha|\leq C$, and
\begin{equation}\label{eq:preliminary-wz}
    |w_z|\leq C.
\end{equation}

The amplitude satisfies the scalar equation
\begin{equation}\label{eq:amplitude-ode}
    \alpha''+u\alpha'+\lambda_z\alpha
    =
    E_\alpha,
\end{equation}
where $|E_\alpha|\leq CB(z)^2$. In particular,
\begin{equation}\label{eq:amplitude-error}
    \left|
        \frac{\alpha''}{\alpha}
        +u\frac{\alpha'}{\alpha}
        +\lambda_z
    \right|
    \leq CB(z).
\end{equation}
All constants are independent of the channel length.
\end{lemma}

\begin{proof}
The fiberwise comparison \eqref{eq:B}, the positive
principal-pair bounds \eqref{eq:principal-bounds},
and the upper and lower fiber area bounds of
Proposition~\ref{prop:regular-channels} give
$cB(z)\leq\alpha(z)\leq CB(z)$. Substituting this
into \eqref{eq:angle-shape} gives the corresponding
bounds for $1+w$, proving
\eqref{eq:amplitude-comparison}.

We next differentiate the functional $\mathcal P_z$
in the height-flow identification. For a function
$f$ held fixed under this identification, we have
\[
\begin{aligned}
    \mathcal P_z'f
    &=
    \int_{Y_z}
        (\psi_z'+\omega_z\psi_z)f\,\dd A_z,\\
    \mathcal P_z''f
    &=
    \int_{Y_z}
    \left(
        \psi_z''+2\omega_z\psi_z'
        +(\omega_z'+\omega_z^2)\psi_z
    \right)f\,\dd A_z.
\end{aligned}
\]
By Lemma~\ref{lem:eigenmotion} and
\eqref{eq:volume-motion}, both $\mathcal P_z'$
and $\mathcal P_z''$ are $O(B(z))$ in the operator
norm on bounded functions.

Since $\alpha=\mathcal P_z\beta$, we obtain
\[
    \alpha'
    =
    \mathcal P_z\beta_z+\mathcal P_z'\beta.
\]
The relative angle estimates
\eqref{eq:relative-heightflow} therefore imply
$|\alpha'|\leq CB(z)$. By
\eqref{eq:amplitude-comparison}, it follows that
$|\alpha'/\alpha|\leq C$.

Differentiating the identity
$1+w=\beta/(\alpha\phi_z)$ gives
\[
    w_z
    =
    (1+w)
    \left(
        \frac{\beta_z}{\beta}
        -\frac{\alpha'}{\alpha}
        -\frac{\phi_z'}{\phi_z}
    \right).
\]
The relative angle estimates, the bound for
$\alpha'/\alpha$, and Lemma~\ref{lem:eigenmotion}
give \eqref{eq:preliminary-wz}.

We now apply $\mathcal P_z$ to the separated
Jacobi equation \eqref{eq:sepangle}. Since $u$
is constant on each fiber and
$\mathcal P_zA_z=\lambda_z\mathcal P_z$, we have
\[
    \mathcal P_z\beta_{zz}
    +u\mathcal P_z\beta_z
    +\lambda_z\alpha
    =
    \mathcal P_zF_0.
\]
On the other hand,
\[
    \alpha''
    =
    \mathcal P_z\beta_{zz}
    +2\mathcal P_z'\beta_z
    +\mathcal P_z''\beta.
\]
Combining these identities yields
\eqref{eq:amplitude-ode}, with
\[
    E_\alpha
    =
    \mathcal P_zF_0
    +2\mathcal P_z'\beta_z
    +(\mathcal P_z''+u\mathcal P_z')\beta.
\]
The first term is $O(B(z)^2)$ by
Lemma~\ref{lem:separated-angle}. The remaining
terms have the same bound, since the derivative
functionals and the functions $\beta,\beta_z$
are $O(B(z))$, while $u$ is uniformly bounded.
Dividing by $\alpha\geq cB(z)$ proves
\eqref{eq:amplitude-error}.
\end{proof}

The amplitude equation \eqref{eq:amplitude-ode}
identifies the longitudinal principal component
of the Jacobi equation. Importantly, the preliminary
estimate \eqref{eq:preliminary-wz} uses only the
relative angle and principal-pair bounds, and not
the integrated estimate that we seek to establish.

\subsubsection{The normalized transverse equation}

Having separated the principal amplitude, we now
derive the equation for the complementary component
$w$. The advantage of this normalization is that
$w$ remains uniformly bounded even when $\beta$
becomes arbitrarily small, and its mean-zero
condition allows us to use the transverse
coercivity estimate \eqref{eq:gap}.

Recall that the transformed transverse diffusion
$T_z$ was defined in \eqref{eq:Tz}. We also set
\[
    b_0(z)=2\frac{\alpha'}{\alpha}+u.
\]

\begin{lemma}[Normalized transverse equation]
\label{lem:normalized-shape-equation}
The normalized transverse profile $w$ defined
in \eqref{eq:angle-shape} satisfies
\begin{equation}\label{eq:shape}
    w_{zz}+b_0(z)w_z+T_zw=R_1,
    \qquad
    \int_{Y_z}w\,\dd\nu_z=0,
\end{equation}
where $|b_0|\leq C$ and $|R_1(z,y)|\leq CB(z)$.
In particular,
\[
    \int_a^b\sup_{Y_z}|R_1|\,\dd z
    \leq C.
\]
The constants are independent of the channel length.
\end{lemma}

\begin{proof}
Write $H=\alpha\phi_z$, so that $\beta=H(1+w)$.
By the ground-state transformation \eqref{eq:Tz},
\[
    A_z(H(1+w))
    =
    H\bigl(\lambda_z(1+w)+T_zw\bigr).
\]
The longitudinal derivatives satisfy
\[
    \beta_z
    =Hw_z+H_z(1+w),\qquad
    \beta_{zz}
    =Hw_{zz}+2H_zw_z+H_{zz}(1+w).
\]
Substituting into the separated Jacobi equation
\eqref{eq:sepangle} and dividing by $H$ gives
\eqref{eq:shape}, with
\[
    R_1
    ={}
    \frac{F_0}{\alpha\phi_z}
    -2\frac{\phi_z'}{\phi_z}w_z
    -
    \left(
        \frac{E_\alpha}{\alpha}
        +b_0\frac{\phi_z'}{\phi_z}
        +\frac{\phi_z''}{\phi_z}
    \right)(1+w).
\]
Here we used the amplitude equation
\eqref{eq:amplitude-ode} to combine the scalar
longitudinal terms.

The bound for $b_0$ follows from
Lemma~\ref{lem:amplitude-equation} and the uniform
bound for $u$.

By \eqref{eq:sepangle} and
\eqref{eq:amplitude-comparison}, the first term
in $R_1$ is $O(B(z))$. The second has the same
bound by Lemma~\ref{lem:eigenmotion} and the
preliminary estimate \eqref{eq:preliminary-wz}.
The remaining terms are $O(B(z))$ by
\eqref{eq:amplitude-error},
\eqref{eq:amplitude-comparison}, and
Lemma~\ref{lem:eigenmotion}.
Consequently, $|R_1|\leq CB(z)$, and the integral
bound follows from \eqref{eq:budget-sum}.
\end{proof}

Lemma~\ref{lem:normalized-shape-equation} reduces
the longitudinal problem to a uniformly elliptic
equation for a bounded mean-zero function, with
forcing that is integrable in height.
The crucial point is that the transverse operator
$T_z$ is uniformly coercive on the mean-zero
subspace, by \eqref{eq:gap}. We shall use this
coercivity to obtain decay of the transverse
profile away from the channel endpoints and
away from the regions where the forcing is
concentrated.

\subsubsection{A length-independent estimate for the transverse norm}

The probability measure $\nu_z$ in the mean-zero
condition of \eqref{eq:shape} varies with height.
To apply the transverse coercivity estimate
to the longitudinal equation, we must account
for this variation.

We first pull back the measures to the reference fiber
$Y_a$ by the height flow of
Lemma~\ref{lem:height-flow}, and write
\[
    \dd\nu_z=\mu_z\,\dd\nu_a,
    \qquad
    \mu_z>0.
\]
Multiplication by $\sqrt{\mu_z}$ gives an isometry
from $L^2(Y_z,\nu_z)$ to the fixed Hilbert space
$\mathcal H=L^2(Y_a,\nu_a)$.

Accordingly, we introduce
\[
    v=\sqrt{\mu_z}\,w,
    \qquad
    \widetilde T_z
    =
    \sqrt{\mu_z}\,T_z\,\mu_z^{-1/2},
\]
where the second expression denotes conjugation
by multiplication operators.

By \eqref{eq:nu-motion}, the logarithmic derivative
$k_z=\partial_z\log\mu_z$ and its first height
derivative are both $O(B(z))$.

\begin{lemma}[Length-independent norm barrier]
\label{lem:norm-barrier}
Under the hypotheses of
Lemma~\ref{lem:normalized-shape-equation},
there exist uniform constants $C,\kappa>0$
such that
\begin{equation}\label{eq:normbarrier}
    \|w(z)\|_{L^2(\nu_z)}
    \leq{}
    C\left(
        e^{-\kappa(z-a)}
        +e^{-\kappa(b-z)}
    \right)
    +
    C\int_a^b
        e^{-\kappa|z-t|}B(t)\,\dd t.
\end{equation}
In particular,
\[
    \int_a^b\|w(z)\|_{L^2(\nu_z)}\,\dd z
    \leq
    C\left(1+\int_a^b B(z)\,\dd z\right).
\]
Neither estimate requires a bound for $b-a$.
\end{lemma}

\begin{proof}
We first express the normalized transverse equation
in the fixed Hilbert space $\mathcal H$.
Differentiating $v=\sqrt{\mu_z}\,w$ gives
\[
    v_z
    =
    \sqrt{\mu_z}
    \left(w_z+\frac12 k_zw\right),\qquad
    v_{zz}
    =
    \sqrt{\mu_z}
    \left(
        w_{zz}+k_zw_z
        +\left(\frac12 k_z'
        +\frac14 k_z^2\right)w
    \right).
\]
Thus \eqref{eq:shape} becomes
\begin{equation}\label{eq:hilbert-shape}
    v_{zz}+b_0v_z+\widetilde T_zv
    =
    \widetilde R_1,
\end{equation}
where
\[
\begin{aligned}
    \widetilde R_1
    =
    \sqrt{\mu_z}\Big[
        R_1+k_zw_z
        +\left(
            \frac12 k_z'
            +\frac14 k_z^2
            +\frac12 b_0k_z
        \right)w
    \Big].
\end{aligned}
\]
The estimates of
Lemmas~\ref{lem:amplitude-equation},
\ref{lem:normalized-shape-equation} and
\ref{lem:eigenmotion}, together with the
probability normalization, imply
\begin{equation}\label{eq:hilbert-forcing}
    \|\widetilde R_1(z)\|_{\mathcal H}
    \leq CB(z).
\end{equation}

Since $\int_{Y_z}w\,\dd\nu_z=0$, the transverse
coercivity estimate \eqref{eq:gap} gives
\begin{equation}\label{eq:hilbert-coercivity}
    -\langle v,\widetilde T_zv\rangle_{\mathcal H}
=
    -\int_{Y_z}wT_zw\,\dd\nu_z
    \geq
    c_P\|v\|_{\mathcal H}^2.
\end{equation}
Notice that $v$ is orthogonal to $\sqrt{\mu_z}$,
rather than necessarily to the constant function
in $\mathcal H$. The coercivity estimate uses the
actual moving mean-zero condition.

We now pass from the Hilbert-space equation
\eqref{eq:hilbert-shape} to a scalar differential
inequality. For $\epsilon>0$, set
\[
    S_\epsilon(z)
    =
    \left(\|v(z)\|_{\mathcal H}^2+\epsilon^2\right)^{1/2}.
\]
Differentiation gives
\[
    S_\epsilon''+b_0S_\epsilon'
    ={}
    \frac{
        \|v_z\|_{\mathcal H}^2
        +\langle v,v_{zz}+b_0v_z\rangle_{\mathcal H}
    }{S_\epsilon}
    -
    \frac{\langle v,v_z\rangle_{\mathcal H}^2}
         {S_\epsilon^3},
\]
and by Cauchy--Schwarz,
\[
    S_\epsilon''+b_0S_\epsilon'
    \geq
    \frac{\langle v,v_{zz}+b_0v_z\rangle_{\mathcal H}}
         {S_\epsilon}.
\]
Substituting \eqref{eq:hilbert-shape},
followed by \eqref{eq:hilbert-forcing}
and \eqref{eq:hilbert-coercivity} yields
\[
    S_\epsilon''+b_0S_\epsilon'
    \geq
    c_P\frac{\|v\|_{\mathcal H}^2}{S_\epsilon}
    -CB(z),
\]
and using
$\|v\|_{\mathcal H}^2/S_\epsilon
\geq S_\epsilon-\epsilon$, we conclude that
\begin{equation}\label{eq:energy}
    \mathcal L S_\epsilon
    \geq-CB(z)-c_P\epsilon,
    \qquad
    \mathcal L=\partial_{zz}+b_0\partial_z-c_P.
\end{equation}

The negative zeroth-order coefficient in
$\mathcal L$ is supplied by the transverse
coercivity, not by the principal eigenvalue
$\lambda_z$.

Choose now $\kappa>0$ sufficiently small that
\[
    \kappa^2+\|b_0\|_\infty\kappa<c_P.
\]
Then the functions $e^{-\kappa(z-a)}$ and
$e^{-\kappa(b-z)}$ satisfy $\mathcal L f\leq0$.
Moreover, for
\[
    E(z,t)=e^{-\kappa|z-t|},
\]
the same inequality holds away from $z=t$.
The jump of its first derivative at $z=t$
is $-2\kappa$, so
\[
    \mathcal L_zE(z,t)
    \leq-2\kappa\delta_t
\]
in the distributional sense.
Consequently, the function
\[
    U_\epsilon(z)
    ={}
    C_2\left(
        e^{-\kappa(z-a)}
        +e^{-\kappa(b-z)}
    \right)
    +
    \frac{C}{2\kappa}
    \int_a^b E(z,t)B(t)\,\dd t
    +\epsilon
\]
satisfies
$\mathcal L U_\epsilon\leq-CB-c_P\epsilon$, and 
the continuity of $B$, supplied by \eqref{eq:B},
gives the regularity required for the scalar
maximum principle.

By \eqref{eq:amplitude-comparison}, the endpoint
norms of $w$ are uniformly bounded. We may
therefore choose $C_2$ independently of the
channel length so that $S_\epsilon\leq U_\epsilon$
at both endpoints.
It follows from \eqref{eq:energy} that
$\mathcal L(S_\epsilon-U_\epsilon)\geq0$.
The maximum principle gives
$S_\epsilon\leq U_\epsilon$ throughout $[a,b]$.
Letting $\epsilon\downarrow0$ and using
$\|v\|_{\mathcal H}=\|w\|_{L^2(\nu_z)}$
proves \eqref{eq:normbarrier}.

Finally, integrating the barrier in height
and using
\[
    \int_a^b e^{-\kappa|z-t|}\,\dd z
    \leq\frac{2}{\kappa}
\]
gives the asserted integral bound.
\end{proof}

The estimate \eqref{eq:normbarrier} distinguishes
the effects of the endpoint data from those of the
forcing. The endpoint contributions decay
exponentially into the channel, while the forcing
contributes through an exponentially decaying
kernel. In particular, each unit of forcing contributes
only a uniformly bounded amount to the height
integral of the transverse norm. It is therefore
the integral of $B(z)$, rather than the length
of the channel, that controls the accumulated
transverse variation.

\subsubsection{Integrated control of the normalized angle}

Lemma~\ref{lem:norm-barrier} controls the
transverse profile in $L^2(\nu_z)$.
For the stationary current, however, we need
pointwise control of the longitudinal derivative
of the normalized angle.
We shall obtain this by applying local elliptic
estimates to \eqref{eq:shape} on height intervals
of uniform size and then summing their bounds.
The exponential kernel in \eqref{eq:normbarrier}
ensures that this summation does not introduce
a factor proportional to the channel length.

\begin{lemma}[Integrated transverse shape control]
\label{lem:integrated-shape}
Under the hypotheses of
Lemmas~\ref{lem:amplitude-equation},
\ref{lem:normalized-shape-equation} and
\ref{lem:norm-barrier}, the normalized transverse
profile satisfies
\begin{equation}\label{eq:wz-integral}
    \int_a^b\sup_{Y_z}|w_z|\,\dd z
    \leq
    C\left(1+\int_a^bB(z)\,\dd z\right).
\end{equation}
Consequently,
\begin{equation}\label{eq:shapeint}
    \int_a^b\sup_{Y_z}
    \left|
        \partial_z\log\frac{\beta}{\alpha}
    \right|\,\dd z
    \leq
    C\left(1+\int_a^bB(z)\,\dd z\right)
    \leq C.
\end{equation}
The constants are independent of $\tau$, $s$
and the channel length.
\end{lemma}

\begin{proof}
We first establish the longitudinal derivative
estimate \eqref{eq:wz-integral}.
Partition $[a,b]$ into successive closed intervals
$J_j$ with disjoint interiors and lengths between
one and two. For example, since $b-a\geq4$,
we may divide the channel into $\lfloor b-a\rfloor$
intervals of equal length.
Let $J_j^+$ denote the interval obtained by enlarging
$J_j$ by a fixed positive amount at either end.
The enlargement is chosen sufficiently small
that only the first and last intervals require
separate endpoint estimates.

\medskip
\noindent
\emph{Summability of the local transverse norms.}
For every $t\in[a,b]$, the spacing and lengths
of the intervals give
\[
    \sum_j
    \sup_{z\in J_j^+\cap[a,b]}
    e^{-\kappa|z-t|}
    \leq C_\kappa.
\]
Indeed, only a uniformly bounded number of intervals
occur at each integer distance from $t$, and their
contributions decay exponentially with that distance.

Applying this observation to the endpoint terms
and the integral term in \eqref{eq:normbarrier}
gives
\begin{equation}\label{eq:tile-norm-sum}
    \sum_j
    \sup_{z\in J_j^+\cap[a,b]}
        \|w(z)\|_{L^2(\nu_z)}
    \leq
    C\left(1+\int_a^bB(t)\,\dd t\right).
\end{equation}
Similarly, the logarithmic Lipschitz bound for
$B$ in \eqref{eq:B} implies that the supremum
of $B$ on an enlarged interval is bounded by
a uniform multiple of its infimum on the original
interval. Since $|J_j|\geq1$, we obtain
\begin{equation}\label{eq:tile-B-sum}
    \sum_j
    \sup_{z\in J_j^+\cap[a,b]}B(z)
    \leq
    C\int_a^bB(t)\,\dd t.
\end{equation}

\medskip
\noindent
\emph{Local elliptic control of the longitudinal derivative.}
In the compatible height-flow charts of
Lemma~\ref{lem:height-flow-charts}, the principal
part of the normalized transverse equation
\eqref{eq:shape} is
\[
    \partial_{zz}
    +\gamma_z^{ab}\partial_{ab},
\]
which is uniformly elliptic, with uniformly controlled
leading coefficients on each fixed-size height
neighbourhood. The first-order coefficients
are uniformly bounded by
\eqref{eq:principal-bounds} and the bound for
$b_0$ in Lemma~\ref{lem:normalized-shape-equation}.

We recall the fixed-window estimate used below. Suppose $U_1\Subset U_2\Subset U_3$ are comparable nested coordinate boxes in dimension $n$, with uniformly positive buffer widths. Let $a^{ij}\partial_{ij}f+b^i\partial_i f=F$ on $U_3$, where $a^{ij}$ are uniformly elliptic with a fixed Lipschitz bound, and $b$ and $F$ are bounded. For smooth $f$ the classical local inhomogeneous boundedness estimate yields
\[
 \|f\|_{L^\infty(U_2)}\le C\big(\|f\|_{L^2(U_3)}+\|F\|_{L^\infty(U_3)}\big).
\]
One may write the leading term in divergence form using the derivative of $a$, absorbing it into the bounded drift, and apply the local scalar elliptic boundedness theorem. The interior $W^{2,p}$ estimate with $p>n$ then gives
\[
 \|f\|_{W^{2,p}(U_1)}\le C_p\big(\|f\|_{L^p(U_2)}+\|F\|_{L^p(U_2)}\big).
\]
The lower-order term is handled by the standard interpolation inequality for first derivatives on nested interior domains. In particular no H\"older estimate for the source $F$ is needed for this $W^{2,p}$ step. Sobolev embedding bounds the supremum of the first derivatives on a slightly smaller box. In the application the leading coefficient is the block inverse metric $(1,\gamma_z^{-1})$ and the drift comprises $b_0$ and the transverse ground-state drift. The bounds follow from the uniform fiber geometry and actual compatible height-flow charts, and $F=R_1$ has a bound by $CB(z)$. All coordinate volume forms are uniformly comparable on these fixed-size windows. The dimension used here is the graph dimension $n$, so any fixed $p>6$ is admissible throughout the spatial range considered here. This proof uses no global estimates on an interval whose length tends to infinity.

For an interval $J_j$ whose enlargement lies
inside the channel, we apply the local
inhomogeneous $L^2$-to-$L^\infty$ estimate,
followed by an interior $W^{2,p}$ estimate
with $p>n$. The forcing  satisfies
$|R_1|\leq CB(z)$, so Sobolev embedding gives
a uniform bound for the first derivatives of
$w$ on the smaller interval.
More precisely, using nested coordinate
neighbourhoods and a uniformly finite cover
of the connected fibers, we obtain
\begin{equation}\label{eq:local-wz}
    \sup_{z\in J_j}\sup_{Y_z}|w_z|
    \leq C\Big(
        \sup_{z\in J_j^+}
            \|w(z)\|_{L^2(\nu_z)}
        +\sup_{z\in J_j^+}B(z)
    \Big).
\end{equation}
Here the coordinate volume measures are
uniformly comparable to $\dd\nu_z\dd z$
by the chart bounds and
\eqref{eq:principal-bounds}. Consequently,
the local $L^2$ norm over a height
neighbourhood is controlled by the supremum
of the transverse $L^2(\nu_z)$ norms appearing
in \eqref{eq:local-wz}.
All constants are uniform, since the elliptic
estimates are applied on neighbourhoods of
fixed size. No global Sobolev or Poincar\'e
inequality on the full channel is used.

\medskip
\noindent
\emph{Summation over the channel.}
Since each interval has length at most two,
summing \eqref{eq:local-wz} and applying
\eqref{eq:tile-norm-sum} and
\eqref{eq:tile-B-sum} gives
\[
    \sum_{j\ \mathrm{interior}}
    \int_{J_j}\sup_{Y_z}|w_z|\,\dd z
    \leq
    C\left(1+\int_a^bB(z)\,\dd z\right).
\]
For the two endpoint intervals, the preliminary
bound \eqref{eq:preliminary-wz} gives a uniformly
bounded contribution.
Combining these estimates proves
\eqref{eq:wz-integral}.

Finally, the decomposition \eqref{eq:angle-shape}
gives
\[
    \partial_z\log\frac{\beta}{\alpha}
    =
    \frac{\phi_z'}{\phi_z}
    +\frac{w_z}{1+w}.
\]
By Lemma~\ref{lem:eigenmotion} and
\eqref{eq:principal-bounds}, the first term is
bounded by $CB(z)$. The second term has
uniformly bounded integral by
\eqref{eq:wz-integral} and the positive lower
bound for $1+w$ in
\eqref{eq:amplitude-comparison}.
It follows that
\[
    \int_a^b\sup_{Y_z}
    \left|
        \partial_z\log\frac{\beta}{\alpha}
    \right|\,\dd z
    \leq
    C\left(1+\int_a^bB(z)\,\dd z\right).
\]
The uniform integral bound
\eqref{eq:budget-sum} now gives
\eqref{eq:shapeint}.
\end{proof}

Lemma~\ref{lem:integrated-shape} controls the
longitudinal variation of the normalized angle
$\beta/\alpha$, without controlling that of
the scalar amplitude $\alpha$ itself.
This distinction is essential: the amplitude
may vary by an arbitrarily large factor over
a long channel, while the remaining transverse
variation has uniformly bounded integral.

In the next subsection, we shall return to the
stationary current \eqref{eq:current}. The estimate
\eqref{eq:shapeint} will allow us to absorb the
principal longitudinal variation of the angle
into a scalar reference weight and control the
remaining contribution by a uniformly integrable
error. Conservation of current across the
channels and at the cores will then be used
to obtain the global stationary-density comparison.

\subsection{Conservation of stationary current and uniform comparison}\label{sec:marginal}
\label{sec:prob-network}
\label{sec:network}
\label{sec:stat-assembly}
The preceding analysis controls the variation of the transverse shape of the angle
along a height channel. We now use this estimate to compare the stationary density
with its reference density. Local Harnack inequalities suffice on the bounded cores
and on individual connected fibers, but their iteration along a long channel would
introduce a constant depending on the channel length. The divergence-free stationary
current provides a different way of passing from one core to another. Its total flux
is constant along each channel and conserved at each core. After normalizing the
fiber marginal, the integrated shape estimate bounds the error in its longitudinal
evolution, independently of the channel length. Conservation then gives a comparison
on the finite incidence graph, even when the channel conductances degenerate.

\begin{theorem}[Uniform stationary comparison from current conservation]\label{thm:channel-comparison}
Let $G=G_{\tau,s}$ be a regularized optical height, let $\rho>0$ be the stationary
density of $L=DB_K(G)$ relative to $\dd V_h$, normalized by
$\int_\Sigma\rho\,\dd V_h=1$, and put
\[
 m_\tau=\beta e^{\tau G^2/2},\qquad
 \zeta=\frac{\rho}{m_\tau},\qquad
 Z_\tau=\int_\Sigma m_\tau\,\dd V_h.
\]
Suppose that the uniform intrinsic geometry and relative angle estimates of Proposition~\ref{lem:geom} hold on the fixed compact smooth receiving family. Then the geometric decomposition, transverse estimates and current conservation established in this section imply \eqref{eq:stat}. More precisely, there is a constant $C\ge1$, depending only on these uniform bounds, such that
\[
 \sup_\Sigma\zeta\le C\inf_\Sigma\zeta,
 \qquad
 C^{-1}\frac{m_\tau}{Z_\tau}\le\rho\le C\frac{m_\tau}{Z_\tau}.
\]
In particular, the conclusion is independent of the regularization parameter,
the physical-time parameter on the fixed compact collar, and the lengths of the
channels. Neither a positive lower bound on channel conductance nor a global
spectral gap of the optical graph is required.
\end{theorem}

\begin{proof}
We first record how the estimates used in the comparison follow from Proposition~\ref{lem:geom}. Lemma~\ref{lem:core-decomposition}, Proposition~\ref{prop:regular-channels} and Lemma~\ref{lem:channel-package} give the finite decomposition, bounded core and fiber diameters, and the integrable angle budget \eqref{eq:budget-sum}. The relative angle and compatible height-flow estimates give \eqref{eq:B} and \eqref{eq:relative-heightflow}. Lemma~\ref{lem:transverse-motion} gives the actual operator and volume variations \eqref{eq:operator-motion} and \eqref{eq:volume-motion}. The principal-pair and reduced-inverse estimates then give Lemma~\ref{lem:eigenmotion} and the amplitude comparison \eqref{eq:amplitude-comparison}. The normalized transverse equation and the length-independent barrier give Lemma~\ref{lem:integrated-shape}, with the bound \eqref{eq:shapeint}. The buffered local elliptic and Harnack estimates used in these steps follow from the same intrinsic charts. Thus all the inputs below are supplied by the preceding results, uniformly on the receiving family.

We first identify the quantity transported along a channel. Recall that
$r=\beta\rho$ is the stationary density relative to graph volume and that the
current $\mathcal I$ in \eqref{eq:current} is divergence-free. Orient the channel
in the direction of increasing height $z=G$. The unit normal to its fiber $Y_z$
is $q\partial_z$, and the normal component of the current is
\[
 \langle\mathcal I,q\partial_z\rangle
 =q\left[r_z-\left(u+2\beta K(\xi,\xi)
                         +2\frac{\beta_z}{\beta}\right)r\right].
\]
Here the normal component of $\nabla_\Gamma G$ is $q$, while the base projection
of $q\partial_z$ is $\beta\xi$ and $P=q\xi$. Applying the divergence theorem
between two regular fibers shows that
\begin{equation}\label{eq:channel-flux}
 j=\int_{Y_z}q\left[r_z-\left(u+2\beta K(\xi,\xi)
                         +2\frac{\beta_z}{\beta}\right)r\right]\dd A_z
\end{equation}
is independent of $z$. Stationarity does not require this current to vanish;
it requires only that its total flux be conserved. In particular, applying
the divergence theorem to each core $C_v$ gives
\[
 \sum_{e\,\mathrm{incident\ to\,v}}\epsilon_{ve}j_e=0,
\]
where $\epsilon_{ve}=1$ at a lower endpoint and $-1$ at an upper endpoint,
with both incidences counted for a loop. This is the conservation law on the
finite connected incidence graph.

Let $M(z)=\int_{Y_z}qr\,\dd A_z$. Since $\omega_z$ denotes the logarithmic
variation of the fiber volume, differentiation yields
\[
 M'=\int_{Y_z}(qr_z+q_zr+\omega_zqr)\dd A_z.
\]
The appropriate normalization is the marginal of the reference weight itself.
Since $r=\beta^2e^{\tau z^2/2}\zeta$, put
\begin{equation}\label{eq:theta-ref}
 A_\beta(z)=\int_{Y_z}q\beta^2\,\dd A_z,\qquad
 \dd\theta_z=\frac{q\beta^2}{A_\beta}\,\dd A_z,\qquad
 \mathcal W_*(z)=A_\beta(z)e^{\tau z^2/2}.
\end{equation}
The normalized marginal $Z_*=M/\mathcal W_*$ is exactly the probability
average $\int_{Y_z}\zeta\,\dd\theta_z$. In particular, its value lies between
the minimum and maximum of $\zeta$ on the fiber, including at either endpoint.
The actual marginal also defines a probability measure
$\dd\sigma_z=qr\,\dd A_z/M=(\zeta/Z_*)\dd\theta_z$.

Set $g_z=2\beta_z/\beta+q_z/q+\omega_z$. The moving integral satisfies
$(\log A_\beta)'=\int g_z\dd\theta_z$. Substituting the flux identity
\eqref{eq:channel-flux} in the derivative of $M$ and using $u=\tau z$ gives
\begin{equation}\label{eq:prob-ode}
 Z_*'=e_*Z_*+\frac{j}{\mathcal W_*},\qquad
 e_*=\int_{Y_z}g_z(\dd\sigma_z-\dd\theta_z)
             +2\int_{Y_z}\beta K(\xi,\xi)\dd\sigma_z.
\end{equation}
This equation is the central reduction. Although the probability $\sigma_z$
depends on the unknown stationary density, its total mass is one. The difference
of the two averages of $g_z$ is therefore bounded in absolute value by
$\osc_{Y_z}g_z$. In this difference the scalar $2\alpha'/\alpha$ cancels.
The remaining terms involve only the transverse shape of the angle and the
controlled motion of the fibers. More precisely, $q_z/q=O(B^2)$ since $q^2=1-\beta^2$ and $\beta_z=O(B)$;
$\omega_z=O(B)$ and $\beta K(\xi,\xi)=O(B)$, so
\begin{equation}\label{eq:prob-edge-budget}
 D_e:=\int_{a_e}^{b_e}|e_*|\,\dd z
 \le 4S_e+C_E\int_{a_e}^{b_e} B_e(z)\,\dd z,\qquad
 S_e:=\int_{a_e}^{b_e}\sup_{Y_z}
       \left|\partial_z\log\frac{\beta}{\alpha}\right|\,\dd z.
\end{equation}
The integrated shape estimate and the physical-volume  budget  \eqref{eq:budget-sum}
then give $\sum_e D_e\le 4C_S|\mathscr E|+(4C_S+C_E)\mathfrak B$, where
$\mathfrak B=\sum_e\int_e B_e$. This bound is obtained before any comparison
of $\rho$ with $m_\tau$ has been established.

We can now pass from the scalar equation to a comparison on the whole graph.
First, on a fixed buffered chart, the quotient equation \eqref{eq:quotient-current}
can be written in graphical form as
\[
 \diver_\Gamma\left[Q_*
  \left(\nabla_\Gamma\zeta-2\zeta K(P,\cdot)^{\sharp_{\bar h}}\right)\right]=0,
 \qquad Q_*=\beta^2 e^{\tau G^2/2}.
\]
Dividing $Q_*$ by its value at the chart center gives uniform upper and lower
bounds there, since $|\nabla_\Gamma\log Q_*|\le2L_\beta+\|u\|_\infty$.
The uniform local positive-solution Harnack estimate thus applies to $\zeta$.
The bounded core and fiber path diameters give, by fixed-scale Harnack chains,
\[
 H_v:=\osc_{C_v}\log\zeta\le C_H(1+D_v),\qquad
 H_f:=\sup_{e,z}\osc_{Y_z}\log\zeta\le C_H(1+D_f).
\]
The endpoint fibers lie in the full graph, so no boundary Harnack estimate
is needed. If there are no channels, set $H_f=0$; the connected graph then
consists of a single core. We use Harnack only on the bounded pieces, not
along a whole long channel.

The remaining step uses conservation of the edge currents.
\begin{lemma}[Additive network comparison]\label{lem:additive-network}
Suppose the incidence graph is finite and connected, the edge currents are
conserved at every vertex, and the normalized marginal on each edge satisfies
\eqref{eq:prob-ode} with positive $\mathcal W_*$. If $Z_*$ is a probability
average of $\zeta$ on every fiber, then
\begin{equation}\label{eq:additive-net}
 \osc_\Gamma\log\zeta\le \sum_v H_v+\sum_e D_e+2H_f.
\end{equation}
\end{lemma}
\begin{proof}
Orient each nonzero current according to its sign in the convention of
\eqref{eq:channel-flux}; allow a zero-current edge to be traversed in either
direction. From any vertex, all vertices can be reached by following these
permitted directions. Otherwise, the set of reachable vertices has a nonempty
cut, by connectedness, and all currents crossing the cut point strictly into
that set. Summing the conservation laws over its vertices gives a contradiction.

In the permitted direction, the integrating factor for \eqref{eq:prob-ode}
gives
\[
 \log Z_*(\mathrm{end})\ge \log Z_*(\mathrm{start})-D_e.
\]
At a port in a core, $\log Z_*$ lies in the range of $\log\zeta$ on that core.
Writing $U_v=\max_{C_v}\log\zeta$, we therefore have
$U_{v'}\ge U_v-H_v-D_e$ along each permitted edge from $v$ to $v'$.
A simple directed path pays for each visited core and channel at most once.
If the maximum or minimum of $\zeta$ lies in the interior of a channel,
insert its fiber as an additional vertex. Conservation persists, and the
integrals $D_e$ over the split intervals add to their original value. There
are at most two additional fiber oscillation costs, each bounded by $H_f$.
Following a simple path from the vertex containing a maximum to the vertex
containing a minimum, and including the oscillation cost at the last vertex,
proves \eqref{eq:additive-net}. The same argument permits loops and parallel
edges; in the single-core case the comparison is immediate.
\end{proof}

Combining the local bounds and \eqref{eq:prob-edge-budget} with this lemma, we obtain
\begin{equation}\label{eq:stat-ledger}
 \osc_\Gamma\log\zeta\le
 C_H\bigl(N_{\rm core}+\sum_v D_v+2(1+D_f)\bigr)
 +4C_S|\mathscr E|+(4C_S+C_E)\mathfrak B.
\end{equation}
The preceding geometric, principal-pair and local elliptic estimates bound every term on the right uniformly. In particular,
there is no term proportional to the length of a channel. The constants in
this estimate include the fixed-fiber Poincar\'e and reduced-inverse constants
and the buffered local regularity constants used in Lemma~\ref{lem:integrated-shape};
no optimal numerical growth rate is asserted.

Finally, the normalization of $\rho$ gives
$1=\int_\Sigma m_\tau\zeta\,\dd V_h$. Thus $Z_\tau^{-1}$ lies between the
extreme values of $\zeta$. Exponentiating \eqref{eq:stat-ledger} proves \eqref{eq:stat}. The current estimate retains nonzero circulation, and its constant has no dependence on the length of an individual channel.
\end{proof}

\begin{remark}[Geometric and analytic inputs]
Theorem~\ref{thm:channel-comparison} derives the comparison in Proposition~\ref{prop:stat} from the preceding uniform
geometric and analytic estimates, particularly Proposition~\ref{lem:geom}, the
compatible buffered height-flow charts, the actual transverse operator
motion \eqref{eq:operator-motion}, and Lemma~\ref{lem:integrated-shape}.
The comparison uses the common geometric and transverse estimates. Neither timelike convergence nor timelike
completeness enters this static comparison.
\end{remark}

The preceding estimates are static ones. They concern the optical equation on an
individual Cauchy hypersurface and make no use of timelike completeness or timelike convergence. We
turn now to the dynamic part of the argument.

\section{Vanishing capillarity and tensor calibration}
\label{sec:evolution}

The preceding section concerns the optical equation
on an individual spacelike hypersurface. We now use
the Lorentzian geometry of the ambient spacetime to
study the regularized solutions as $\tau\to0$.

Our objective is to obtain a smooth global solution
of the unregularized optical equation $B_KF=0$ on
a compact Cauchy hypersurface. There are two
difficulties in passing to this limit. The first
is to establish that the capillarity term $\tau G_\tau$
converges uniformly to zero. The second is to exclude
degeneration of the spatial gradient of $G_\tau$.
The latter does not follow from the uniform
regularity of the auxiliary graphs, since a smooth
limiting graph may contain vertical cylindrical
regions.

We  address the first difficulty by Lorentzian
distance comparison and the second by combining
the stationary measure estimates of
Proposition~\ref{prop:stat} with an evolution
identity for the regularized optical equation. In fact, the argument gives more than a solution
of the scalar optical equation. It recovers the
full tensor equation
\[
    D^2F=W_FK,
    \qquad
    W_F=(1+|DF|_h^2)^{1/2},
\]
together with the vanishing of the Ricci contraction
in the associated timelike direction.

Throughout this section, we work on a fixed Gaussian
normal neighbourhood of a smooth compact spacelike
Cauchy hypersurface, parametrized by $s\in I$.
All uniform constants may depend on the geometry
of this neighbourhood, but are independent of
$\tau$ and $s$.

\subsection{Evolution of the regularized optical equation}
\label{sec:time-evolution}

Let $G=G_{\tau,s}$ be the smooth family of solutions
of \eqref{eq:reg}, and recall that $u=\tau G$.
Associated with $G$ is the future-directed unit
timelike vector
\[
    V=W\nu-DG.
\]
As in \eqref{eq:raychaudhuri}, we define the geometric defect by
\[
    Q=
    |D^2G-WK|_{\bar h}^2+\Ric_g(V,V).
\]
By the optical restriction identity
\eqref{eq:restriction}, the first term is the
squared norm of the spacetime Hessian of a local
unit timelike eikonal extension of $G$.
The timelike convergence condition
\eqref{eq:tcc} ensures that both terms in $Q$
are nonnegative.

The significance of this quantity is that its
vanishing gives precisely the tensor calibration
that we seek. The following evolution identity
relates $Q$ to the variation of the scalar
quantity $u$ in Gaussian normal time.

For the physical linearization $L=DB_K(G)$,
we introduce the normalized resolvent
\[
    \Res_\tau=\tau(\tau-L)^{-1}.
\]
The maximum principle gives positivity of
$\Res_\tau$, and $L1=0$ implies $\Res_\tau1=1$.

\begin{lemma}[Evolution of the optical quantity]
\label{lem:evol}
Under the timelike convergence condition
\eqref{eq:tcc}, the regularized family
\eqref{eq:reg} satisfies
\begin{equation}\label{eq:evol}
\begin{aligned}
    \partial_su
    &=
    \tau(W-\Res_\tau\beta)
    +\Res_\tau(\beta Q)\\
    &\geq
    \Res_\tau(\beta Q)
    \geq0.
\end{aligned}
\end{equation}
In particular, the optical quantity $u=\tau G$
is nondecreasing in Gaussian normal time.
\end{lemma}

\begin{proof}
Fix a receiving hypersurface $\Sigma_s$.
By Lemma~\ref{lem:eikonal}, the function
$G=G_{\tau,s}$ admits a local unit timelike
eikonal extension $T$, with
\[
    \partial_sT=W
\]
on the chosen hypersurface.

We distinguish this local extension from
the actual family of regularized solutions.
The former satisfies the eikonal equation
in a spacetime neighbourhood, whereas the
latter satisfies the regularized optical
equation on each hypersurface.

By Proposition~\ref{prop:restriction}
and the Raychaudhuri identity
\eqref{eq:raychaudhuri},
\[
    \Box_gT=B_KG,
    \qquad
    V(\Box_gT)=Q
\]
on $\Sigma_s$.
Writing $\dot B_K$ for the derivative of
the coefficients of $B_K$ at fixed spatial
function, and using $V=W\partial_s-DG$,
we obtain
\[
    Q
    =
    W\bigl(\dot B_K(G)+LW\bigr)
    -DG(u).
\]
Multiplication by $\beta=W^{-1}$ gives
\[
    \dot B_K(G)+LW
    =
    \beta Q+P(u),
\]
and since $u=\tau G$ and $P(G)=W-\beta$,
this becomes
\[
    \dot B_K(G)+LW
    =
    \beta Q+\tau(W-\beta).
\]
On the other hand, differentiation of the
actual regularized equation \eqref{eq:reg}
with respect to $s$ gives
\[
    \dot B_K(G)+L\partial_sG
    =
    \tau\partial_sG,
\]
and subtracting the two identities yields
\[
    (\tau-L)(\partial_sG-W)
    =
    \beta Q-\tau\beta.
\]
Applying $\Res_\tau$ and recalling that
$\partial_su=\tau\partial_sG$, we conclude that
\[
    \partial_su
    =
    \tau(W-\Res_\tau\beta)
    +\Res_\tau(\beta Q).
\]

Finally, $0<\beta\leq1\leq W$.
Positivity of the resolvent and the identity $\Res_\tau1=1$
therefore imply $W-\Res_\tau\beta\geq0$.
Since $Q\geq0$, this proves \eqref{eq:evol}.
\end{proof}

The evolution identity \eqref{eq:evol} is a
pointwise comparison between the variation of
the regularized optical equation and the full
geometric defect. It does not require the
existence of a global eikonal potential.

We now make use of the stationary comparison
established in Section~\ref{sec:stat}. First,we write 
\[
    \dd\pi_{\tau,s}=\rho_{\tau,s}\,\dd V_{h_s}
\]
for the stationary probability measure of $L$
on the receiving hypersurface.

\begin{lemma}[Stationary balance]
\label{lem:stationary-balance}
At each fixed $\tau>0$ and $s\in I$, we have
\begin{equation}\label{eq:energy-fixed-time}
    \int_\Sigma\partial_su\,\dd\pi_{\tau,s}
    =
    \tau\int_\Sigma(W-\beta)\,\dd\pi_{\tau,s}
    +
    \int_\Sigma\beta Q\,\dd\pi_{\tau,s}.
\end{equation}
In particular,
\[
    \int_\Sigma\beta Q\,\dd\pi_{\tau,s}
    \leq
    \int_\Sigma\partial_su\,\dd\pi_{\tau,s}.
\]
\end{lemma}

\begin{proof}
For a smooth function $f$, put $v=\Res_\tau f$.
Then
\[
    v-\tau^{-1}Lv=f.
\]
By stationarity,
$\int_\Sigma Lv\,\dd\pi_{\tau,s}=0$.
Consequently,
\[
    \int_\Sigma\Res_\tau f\,\dd\pi_{\tau,s}
    =
    \int_\Sigma f\,\dd\pi_{\tau,s}.
\]
Integration of \eqref{eq:evol} against
$\dd\pi_{\tau,s}$ gives
\eqref{eq:energy-fixed-time}.
The inequality follows from $W\geq\beta$.
\end{proof}

The stationary measure thus removes the resolvent
from the evolution equation and gives direct
integral control of the geometric defect.
All integrations in Lemma~\ref{lem:stationary-balance}
are performed at a fixed receiving time.
In particular, no differentiation of the
stationary density with respect to physical
time is required.

\medskip
\noindent\textbf{Stationary resolvent and general lapse.}
\label{sec:res-inequality}
\begin{lemma}[Stationary resolvent inequality]\label{lem:res}
Let $L$ be the diffusion of Lemma~\ref{lem:fixed-diffusion} with stationary probability $\dd\pi$, and let $R_\tau=\tau(\tau-L)^{-1}$, $\tau>0$. For real smooth $f$,
\begin{equation}\label{eq:res}
 \int fR_\tau f\,\dd\pi\geq\left(\int f\,\dd\pi\right)^2.
\end{equation}
\end{lemma}
\begin{proof}
Put $v=R_\tau f$. Then $f=v-\tau^{-1}Lv$ and stationarity gives $\int v\,\dd\pi=\int f\,\dd\pi$. By the product rule and the energy identity in \eqref{eq:diffusion-product},
\[
 \int fv\,\dd\pi=\int v^2\,\dd\pi+\tau^{-1}\int a(\dd v,\dd v)\,\dd\pi\geq\left(\int v\,\dd\pi\right)^2.
\]
This does not assume reversibility.
\end{proof}
For an orthogonal temporal splitting $g=-N^2\dd t^2+h_t$, set $u=\tau G_{\tau,t}$ and let $L=DB_t(G_{\tau,t})$. The local eikonal extension has time derivative $NW$, while its geodesic field is $(W/N)\partial_t-DG$. The restriction and evolution identities therefore give
\[
 \dot B_t(G)+L(NW)=N\beta Q+NP(u).
\]
On differentiating the actual family, $\dot B_t(G)+L\partial_tG=\tau\partial_tG$. Since $P(u)=\tau(W-\beta)$, subtraction yields
\[
 (\tau-L)(\partial_tG-NW)=N\beta Q-\tau N\beta.
\]
Consequently
\[
 \partial_tu=\tau\bigl(NW-\mathcal R_\tau(N\beta)\bigr)+\mathcal R_\tau(N\beta Q).
\]
For $N=1$ the first term is nonnegative, as in \eqref{eq:evol}. For a spatially varying lapse its sign does not follow from positivity and preservation of constants alone. This is why the monotonicity and time-selection argument is carried out in Gaussian normal time.

\subsection{Lorentzian distance comparison and vanishing capillarity}
\label{sec:distance}

We next use timelike completeness to control the
magnitude of $u=\tau G$.

The argument is based on comparison with the
Lorentzian distance to a distant compact Cauchy
hypersurface. These distance functions need not
be smooth, and their spatial gradients need not
be uniformly bounded as the comparison
hypersurfaces recede. We therefore work with smooth upper supports
obtained by shortening maximizing timelike
geodesics. The resulting comparison will also
be used in the analysis of Cauchy Busemann
functions in Section~\ref{sec:splitting}.

\begin{lemma}[Shortened-distance support comparison]
\label{lem:distance-support}
Assume the timelike convergence condition
\eqref{eq:tcc}. Let $S$ be a compact subset of
the spacetime and let
\[
    D_S(x)=d(x,S)
\]
be the Lorentzian distance to $S$, where $d$ denotes the spacetime time-separation function.
Suppose $D_S(p)=\ell>0$, and let
$\gamma:[0,\ell]\to M$ be a unit-speed maximizing
timelike geodesic from $p$ to $S$.

For $0<\eps<\ell$, set
    $q_\eps=\gamma(\ell-\eps),$ and $
    \ell_\eps=\ell-\eps.$
Then
    $\varphi_\eps(x)
    :=
    -\eps-d(x,q_\eps)$
is a smooth upper support of $-D_S$ in a
neighbourhood of $p$, with past-directed
unit timelike gradient. Moreover,
\begin{equation}\label{eq:distance-support}
    \Box_g\varphi_\eps(p)
    \leq\frac{n}{\ell_\eps}.
\end{equation}
In particular, on any smooth spacelike
hypersurface $\Sigma$ through $p$,
\[
    B_K(\varphi_\eps|_\Sigma)(p)
    \leq\frac{n}{\ell_\eps}.
\]
\end{lemma}

\begin{proof}
The shortened segment from $p$ to $q_\eps$
is uniquely maximizing. Indeed, a second
maximizing geodesic could be concatenated
with the remaining segment of $\gamma$ to
obtain a maximizing curve from $p$ to $S$.
Such a curve cannot have a corner.
Geodesic uniqueness then identifies the two
initial segments.
Furthermore, the endpoints of the shortened
segment are nonconjugate. Otherwise, a
conjugate point would occur in the interior
of the original maximizing segment,
contradicting maximality.

The timelike cut-locus criterion, applied in
the time-reversed spacetime, therefore shows
that
\[
    r(x)=d(x,q_\eps)
\]
is smooth in a neighbourhood of $p$
\cite[Chs.~8--10]{BEE}.
Its gradient is future-directed unit timelike.
By the reverse triangle inequality,
\[
    D_S(x)\geq d(x,q_\eps)+\eps
\]
near $p$, with equality at $p$.
Consequently, $\varphi_\eps=-\eps-r$
is the asserted upper support.

It remains to establish \eqref{eq:distance-support}.
In the time-reversed orientation, parametrize
the shortened segment by
$\eta:[0,\ell_\eps]\to M$, from $q_\eps$ to $p$.
Let $E_1,\dots,E_n$ be parallel orthonormal
spacelike fields perpendicular to $\dot\eta$.
The timelike index lemma, applied to the
comparison fields
\[
    X_a(t)=\frac{t}{\ell_\eps}E_a(t),
\]
gives
\[
    \nabla_g^2r(E_a,E_a)\big|_p
    \geq I_\eta(X_a,X_a),
\]
where the proper-time index form is
\[
    I_\eta(X,X)
    =
    -\int_0^{\ell_\eps}
    \left(
        |D_tX|^2
        -g(R(X,\dot\eta)\dot\eta,X)
    \right)\dd t.
\]
See \cite[Ch.~10]{BEE} and
\cite[Lemma~3.3]{AliasHurtadoPalmer}.

Since the Hessian of $r$ annihilates its
timelike gradient, summing the inequalities
over the orthonormal spacelike fields gives
\[
    \Box_gr(p)
    \geq
    -\frac n{\ell_\eps}
    +
    \int_0^{\ell_\eps}
    \left(\frac t{\ell_\eps}\right)^2
    \Ric_g(\dot\eta,\dot\eta)\,\dd t.
\]
The timelike convergence condition implies
$\Box_gr(p)\geq-n/\ell_\eps$,
and hence \eqref{eq:distance-support}.

Finally, since $\varphi_\eps$ satisfies the
unit timelike eikonal equation near $p$,
Proposition~\ref{prop:restriction} gives
\[
    B_K(\varphi_\eps|_\Sigma)(p)
    =
    \Box_g\varphi_\eps(p).
\]
This proves the last assertion.
\end{proof}

We emphasize that Lemma~\ref{lem:distance-support}
uses only a single shortened maximizing
geodesic at the point of contact. No uniform
regularity of the family of distance functions
is required.

We now apply the comparison to the regularized
optical equation.

\begin{lemma}[Vanishing capillarity]
\label{lem:cap}
Under two-sided timelike completeness and the
timelike convergence condition \eqref{eq:tcc},
the regularized solutions satisfy
\begin{equation}\label{eq:cap}
    \lim_{\tau\downarrow0}
    \sup_{s\in I}
    \|\tau G_{\tau,s}\|_\infty
    =0.
\end{equation}
\end{lemma}

\begin{proof}
Fix $R>0$.
By future timelike completeness, the future
unit normal geodesics starting on the compact
Gaussian normal neighbourhood exist through
proper time $R$.
Their endpoints form a compact set.

Choose a smooth compact Cauchy temporal
hypersurface $S_R^+$ lying at a temporal
level greater than that of every point of
this endpoint set and of the receiving
neighbourhood.
Extending the normal segments by future
timelike curves to $S_R^+$ gives
\[
    D_R(x):=d(x,S_R^+)\geq R
\]
throughout the receiving neighbourhood.
Global hyperbolicity and compactness of
$S_R^+$ imply that $D_R$ is continuous
and bounded on this neighbourhood.

Fix $\tau$ and $s$, and choose a maximum
point $p$ of
\[
    G_{\tau,s}+D_R|_{\Sigma_s}.
\]
Let $\gamma$ be a maximizing timelike geodesic
from $p$ to $S_R^+$, of length
$\ell=D_R(p)\geq R$.
By Lemma~\ref{lem:distance-support},
there is a smooth upper support
$\varphi_\eps$ of $-D_R$ at $p$ satisfying
\[
    B_K(\varphi_\eps|_{\Sigma_s})(p)
    \leq\frac n{\ell-\eps}.
\]
Since $\varphi_\eps\geq-D_R$, with
equality at $p$, the function
$G_{\tau,s}-\varphi_\eps|_{\Sigma_s}$
has a local maximum at $p$.
Consequently, their gradients agree and
\[
    D^2G_{\tau,s}(p)
    \leq D^2(\varphi_\eps|_{\Sigma_s})(p).
\]
The optical operator is elliptic, and its
coefficients agree at the common gradient.
It follows from \eqref{eq:reg} that
\[
    \tau G_{\tau,s}(p)
    =
    B_KG_{\tau,s}(p)
    \leq
    B_K(\varphi_\eps|_{\Sigma_s})(p)
    \leq\frac n{\ell-\eps}.
\]
Letting $\eps\downarrow0$ gives
$\tau G_{\tau,s}(p)\leq n/R$.
By the defining maximality of $p$,
\[
    \max_{\Sigma_s}G_{\tau,s}
    \leq
    G_{\tau,s}(p)
    +\osc_{\Sigma_s}D_R,
\]
and we therefore obtain
\[
    \tau\max_{\Sigma_s}G_{\tau,s}
    \leq
    \frac nR+\tau\osc_{\Sigma_s}D_R.
\]

Since for fixed $R$, the oscillation of $D_R$
is uniformly bounded on the compact
receiving neighbourhood, we thus have
\[
    \limsup_{\tau\downarrow0}
    \sup_{s\in I}
    \tau\max_{\Sigma_s}G_{\tau,s}
    \leq\frac nR,
\]
and finally, sending $R\to\infty$ gives the required
upper bound.

The lower bound follows by time reversal.
Indeed, we have $B_{-K}(-G)=-B_KG,$
and past timelike completeness permits the
same argument with distant past Cauchy
hypersurfaces.
Combining the two bounds proves
\eqref{eq:cap}.
\end{proof}

The order of the limits in this argument is
important. We first send $\tau\to0$ while
keeping the comparison hypersurface fixed,
and only afterwards let it recede to infinity.
Thus no uniform bound for the oscillations
of the distant Lorentzian distance functions
is needed.

The estimate \eqref{eq:cap}, however,  stil does not
give compactness of the functions $G_{\tau,s}$
modulo constants. Their gradients and height
oscillations may still diverge. To exclude
this possibility, we return to the stationary
measure estimates.

\subsection{Stationary measures and the weighted geometric defect}
\label{sec:retention}

Recall from Proposition~\ref{prop:stat} that
the stationary density of the physical
linearization satisfies
\[
    \rho\asymp\frac{m_\tau}{Z_\tau},
    \qquad
    m_\tau=\beta e^{\tau G^2/2},
    \qquad
    Z_\tau=\int_\Sigma m_\tau\,\dd V_h,
\]
where the comparison constants are uniform.
The exponential factor in $m_\tau$ need not
remain bounded as $\tau\to0$. In particular,
vanishing capillarity does not imply
$\tau\|G\|_\infty^2\to0$.

We therefore normalize the stationary density
relative to an absolute extremum of $G$.
Write
\[
    M=\|G\|_\infty,
    \qquad
    c=G(p_\tau),
    \qquad
    |c|=M.
\]
The importance of such a point is that
$\beta(p_\tau)=1$, independently of the
behaviour of the angle elsewhere on the
hypersurface.

\begin{lemma}[Stationary density and mass retention]
\label{lem:retention}
For $2\leq n\leq6$, Propositions~\ref{lem:geom} and \ref{prop:stat} give
\begin{equation}\label{eq:stationary-extremum}
    Z_\tau\asymp e^{\tau M^2/2},
    \qquad
    \rho\asymp
    \beta e^{-\tau(M^2-G^2)/2}.
\end{equation}
In particular, $\rho\leq C\beta\leq C$.

Moreover, there exists a physical ball
$U_\tau$ of uniform radius about $p_\tau$
on which the spatial gradient of $G$ is uniformly bounded
and
\begin{equation}\label{eq:retained}
    \int_{U_\tau}\rho\,\dd V_h\geq c_0>0.
\end{equation}
\end{lemma}

\begin{proof}
By Lemma~\ref{lem:cap-geometry}, there is
a physical ball of uniform radius about
$p_\tau$ on which $\beta\geq1/2$ and
$|G-c|\leq C$.
By Lemma~\ref{lem:grad}, we also have
$\tau M\leq U_0$ for a uniform constant
$U_0$.
Since $|c|=M$,
\[
    0\leq
    \frac{\tau}{2}(M^2-G^2)
    \leq
    \tau M|G-c|.
\]
Consequently, on the ball supplied by
Lemma~\ref{lem:cap-geometry},
\[
    m_\tau
    =
    \beta e^{\tau G^2/2}
    \geq
    c_1 e^{\tau M^2/2}.
\]
The uniform lower volume bound for
this ball gives
\[
    Z_\tau\geq c_2e^{\tau M^2/2}.
\]
The opposite inequality follows from
$m_\tau\leq e^{\tau M^2/2}$ on the
whole hypersurface and the uniform
upper bound for its physical volume.
The stationary comparison \eqref{eq:stat}
now gives \eqref{eq:stationary-extremum}.
The resulting positive lower bound for
$\rho$ on the bounded-slope ball proves
\eqref{eq:retained}.
\end{proof}

Lemma~\ref{lem:retention} has two consequences.
First, the stationary measure retains a
uniformly positive amount of mass near an
absolute extremum of $G$.
Second, its upper bound with respect to physical
volume allows us to compare the stationary
balance with the unweighted integral of
$\partial_su$.

To express the resulting estimate, define the weighted defect
\begin{equation}\label{eq:weighted-defect}
    \mathcal D_\tau
    :=
    \int_\Sigma
        \beta^2e^{-\tau(M^2-G^2)/2}
        Q\,\dd V_h.
\end{equation}

\begin{lemma}[Weighted defect estimate]
\label{lem:weighted-defect}
Under the hypotheses of
Lemma~\ref{lem:retention},
\begin{equation}\label{eq:weighted-small}
    \mathcal D_\tau
    \leq
    C\int_\Sigma\partial_su\,\dd V_h.
\end{equation}
\end{lemma}

\begin{proof}
By \eqref{eq:stationary-extremum},
\[
    \beta^2e^{-\tau(M^2-G^2)/2}
    \leq C\beta\rho.
\]
Since $Q\geq0$, the stationary balance
\eqref{eq:energy-fixed-time} gives
\[
    \mathcal D_\tau
    \leq C\int_\Sigma\beta Q\rho\,\dd V_h
    \leq C\int_\Sigma\partial_su\,\rho\,\dd V_h\leq C\int_\Sigma\partial_su\,\dd V_h,
\]
where the last inequality uses
$\rho\leq C$ and $\partial_su\geq0$.
\end{proof}

This is the point at which the stationary
comparison of Section~\ref{sec:stat} enters
the Lorentzian rigidity argument.

The estimate \eqref{eq:weighted-small}
converts small variation of the regularized
optical quantity into small weighted geometric
defect. The remaining difficulty is that the
weight in \eqref{eq:weighted-defect} may
become arbitrarily small where the angle
degenerates or where the height escapes
from the chosen extremum.

We next show that sufficiently small weighted
defect excludes both possibilities.

\subsection{Uniform gradient estimates}
\label{sec:defect-barrier}

The objective of this subsection is to recover
a uniform positive lower bound for $\beta$
from smallness of $\mathcal D_\tau$.

The argument starts at an absolute extremum
of $G$, where $\beta=1$, and propagates the
gradient estimate along physical geodesics.
It is essential that we do not assume a
global gradient bound in estimating the
geometric defect.

For brevity, we shall write
\[
    E_G=D^2G-WK.
\]
The timelike convergence condition then gives
$Q\geq |E_G|_{\bar h}^2$, and the differentiation of
$W=(1+|DG|_h^2)^{1/2}$ yields
\begin{equation}\label{eq:gradient-defect}
    D\log W
    =
    K(P,\cdot)+\beta E_G(P,\cdot).
\end{equation}
Thus, control of the tensor defect gives
control of the logarithmic derivative of
the physical slope.

\begin{lemma}[Gradient recovery from the weighted defect]
\label{lem:gradient-barrier}
Assume the uniform graphical estimates of
Proposition~\ref{lem:geom}, the bound
$\tau M\leq U_0$, and
$Q\geq |D^2G-WK|_{\bar h}^2$.

There exist constants $b_*,\eps_*>0$ such that
\begin{equation}\label{eq:gradient-recovery}
    \mathcal D_\tau<\eps_*
    \quad\Longrightarrow\quad
    \inf_\Sigma\beta\geq b_*,
    \qquad
    \|Q\|_\infty
    \leq C\mathcal D_\tau^{1/(n+1)}.
\end{equation}
The constants are independent of $\tau$
and of the height range of $G$.
\end{lemma}

\begin{proof}
We first obtain a pointwise estimate for $Q$
in regions where the angle is bounded below
and the height remains within a bounded
distance of the chosen extremum.

\medskip
\noindent
\emph{Local recovery of the geometric defect.}
Fix $0<b\leq1$ and $H>0$, and consider the set
\[
    \Omega_{b,H}
    =
    \{x\in\Sigma:
        \beta(x)\geq b,\ |G(x)-c|\leq H\}.
\]
At every point $x\in\Omega_{b,H}$,
the physical Lipschitz estimate for $\beta$
in \eqref{eq:relative} gives a ball of
uniform radius $r_b>0$ on which
$\beta\geq b/2$.
After decreasing $r_b$, the gradient bound
$|DG|\leq2/b$ also gives $|G-c|\leq H+1$
on this ball.

On these neighbourhoods the graph metric
and the physical metric are uniformly
comparable, with constants depending on $b$.
The relation between the graph second
fundamental form and the spatial Hessian is
\[
    II_\Gamma=\beta D_h^2G,
\]
where the graph lift is understood.
The uniform estimates of
Proposition~\ref{lem:geom} therefore give
a physical Hessian bound on these
neighbourhoods.

To control one further derivative, recall
the connection difference
\[
    \bar D_XY-D_XY
    =
    D_h^2G(X,Y)\bar\nabla G.
\]
Differentiating
$D_h^2G=\beta^{-1}II_\Gamma$,
and using the uniform bounds for the
graph covariant derivative of $II_\Gamma$,
the connection difference and $D_h\beta$,
gives a physical third derivative bound.

The smooth background geometry consequently
gives a uniform physical Lipschitz bound
$L_b$ for $Q$ on a smaller ball.
These derivative estimates are local and
use only the positive angle bound on that
ball.
On the same ball, the weight in
\eqref{eq:weighted-defect} satisfies
\[
    \beta^2e^{-\tau(M^2-G^2)/2}
    \geq
    \frac{b^2}{4}e^{-U_0(H+1)}.
\]
If $Q(x)>0$, the Lipschitz bound gives
$Q(y)\geq Q(x)/2$ on a physical ball
about $x$ of radius
\[
    \min\left\{r_b,\frac{Q(x)}{2L_b}\right\},
\]
where we may take $L_b\geq1$.
By the uniform lower volume bounds for
small physical balls, we obtain
\begin{equation}\label{eq:local-defect-recovery}
    \mathcal D_\tau
    \geq
    c_{b,H}Q(x)
    \min\left\{
        r_b,\frac{Q(x)}{2L_b}
    \right\}^{n}.
\end{equation}
The assertion is immediate if $Q(x)=0$.

It follows that, for sufficiently small
$\mathcal D_\tau$, we have
\begin{equation}\label{eq:protected-defect}
    \sup_{\Omega_{b,H}}Q
    \leq
    C_{b,H}\mathcal D_\tau^{1/(n+1)}.
\end{equation}

\medskip
\noindent
\emph{Propagation of the angle bound.}
We now choose $b$ and $H$ so that
$\Omega_{b,H}$ contains the entire
hypersurface.
By \eqref{eq:gradient-defect}, and using
$Q\geq |E_G|_{\bar h}^2$, we have
\begin{equation}\label{eq:logW-defect}
    |D_h\log W|
    \leq
    K_0+W\sqrt Q,
    \qquad
    K_0=\|K\|_\infty.
\end{equation}
Indeed, we have $|P|_{\bar h}\leq W$, and a physical
unit vector has graph norm at most $W$.

Let $D_0$ be a uniform upper bound for the
physical diameters of the receiving
hypersurfaces. Choose
\[
    b_*=\frac12e^{-(K_0+1)D_0},
    \qquad
    H_*=\frac{2(D_0+1)}{b_*}.
\]
By \eqref{eq:protected-defect}, there
exists $\eps_*>0$ such that
$\mathcal D_\tau<\eps_*$ implies
\[
    Q\leq b_*^2
    \qquad\text{on }\Omega_{b_*,H_*}.
\]
On this set, $W\leq b_*^{-1}$, and
\eqref{eq:logW-defect} therefore gives
\[
    |D_h\log W|\leq K_0+1.
\]

Let $\gamma$ be a physical minimizing
geodesic from $p_\tau$ to an arbitrary
point $x\in\Sigma$.
At its initial point, $W=1$ and $G=c$.
Until a possible first exit from
$\Omega_{b_*,H_*}$, integrating gives
\[
    W(\gamma(t))
    \leq
    e^{(K_0+1)D_0}
    =
    \frac1{2b_*}.
\]
Consequently, this gives
$    \beta(\gamma(t))\geq2b_*.$
On the same portion of the geodesic,
the spatial gradient bound gives
\[
    |G(\gamma(t))-c|
    \leq\frac{D_0}{b_*}
    <H_*.
\]
Both inequalities are strict relative
to the defining bounds of
$\Omega_{b_*,H_*}$, and 
a first exit is therefore impossible.

Since every point of the connected compact
hypersurface can be joined to $p_\tau$ by
such a geodesic, we conclude that
\[
    \Omega_{b_*,H_*}=\Sigma.
\]
The lower angle bound and the global
defect estimate \eqref{eq:gradient-recovery}
now follow from
\eqref{eq:protected-defect}.
\end{proof}

The essential feature of Lemma~\ref{lem:gradient-barrier}
is that the local pointwise estimates are obtained
before the global slope bound. The propagation
argument then excludes the regions in which
the weight in \eqref{eq:weighted-defect}
could have become small.

In particular, sufficiently small weighted
defect gives not merely a locally graphical
limit near an extremum, but a uniform bound
for the spatial gradient on the entire
hypersurface. We note that the argument uses the stronger inequality
$Q\geq|E_G|_{\bar h}^2$, supplied by timelike
convergence, rather than nonnegativity of
$Q$ alone.

\subsection{Passage to the unregularized optical equation}
\label{sec:calibration}

We will now  combine the
vanishing-capillarity estimate with the
physical-time evolution.
The evolution identity \eqref{eq:evol} shows that $u$ is
nondecreasing in Gaussian normal time,
while Lemma~\ref{lem:cap} shows that its
magnitude converges uniformly to zero.
We shall use these two facts to select
receiving hypersurfaces on which the
integral of $\partial_su$ is small.

\begin{lemma}[Selection of receiving hypersurfaces]
\label{lem:time-selection}
Let $\Sigma_0$ be the central hypersurface
of the fixed Gaussian normal neighbourhood.
There exist sequences $\tau_j\downarrow0$
and $s_j\to0$ such that
\begin{equation}\label{eq:selected-time}
    \int_\Sigma
        \partial_su_{\tau_j,s_j}\,
        \dd V_{h_{s_j}}
    \longrightarrow0.
\end{equation}
\end{lemma}

\begin{proof}
Choose $\eps_j\downarrow0$ so that
$[-\eps_j,\eps_j]\subset I$.
By \eqref{eq:cap}, we may choose
$\tau_j\downarrow0$ with
\[
    \sup_{s\in I}
    \|u_{\tau_j,s}\|_\infty
    \leq\eps_j^3.
\]
Using the fixed reference volume measure
$\dd V_{h_0}$ gives the bound 
\[
    \int_{-\eps_j}^{\eps_j}
    \int_\Sigma
        \partial_su_{\tau_j,s}\,
        \dd V_{h_0}\dd s
=
    \int_\Sigma
        \bigl(
            u_{\tau_j,\eps_j}
            -u_{\tau_j,-\eps_j}
        \bigr)\dd V_{h_0}
\leq
    2\eps_j^3\Vol_{h_0}(\Sigma).
\]
By \eqref{eq:evol}, the integrand is
nonnegative, and the uniform equivalence of
the volume measures $\dd V_{h_s}$ and
$\dd V_{h_0}$ therefore implies
\[
    \int_{-\eps_j}^{\eps_j}
    \int_\Sigma
        \partial_su_{\tau_j,s}\,
        \dd V_{h_s}\dd s
    \leq C\eps_j^3.
\]
Averaging over the interval of length
$2\eps_j$, we find
$s_j\in[-\eps_j,\eps_j]$ that satisfies
\[
    \int_\Sigma
        \partial_su_{\tau_j,s_j}\,
        \dd V_{h_{s_j}}
    \leq C\eps_j^2,
\]
thereby proving \eqref{eq:selected-time}.
\end{proof}

Combining Lemma~\ref{lem:time-selection}
with the weighted defect estimate
\eqref{eq:weighted-small}, we obtain a
sequence of regularized solutions on
hypersurfaces converging to $\Sigma_0$
for which $\mathcal D_{\tau_j}\to0$.

\begin{proposition}[Global optical solvability and tensor calibration]
\label{prop:global}
Assume the Bartnik hypotheses in spatial dimensions $2\leq n\leq6$. On the fixed compact Gaussian normal neighbourhood, Proposition~\ref{lem:geom} gives the uniform graph estimates and Theorem~\ref{thm:channel-comparison} gives the stationary comparison \eqref{eq:stat}.
Then on the central smooth compact spacelike
Cauchy hypersurface $\Sigma$ there exists
a smooth function $F$ satisfying
\begin{equation}\label{eq:tensor}
\begin{gathered}
    D^2F=W_FK,
    \qquad
    W_F=(1+|DF|_h^2)^{1/2},\\
    \Ric_g(V_F,V_F)=0,
    \qquad
    V_F=W_F\nu-DF.
\end{gathered}
\end{equation}
In particular,
\begin{equation}\label{eq:zero-optical}
    B_KF=0
    \qquad\text{on }\Sigma.
\end{equation}
\end{proposition}

\begin{proof}
Use the Gaussian normal neighbourhood on which the estimates hold, and apply
Lemma~\ref{lem:time-selection}.
For the selected regularized solutions,
write
\[
    G_j=G_{\tau_j,s_j},
    \qquad
    \beta_j=(1+|DG_j|_{h_{s_j}}^2)^{-1/2},
\]
and denote the corresponding geometric
defects by $Q_j$. By \eqref{eq:weighted-small}
and \eqref{eq:selected-time}, we have 
    $\mathcal D_{\tau_j}\rightarrow0,$ and 
Lemma~\ref{lem:gradient-barrier} therefore
gives, for sufficiently large $j$,
\[
    \inf_\Sigma\beta_j\geq b_*>0,
    \qquad
    \|Q_j\|_\infty\longrightarrow0.
\]

Choose now an absolute extremum $p_j$ of $G_j$
and set $c_j=G_j(p_j)$.
The functions
\[
    F_j=G_j-c_j
\]
have uniformly bounded spatial gradients, and since the physical diameters of the
receiving hypersurfaces are uniformly
bounded, the functions $F_j$ themselves
are uniformly bounded.

The optical operator is invariant under
addition of constants, so
\[
    B_{K_{s_j}}F_j
    =
    \tau_jG_j.
\]
By Lemma~\ref{lem:cap}, the right-hand
side converges uniformly to zero. The positive lower angle bound allows us
to transfer the smooth graphical estimates
of Proposition~\ref{lem:geom} to physical
coordinate charts.
Equivalently, the equations for $F_j$ are
now uniformly elliptic, and the derivative
bounds follow by elliptic bootstrapping.

After passing to a subsequence, $F_j$
converges smoothly to a global function
$F$ on $\Sigma_0$.
Since $s_j\to0$, the physical metrics,
second fundamental forms and ambient
curvature tensors converge smoothly to
those of the central hypersurface.

Finally, $Q_j\to0$ uniformly, and both
terms in
\[
    Q_j
    =
    |D^2F_j-W_jK_{s_j}|_{\bar h_j}^2
    +\Ric_g(V_j,V_j)
\]
are nonnegative.
Passing to the limit therefore yields both identities
in \eqref{eq:tensor}.
Taking the trace with respect to
$\bar h_F=h+\dd F\otimes\dd F$ gives
\eqref{eq:zero-optical}.
\end{proof}

Proposition~\ref{prop:global} recovers the
tensorial information lost in passing from
the spacetime Hessian to the scalar optical
equation. The stationary measures are the
mechanism by which the physical-time
evolution detects the geometric defect
despite degeneration of the regularized
elliptic operators.
For the splitting argument that follows,
however, we shall see that the weaker conclusion
\eqref{eq:zero-optical} is sufficient.

In the next section, we shall compare a
smooth global solution of $B_KF=0$ on a
single compact Cauchy hypersurface with
the future and past Cauchy Busemann
functions. The shortened-distance support
comparison of Lemma~\ref{lem:distance-support}
will supply the optical inequalities for
their spatial traces.
We shall show that the existence of the
global optical potential forces these
traces to be finite and to agree with
$F$ up to additive constants. This will
give a complete timelike line and hence
the Lorentzian product decomposition.

\section{Cauchy Busemann functions and Lorentzian splitting}
\label{sec:splitting}

In Proposition~\ref{prop:global}, we obtained a smooth
global function $F$ on a compact spacelike Cauchy
hypersurface $\Sigma$ satisfying the tensor calibration
\eqref{eq:tensor} and, in particular, the unregularized
optical equation
\[
    B_KF=0.
\]
We shall now show that the existence of such an optical
potential forces the spacetime to split.

The connection between the optical equation and the
global causal geometry is provided by the future and
past Cauchy Busemann functions. We shall prove that
their restrictions to $\Sigma$ agree with $F$ up to
additive constants. In particular, both restrictions
are finite everywhere on $\Sigma$.

The resulting identification of the Busemann traces
will allow us to construct complete timelike lines
through the points of $\Sigma$, with initial directions
determined by the optical potential.

The argument in this section is dimension-independent.
The dimension restriction enters only through the first regularization and its full-boundary estimates; the final section gives the Plateau construction.

\subsection{Cauchy Busemann functions}
\label{sec:cauchy-busemann}

We use Cauchy Busemann functions associated with the
Lorentzian distance levels of a compact spacelike
Cauchy hypersurface; see also \cite{MinguzziBusemann}.
We first establish the properties of these levels
needed for our optical comparison.

Write $d$ for the Lorentzian distance and define
\[
    r_\Sigma^+(x)=d(\Sigma,x),
    \qquad x\in J^+(\Sigma).
\]
For $R>0$, set
\[
    S_R^+
    =
    \{x\in J^+(\Sigma):r_\Sigma^+(x)=R\}.
\]
The past distance function and its levels are
defined analogously by
\[
    r_\Sigma^-(x)=d(x,\Sigma),
    \qquad
    S_R^-=\{x:r_\Sigma^-(x)=R\}.
\]

\begin{lemma}[Compactness of Cauchy distance levels]
\label{lem:busemann-levels}
Assume global hyperbolicity, compactness of $\Sigma$
and two-sided timelike completeness. Then the
distance sublevel sets
\[
    \{x\in J^\pm(\Sigma):r_\Sigma^\pm(x)\leq R\}
\]
are compact for every finite $R$.

Moreover, $r_\Sigma^+$ diverges along every
future-inextendible causal curve after it crosses
$\Sigma$, and $r_\Sigma^-$ has the corresponding
property toward the past.

In particular, $S_R^\pm$ are compact Cauchy sets,
although they need not be smooth hypersurfaces.
\end{lemma}

\begin{proof}
We prove the future assertion, the past assertion
being obtained by time reversal.

By global hyperbolicity and compactness of $\Sigma$,
every point $x\in I^+(\Sigma)$ can be joined to
$\Sigma$ by a maximizing timelike geodesic.
The first variation of proper time shows that
such a geodesic starts orthogonally to $\Sigma$.

Consequently,
\[
    \{x\in J^+(\Sigma):r_\Sigma^+(x)\leq R\}
    \subseteq
    \exp^\perp(\Sigma\times[0,R]),
\]
where $\exp^\perp$ denotes the future unit normal
exponential map.

By timelike completeness, the normal exponential
map is defined on the entire compact set
$\Sigma\times[0,R]$. Its image is therefore
compact. Continuity of Lorentzian distance and
closedness of $J^+(\Sigma)$ show that the sublevel
set on the left is closed, hence compact.

The reverse triangle inequality implies that
$r_\Sigma^+$ is nondecreasing along future-directed
causal curves. It is strictly increasing along
nonconstant causal segments in $I^+(\Sigma)$.
Indeed, equality along such a segment would make
its concatenation with a maximizing timelike
geodesic from $\Sigma$ a maximizing causal curve,
which must be a smooth timelike geodesic.
This excludes a nontrivial null segment, while
strict increase along timelike segments follows
directly from the reverse triangle inequality.

If $r_\Sigma^+$ remained bounded along a
future-inextendible causal curve after crossing
$\Sigma$, the remaining portion of that curve
would be contained in a compact distance
sublevel set. This contradicts causal
nonimprisonment in a globally hyperbolic
spacetime.

Thus $r_\Sigma^+$ increases from zero to infinity
along every future-inextendible causal curve
issuing from $\Sigma$. Every inextendible causal
curve therefore meets each $S_R^+$ exactly once.
Compactness of the level follows from that of
the corresponding sublevel set.
\end{proof}

For sufficiently large $R$, the future and past
Cauchy Busemann approximations are given by
\[
    b_R^+(x)=R-d(x,S_R^+),
    \qquad
    b_R^-(x)=d(S_R^-,x)-R.
\]
In particular, both are defined and finite on
the original compact hypersurface $\Sigma$.

For convenience, we use the nonnegative
functions
\begin{equation}\label{eq:busemann-approximations}
    f_R^+(x)=R-d(x,S_R^+),
    \qquad
    f_R^-(x)=R-d(S_R^-,x),
    \qquad x\in\Sigma.
\end{equation}

Their extended limits define the spatial traces
of the signed Cauchy Busemann functions:
\begin{equation}\label{eq:busemann-traces}
    b^+|_\Sigma=\lim_{R\to\infty}f_R^+,
    \qquad
    b^-|_\Sigma=-\lim_{R\to\infty}f_R^-.
\end{equation}

We do not assume that these limits are finite
everywhere.

\begin{lemma}[Monotonicity and normalization]
\label{lem:busemann-monotone}
The functions $f_R^\pm$ are continuous,
nonnegative and nondecreasing with respect to
$R$. Moreover,
\[
    \min_\Sigma f_R^\pm=0.
\]
Consequently, their extended limits
\[
    f^\pm=\lim_{R\to\infty}f_R^\pm
\]
are lower semicontinuous and satisfy
\[
    \min_\Sigma f^\pm=0.
\]
In particular, each limit is finite at some
point of $\Sigma$.
\end{lemma}

\begin{proof}
Continuity follows from global hyperbolicity
and compactness of the distance levels.

For $x\in\Sigma$ and $y\in S_R^+$,
we have $d(x,y)\leq d(\Sigma,y)=R$.
Taking the maximum over $y\in S_R^+$ gives
$f_R^+(x)\geq0$.

Conversely, choose a point $y\in S_R^+$ and
a maximizing geodesic from $\Sigma$ to $y$.
If $p\in\Sigma$ is its initial point, then
$d(p,y)=R$, whence $f_R^+(p)=0$.

Now let $S>R$. A maximizing geodesic from
$x\in\Sigma$ to $S_S^+$ crosses $S_R^+$
at some point $q$.
If $y$ is its terminal point, then
\[
    R+d(q,y)
    \leq d(\Sigma,y)=S.
\]
Thus its remaining length after crossing
$S_R^+$ is at most $S-R$, and
\[
    d(x,S_S^+)
    \leq d(x,S_R^+)+S-R.
\]
Equivalently, $f_S^+(x)\geq f_R^+(x)$.

The assertions for $f_R^-$ follow by time
reversal.

The monotone limits are lower semicontinuous.
Furthermore, the zero sets
\[
    Z_R^\pm=\{x\in\Sigma:f_R^\pm(x)=0\}
\]
are nonempty compact sets, decreasing as
$R$ increases. Compactness of $\Sigma$ gives
\[
    \bigcap_{j=1}^\infty Z_j^\pm\neq\varnothing.
\]
At every point in the corresponding intersection
the monotone limit is zero.
\end{proof}

Lemma~\ref{lem:busemann-monotone} gives a finite
point for each Busemann trace without requiring
the construction of a limiting calibrated ray.
The difficulty is to extend this finiteness to
the entire hypersurface.

We shall obtain this from the optical equation.

\subsection{Optical inequalities for the Busemann traces}
\label{sec:busemann-optical}

The distance comparison in
Lemma~\ref{lem:distance-support} supplies the
connection between the Lorentzian distance
functions and the spatial optical operator.

We first establish an approximate optical
inequality for the finite-distance functions
$f_R^+$. The error will tend uniformly to zero
as the distance levels recede.

Put
\[
    \ell_R^+
    =
    \inf_{x\in\Sigma}d(x,S_R^+),
    \qquad
    \ell_R^-
    =
    \inf_{x\in\Sigma}d(S_R^-,x).
\]

\begin{lemma}[Uniform divergence of comparison distances]
\label{lem:busemann-distance-divergence}
Under two-sided timelike completeness,
\[
    \ell_R^\pm\longrightarrow\infty
    \qquad\text{as }R\to\infty.
\]
\end{lemma}

\begin{proof}
Fix $T>0$. The future unit normal geodesics
starting from $\Sigma$ exist through proper
time $T$, and their endpoints form a compact
set $E_T$.

Choose
\[
    R>\max_{E_T}r_\Sigma^+.
\]
By Lemma~\ref{lem:busemann-levels}, a future
timelike extension from any point of $E_T$
meets $S_R^+$.

Concatenating the original length-$T$ normal
segment with this extension gives
\[
    d(x,S_R^+)\geq T
    \qquad\text{for every }x\in\Sigma.
\]
Thus $\ell_R^+\geq T$ for all sufficiently
large $R$. Since $T$ was arbitrary,
$\ell_R^+\to\infty$.

The past assertion is analogous.
\end{proof}

\begin{lemma}[Optical inequality for the extended Busemann trace]
\label{lem:busemann-viscosity}
Assume the Bartnik hypotheses.
If $\varphi$ is a smooth lower test of
$b^+|_\Sigma$ at a point $p$ where $b^+$ is
finite, then
\begin{equation}\label{eq:busemann-future-optical}
    B_K\varphi(p)\leq0.
\end{equation}
Similarly, if $\psi$ is a smooth upper test
of $b^-|_\Sigma$ at a finite point $p$, then
\begin{equation}\label{eq:busemann-past-optical}
    B_K\psi(p)\geq0.
\end{equation}
\end{lemma}

\begin{proof}
We first prove the approximate inequality for
$f_R^+$.

Let $\varphi$ be a smooth lower test of $f_R^+$
at $p\in\Sigma$, and choose a unit-speed
maximizing timelike geodesic from $p$ to $S_R^+$
of length $\ell=d(p,S_R^+)$.

For sufficiently large $R$, Lemma~
\ref{lem:busemann-distance-divergence} ensures
that $\ell>0$. Shorten the geodesic by a
proper-time amount $\eps>0$ and denote its
new terminal point by $q_\eps$.

By Lemma~\ref{lem:distance-support}, the function
\[
    U_{R,\eps}(x)
    =
    R-\eps-d(x,q_\eps)
\]
is a smooth upper support of the Busemann
approximation at $p$, and
\[
    \Box_gU_{R,\eps}(p)
    \leq\frac{n}{\ell-\eps}.
\]

On the spatial hypersurface we have
\[
    \varphi
    \leq f_R^+
    \leq U_{R,\eps}|_\Sigma,
\]
with equality at $p$. Thus the gradients of
$\varphi$ and $U_{R,\eps}|_\Sigma$ coincide
at $p$, while their Hessians satisfy
\[
    D^2\varphi(p)
    \leq D^2(U_{R,\eps}|_\Sigma)(p).
\]

By ellipticity of $B_K$ and the optical
restriction identity \eqref{eq:restriction},
\[
    B_K\varphi(p)
    \leq
    B_K(U_{R,\eps}|_\Sigma)(p)
    =
    \Box_gU_{R,\eps}(p).
\]
Sending $\eps\downarrow0$ gives
\begin{equation}\label{eq:finite-busemann-optical}
    B_K\varphi(p)
    \leq\frac{n}{\ell_R^+}.
\end{equation}

We next pass to the extended limit
$f^+=b^+|_\Sigma$.
Since this function may take the value
$+\infty$, we give the contact argument
explicitly.

Let $\varphi$ be a smooth lower test of $f^+$
at a finite point $p$. In local coordinates,
replace $\varphi$ by
\[
    \widetilde\varphi(x)
    =
    \varphi(x)-|x-p|^4.
\]
This makes the contact strict without changing
the first or second derivatives at $p$.

On a sufficiently small closed coordinate
ball about $p$, choose $p_R$ minimizing
$f_R^+-\widetilde\varphi$.

We claim that $p_R\to p$.
Indeed, along a subsequence with $p_R\to p_*$,
monotonicity and continuity of the finite
approximations imply
\[
    \liminf_{R\to\infty}f_R^+(p_R)
    \geq f^+(p_*).
\]
To see this, fix $R_0$ and use
$f_R^+(p_R)\geq f_{R_0}^+(p_R)$ for
$R\geq R_0$, then let $R_0\to\infty$.

On the other hand, minimality of $p_R$ gives
\[
\begin{aligned}
    (f_R^+-\widetilde\varphi)(p_R)
    &\leq(f_R^+-\widetilde\varphi)(p)\\
    &\leq(f^+-\widetilde\varphi)(p)
    =0.
\end{aligned}
\]
It follows that
$(f^+-\widetilde\varphi)(p_*)\leq0$.
Strictness of the contact forces $p_*=p$.

Thus $p_R$ lies in the interior of the
coordinate ball for sufficiently large $R$.
Adding a constant to $\widetilde\varphi$
gives a lower test of $f_R^+$ at $p_R$.
Since $B_K$ is invariant under addition of
constants, \eqref{eq:finite-busemann-optical}
implies
\[
    B_K\widetilde\varphi(p_R)
    \leq\frac{n}{\ell_R^+}.
\]
Passing to the limit and using
Lemma~\ref{lem:busemann-distance-divergence}
gives \eqref{eq:busemann-future-optical}.

For the past inequality, reverse the
time orientation. The second fundamental
form changes from $K$ to $-K$, and the
future Busemann trace in the reversed
orientation is $-b^-|_\Sigma$.
The identity
\[
    B_{-K}(-G)=-B_KG
\]
then gives \eqref{eq:busemann-past-optical}.
\end{proof}

The inequalities of Lemma~\ref{lem:busemann-viscosity}
have been obtained without assuming that the
Busemann traces are continuous on their finite
domains, or that their spatial gradients exist.

In particular, the argument does not require
uniform Lipschitz estimates for families of
Lorentzian distances to receding Cauchy
hypersurfaces.

\subsection{Rigidity of the Busemann traces}
\label{sec:busemann-rigidity}

We now use the global optical potential
obtained in Proposition~\ref{prop:global}
to establish finiteness of the Busemann
traces throughout $\Sigma$.

The main difficulty is that the optical
operator is not uniformly elliptic over
unbounded gradients. Indeed, its principal
tensor is
\[
    A=h^{-1}
    -
    \frac{DG\otimes DG}{1+|DG|_h^2},
\]
whose smallest eigenvalue relative to $h$
is $(1+|DG|_h^2)^{-1}$.

Nevertheless, comparison with a fixed
smooth optical potential only requires
test functions with bounded gradients.
This observation allows us to prove a
strong comparison principle even when
the function being compared takes the
value $+\infty$.

\begin{lemma}[Extended-valued optical comparison]
\label{lem:extended-optical-comparison}
Let $\Sigma$ be compact and connected, and
let $F$ be a smooth function satisfying
$B_KF\geq0$.

Suppose
\[
    f:\Sigma\longrightarrow
    \mathbb R\cup\{+\infty\}
\]
is lower semicontinuous, finite somewhere,
and satisfies
\[
    B_K\varphi(p)\leq0
\]
for every smooth lower test $\varphi$ at
every finite point $p$ of $f$.

Then there exists a constant $c$ such that
\begin{equation}\label{eq:extended-comparison}
    f=F+c
    \qquad\text{on }\Sigma.
\end{equation}
In particular, $f$ is finite everywhere,
and $B_KF=0$.
\end{lemma}

\begin{proof}
By compactness and lower semicontinuity,
the extended function $f-F$ attains a
finite minimum. Set
\[
    c=\min_\Sigma(f-F),
    \qquad
    w=f-F-c.
\]
Then $w\geq0$, and its zero set
\[
    Z=\{x\in\Sigma:w(x)=0\}
\]
is nonempty and closed.

We derive a uniformly elliptic test
inequality for $w$ on a relatively compact
coordinate neighbourhood.

In local coordinates, write
\[
    B_KG
    =
    a^{ij}(x,\partial G)\partial_{ij}G
    +C(x,\partial G),
\]
where the Christoffel terms are included
in the lower-order expression $C$.

Let $\zeta$ be a smooth lower test of $w$
at a finite point, satisfying
$|\partial\zeta|\leq1$.
Then $F+c+\zeta$ is a lower test of $f$
at that point. Hence
\[
    B_K(F+\zeta)\leq0\leq B_KF.
\]
Subtracting the two optical expressions
gives
\[
\begin{aligned}
    a^{ij}(x,\partial F+\partial\zeta)
        \partial_{ij}\zeta
    \leq{}&
    \bigl(
        a^{ij}(x,\partial F)
        -a^{ij}(x,\partial F+\partial\zeta)
    \bigr)\partial_{ij}F\\
    &+C(x,\partial F)
    -C(x,\partial F+\partial\zeta).
\end{aligned}
\]

Because $F$ is smooth and
$|\partial\zeta|\leq1$, the gradient
arguments remain in a compact set.
The smooth dependence of the coefficients
on the gradient therefore gives
\[
    a^{ij}(x,\partial F+\partial\zeta)
    \partial_{ij}\zeta
    \leq C_0|\partial\zeta|.
\]
The principal tensor is uniformly elliptic
on this compact set of gradient arguments.
Thus, for suitable constants
$0<\lambda\leq\Lambda$, the lower Pucci
operator satisfies
\begin{equation}\label{eq:busemann-pucci}
    \mathcal P^-_{\lambda,\Lambda}
        (\partial^2\zeta)
    -
    C_0|\partial\zeta|
    \leq0.
\end{equation}
Here, for a symmetric matrix $M$ with
eigenvalues $\mu_i$,
\[
    \mathcal P^-_{\lambda,\Lambda}(M)
    =
    \lambda\sum_{\mu_i>0}\mu_i
    +
    \Lambda\sum_{\mu_i<0}\mu_i.
\]

We emphasize that \eqref{eq:busemann-pucci}
is asserted only for lower tests whose
gradients are bounded by one.

Suppose now that $Z\neq\Sigma$.
By connectedness, $Z$ has a boundary
point in $\Sigma$. Choose a coordinate
ball $B_R(y)$ contained in the positive
set of $w$, with its closure contained
in the coordinate neighbourhood, and
tangent to $Z$ at a point $p$.

On the annulus
\[
    R/2\leq|x-y|\leq R,
\]
consider
\[
    \zeta(x)
    =
    \epsilon
    \left(
        e^{-k|x-y|^2}-e^{-kR^2}
    \right).
\]
Writing $r=|x-y|$, the radial and tangential
eigenvalues of its Euclidean Hessian are,
respectively,
\[
    2k\epsilon e^{-kr^2}(2kr^2-1),
    \qquad
    -2k\epsilon e^{-kr^2}.
\]
Choosing $k$ sufficiently large gives
\begin{equation}\label{eq:busemann-strict-barrier}
    \mathcal P^-_{\lambda,\Lambda}
        (\partial^2\zeta)
    -C_0|\partial\zeta|
    >0
\end{equation}
throughout the annulus.

We may then choose $\epsilon>0$ sufficiently
small that $|\partial\zeta|\leq1$ and
$\zeta\leq w$ on the inner sphere.
The latter is possible because $w$ is
lower semicontinuous and strictly positive
on that compact sphere. If $w$ is infinite
there, any finite positive lower bound
may be used.

On the outer sphere, $\zeta=0\leq w$.
If $w-\zeta$ attained a negative minimum
inside the annulus, the minimum would
necessarily occur at a finite point of $w$.
Adding the minimum value to $\zeta$ would
therefore produce a lower test contradicting
\eqref{eq:busemann-pucci} and
\eqref{eq:busemann-strict-barrier}.

Consequently, $w\geq\zeta$ throughout the
annulus.

At the tangent point $p$, we have
$w(p)=\zeta(p)=0$. Moreover, $\zeta\leq0$
just outside the ball, while $w\geq0$.
Thus $\zeta$ itself is a smooth lower test
of $w$ at $p$.

This again contradicts
\eqref{eq:busemann-pucci}, since the strict
inequality \eqref{eq:busemann-strict-barrier}
holds at $p$.

We conclude that $Z=\Sigma$.
Hence $f=F+c$ everywhere, proving
\eqref{eq:extended-comparison}.

Finally, $F+c$ is now a smooth lower test
of $f$ at every point. The optical test
inequality gives $B_KF\leq0$, and the
assumed opposite inequality gives
$B_KF=0$.
\end{proof}

The significance of
Lemma~\ref{lem:extended-optical-comparison}
is that it establishes global finiteness
and rigidity simultaneously. It is not
necessary first to identify the connected
components of the finite domain and then
to continue the comparison across their
boundaries.

We apply it to the optical potential
obtained in Section~\ref{sec:evolution}.

\begin{proposition}[Identification of the Cauchy Busemann traces]
\label{prop:busemann-identification}
Assume the Bartnik hypotheses and suppose
there exists a smooth function $F$ on
$\Sigma$ satisfying $B_KF=0$.

Then the Cauchy Busemann functions have finite
traces on the entire hypersurface, and
\begin{equation}\label{eq:busemann-identification}
    b^+|_\Sigma=F-\min_\Sigma F,
    \qquad
    b^-|_\Sigma=F-\max_\Sigma F.
\end{equation}
In particular,
\begin{equation}\label{eq:busemann-gap}
    b^+|_\Sigma-b^-|_\Sigma
    =
    \osc_\Sigma F.
\end{equation}
Moreover, the convergence of the finite-distance
approximations in \eqref{eq:busemann-traces}
is uniform on $\Sigma$.
\end{proposition}

\begin{proof}
By Lemma~\ref{lem:busemann-monotone},
$b^+|_\Sigma$ is lower semicontinuous,
finite somewhere, and has minimum zero.
By Lemma~\ref{lem:busemann-viscosity},
it satisfies the lower-test optical
inequality required in
Lemma~\ref{lem:extended-optical-comparison}.

Consequently, $b^+|_\Sigma=F+c_+$.
Its normalization gives
$c_+=-\min_\Sigma F$.

In the reversed time orientation,
$-F$ satisfies $B_{-K}(-F)=0$.
Applying the same comparison gives
\[
    -b^-|_\Sigma
    =
    -F+\max_\Sigma F.
\]
This proves \eqref{eq:busemann-identification}
and \eqref{eq:busemann-gap}.

Both limits are now continuous.
Since $f_R^\pm$ are continuous and
monotonically increasing on the compact
hypersurface $\Sigma$, Dini's theorem
gives uniform convergence.
\end{proof}

The identity \eqref{eq:busemann-gap}
also has a direct interpretation in terms
of the proper time between distant past
and future Cauchy levels.

Indeed, every maximizing curve joining
$S_R^-$ to $S_R^+$ crosses $\Sigma$.
Conversely, maximizing segments from
$S_R^-$ to a point of $\Sigma$ and from
that point to $S_R^+$ can be concatenated.
Consequently,
\[
    d(S_R^-,S_R^+)
    =
    \max_{x\in\Sigma}
    \bigl(d(S_R^-,x)+d(x,S_R^+)\bigr).
\]
In terms of the approximations
\eqref{eq:busemann-approximations},
\[
    2R-d(S_R^-,S_R^+)
    =
    \min_{x\in\Sigma}
    \bigl(f_R^+(x)+f_R^-(x)\bigr).
\]
By Proposition~\ref{prop:busemann-identification},
both approximations converge uniformly, and hence
\begin{equation}\label{eq:busemann-deficit}
    \lim_{R\to\infty}
    \bigl(2R-d(S_R^-,S_R^+)\bigr)
    =
    \osc_\Sigma F.
\end{equation}

Thus the oscillation of the optical potential
measures the asymptotic proper-time deficit
between the distant Cauchy levels.

This already relates global optical solvability
to the distance criterion for cosmological
splitting in \cite{MinguzziBusemann}.
We shall instead give a direct construction
of timelike lines from the identified
Busemann traces.

\subsection{Construction of timelike lines and splitting}
\label{sec:one-slice}
\label{sec:busemann-lines}

The uniform convergence in
Proposition~\ref{prop:busemann-identification}
allows us to recover the initial directions
of maximizing timelike rays from the smooth
optical potential.

Rather than taking limits of arbitrary
maximizing geodesics, whose unit timelike
initial velocities need not remain in a
compact set, we construct geodesics through
a weighted distance maximization on $\Sigma$.

The first variation of this maximization
determines their initial velocities in
terms of the gradient of the weight.
This ensures a timelike limit without
requiring a separate exclusion of null
limiting geodesics.

For $p\in\Sigma$, write
\[
    V_F(p)=W_F(p)\nu_p-DF(p),
    \qquad
    W_F=(1+|DF|_h^2)^{1/2}.
\]
This is a future-directed unit timelike
vector. By timelike completeness, it
determines a complete unit-speed
timelike geodesic $\gamma_p:\mathbb R\to M$,
with
\[
    \gamma_p(0)=p,
    \qquad
    \dot\gamma_p(0)=V_F(p).
\]

\begin{lemma}[Future rays from weighted distance maximization]
\label{lem:busemann-weighted-ray}
Under the hypotheses of
Proposition~\ref{prop:busemann-identification},
the future portion of $\gamma_p$ satisfies
\begin{equation}\label{eq:busemann-future-ray}
    F(y)+d(y,\gamma_p(t))
    \leq F(p)+t
\end{equation}
for every $t>0$ and every $y\in\Sigma$
chronologically preceding $\gamma_p(t)$.

In particular, $\gamma_p|_{[0,\infty)}$
is a future timelike ray.
\end{lemma}

\begin{proof}
Fix $p\in\Sigma$. For each sufficiently
large $R$, choose $q_R\in S_R^+$ such that
\[
    d(p,q_R)=d(p,S_R^+).
\]
By the definition of $f_R^+$,
\[
    d(p,q_R)=R-f_R^+(p).
\]
Proposition~\ref{prop:busemann-identification}
therefore implies that $d(p,q_R)\to\infty$.

Set
\[
    e_R
    =
    \sup_\Sigma
    \bigl(F-\min_\Sigma F-f_R^+\bigr).
\]
The monotonicity and uniform convergence of
$f_R^+$ give $e_R\geq0$ and $e_R\to0$.

For every $y\in\Sigma$, we have
\[
\begin{aligned}
    F(y)+d(y,q_R)
    &\leq F(y)+d(y,S_R^+)\\
    &=R+F(y)-f_R^+(y)\\
    &\leq R+\min_\Sigma F+e_R.
\end{aligned}
\]
At the chosen point $p$,
\[
    F(p)+d(p,q_R)
    =
    R+F(p)-f_R^+(p)
    \geq R+\min_\Sigma F.
\]

Choose a smooth nonnegative function $\chi$
on $\Sigma$ whose only zero is $p$, and set
\[
    \eta_R=\sqrt{e_R}+R^{-1},
    \qquad
    F_R=F-\eta_R\chi.
\]
Let $p_R$ be a maximum point on $\Sigma$
of the weighted distance function
\[
    y\longmapsto F_R(y)+d(y,q_R).
\]
Since $\chi(p)=0$, comparison with the
value at $p$ gives
\[
    \eta_R\chi(p_R)\leq e_R.
\]
As $e_R/\eta_R\to0$ and $\chi$ vanishes
only at $p$, compactness of $\Sigma$
implies $p_R\to p$.

Furthermore, $F_R\to F$ smoothly and
\[
    d(p_R,q_R)
    \geq d(p,q_R)+F_R(p)-F_R(p_R).
\]
Thus, writing $\ell_R=d(p_R,q_R)$,
we have $\ell_R\to\infty$.

Let $\gamma_R:[0,\ell_R]\to M$ be a
unit-speed maximizing timelike geodesic
from $p_R$ to $q_R$.

We now compute its initial velocity.
Although $d(\cdot,q_R)$ need not be smooth
at $p_R$, the shortened-distance argument
of Lemma~\ref{lem:distance-support}
provides a smooth supporting distance
function.

Fix an interior point $\gamma_R(t_0)$
of the maximizing geodesic. Near $p_R$,
the reverse triangle inequality gives
\[
    d(y,q_R)
    \geq d(y,\gamma_R(t_0))+\ell_R-t_0,
\]
with equality at $p_R$.
The shortened point-distance on the
right-hand side is smooth near $p_R$.

Consequently, $p_R$ is a local maximum of
\[
    y\longmapsto
    F_R(y)+d(y,\gamma_R(t_0)).
\]
By the first variation formula, for every
$X\in T_{p_R}\Sigma$,
\[
    \dd F_R(X)+g(\dot\gamma_R(0),X)=0.
\]
The tangential component of $\dot\gamma_R(0)$
is therefore $-DF_R(p_R)$.
Since $\dot\gamma_R(0)$ is future-directed
and unit timelike, its normal component
is uniquely determined. Hence
\begin{equation}\label{eq:busemann-initial-velocity}
    \dot\gamma_R(0)
    =
    W_{F_R}(p_R)\nu_{p_R}
    -
    DF_R(p_R).
\end{equation}

Since $p_R\to p$ and $F_R\to F$ smoothly,
the initial data converge to
$(p,V_F(p))$.
In particular, the limiting initial vector
is unit timelike.

Smooth dependence of geodesics on their
initial data therefore gives
\[
    \gamma_R(t)\longrightarrow\gamma_p(t)
\]
on every fixed compact proper-time interval
in $[0,\infty)$.

Fix $t>0$ and suppose $y\in\Sigma$ satisfies
$y\ll\gamma_p(t)$.
By openness of the chronological relation,
$y\ll\gamma_R(t)$ for all sufficiently
large $R$.

The reverse triangle inequality, together
with maximality of the weighted distance
at $p_R$, gives
\[
\begin{aligned}
    F_R(y)+d(y,\gamma_R(t))+\ell_R-t
    &\leq F_R(y)+d(y,q_R)\\
    &\leq F_R(p_R)+\ell_R.
\end{aligned}
\]
Cancelling $\ell_R$ yields
\[
    F_R(y)+d(y,\gamma_R(t))
    \leq F_R(p_R)+t.
\]
Passing to the limit, using continuity of
Lorentzian distance, proves
\eqref{eq:busemann-future-ray}.

Taking $y=p$ gives $d(p,\gamma_p(t))\leq t$.
The opposite inequality follows from the
length of the timelike geodesic itself.
Thus every initial segment of $\gamma_p$
is maximizing, and so is every subsegment.
\end{proof}

The time-reversed construction gives a
past ray determined by the same optical
potential.

\begin{lemma}[Past rays and the matching inequality]
\label{lem:busemann-past-ray}
For every $s>0$ and every $y\in\Sigma$
chronologically succeeding $\gamma_p(-s)$,
we have
\begin{equation}\label{eq:busemann-past-ray}
    d(\gamma_p(-s),y)-F(y)
    \leq s-F(p).
\end{equation}
In particular, the past portion of
$\gamma_p$ is a past timelike ray.
\end{lemma}

\begin{proof}
Reverse the time orientation and replace
$F$ by $-F$.
By \eqref{eq:busemann-identification},
the future Cauchy Busemann trace in the
reversed orientation is
\[
    -b^-|_\Sigma
    =
    -F+\max_\Sigma F.
\]
Lemma~\ref{lem:busemann-weighted-ray}
therefore applies to the potential $-F$.

The corresponding initial vector in the
reversed orientation is
\[
    W_F(-\nu)-D(-F)
    =
    -W_F\nu+DF
    =
    -V_F.
\]
By uniqueness of geodesics, the ray obtained
in the reversed orientation is
$s\mapsto\gamma_p(-s)$.
The inequality \eqref{eq:busemann-future-ray}
then becomes \eqref{eq:busemann-past-ray}.
\end{proof}

The future and past inequalities have
opposite contributions from the optical
potential. Their sum will therefore give
the required maximizing property across
the Cauchy hypersurface.

\begin{proposition}[Single-slice optical solvability implies splitting]
\label{prop:single-slice}
Under the Bartnik hypotheses, suppose
there exists a smooth function $F$ on one
compact spacelike Cauchy hypersurface
satisfying
\[
    B_KF=0.
\]
Then the spacetime contains a complete
timelike line through every point of
$\Sigma$, and splits isometrically as
\begin{equation}\label{eq:busemann-splitting}
    (M,g)
    \cong
    (\mathbb R\times S,-\dd t^2+h_S),
\end{equation}
where $S$ is compact and $\Ric_{h_S}\geq0$.
\end{proposition}

\begin{proof}
Fix $p\in\Sigma$ and let $\gamma_p$ be
the complete timelike geodesic with
initial velocity $V_F(p)$.

For $s,t>0$, choose a maximizing
timelike geodesic from $\gamma_p(-s)$
to $\gamma_p(t)$.
It crosses the Cauchy hypersurface
$\Sigma$ at a point $y$.

By Lemmas~\ref{lem:busemann-weighted-ray}
and \ref{lem:busemann-past-ray},
\[
\begin{aligned}
    d(\gamma_p(-s),y)
    &\leq s+F(y)-F(p),\\
    d(y,\gamma_p(t))
    &\leq t+F(p)-F(y).
\end{aligned}
\]
Since the two portions of a maximizing
geodesic are themselves maximizing,
adding the inequalities gives
\[
    d(\gamma_p(-s),\gamma_p(t))
    \leq s+t.
\]
The opposite inequality follows from
the length of the segment of $\gamma_p$
between these two points.

Consequently,
\[
    d(\gamma_p(-s),\gamma_p(t))=s+t.
\]
Every finite segment of $\gamma_p$
is contained in such a maximizing segment.
Thus $\gamma_p$ is a complete timelike line.

The classical Lorentzian splitting theorem
\cite{Galloway,BEE}, applied under global
hyperbolicity, timelike completeness and
\eqref{eq:tcc}, gives the product
decomposition \eqref{eq:busemann-splitting}.

Each vertical timelike line of the product
meets the original compact Cauchy hypersurface
exactly once. Projection along the product
lines therefore identifies that hypersurface
with $S$. In particular, $S$ is compact.

Finally, for every spatial vector $X\in TS$,
choose $a>|X|_{h_S}$ so that
$a\partial_t+X$ is timelike.
The product curvature identity and timelike
convergence give
\[
    \Ric_{h_S}(X,X)
    =
    \Ric_g(a\partial_t+X,a\partial_t+X)
    \geq0.
\]
This completes the proof.
\end{proof}

Proposition~\ref{prop:single-slice} requires
only a global solution of the scalar
zero-optical equation on one compact
Cauchy hypersurface.

In particular, neither the full tensor
calibration nor a compatible family of
optical potentials on different Cauchy
hypersurfaces is needed for this causal
conclusion.

The essential use of the Busemann functions
is to relate the optical potential to
maximizing proper time. The two signed
traces determine opposite weighted
distance inequalities, whose combination
gives the timelike line.

\subsection{Completion of the splitting argument}
\label{sec:assembly}

\begin{proof}[Proof of Theorem~\ref{thm:main} for $2\leq n\leq6$]
Fix a smooth compact spacelike Cauchy hypersurface $\Sigma$ and a compact Gaussian normal neighbourhood. The fixed-parameter optical family exists by Theorem~\ref{thm:existence}. Since $2\leq n\leq6$, Proposition~\ref{lem:geom} supplies the uniform intrinsic graph and relative angle estimates. Theorem~\ref{thm:channel-comparison} therefore gives the stationary comparison \eqref{eq:stat}, with a constant uniform in the regularization and receiving-time parameters. Lemma~\ref{lem:cap} gives vanishing capillarity. The weighted-defect estimate and quantitative gradient recovery then give Proposition~\ref{prop:global} on the central hypersurface, with no further hypotheses. In particular, the resulting smooth height satisfies $B_KF=0$ on all of $\Sigma$.

Proposition~\ref{prop:single-slice} applies to this height. The future and past Cauchy Busemann comparisons give a complete timelike line, and the classical Lorentzian splitting theorem gives an isometry with $(\R\times S,-\dd t^2+h_S)$, where $S$ is compact and $\Ric_{h_S}\geq0$. Each vertical timelike line meets the original Cauchy hypersurface exactly once. The projection of that hypersurface to $S$ is consequently bijective and, by spacelikeness, a local diffeomorphism. It is thus a diffeomorphism. Pulling $h_S$ back to $\Sigma$ gives the asserted metric $h_*$. This completes the proof.
\end{proof}

\section{A Plateau regularization in arbitrary spatial dimension}\label{sec:plateau}
In the proof of Proposition~\ref{prop:single-slice}, the dimension of the Cauchy
hypersurface played no role. Thus it suffices, in any dimension, to find a smooth
function $F$ on $\Sigma$ satisfying
\[
 B_KF=0.
\]
The difficulty in the preceding construction was that we needed uniform regularity
along the entire limiting graph. We shall see that, for a different choice of the
regularizing term, the causal geometry singles out the points at which regularity is
needed.

We first construct a solution on a connected open set $D\subset\Sigma$. After
reversing the time orientation, the corresponding height $U$ tends to $-\infty$ at
$\partial D$. We refer to the pair $(D,U)$ as a cap and to $\partial D$ as its rim. If
$D=\Sigma$, a sign argument gives the desired equation. Suppose, therefore, that $D$
is proper. We shall compare $U$ with the Lorentzian distance to points arbitrarily far
to the future. The main difficulty is that the points at which the comparison is
attained may approach $\partial D$.

To see which part of the rim matters, we follow the maximizing segments up to a fixed
Cauchy hypersurface. At some points of the rim we can improve the comparison simply by
moving the initial point into $D$. At the remaining points the causal relation gives a
smooth one-sided support. We use this support to prove regularity and then deform the
height near these points. The comparison is consequently attained in a fixed compact
subset of $D$, where the equality case of the distance estimate contradicts the
boundary behaviour of $U$.

Throughout this section $1\leq n<\infty$. All estimates may depend on $n$.

\subsection{Weighted distance comparison and the optical sign}
For a height $H$ write $\OptS_H=D^2H-W_HK$. In the auxiliary product we use the upward
normal $(-P_H,\beta_H)$. Thus the expansion in this orientation is
\begin{equation}\label{plat:eq:theta}
\Theta_H=H_\Gamma+\operatorname{tr}_{T\Gamma}K=-\beta_H B_KH.
\end{equation}
Here $\Gamma$ is a graph in the Riemannian product. The vector field which determines
the initial direction of the timelike geodesics in $M$ is $V_H=W_H\nu-DH$, as in
Section~\ref{sec:optical}. We first recall how the two descriptions enter the distance
comparison.
\subsubsection{Weighted endpoint variation}\label{plat:mod:1}

Let $i:S\to M$ be a smooth spacelike immersion and let $H$ be smooth on $S$. Suppose
that $x$ is an interior local maximum of
\[
 y\longmapsto H(y)+d(i(y),q),\qquad \ell=d(i(x),q)>0.
\]
We claim that under the timelike convergence condition,
\[
 B_KH(x)\leq \frac n\ell.
\]
Since $q$ may be a cut point of $i(x)$, we carry out the variation on a maximizing segment.
Let $\gamma:[0,\ell]\to M$ be a future-directed unit speed maximizing geodesic from
$i(x)$ to $q$ and put $V=\dot\gamma$. Vary its initial point along $i(S)$ with
velocity $X$, keeping $q$ fixed. The length $L$ of the varied curve is bounded above
by the distance between its endpoints, with equality at the original curve. Thus the
sum of $H$ and $L$ has a local maximum at the original curve. The first variation
formula \cite[Ch.~10, Thm.~4]{ON} gives
\begin{equation}\label{plat:eq:first}
 L'(0)=g(V(0),X),\qquad dH(X)+g(V(0),X)=0,\qquad V(0)=W_H\nu-DH.
\end{equation}

For the second variation it is convenient to move the initial point a short distance
along $\gamma$. This replaces the weighted maximum by an ordinary distance maximum on
a nearby spacelike hypersurface.

Near the initial point $x$, extend the smooth initial unit field $V_0=W_H\nu-DH$ by
its geodesic tube $\Phi(t,y)=\exp_{i(y)}(tV_0(y))$. The map is locally nonsingular at
$t=0$. In its pullback metric, $g_{tt}=-1$, and $\partial_tg_{tX}=g(V,\nabla_XV)=0$
for a commuting label field $X$. Thus $g_{tX}=-dH(X)$ and $V=\partial_t=-\nabla T$,
where $T=t+H(y)$. The level sets of $T$ in this tube are physical spacelike sections
orthogonal to $V$.

Fix a sufficiently small $a>0$, $a<\ell$. The section $T=H(x)+a$ is parameterized locally by
\[
 z_a(y)=\Phi(a+H(x)-H(y),y).
\]
Shrink the label neighborhood so the elapsed time $t_a(y)=a+H(x)-H(y)$ is positive and
$z_a(y)\ll q$. The segment from $i(y)$ to $z_a(y)$ has length $t_a(y)$, whether or not
it maximizes. Reverse triangle and weighted maximality yield
\[
 H(y)+t_a(y)+d(z_a(y),q)\leq H(y)+d(i(y),q)\leq H(x)+\ell.
\]
Hence $d(z_a(y),q)\leq\ell-a$, with equality at $y=x$. The suffix $\gamma|_{[a,\ell]}$
is an ordinary locally maximizing normal segment from this section. The positive shift
is essential: at $a=0$ the displacement for neighboring labels could be negative.

At the original point, tangents of the section $T=H(x)$ are $jX=X-dH(X)V=X+g(X,V)V$. Direct computation gives
\begin{equation}\label{plat:eq:j}
 g(jX,jY)=h(X,Y)+dH(X)dH(Y)=\widehat h_H(X,Y).
\end{equation}
The optical-section shape form, with future normal $V$, satisfies
\begin{equation}\label{plat:eq:optshape}
 K^{\rm opt}_0(jX,jY)=g(\nabla_X V,Y)=W_H K(X,Y)-D^2H(X,Y)=-\mathcal S_H(X,Y).
\end{equation}
Indeed $\nabla_VV=0$ and $g(\nabla_XV,V)=0$. Its trace is $-\Bop_KH$ by
\eqref{plat:eq:j}. This shape form concerns the physical optical section, not the
auxiliary Riemannian graph.

Apply ordinary hypersurface second variation to the maximizing normal suffix from the
section at $a$. A smooth perpendicular field $Z$ with $Z(\ell)=0$ restricts to an
admissible field since its value at $a$ is tangent to the section. Such fields are
realized by a local smooth endpoint variation (exponential variation corrected at the
initial endpoint). Timelikeness persists on the compact interval. In the curvature
convention of this manuscript the nonnegative form is
\[
 \int_a^\ell (|D_tZ|^2-g(R(Z,V)V,Z))\dd t +K^{\rm opt}_a(Z(a),Z(a)).
\]
Take $a\downarrow0$ using the smooth local tube and \eqref{plat:eq:optshape}. Thus
\begin{equation}\label{plat:eq:index}
 Q_H(Z,Z):=\int_0^\ell (|D_tZ|^2-g(R(Z,V)V,Z))\dd t
 -\OptS_H(j^{-1}Z(0),j^{-1}Z(0))\geq0.
\end{equation}
Approximation gives the result for $H^1$ perpendicular fields with terminal trace
zero. Its bilinear polarization obeys the positive-semidefinite Cauchy--Schwarz
inequality. This includes the possible degenerate or cut endpoint case. No uniform
size of a variation neighborhood as $q$ recedes is needed.

With a parallel orthonormal screen frame $E_i$ and $f=1-t/\ell$, tracing gives
\begin{equation}\label{plat:eq:trace}
 0\leq\sum_{i=1}^n Q_H(fE_i,fE_i)=\frac n\ell-\Bop_KH-\int_0^\ell f^2\Ric_g(V,V)\dd t.
\end{equation}
The timelike convergence condition implies $\Bop_KH\leq n/\ell$. In particular, a
positive normalized margin $\beta_H\Bop_KH\geq c\epsilon$ gives $\ell\leq
n/(c\epsilon)$ without a uniform boost bound.

For later use, denote the physical expansion on the local tube by $\theta(t)=\Div V$.
The shifted section is an ordinary maximizing origin, so the same trace test at $a$
gives
\begin{equation}\label{plat:eq:shifttrace}
 -\theta(a)\leq\frac{n}{\ell-a},\qquad
 \frac{d}{dt}(-\theta)=|K_t^{\rm opt}|^2+\Ric(V,V)\geq |K_t^{\rm opt}|^2.
\end{equation}
The second identity is Raychaudhuri for the unit gradient geodesic congruence. It is
used only while the local tube is nonsingular.
\subsubsection{The sign of the optical operator on a compact hypersurface}\label{plat:mod:2}
On a compact hypersurface, future completeness allows us to let the length in
\eqref{plat:eq:trace} tend to infinity. We shall need the following consequence twice,
once in each time orientation.
\begin{proposition}\label{plat:prop:sign}
Suppose that $(M,g)$ is globally hyperbolic, satisfies the timelike convergence
condition and is future timelike geodesically complete. Let $i:S\to M$ be a smooth
spacelike immersion of a compact connected manifold without boundary. If $H\in
C^\infty(S)$ satisfies $B_KH\geq0$, then $B_KH\equiv0$.
\end{proposition}
\begin{proof}
Suppose first that $\Bop_KH>0$ everywhere. From a fixed parameter point $p$, follow a
complete future unit timelike geodesic to proper time $T$, giving an endpoint $q_T$.
Compactness of the causally admissible subset of the parameter manifold and continuity
of $d$ give a maximizing origin $x_T$ for $H+d(i(\cdot),q_T)$. Its distance satisfies
\begin{equation}\label{plat:eq:long}
 \ell_T\geq T+H(p)-\sup H\longrightarrow\infty.
\end{equation}
For large $T$, this is a positive timelike distance and the maximum is interior in the
set of parameters chronologically preceding $q_T$. Section~\ref{plat:mod:1}
contradicts the positive minimum of $\Bop_KH$. The argument never assumes that the
immersion is injective or acausal.

If the nonnegative trace is positive somewhere, let $L=D_H\Bop_K$ denote its spatial
linearization. This is a smooth uniformly elliptic operator with $L1=0$ and no
zeroth-order term. The maximum principle gives a kernel consisting of constants on the
connected closed manifold. Classical index-zero Fredholm theory and the positive
principal adjoint state give $\psi>0$, $L^*\psi=0$, spanning the adjoint kernel.
Choose $\eta\geq0$ smooth supported where the trace is bounded below by a strictly
positive constant, normalized by $\int\eta\psi=\int\psi$. Solve $Lv=1-\eta$. For
sufficiently small positive $s$, the height $H+sv$ has strictly positive trace.
Indeed, on the complement of $\supp\eta$ use the uniform Taylor remainder and the
first variation $1$, and on its support use the original strictly positive margin.
This contradicts the first part of the proof.
\end{proof}
\subsection{The monotone reaction and selection of a cap}
\label{plat:mod:3}
We now return to the compact Cauchy hypersurface $\Sigma$. We want to let the height
become large on part of $\Sigma$ while keeping its minimum bounded. For this purpose
we shall modify the reaction term only at heights below one. We first recall why the
gradient estimate of Lemma~\ref{lem:grad} is uniform under this modification.

Let $B_KG=f(G)$, where $f$ is smooth and nondecreasing. Evaluating the equation at the extrema of $G$ gives
\begin{equation}\label{plat:eq:reaction}
-\max\vartheta\le f(G)\le-\min\vartheta.
\end{equation}
In the graph metric, put $w=\log W$ and let $\mathcal D$ be the operator of
Lemma~\ref{lem:angle} with $u=f(G)$. Its identities give
\[
\mathcal Dw\geq |\nabla_\Gamma w|^2+|II_\Gamma|^2-C_0,\qquad |\mathcal DG|\leq C_1.
\]
At a maximum of $w+\sigma L G$ ($\sigma=\pm1$) with $DG\ne0$, use an $h$-orthonormal
frame whose first vector is parallel to $DG$. The critical-point equation gives
$G_{11}=-\sigma L W^2$, $G_{1a}=0$ for $a>1$. Hence $|II_\Gamma|_{\bar h}^2\geq
L^2\beta^2$ and $|\nabla_\Gamma w|^2=L^2(1-\beta^2)$. Choosing $L^2-C_1L-C_0>0$
contradicts the maximum principle. Both maxima of the auxiliary expressions therefore
occur where $W=1$. Comparing their values gives
\begin{equation}\label{plat:eq:anchor}
W(x)\leq \exp\bigl(L\min\{G(x)-\min G,\max G-G(x)\}\bigr).
\end{equation}
The constants are uniform along the homotopy $K\mapsto sK$ and independent of the monotone reaction.

\subsubsection{Construction of the cap}\label{plat:mod:4}
The term $\tau G$ makes the equation strictly monotone for each $\tau>0$. To keep the
minimum under control as $\tau\downarrow0$, we subtract a smooth function which
vanishes on $[1,\infty)$.
Choose a fixed $\lambda$ with $\lambda g_0(0)>\|\tr K\|_\infty$, where
\[
 g_0(s)=\begin{cases}\exp(-1/(1-s)^2),&s<1,\\0,&s\geq1.\end{cases}
 \qquad f_\tau(s)=\tau s-\lambda g_0(s),\quad\tau>0.
\]
Then $g_0$ is smooth, nonnegative and nonincreasing, $f_\tau'\geq\tau$, and
$f_\tau:\R\to\R$ is bijective. Solve $\Bop_KG_\tau=f_\tau(G_\tau)$ by continuity along
$sK$. At $s=0$ the unique constant reaction root solves it. At fixed $\tau$,
\eqref{plat:eq:reaction} confines the heights to a compact interval and
\eqref{plat:eq:anchor} confines the slopes. Both bounds hold on the full homotopy.

To prove closedness, we obtain a H\"older estimate for the first derivatives directly
from the divergence form of the equation \cite[Chs.~6, 8, 13]{GT}. Write the
normalized equation as $\partial_i a^i(x,DG)+B(x,G,DG)=0$, where $a^i=\sqrt{\det
h}\,P^i$. The principal derivative in momentum is $\sqrt{\det h}\,\beta A^{ij}$, with
eigenvalues relative to $h$ proportional to $\beta,\ldots,\beta,\beta^3$.
Differentiating for $v=\partial_kG$ gives the distributional equation
\begin{equation}\label{plat:eq:dd}
 \partial_i(a^i_{p_j}\partial_jv)=\partial_i(-a^i_{x_k}-\delta^i_k B).
\end{equation}
Its right-hand vector is bounded on the prescribed slope and height range,
\emph{without} a Hessian estimate; $a^i_{x_k}$ is the partial derivative with momentum
fixed. In particular the flux is in $L^q$ for any fixed finite $q>n$ on buffered
coordinate patches. The interior divergence-form Hölder estimate \cite[Thm.~8.24 and
\S11.3]{GT} applies to $v$. Thus $DG$ is uniformly Hölder continuous, and the original
nondivergence form has Hölder coefficients and right-hand side. Schauder and
differentiated interior estimates \cite[Thm.~6.2]{GT} give all fixed higher bounds on
smaller charts. A finite atlas gives global bounds for fixed discount. No boundary
estimates are involved. When $n=1$, the slope and height bounds give the second
derivative bound directly from the uniformly elliptic ordinary differential equation,
and differentiation gives the higher bounds.

We can therefore carry out the continuation at fixed $\tau$ with
\[
 \mathcal F_\tau:[0,1]\times C^{2,\alpha}(\Sigma)\to C^{0,\alpha}(\Sigma),\qquad
 \mathcal F_\tau(s,G)=\Bop_{sK}G-f_\tau(G),
\]
where $0<\alpha<1$ is fixed, chosen below the uniform initial Hölder exponent if
necessary. The map extends smoothly in the parameter near the interval. Any
$C^{2,\alpha}$ solution bootstraps to a smooth one. Its linearization has positive
principal matrix and zeroth order $-f_\tau'(G)\leq-\tau$. The maximum principle gives
a trivial kernel. The linearized elliptic map between the indicated Hölder spaces is
Fredholm of index zero on the closed manifold (deform its positive principal matrix to
$h^{-1}$ and its lower-order coefficients to those of $\Delta_h-1$). The implicit
function theorem therefore gives relative openness. For closedness use the higher
estimates just proved, in particular compactness in the stated $C^{2,\alpha}$ space
along every convergent parameter sequence. The constant root at $s=0$ starts the
continuation. This establishes existence at $s=1$. Comparison at a maximum of a
difference gives uniqueness since $f_\tau$ is strictly increasing. None of these
fixed-discount steps presumes any uniform absolute height bound as $\tau\downarrow0$.

At a minimum $G_\tau>0$ by the choice of $\lambda$ and \eqref{plat:eq:reaction}. If
its minimum exceeded the root $s_\tau\in(0,1)$, then $\Bop_KG_\tau>0$ globally,
contrary to Proposition~\ref{plat:prop:sign} in the original orientation. Thus $0<\min
G_\tau\leq s_\tau<1$. Comparison also gives $G_\tau$ increasing as $\tau$ decreases.
If $0<\tau'<\tau$, then
$f_{\tau'}(G_\tau)=f_\tau(G_\tau)-(\tau-\tau')G_\tau<f_\tau(G_\tau)$. At a positive
maximum of $G_\tau-G_{\tau'}$, the common gradient and the Hessian comparison give
$\Bop_KG_\tau-\Bop_KG_{\tau'}\leq0$, whereas the preceding strict inequality and
monotonicity of $f_{\tau'}$ make this difference positive. Hence $G_{\tau'}\geq
G_\tau$.

Fix the exponent $L$ from Section~\ref{plat:mod:3}, and set $v_\tau=e^{-LG_\tau}$. The
minimum-anchored bound implies $|Dv_\tau|\leq L$ and $\max v_\tau\geq e^{-L}$.
Equicontinuity, compactness and monotonicity give uniform convergence to $v\geq0$ with
$\{v>0\}\neq\varnothing$. Fix a connected component $D$ of $\{v>0\}$. We shall work
with this same component throughout the proof.

 Each compact subset of $D$ has bounded $G_\tau$ and $DG_\tau$, by uniform convergence and \eqref{plat:eq:anchor}. The estimates following \eqref{plat:eq:dd} then give smooth local convergence to $F=-L^{-1}\log v$ and $\Bop_KF=-\lambda g_0(F)$. Every boundary point of $D$ has $v=0$ (a connected positive neighborhood would belong to the same component). In particular $F\to+\infty$ uniformly on approach to its rim.

It is convenient from now on to reverse the time orientation. The second fundamental
form becomes $\kappa=-K$. With $U=-F$ we have
\begin{equation}\label{plat:eq:cap}
 \boxed{\Bop_\kappa U=\lambda g_0(-U)\geq0,\quad
 \Bop_\kappa U=0\text{ on }\{U\leq-1\},\quad U\to-\infty\text{ at }\partial D.}
\end{equation}
If $D=\Sigma$, Proposition~\ref{plat:prop:sign} gives $B_\kappa U=0$ and we can apply
Proposition~\ref{prop:single-slice} to $F=-U$. The rest of the argument is devoted to
ruling out $\partial D\neq\varnothing$.

Let $\tau_j\downarrow0$ and put $U_j=-G_{\tau_j}$. Then $U_j\to U$ smoothly on compact subsets of $D$.

Two consequences of the construction will be useful. First, since $v$ is $L$-Lipschitz
and vanishes on $\partial D$, the identity $U=L^{-1}\log v$ gives, when $D$ is proper,
\begin{equation}\label{plat:eq:blowdownquant} U(x)\leq L^{-1}\log\bigl(Ld_h(x,\partial D)\bigr).\end{equation}
Second, the approximating heights are defined on all of $\Sigma$. Their normal fields
$N_j=(-P_{U_j},\beta_{U_j})$ satisfy $|N_j|=1$ and $|\Div N_j|\leq 2\|\tr
K\|_\infty+\|K\|_{\mathrm{op},\infty}$ by \eqref{plat:eq:reaction} and the divergence
formulation of $B_K$, including outside $D$. They converge to the graph normal locally
on the chosen component. The global divergence bound will allow us to compare
perimeters even for variations which cross the rim.

\subsection{Perimeter comparison for the cap and its limiting cylinder}\label{plat:mod:5}
Assume henceforth that $D$ is proper. Translating the graph of $U$ upwards, we expect
to recover the cylinder over $\partial D$. For the regularity argument we need
convergence of the areas as well. There are two limits to consider. We first let the
regularizing parameter tend to zero at a fixed translation, and then let the
translation tend to infinity. Between these two limits we must separate $D$ from the
other components of $\{v>0\}$.

In the auxiliary product $\overline M=(\Sigma\times\R,h+dz^2)$ define
\[
 E_R=\{(x,z):x\in D,\ z<U(x)+R\},\qquad E_\infty=D\times\R,
 \quad \Gamma_R=\{z=U(x)+R:x\in D\}.
\]

For any nonnegative compactly supported smooth cutoff $a$ write $P(E;a)=\int
a\dd|D\chi_E|$. Uniform blow-down implies $\partial E_R=\Gamma_R$ at finite height.
Each fixed compact portion of $\Gamma_R$ projects into a compact subset of $D$. We use
classical variational perimeter comparison.

We begin with the global graphs. The useful observation is that once the divergence of
a given graph is fixed, convexity gives an area comparison with a volume error.
Vertical rearrangement then allows arbitrary competitors \cite{Giusti,Maggi}.

Write $H_j=U_j+R$ for a fixed translated global discounted height and
$Z_j=DH_j/W_{H_j}$, $\zeta_j=\Div_h Z_j$. By the divergence formulation and
\eqref{plat:eq:reaction}, $|\zeta_j|\leq C$ uniformly, with $C$ depending only on the
original tensor data. Freeze this realized scalar forcing. The BV area of a height $H$
is
\[
 \mathcal A(H)=\int_\Sigma\sqrt{1+|\nabla H|^2}\dd V_h+|D^sH|(\Sigma).
\]
Convexity of the graph-area integrand and $|Z_j|\leq1$ imply $\mathcal A(H)-\mathcal
A(H_j)\geq\int Z_j\cdot dD(H-H_j)=-\int\zeta_j(H-H_j)\dd V_h$. Hence $H_j$ minimizes
$\mathcal A(H)+\int\zeta_j H$ over BV heights. Here $\zeta_j$ is held fixed when $H$
varies, since the forcing in the optical equation itself depends on the normal.

Let $E_j=\{z<H_j(x)\}$ in $\Sigma\times\R$ and let a finite-perimeter competitor $F$
differ from it only in a compact region. Choose $T$ containing this perturbation and
the entire finite range of $H_j$, with the full phase near $-T$ and empty phase near
$T$. Define $H_F(x)=-T+\int_{-T}^T\chi_F(x,z)\dd z$. With the product metric,
integration along fibers gives the vector-measure identity
$(DH_F,-dV_h)=\pi_\#D\chi_F$ on this window, identifying horizontal vectors using the
common base metric. For the vertical component this follows from the two constant end
traces. For the horizontal component it is distributional integration by parts.
Projection and fiber summation cannot increase total variation. Thus $\mathcal
A(H_F)=|(DH_F,-dV_h)|(\Sigma)\leq P(F;\Sigma\times(-T,T))$. Also
$\int\zeta_j(H_F-H_j)=\int\zeta_j(x)(\chi_F-\chi_{E_j})\dd V_h\dd z$. Combining these
comparisons and cancelling unchanged perimeter gives
\begin{equation}\label{plat:eq:altpenalty}
 P(E_j;W)\leq P(F;W)+\int_W\zeta_j(x)(\chi_F-\chi_{E_j})\dd V
 \leq P(F;W)+C|F\triangle E_j|.
\end{equation}
Here $W$ contains the compact perturbation with a buffer. The choice of $T$ may depend
on $j,F$. The constant does not. This is the bounded-forcing Riemannian product
version of the classical graph-to-perimeter argument in Giusti \cite[Thm.~14.6,
Lem.~14.7, Thm.~14.9]{Giusti}.

We record how the comparison passes to a limit. We allow the metric to vary as we
shall also apply the argument after rescaling at a boundary point.
Following \cite[Thm.~21.14, pp.~285--288]{Maggi}, suppose in a coordinate region
$g_j\to g$ smoothly locally, $\chi_{E_j}\to\chi_E$ locally in $L^1$, and the $E_j$
have uniform local perimeter bounds and comparisons with volume penalties
$\Lambda_j\to\Lambda\geq0$. Smooth metric equivalence gives the usual BV lower
semicontinuity. For a coordinate ball $B_r$ with a compact larger buffer
$B_{r+\delta}$, coarea selects good radii $s_j\in(r,r+\delta)$ at which the perimeter
measures charge no sphere and the BV trace mismatch between $E_j$ and $E$ on $\partial
B_{s_j}$ is at most $2\delta^{-1}|(E_j\triangle E)\cap(B_{r+\delta}\setminus B_r)|$.
It tends to zero. At almost every radius the slicing and gluing formula identifies
this mismatch with the extra interface perimeter. Insert $E$ inside the sphere,
leaving $E_j$ outside. The penalty comparison, made in the larger buffered region,
cancels the unchanged outside perimeter and yields
\[
 \limsup_j P_{g_j}(E_j;B_r)\leq P_g(E;B_{r+\delta}).
\]
Here the seam error and the bounded penalty times local $L^1$ discrepancy vanish.
Metrics converge uniformly on the fixed ball, so the fixed comparison phase has
convergent perimeter. Decrease $\delta$ to zero at a continuity radius. Lower
semicontinuity gives equality. This works at each continuity ball and identifies the
weak perimeter limit. For an arbitrary compactly supported competitor $F$ of $E$, use
the same insertion with $F$ in place of $E$ and the gluing sphere in an annulus where
$F=E$. Pass to the limit using strict perimeter convergence, and cancel the annulus
where unchanged. This proves the inherited comparison with penalty $\Lambda$. Local
perimeter bounds needed to start the argument follow from comparison by deletion in a
slightly larger ball and the bounded interface area. In particular at magnification
the penalty $Cr_j$ tends to zero and the limiting Euclidean phase actually minimizes
perimeter. No unidentified varifold multiplicity has been used in this closure
argument.

We now take the first limit. The point is that although distinct components may have
intersecting closures in $\Sigma$, their subgraphs remain separated at every finite
height.
For fixed $R$, the global subgraphs converge in local $L^1$ to $E_R^{\rm
all}=\{z<U_{\rm all}(x)+R\}$, with $U_{\rm all}=L^{-1}\log v$ on $\{v>0\}$ and
$-\infty$ elsewhere. This follows pointwise on almost every product fiber from the
uniform compactification limit. By \eqref{plat:eq:altpenalty} and the closure argument
they inherit the uniform penalty. Decompose $E_R^{\rm all}=E_R^D\cup B_R$, with the
first part the chosen $D$ from Section~\ref{plat:mod:4} and the second the union of
all other parts. Their closures are disjoint at finite auxiliary height: a common
closure point $(x,z)$ would have $v(x)\geq e^{L(z-R)}>0$, so a small connected
positive neighborhood of $x$ would lie in one component and could not meet both. In a
compact height window there are only finitely many pieces, since a positive-level
compact base set has a finite cover by connected positive neighborhoods. Thus the two
perimeters add locally. For any compact perturbation $F$ of $E_R^D$, compete against
$E_R^{\rm all}$ with $F\cup B_R$. Perimeter subadditivity and $|(F\cup B_R)\triangle
E_R^{\rm all}|\leq|F\triangle E_R^D|$ allow cancellation of $P(B_R;W)$. This proves
the uniform penalty for $E_R^D$.

Now take $R\to\infty$ for this selected component. Closure gives strict perimeter
transmission to $D\times\R$ and the same volume penalty. In particular
\begin{equation}\label{plat:eq:strict}|D\chi_{E_R}|\rightharpoonup|D\chi_{E_\infty}|.\end{equation} 

If a spatial competitor $D'$ differs from $D$ in a compact part of a region $W$,
insert $D'\times(-T,T)$ in $D\times\R$, unchanged outside the interval. The vertical
perimeter difference is $2T(P(D';W)-P(D;W))$, the end-cap contribution is at most
$2|D\triangle D'|$, and the volume penalty is $2TC|D\triangle D'|$. Dividing by $2T$
and sending $T\to\infty$ gives the spatial $C$-penalty comparison. Conversely apply
the spatial comparison to a.e. horizontal slice of a cylindrical competitor,
integrate, and use the BV slicing inequality. Compare \cite[Ch.~16,
Example~16.2]{Giusti}. The volume error persists at this scale and vanishes upon
rescaling.

It remains to identify the support of the limiting perimeter measure. In particular,
we must rule out a point of the topological boundary which disappears in the limit as
a set of finite perimeter.
For a $C$-penalty minimizing phase in a smooth compact metric chart, let $m(r)=|E\cap
B_r(o)|$ at a perimeter-support point. For a.e. small radius, deletion and addition of
the spherical interface give $P(E\cap B_r)\leq 2m'(r)+Cm(r)$, in metric volume and
area (a.e. $m'$ is the spherical trace area). The local isoperimetric inequality gives
$m^{(d-1)/d}\leq C_d(2m'+Cm)$, with $d=n+1$. Since $m\leq C'r^d$, absorb the last term
for sufficiently small fixed radii. Integrating $m'\geq c m^{(d-1)/d}$ from radii
approaching zero yields $m(r)\geq c'r^d$. Positivity at all radii follows from support
membership. Apply the same argument to the complement. Relative isoperimetry gives
lower perimeter density, and deletion on good spheres gives the upper bound. This is
the classical density argument of Maggi \cite[Thm.~21.11]{Maggi}. Constants are
uniform for the fixed chart geometry and for the smoothly converging metrics in
magnified compact regions.

Given $p\in\partial D$, choose  points $x_i\in D$ approaching it and translations
$R_i=z_0-U(x_i)\to\infty$. The graph support points $(x_i,z_0)$ have these two-sided
densities in fixed balls. Passing to the $L^1$ limit gives both phases positive volume
in every sufficiently small ball about $(p,z_0)$. Hence this point belongs to the
perimeter support of the cylinder. Off the topological rim the phase is locally
constant. This gives the support identity \eqref{plat:eq:support} and excludes
invisible cracks in the selected representative.
\begin{equation}\label{plat:eq:support}\operatorname{supp}|D\chi_{D\times\R}|=\partial D\times\R.\end{equation}

\subsection{Causal marking and tangent planes}\label{plat:mod:6}
Fix a smooth compact Cauchy hypersurface $\Sigma_s$ to the future of $\Sigma$ in the
reversed time orientation. Suppose a causal curve from $p\in\partial D$ meets
$\Sigma_s$ at $y$. If $y\in I^+(D)$, we can reach $y$ from an interior point of $D$ by
a timelike curve. This will enable us to discard the portion of a maximizing segment
preceding $y$ and improve the weighted distance. We therefore mark precisely the
points for which this replacement can fail.
Thus we set
\begin{equation}\label{plat:eq:marks}
 \mathcal O=\{p\in\partial D: p\leq y\text{ for some }y\in\Sigma_s\setminus I^+(D)\}.
\end{equation}
This set is compact by closedness of $J^+$ and compactness of the two slices. If $p$
is marked, a causal connection to such a $y$ is null: a timelike connection would
persist at nearby points of $D$. A short initial portion of that null geodesic ends at
$q_0$ in a convex normal neighborhood of $p$. The local past null cone of $q_0$ is
smooth near $p$, and intersects the spacelike initial slice transversely. Its
chronological side misses $D$ by push-up along the remaining causal segment to $y$.
This supplies a smooth one-sided spatial support, with no favorable mean curvature
sign asserted. Magnification of the product phase at $o=(p,0)$ confines every tangent
phase to the half-space $\{z\cdot e\leq0\}$ in the auxiliary tangent space, where $e$
is the horizontal outward normal of this support. (Here $z$ in a tangent calculation
denotes the full tangent vector, not just the auxiliary height.)

We next show that any such support forces a tangent plane of multiplicity one. The
multiplicity is important here, since we shall apply Allard's theorem to the
translated graphs. We use compactness for sets of finite perimeter and the associated
perimeter varifolds \cite{Allard,Simon,Maggi}.

Fix any point of the rim with a smooth one-sided spatial support, including any causal
mark. Magnify the cylinder there at scales $r_j\downarrow0$. The preceding BV
compactness and density give a tangent phase $E_*$ containing the origin in its
perimeter support, confined to the closed supporting half-space $N$. Its rescaled
penalty tends to zero. By the gluing argument the tangent phase minimizes Euclidean
perimeter and its mass is the strict limit of the magnified phase perimeters. Take the
canonical perimeter varifold $V_*=|\partial^*E_*|$ of the minimizing set $E_*$. De
Giorgi's structure theorem gives integrality and unit multiplicity a.e., with mass
exactly $|D\chi_{E_*}|$. Perimeter minimality gives stationarity in the full tangent
space.

Apply White's Theorem~4(2) \cite{WhiteMP} to the half-space, whose connected flat
boundary is minimal, and this stationary integral hypersurface varifold, which touches
the boundary. The theorem decomposes it into a boundary-supported constant integer
multiplicity part and a remainder with support disjoint from the boundary. The first
part has positive multiplicity since there is contact, and it must have multiplicity
one by the canonical phase varifold. Thus there is a neighborhood of the origin on
which the mass is precisely unit plane measure and the phase is the occupied
half-space. This is a local planar conclusion. Global conicality is not needed. By
choosing a sufficiently smaller fixed scale inside this neighborhood, then
sufficiently late approximation indices, there are arbitrarily small physical scales
on which both phase and mass are as close as desired to a unit half-space and plane.

It is here that we use the integrality in White's formulation of the maximum
principle. De Giorgi's representation theorem supplies this property for the perimeter
varifold of $E_*$. The convergence of the perimeter measures identifies its mass with
the limit of the rescaled masses.

\subsection{Regularity at the marked points and inverse graphs}\label{plat:mod:7}
We have found scales at which the limiting cylinder is close to a single plane. We fix
one such scale before translating the graphs. This order of choices gives a
neighbourhood whose size is independent of the translation.
\begin{proposition}[Marked-rim regularity]\label{plat:cert:marked}
Let $D,U$ be the selected proper cap obtained in Section~\ref{plat:mod:4}, and let
$\mathcal O$ be the causal marked set of \eqref{plat:eq:marks}. At every rim point
admitting a smooth one-sided spatial support, in particular at every point of
$\mathcal O$, the topological rim is locally a smooth hypersurface with an occupied
inward side. The translated graphs of $U$ are single sheets converging smoothly to the
vertical cylinder on smaller fixed regular charts. On every compact patch contained in
the regular part of the rim and on each whole compact connected regular component
there is a smooth inward inverse graph $\rho=u(r,y)$ for all sufficiently large
$r=-U$, with $u>0$, $u\to0$ and $w=-u_r>0$. For each fixed strip width and fixed
derivative order, the translated inverse heights converge to zero in that derivative
norm. The marked points can be covered by finitely many mutually disjoint regular
regions, each either a closed component or a relatively compact smooth domain in a
larger regular patch.
\end{proposition}
\begin{proof}
Fix $p\in\partial D$ admitting a smooth one-sided support. By Section~\ref{plat:mod:6}
this includes every marked point. At $o=(p,0)$ the supporting plane is vertical, so we
shall write the translated graphs over this plane, with one of the spatial coordinates
as the dependent variable.

Embed the fixed compact spatial manifold isometrically in Euclidean space and extend
this embedding by the identity in the vertical direction, as in
Section~\ref{sec:allard}. The second fundamental form of the product embedding is
bounded independently of height. Thus the bounded intrinsic graph mean curvature gives
a bounded Euclidean graph mean curvature. Fix a marked point $o=(p,0)$. By the
preceding tangent argument, choose a sufficiently small good radius at which the
limiting mass in a slightly enlarged ball is close to unit-plane mass. Choose a
continuity radius and a buffer. Only then choose a sufficiently deep translation.
Since the limiting mass gives positive mass to every ball about $o$, we can choose
support centers $o_R\in\Gamma_R$ with $o_R\to o$. The fixed-scale mass ratios at these
centers are nearly one by inclusion into the buffered larger comparison ball and
\eqref{plat:eq:strict}. Allard's theorem \cite[\S8, Thm.~8.1, pp.~466--467]{Allard},
in the formulation of \cite[Ch.~5, Thm.~5.2]{Simon}, uses a support center, a.e.
positive lower density, near-unit mass and small scaled $L^p$ first variation (take
$p>\max\{n,2\}$). Here the density is one on the  embedded smooth graphs, and the
scaled mean-curvature norm is bounded by a fixed multiple of $C_*r$ on radius $r$
balls. There is no singular first variation since the graphs have no finite-height
boundary. Thus the theorem gives a local support graph with uniform scaled
$C^{1,\alpha}$ control on a smaller ball.

We need to write all sufficiently deep translates over the same vertical plane $P$.
Suppose that on every sufficiently small neighbourhood there are arbitrarily deep
translates which fail to be single graphs of small slope over $P$. Choose scales
$s_i\downarrow0$ as in Section~\ref{plat:mod:6}. By \eqref{plat:eq:strict} we can
choose a translate failing the conclusion at each scale so far along the sequence that
the rescaled measures converge to unit plane measure on a fixed larger ball. Write
$M_i$ for these magnified smooth graphs. Their mean curvature tends to zero. Every
weak varifold limit on this region is stationary with mass supported on $P$. Testing
its first variation with $X=\chi(z)(z\cdot e)e$ for each normal direction $e\perp P$
identifies its plane distribution with $P$, by stationarity and the displayed normal
tests. Consequently, on buffered smaller regions,
\begin{equation}\label{plat:eq:tilt}
 \int_{M_i\cap B_{\rm in}}|\pi_{T_zM_i}-\pi_P|^2\dd\mu_i(z)\longrightarrow0.
\end{equation}
Here $B_{\rm in}$ denotes a fixed smaller comparison ball, and one first uses a
compactly supported cutoff equal to one there. In addition, smooth monotonicity at
support points and the mass convergence force the supports into a narrowing slab
around $P$ on interior balls.

We apply Allard directly at any putative bad centers $p_i$ in a fixed smaller
comparison ball where the tilt is at least $\delta>0$. Extract $p_i\to p_\infty\in P$.
On a fixed ball around $p_i$, chosen with an outer buffer and limiting continuity
radius, the mass ratios tend to one (by inclusions around $p_\infty$) and the scaled
$L^p$ mean curvature tends to zero, $p>\max\{n,2\}$. The approximants are rectifiable
of unit density and have no boundary in the ball. The theorem gives uniform tangent
H\"older control on a definite smaller ball about each $p_i$. The definite tilt
persists on a smaller fixed neighborhood carrying positive mass by monotonicity,
contradicting integral tilt convergence. Thus the tangent planes align uniformly on
interior regions.

Consider the orthogonal projection onto $P$ over a smaller disk. The uniform tilt
bound makes this projection a local diffeomorphism. It is proper since the graphs lie
in a thin slab disjoint from the upper and lower faces of the cylinder and have no
boundary in its interior. Its image is nonempty, open and closed in the disk. Thus it
is a finite covering. By the area formula and convergence of the mass to that of a
single disk, the covering has degree one for all sufficiently large $i$. Passing back
to the rescaled ambient coordinates preserves the small slope bound. This contradicts
the choice of the translates and gives a fixed neighbourhood with uniform
$C^{1,\alpha}$ estimates.

On these regular inverse charts the exact equation is
$H_{\Gamma_R}+\tr_{T\Gamma_R}\kappa=0$ for $R$ sufficiently large, because a fixed
auxiliary-height window lies entirely on $U\leq-1$. The metric and tensor coefficients
in the graph equation are smooth, and the bounded inverse slopes give uniform
ellipticity. The $C^{1,\alpha}$ bounds from the graphical step give H\"older
coefficients. Interior Schauder and differentiated estimates on smaller charts give
all fixed smooth bounds. Limits have the unique support given by
\eqref{plat:eq:strict} and \eqref{plat:eq:support}; they are smooth vertical
cylinders. In particular the  topological rim is smooth near the marked point. Its two
local sides have constant indicators almost everywhere. Positive perimeter forces the
sides to differ. The support identity \eqref{plat:eq:support} excludes any additional
topological rim on either side, and the openness of $D$ identifies the occupied side
pointwise. The same graphical conclusion holds in the interior of each resulting
regular patch, by this argument at its neighboring regular points (the limiting
tangent there is the unit plane).

We now pass from the local graphs to coordinates along the rim. In these coordinates
the depth $r=-U$ will be an independent variable.
Let $S$ be a whole compact connected regular component of the rim, or take a fixed
compact patch contained in a slightly larger connected regular patch. Choose a smooth
inward collar on a buffered regular neighborhood of this compact set, free of other
rim sheets. For a whole compact regular component this is a tubular collar disjoint
from the rest of the rim. For a partial patch it is understood within a larger patch
of the same regular component, not as disjointness from the neighboring portion of
that component. Local embeddedness and compactness supply this choice. Choose finitely
many overlapping smaller regular charts with a buffer. All deep translates have a
common depth threshold for the smooth one-sheet property in them. Deep levels of $U$
in this collar must lie in its narrow graphical region because $U$ is bounded on fixed
interior compact parts of the collar away from the rim. The local representations of
each such level agree on overlaps by uniqueness of the sheet, giving $\rho=u(r,y)$ at
every sufficiently large depth, not just a subsequence of depths. The original graph
is transverse to its vertical fibers in the inverse chart. More explicitly
$U(u(r,y),y)=-r$ gives $U_\rho u_r=-1$. Since $u>0$ and $u\to0$ along each fiber, the
nonzero derivative $u_r$ is negative. The finite cover and the smooth elliptic
bootstrap give, for each fixed width $A_0$ and order $m$,
\[
 \lim_{t\to\infty}\|u(t+\cdot,\cdot)\|_{C^m([-A_0,A_0]\times S)}=0
\]
on the fixed compact section (on a partial patch take buffered smaller charts). Indeed
every failing sequence would have a smoothly convergent subsequence whose support must
be the vertical cylinder, hence whose inverse height is zero. The threshold is allowed
to depend on $m,A_0$. Smooth positive changes of the inward collar lapse preserve
these conclusions. The collar is smooth across the rim, not merely $C^{1,\alpha}$ with
the correct initial lapse. This is needed for the autonomous inverse equation of
Section~\ref{plat:mod:9}.

The regular part of the  rim is relatively open and a smooth manifold. Its connected
components are relatively open in that part. Since $\mathcal O$ is compact and
contained in it, only finitely many such components meet $\mathcal O$. The
intersection of each with $\mathcal O$ is compact (a component is closed in the
regular part). If the marked intersection is proper in its regular component, it is
contained in a relatively compact connected smooth Dirichlet patch with a larger
regular buffer. Such patches may be constructed by connecting a finite cover of the
compact marks by paths and smoothing a buffered neighborhood. In a compact component
omit a small ball disjoint from the marks. In dimension zero each relevant component
is a point and is whole. If the marked intersection is the entire component, that
component is compact without boundary. The finite selected compact supports can be put
in mutually disjoint spatial neighborhoods. No uniform radius or smoothness assertion
is made near the unmarked singular rim. These conclusions establish the proposition.
\end{proof}

\subsection{The principal eigenvalue of the linearized expansion}\label{plat:mod:8}
We would like to move the graph slightly into $D$ so as to make its expansion strictly
negative. Since the translates converge smoothly to a cylinder, we first study the
effect of a normal variation of its cross-section $S$. The distinction between a
proper open subset of $S$ and the whole of $S$ will be essential.
Let $J$ be the outward expansion linearization of the vertical cylinder, under spatial
normal speed $f$. For the outward spatial normal $\eta$ and its shape tensor
$\mathrm{II}_S$, the normal variation of $H_S$ is $-\Delta_S
f-(|\mathrm{II}_S|^2+\Ric_h(\eta,\eta))f$. Differentiating the tangential trace of
$\kappa$ gives $f\tr_S\nabla_\eta\kappa+2\kappa(\eta,D_S f)$. Hence
\begin{equation}\label{plat:eq:J}
 Jf=-\Delta_Sf+2\kappa(\eta,D_Sf)+
   \bigl(\tr_S\nabla_\eta\kappa-|\mathrm{II}_S|^2-\Ric_h(\eta,\eta)\bigr)f.
\end{equation}

\begin{proposition}[Transverse spectral sign]\label{plat:prop:spectral-sign}
Let $\Omega$ be a connected smooth domain with nonempty boundary compactly contained
in a regular patch of the rim. Then the principal Dirichlet eigenvalue of $J$ on
$\Omega$ is positive. On a closed connected regular component the principal eigenvalue
is nonnegative. For $n=1$ the section is a point and $J=0$.
\end{proposition}
\begin{proof}
Translation in the vertical direction gives a positive solution of the linearized
equation. We shall pair its limit with the principal eigenfunction of the adjoint
\cite{GT,AMS}.
If the section is a point ($n=1$), $J=0$ (all transverse terms and the one-dimensional
spatial Ricci tensor vanish). It is a whole critical section, with no proper Dirichlet
patch. Otherwise the following spectral arguments apply. In the unit inward collar
gauge, the limiting longitudinal Jacobi equation is $-q_{rr}+Jq=0$. On the  deep
inverse graph the equation is autonomous in $r$; $w=-u_r>0$ therefore solves its
homogeneous linearization. On fixed interior patches its coefficients are smoothly
bounded and uniformly elliptic, converging to the cylindrical coefficients. Harnack
and interior differentiation on overlapping charts compare $w$ with its value at a
fixed point of the cross-section and give relative $C^k$ bounds. Normalize on
translates of arbitrarily large depth and take a diagonal limit. We obtain a positive
entire $q$ on the fixed larger regular patch times $\R$. No sign of the zeroth-order
coefficient $c$ is needed for the positive-solution Harnack estimate. If a version
requiring $c\leq0$ is used, lift $w$ to $w e^{\alpha t}$ in one extra bounded
coordinate $t$ and add $\partial_{tt}$ to the operator while replacing $c$ by
$c-\alpha^2$. Choose $\alpha^2\geq\sup c$. The lifted homogeneous equation has
nonpositive zeroth order and uniformly controlled coefficients, so its Harnack
estimate at $t=0$ gives the desired estimate for $w$.

For a proper buffered smooth connected Dirichlet domain $\Omega$ let $\lambda_1$ be
the principal eigenvalue and let $\psi>0$ be the adjoint Dirichlet state. Standard
principal-state theory for the uniformly elliptic operator with principal part
$-\Delta$ gives positive right and adjoint states and $\partial_{\nu_\Omega}\psi<0$ by
Hopf. The transverse boundary is inside the larger regular patch. Green's identity
applied to the entire positive $q$ gives
\begin{equation}\label{plat:eq:m}
 m''=\lambda_1 m+\int_{\partial\Omega}q\,\partial_{\nu_\Omega}\psi,\qquad
 m(r)=\int_\Omega q(r,y)\psi(y)\dd\sigma>0.
\end{equation}
The drift boundary contribution vanishes because $\psi=0$. If $\lambda_1\leq0$, then
$m$ is strictly concave and positive on $\R$, which is impossible. Thus $\lambda_1>0$.
For a whole connected closed component the same identity without the boundary integral
gives $\lambda_1\geq0$. The principal-state existence used here is the classical
compact positive resolvent result (apply a sufficiently large shift, the maximum and
Hopf principles, and the compact positive operator theorem). No general maximum
principle on an unbounded or singular domain is invoked.

For a fixed interior patch, the same argument yields a quantitative gap: if $C_H$
compares the maximum and minimum of the positive entire $q$ on $\overline\Omega$ at
each depth, then
\[\lambda_1(J_\Omega)\geq \frac{\int_{\partial\Omega}(-\partial_\nu\psi)}{C_H\int_\Omega\psi}>0.\]
Indeed $m''\leq(\lambda_1-\delta_\Omega)m$ by the negative boundary flux. Positivity
on the whole real line excludes $\lambda_1<\delta_\Omega$. The lower bound depends on
the choice of $\Omega$ and the larger regular patch on which Harnack is applied.
\end{proof}
\subsection{The critical longitudinal estimate}\label{plat:mod:9}
Suppose now that $S$ is a closed connected regular component for which the principal
eigenvalue is zero. We call the corresponding end critical. Let $\phi$ and $\psi$ be
positive functions on $S$ satisfying
\[
 J\phi=0,\qquad J^*\psi=0.
\]
For every normal variation with speed $f$ we have
\[
 \int_S\psi Jf\,\dd\sigma=0.
\]
Thus no variation of the cross-section alone can give a strictly negative first
variation of the expansion everywhere on $S$. We shall instead change the rate at
which the graph approaches $S$.

To do so we need to compare the vertical component $\beta_U$ of the graph normal with
a function of the depth alone. Harnack's inequality will give a comparison of their
sizes. The essential point is to control the error after logarithmic differentiation.
\begin{proposition}\label{plat:prop:longitudinal} Choose a smooth inward collar with
initial velocity $\partial_\rho=-\phi\eta$ and define $d\pi=\phi\psi\dd\sigma$
normalized to be a probability measure. On the  inverse graph $\rho=u(r,y)$, let
$w=-u_r>0$ and $b(r)=\int_Sw\dd\pi$. Then $b>0$, $b\to0$, $\int_R^\infty b<\infty$,
and, on a sufficiently deep tail,
\begin{equation}\label{plat:eq:repay}
 \partial_r(w/b)=O(b),\qquad \beta_U\asymp b,\qquad
 \frac{P_U(\beta_U)}{|P_U|^2}=-\frac{b'}b+O(b).
\end{equation}
The first estimate holds in every fixed finite derivative norm on fixed-width smaller
strips, after choosing the depth threshold for that norm. All constants concern the
original end and are independent of a later stopping parameter. In particular, $b$
need not be monotone.\end{proposition}

\begin{proof}
We first derive the equation in the collar coordinates and identify the limit of the
normalized translates of $w$. We then estimate the derivative of $w/b$ by applying the
Poincar\'e inequality on $S$. The measure $\pi$ is chosen so that the limiting
transverse operator has integral zero against $\pi$.
We retain the mixed terms in the spatial metric since the choice of $\phi$ fixes only
the initial velocity of the collar. In the product metric $h(\rho,y)+dr^2$, define the
local function $F(\rho,y,r)=\rho-u(r,y)$. Set $\alpha=d\rho-D_yu$, $a^2=|\alpha|_h^2$,
$Z_0^2=a^2+u_r^2$. The outward normal (outward from the inward side) is $-\nabla
F/Z_0$. Write $\mathcal A^{AB}=\bar h^{AB}-F^AF^B/Z_0^2$. The exact expansion equation
is
\[
 -Z_0^{-1}\mathcal A^{AB}\bar\nabla^2_{AB}F+\mathcal A^{ij}\kappa_{ij}=0,
\]
where $A,B$ are ambient indices and $i,j$ spatial. Multiplying by $Z_0$ gives
\[
 \mathcal A^{rr}u_{rr}+2\mathcal A^{ra}u_{ra}+\mathcal A^{ab}u_{ab}
   +\mathcal A^{ij}\Gamma^k_{ij}(h)\alpha_k+Z_0\mathcal A^{ij}\kappa_{ij}=0.
\]
All spatial coefficients are evaluated at $(u,y)$. The covector $\alpha$ satisfies
$\alpha(\partial_\rho)=1$, so on the fixed compact collar
\begin{equation}\label{plat:eq:denominator}
 a^2=|\alpha|_h^2\geq\bigl(\sup|\partial_\rho|_h^2\bigr)^{-1}>0.
\end{equation}
In particular $\mathcal A^{rr}=a^2/Z_0^2$ is bounded away from zero on the bounded-jet
tail. Dividing by it normalizes the principal coefficient in $r$. In particular,
\begin{equation}\label{plat:eq:mix}
 a^{rr}=1,\quad a^{ra}=\frac{u_r\alpha^a}{a^2},\quad
 a^{ab}=\frac{Z_0^2h^{ab}-\alpha^a\alpha^b}{a^2},\qquad
 \alpha^a=h^{a\rho}-h^{ab}u_b.
\end{equation}
The equation is smooth and uniformly elliptic near its limiting zero jet. It is
invariant under $r\mapsto-r$ (odd jets are $u_r,u_{ra}$). At the zero jet
$\partial_\rho=-\phi\eta$, $Z_0=\phi^{-1}$ and $\mathcal A^{rr}=1$. The linearization
of the \emph{unmultiplied expansion} in the inverse-height variation $q$ is $\phi
q_{rr}-J(\phi q)$. Multiplication by $Z_0$ and division by $\mathcal A^{rr}$ at that
jet give $q_{rr}-\phi^{-1}J(\phi q)$ (the expansion itself vanishes there, so
differentiated normalization factors contribute zero). Thus the limiting normalized
operator is
\begin{equation}\label{plat:eq:P0}
 \mathcal P_0=\partial_{rr}+L,\qquad L=-\phi^{-1}J(\phi\,\cdot),\quad L1=0,\quad \int_S Lq\dd\pi=0.
\end{equation}
The last equality is adjointness with $J^*\psi=0$. The invariant probability measure
$\dd\pi$ uses the area form of the fixed limiting section, not the moving area forms
of the inverse graphs.

Since the equation has no explicit dependence on $r$, differentiation shows that
$w=-u_r$ satisfies the homogeneous linearized equation. In the normalized coordinates
its equation is
\begin{equation}\label{plat:eq:w}
 w_{rr}+2C\cdot D_S w_r+B w_r+L_rw+cw=0,
\end{equation}
where $L_r$ includes the transverse second and first order terms only. The
coefficients converge in fixed strip norms to those of \eqref{plat:eq:P0}. Harnack on
overlapping charts of the compact section and buffered strip, followed by
differentiation estimates, gives for each fixed width and order
\begin{equation}\label{plat:eq:rel}
 w\asymp b(r),\qquad \|w\|_{C^k([r-a_0,r+a_0]\times S)}\leq C_{k,a_0}b(r).
\end{equation}
The constants are uniform in large $r$ by smooth strip convergence. Integration of
$w=-u_r$ and $u\to0$ gives $\int_R^\infty b(r)\dd r=\int_Su(R,y)\dd\pi$, and $b\to0$
by strip convergence of $u$. Every sequence of normalized translates
$w(r_j+s,y)/b(r_j)$ has a positive smooth entire subsequential limit $q$ solving
$\mathcal P_0q=0$ and of $\pi$-mean one at $s=0$. A simple minimum principle
identifies it. Define $m_-(s)=\min_S q(s,\cdot)>0$. On any finite cylinder, the affine
interpolation of its two endpoint values solves $\mathcal P_0a=0$ because $L1=0$, and
lies below $q$ at both ends. The classical minimum principle (no lateral boundary)
gives $q\geq a$. Thus $m_-$ is concave and positive on the whole real line, hence
constant. The nonnegative solution $q-m_-$ attains zero, so the strong minimum
principle gives $q\equiv1$. This avoids an entire-cylinder boundedness assumption or a
spectral decomposition.

All normalized translates therefore converge to one in every fixed interior smooth
norm. With $q_t(s,y)=w(t+s,y)/b(t)$ the denominator is constant in $s$. For each
$j\geq1$,
\[
 \frac{b^{(j)}(t)}{b(t)}=\int_S\partial_s^j q_t(0,y)\dd\pi\longrightarrow0.
\]
Differentiating the quotient identities shows that $\mu=b'/b$ and $d=b''/b$ tend to
zero with all their fixed derivatives. This is a consequence of the qualitative
normalized limit, not of the quantitative repayment estimate to be proved. Invariance
and the product rule also give
\begin{equation}\label{plat:eq:invarenergy}
 \int_S qLq\dd\pi=-\int_S|D_Sq|^2\dd\pi.
\end{equation}
To obtain a rate of convergence, we return to the coefficients of the equation.
Reflection of the auxiliary coordinate implies $C,B=O(b)$ in all fixed strip norms:
$C$ is proportional to $u_r$ by \eqref{plat:eq:mix}; the longitudinal first order
coefficient in the linearization of the normalized equation is
\[
 B=2(\partial_{u_r}a^{ra})u_{ra}+(\partial_{u_r}a^{ab})u_{ab}
                  +\partial_{u_r}\mathcal G_{\rm norm}.
\]
The last two coefficient derivatives vanish when $u_r=0$, by parity, and the first
term contains $u_{ra}$. This remains true for nonorthogonal collars. Further, the
longitudinal derivative of every coefficient is $O(b)$ in each fixed norm: the smooth
jet expressions are autonomous. For example a coefficient $A(y,j^2u)$ satisfies
$\partial_r A=D_{j^2u}A[j^2u_r]$. The $C^k$ estimate of this derivative uses the
relative bounds \eqref{plat:eq:rel} for $w=-u_r$ through order $k+2$ and ordinary
bounded derivatives of $u$ on the larger strips. Each differentiated product contains
at least one such relative factor. There is no use of a bound on $(w/b)_r$ here. The
undifferentiated $L_r-L$ and $c$ need only tend to zero. We do not assume a rate for
them.

We can now estimate the variation of the normalized function along the cylinder. The
normalization gives a derivative of mean zero on each section. Differentiating the
equation also introduces a scalar term involving the third derivative of $b$. We
eliminate this term by taking the mean before estimating the remaining terms.

Put $v=w/b$, $\mu=b'/b$, $d=b''/b$. If $S$ is a point, $v\equiv1$ and the projected
arguments are unnecessary. Otherwise fix its positive Poincar\'e constant $\lambda_P$
in the invariant probability measure.
Define the transverse operator
\[
 \mathcal E=L_r-L+2\mu C\cdot D_S+c+\mu B.
\]
It is $o(1)$ in coefficient norms and $\mathcal E_r=O(b)$ by the preceding coefficient
estimates, including terms with bounded $\mu'$ multiplying $B,C=O(b)$. Dividing
\eqref{plat:eq:w} by $b$ gives
\[
 \mathcal P_0v+2C\cdot D_Sv_r+(2\mu+B)v_r+(\mathcal E+d)v=0.
\]
Put $z=v_r$, so $\avg{z}=0$. Define
\begin{align*}
 \mathcal A_z={}&\mathcal P_0+2C\cdot D_S\partial_r+(2\mu+B)\partial_r\\
 &+\mathcal E+d+2C_r\cdot D_S+2\mu'+B_r.
\end{align*}
Differentiation yields $\mathcal A_z z=-\mathcal E_r v-d'v$. Taking the fixed
transverse mean eliminates $d'$ exactly, since $\avg{v}=1$:
\begin{equation}
 \mathcal A_z z-v A(r)=F_1,\qquad
 A(r)=\avg{\mathcal A_z z},\quad F_1=-\mathcal E_rv+v\avg{\mathcal E_rv}=O(b).
 \label{plat:eq:normalized-zproj}
\end{equation}
Write $\mathcal A_z=\partial_{rr}+2C\cdot D_S\partial_r+(2\mu+B)\partial_r+\mathcal
T_r$, with $\mathcal T_r\to L$. On the fixed closed section, integration by parts
gives the exact lower-order mean
\begin{equation}
 A(r)=\avg{(\mathcal T_r^{*,\pi}1)z+(B-2\Div_\pi C)z_r}.
 \label{plat:eq:normalized-mean}
\end{equation}
Here $\Div_\pi$ and the adjoint use $\pi$. The mean of $z_{rr}$ vanishes identically,
as does that of $2\mu z_r$. Since $L^{*,\pi}1=0$, the coefficients in
(\ref{plat:eq:normalized-mean}) are $o(1)$. In particular $|A|\leq
o(1)(\|z\|_2+\|z_r\|_2)$. This is the effective first-order nature of the nonlocal
term, with no second longitudinal derivative restored.

Set $E=\avg{z^2}$. Pair (\ref{plat:eq:normalized-zproj}) with $z$. The limiting term
equals $\frac12E''-\|z_r\|_2^2-\|D_Sz\|_2^2$. Integrate mixed terms once in $y$, for
example $\avg{2z C\cdot D_Sz_r}=-2\avg{z_r(C\cdot D_Sz+z\Div_\pi C)}$, and transverse
second-order errors once in $y$. Smooth convergence of those coefficients and their
transverse derivatives allows absorption into the two gradient terms plus a small
multiple of $E$. The mean term is bounded by $o(1)\|z\|_2(\|z\|_2+\|z_r\|_2)$, since
$v$ is bounded. Hence for arbitrarily small fixed $\delta>0$ on a sufficiently deep
tail,
\[
 \tfrac12 E''\geq(1-\delta)(\|z_r\|_2^2+\|D_S z\|_2^2)-\delta E-Cb\sqrt E.
\]
The Poincar\'e inequality for the fixed positive smooth density and mean-zero $z$ gives
\begin{equation}
 E''-c_0 E\geq-C_0 b^2,\qquad c_0>0.\label{plat:eq:normalized-var}
\end{equation}
Because $(b^2)''/b^2=2d+2\mu^2\to0$, the function $Mb^2$ is a comparison supersolution
for $E$ on a sufficiently deep tail when $M$ is sufficiently large, also satisfying
$Mb(R)^2\geq E(R)$. Both terms tend to zero at infinity. A positive maximum of
$E-Mb^2$ is impossible, giving $E\leq Mb^2$ without assuming boundedness of $z/b$.

Integrate the energy inequality against a nonnegative cutoff on fixed interior strips
and integrate $E''$ twice. Using $b(r)\asymp b(t)$ on such strips gives
$\|z\|_{H^1}\leq C b(t)$ on the smaller strip. Restore the mean using the ordinary
local equation $\mathcal A_z z=F_1+vA$. Equation (\ref{plat:eq:normalized-mean}) gives
$\|A\|_{H^j(I)}\leq C_j\|z\|_{H^{j+1}(I\times S)}$. Multiplication by $v$ preserves
the estimates. Interior elliptic $H^{j+2}$ estimates on nested strips bootstrap from
$H^1$ through every required order, with $F_1=O(b(t))$ in the corresponding norms.
Taking $m>n/2$ and applying Sobolev embedding proves $\|z\|_\infty\leq Cb(t)$. This
gives the quantitative relative estimate by scalar variance and local elliptic
estimates.

For example, for the supremum estimate we may take $m=\max(3,\lfloor n/2\rfloor+1)$.
The preceding argument uses the relative estimates for $w$ through order $m+4$,
convergence of the normalized translates through order $m+3$, and convergence of the
coefficients through order $m+2$, with the $O(b)$ estimates through order $m+1$. Since
the coefficients involve at most second derivatives of $u$, smooth convergence through
order $m+8$ on larger strips suffices. Proposition~\ref{plat:cert:marked} gives this
convergence for each fixed $m$. Increasing $m$ gives the higher derivative estimates.

It remains to express the estimate in terms of the original height $U$. The implicit
level relation gives $dr=-\alpha/w$, $DU=\alpha/w$ and, exactly,
\[
 \beta_U=w/Z_0,\qquad P_U=\alpha^\sharp/Z_0,
 \qquad \frac{Dr}{|Dr|^2}=\partial_r-\frac{w\alpha^a}{a^2}\left.\partial_{y^a}\right|_r.
\]
The last equality is checked by applying the spatial vector field to $r$ and the
collar functions $y^a$. Smooth collar bounds give $Z_0\asymp1$, $\partial_r\log
Z_0=O(b)$, and bounded transverse derivatives of $\log\beta_U$ by \eqref{plat:eq:rel}.
Also $\partial_r\log w=b'/b+O(b)$ since $v\to1$ and $v_r=O(b)$. The spatial formula,
with $P_U=-\beta_U Dr$, gives
\[
 \frac{P_U(\beta_U)}{|P_U|^2}=-\frac{Dr}{|Dr|^2}(\log\beta_U)
        =-\frac{b'}b+O(b).
\]
This proves \eqref{plat:eq:repay}.\end{proof}

\subsection{Deformation near the strictly stable part of the rim}\label{plat:sec:spatial-deform}

We now construct the deformations needed for the distance comparison. Consider first a
proper patch containing the marked points of a regular component, or a closed
component with positive principal eigenvalue. In either case
Proposition~\ref{plat:prop:spectral-sign} gives $\lambda_1>0$. The sign of the
variation on the limiting cylinder therefore persists on all sufficiently deep
translates.
Let $\phi$ be the positive principal eigenfunction of $J$. The spatial inward
variation with normal speed $-\phi$ gives derivative of $\Theta$ equal to
$-J\phi=-\lambda_1\phi<0$. On a proper patch multiply by a fixed smooth transverse
cutoff equal to one on a neighborhood of all its marks. Extend to a smooth spatial
vector field in a fixed collar, with support within the regular buffer and equal to
the chosen displacement at the rim. Let $\Psi_\epsilon$ denote its flow (compose the
finitely many flows on disjoint supports). Lift this diffeomorphism by leaving
auxiliary height fixed. The moved graph is that of $U\circ\Psi_\epsilon^{-1}$ on the
moved phase. On the compact selected marked portion the cylinder variation has a
uniformly strict sign. Convergence of the translated graphs in $C^2$ gives a fixed
depth beyond which the variation at $\epsilon=0$ is at most $-2c$, for some $c>0$. Its
second $\epsilon$ derivative is uniformly bounded there, since the original jets lie
in a compact regular graph regime and the flow is fixed smooth. The undeformed deep
expansion is zero. Thus for all sufficiently small $\epsilon>0$, uniformly on that
whole original deep neighborhood, the deformed height satisfies
\begin{equation}\label{plat:eq:spatmargin}
 -\Theta_{\rm moved}=\widetilde\beta\Bop_\kappa H_\epsilon^{\rm pre}\geq c\epsilon.
\end{equation}
The same range of $\epsilon$ works at every depth beyond the chosen threshold. Where
the cutoff varies, the expansion may have either sign. The deep part of that region
lies near the unmarked rim and will be excluded by the causal comparison in
Section~\ref{plat:mod:11}. Its remaining part lies in a fixed compact subset of $D$.

\subsection{Deformation on a critical end}\label{plat:mod:10}

On a critical end we keep the level sets of $U$ fixed and change their heights. More
precisely, we replace $U$ by $F_\epsilon(U)$ with $F_\epsilon'\geq1$. The derivative
may become infinite at a finite depth. We stop there and retain only the part of the
end preceding that level. We shall see that a weighted maximum cannot occur at the new
boundary.
The choice of $F_\epsilon$ is dictated by \eqref{plat:eq:repay}. If
$k(r)=F_\epsilon'(-r)$ and $q=1-k^{-2}$, the leading terms in the expansion involve
$q'/2+qb'/b$. We can prescribe their sign by choosing $Q=b^2q$, since
\[
 \frac{q'}2+q\frac{b'}b=\frac{Q'}{2b^2}.
\]
The integrability of $b$ allows us to keep $Q$ positive while making $-Q'/b$ large compared with $Q$.
On the end under consideration $\Bop_\kappa U=0$ for $r\geq1$. By
Proposition~\ref{plat:prop:longitudinal} we may choose $R>1$ so that throughout $r\geq
R$, writing $\beta=\beta_U$, $P=P_U$,
\[
 c_- b\leq\beta\leq c_+b,\quad \beta\leq1/2,\quad |P|^2\geq3/4,\quad
 \left|\frac{P(\beta)}{|P|^2}+\frac{b'}b\right|\leq C_e b.
\]
Put $a(r)=\int_r^\infty b(s)\dd s$, which is positive and tends to zero. For $R$
sufficiently deep (specified below) define
\begin{equation}\label{plat:eq:profile}
 Q_\epsilon(r)=\frac{\epsilon b(R)^2}{2}\left(1+\frac{a(r)}{a(R)}\right),\quad
 q_\epsilon=Q_\epsilon/b^2,\quad k=(1-q_\epsilon)^{-1/2},\quad
 \Lambda=(1-\beta^2q_\epsilon)^{-1/2}.
\end{equation}
For $0<\epsilon<1$, write $q_\epsilon=\epsilon\mathfrak q$ with a fixed smooth
$\mathfrak q>0$ on the original tail. Then $\mathfrak q(R)=1$ and $\mathfrak
q\to\infty$ since $b\to0$ and $Q_\epsilon/\epsilon$ is bounded below by $b(R)^2/2$.
The first stopping level
\[
 r_\epsilon=\inf\{r\geq R:q_\epsilon(r)=1\}
\]
is finite and greater than $R$; $0<q_\epsilon<1$ before it, regardless of oscillations
of $b$ or $q_\epsilon$. The first stopping level tends to infinity as $\epsilon\to0$,
by uniform smallness on fixed compact depth intervals. Extend the profile formula
backwards on a fixed transition strip $[R-1,R]$ (choose $R-1$ in the regular inverse
collar), multiplying it there by a nonnegative smooth cutoff, zero near $R-1$ and one
near $R$. It is less than one there for sufficiently small $\epsilon$. Put $k=1$
before the transition. On the retained critical end use the height
\begin{equation}\label{plat:eq:anchoredstop}
 H^{\rm cr}_\epsilon(r,y)=-(R-1)-\int_{R-1}^r k(s)\dd s\qquad (r<r_\epsilon).
\end{equation}
This agrees smoothly with $U=-r$ before the transition and is at most $U$, since
$k\geq1$. On fixed interior compacts its difference from $U$ is $O(\epsilon)$ in
$C^2$.

On the deep tail $H^{\rm cr}_\epsilon=F_\epsilon(U)$ with $F_\epsilon'=k$. Directly from the definitions,
\[
 \widetilde P=\Lambda P,\qquad \widetilde\beta=\beta\Lambda/k.
\]
Using the original zero-expansion equation and $P(r)=-|P|^2/\beta$, the exact divergence formula is
\begin{align}
 \widetilde\beta\Bop_\kappa H^{\rm cr}_\epsilon
 &=P(\Lambda)+(\Lambda-1)(\tr\kappa+\Lambda\kappa(P,P))\notag\\
 &=\Lambda^3\beta\bigl(q_\epsilon P(\beta)-\tfrac12q_\epsilon'|P|^2\bigr)
      +(\Lambda-1)(\tr\kappa+\Lambda\kappa(P,P)).\label{plat:eq:stopid}
\end{align}
For any positive $q<1$ with $Q=b^2q$ nonincreasing, set $e=P(\beta)/|P|^2+b'/b$. Then
the bracket in \eqref{plat:eq:stopid} equals $|P|^2(qe-Q'/(2b^2))$. The bounds on
$\beta$, $|P|$, $e$ and $\Lambda$ give fixed constants $c_*,C_*>0$ (valid uniformly on
the whole original sufficiently deep tail) such that
\begin{equation}\label{plat:eq:budget}
 N:=\widetilde\beta\Bop_\kappa H^{\rm cr}_\epsilon\geq c_*\frac{-Q'}{b}-C_*Q.
\end{equation}
Indeed $1\leq\Lambda\leq2/\sqrt3$, and the derivative term is bounded below by
$(3c_-/8)(-Q'/b)$, so this value is admissible for $c_*$. The $qe$ term and the tensor
remainder have absolute value at most a constant times $b^2q=Q$, since $|e|\leq C_e b$
and $\Lambda-1\leq C\beta^2q$. Fix the tail constants first (they remain valid on
every deeper tail), then deepen $R$ so $c_* /(2a(R))-C_*\geq1$. The function
$Q_\epsilon$ in \eqref{plat:eq:profile} lies between $\epsilon b(R)^2/2$ and $\epsilon
b(R)^2$, and $-Q_\epsilon'/b=\epsilon b(R)^2/(2a(R))$. Thus
\begin{equation}\label{plat:eq:stopmargin}
 \boxed{\widetilde\beta\Bop_\kappa H^{\rm cr}_\epsilon\geq\epsilon b(R)^2>0.}
\end{equation}

Thus the lower bound is independent of the distance to the stopping level, even though
the derivative of the new height may diverge there. On the fixed transition strip the
change in the expansion is $O(\epsilon)$. Since there are only finitely many critical
components, we can take the same range of $\epsilon$ for all of them.

At the stopping section, \eqref{plat:eq:anchoredstop} either tends to $-\infty$ or has
a finite limit. In the finite case the inward difference quotient is infinite: along
$r=r_\epsilon-s$ the height gain is $\int_{r_\epsilon-s}^{r_\epsilon}k\dd r$, whose
ratio to $s$ tends to infinity since $k\to\infty$. At the first stopping level,
$q_\epsilon'(r_\epsilon)\geq0$. If it is positive, $1-q_\epsilon(r)\sim
q_\epsilon'(r_\epsilon)(r_\epsilon-r)$, so the integral converges and
\[
 H^{\rm cr}_\epsilon(r)-H^{\rm cr}_\epsilon(r_\epsilon)
 \sim 2\sqrt{\frac{r_\epsilon-r}{q_\epsilon'(r_\epsilon)}}.
\]
If the derivative vanishes, smoothness at the finite hit implies $0<1-q_\epsilon\leq
C_\epsilon(r_\epsilon-r)^2$ from the retained side, so the integral diverges and the
height tends to $-\infty$. In either case the appropriate upper semicontinuous
boundary value is defined. Local constants may depend on $\epsilon$. No transversality
or monotonicity hypothesis is needed.  The wall itself is a smooth original finite
level of $U$, by the inverse collar preparation.

\subsection{Deformation of the selected cap and causal exclusion}\label{plat:mod:11}
The two deformations change the domain in different ways. Near a strictly stable part
of the rim we move the domain by the spatial flow $\Psi_\epsilon$. On a critical end
we remove the portion beyond the stopping level. We denote the resulting open subset
of $\Sigma$ by $D_\epsilon$. We first collect the properties of its height
$H_\epsilon$ and then explain why the rest of the rim requires no deformation.
\begin{proposition}\label{plat:hyp:deformation}
For the selected proper cap $D,U$ of the monotone reaction, with causally marked set
$\mathcal O$ for one fixed later Cauchy slice $\Sigma_s$, there are open sets
$D_\epsilon$, smooth heights $H_\epsilon$ on them, and spatial diffeomorphisms
$\Psi_\epsilon$ satisfying the following for all sufficiently small $\epsilon>0$:
\begin{enumerate}[label=(\roman*)]
\item Each compact subset of $D$ is eventually contained in $D_\epsilon$ and
$H_\epsilon\to U$ locally uniformly there.
\item $D_\epsilon\subset\Psi_\epsilon(D)$, $\Psi_\epsilon^{-1}\to\mathrm{id}$
uniformly, and the heights extend upper semicontinuously to the retained closures,
with a common finite upper bound and
\begin{equation}\label{plat:eq:upper}
\overline H_\epsilon\leq\overline U\circ\Psi_\epsilon^{-1}+C_*,
\end{equation}
where $\overline U=-\infty$ at the original rim and $C_*$ is fixed. At every
finite-height boundary point there is a smooth inward path with infinite positive
height-gain quotient.
\item On a fixed open neighborhood $V$ of $\mathcal O$, $B_\kappa H_\epsilon\geq
m(\epsilon)>0$ on $V\cap D_\epsilon$. This margin is uniform in retained depth.
\end{enumerate}
\end{proposition}
\begin{proof}
By Proposition~\ref{plat:cert:marked}, choose the finite family of buffered regular
regions containing all the marks, with disjoint spatial neighborhoods for distinct
selected components. For a proper Dirichlet patch choose the transverse cutoff to
equal one on an open neighborhood of its compact marked subset, with closure inside
the buffered patch. Proposition~\ref{plat:prop:spectral-sign} makes each such patch
strictly stable. A whole closed component is either strictly stable or critical. In
the strictly stable regions fix the spatial vector fields of
Section~\ref{plat:sec:spatial-deform}. Their supports are disjoint from the full
buffered collars of the whole critical components. Their combined spatial flow
$\Psi_\epsilon$ is a smooth global diffeomorphism of the compact base, is the identity
on those critical collars, and $\Psi_\epsilon^{\pm1}\to\mathrm{id}$ smoothly. Fix the
common depth thresholds for the stable estimate \eqref{plat:eq:spatmargin} before
choosing $\epsilon$.

For each whole critical component $S$, use the principal inward gauge and the fixed
deep threshold $R_S$ of Section~\ref{plat:mod:10}. Write $r_{\epsilon,S}$ for the
first stopping level on its entire closed cross-section. Let $T_{\epsilon,S}$ be the
part of that end with $r\geq r_{\epsilon,S}$ in its inward collar. The inverse-graph
construction gives a genuine full tubular end: by taking $R_S$ sufficiently deep,
every such level lies strictly inside the fixed collar, and has no transverse
boundary. Thus $T_{\epsilon,S}$ is relatively closed in $D$, and its only relative
boundary in $D$ is the smooth finite original level $r=r_{\epsilon,S}$. No lateral
wall is introduced. The sets $T_{\epsilon,S}$ escape every compact subset of $D$ as
$\epsilon\downarrow0$, because the stopping levels tend to infinity. Define
\begin{equation}\label{plat:eq:retained-domain}
 D_\epsilon=\Psi_\epsilon\left(D\setminus\bigcup_{S\,{\rm critical}}T_{\epsilon,S}\right).
\end{equation}
On a retained critical end use $H_\epsilon^{\rm cr}$ from
\eqref{plat:eq:anchoredstop}, including its fixed shallow transition. Outside these
collars put $H_\epsilon=U\circ\Psi_\epsilon^{-1}$. On the overlap the flow is the
identity and the critical profile agrees with $U$ on an open buffer. Hence the two
definitions agree smoothly, with no gluing error in the optical equation. The supports
are fixed and disjoint, and the number of profiles is finite, so one common
sufficiently small parameter works for all of them. The domain is open. For every
compact $C\Subset D$, a larger compact interior buffer contains
$\Psi_\epsilon^{-1}(C)$ for all sufficiently small $\epsilon$ and is eventually
disjoint from the trimmed tails. Hence $C\subset D_\epsilon$ eventually. Smooth
dependence of the flow and the $C^2$ convergence of the fixed profiles on interior
compacts give $H_\epsilon\to U$ there, in particular locally uniformly. This proves
(i).

The critical profiles have $k\geq1$, so their heights are at most $U$. Elsewhere the
height equals the pulled-back original height. In particular
\[
 H_\epsilon(x)\leq U(\Psi_\epsilon^{-1}x)\quad(x\in D_\epsilon).
\]
The boundary of $D_\epsilon$ is contained in the moved original rim and the finitely
many stopping walls. Extend $U$ by $-\infty$ on its rim. Uniform blow-down makes this
an upper semicontinuous extension $\overline U$ to $\overline D$. At every surviving
old rim point the preceding height bound forces the retained height to tend to
$-\infty$. At the finite-depth stopping walls the height is the one-variable profile
\eqref{plat:eq:anchoredstop}, with the boundary values and inward difference quotients
proved in Section~\ref{plat:mod:10}. In particular the limit exists in $[-\infty,\sup
U]$, independently of the transverse point. The bound extends to the retained closure,
either directly at these wall limits or by the upper semicontinuity of $\overline
U\circ\Psi_\epsilon^{-1}$ at the old rim. Thus (ii) holds with $C_*=0$. We require no
gradient bound at the finite-height stopping walls.

We finally choose the neighbourhood $V$ in (iii). On each strictly stable patch take a
neighbourhood of the marked points whose closure lies where the cutoff is one. On this
smaller patch \eqref{plat:eq:spatmargin} holds beyond a fixed depth. On a critical
component \eqref{plat:eq:stopmargin} holds from $R_S$ up to the stopping level.

Since the rim is embedded near the marked points, the inward collars contain all
points of $D$ sufficiently close to these points. Moreover, $U\to-\infty$ uniformly at
the rim. Thus we can choose an open neighbourhood $W$ of $\mathcal O$ such that each
point of $W\cap D$ lies in one of the collars beyond the corresponding fixed depth.
Choose $V$ with $\mathcal O\subset V\Subset W$. Uniform convergence of
$\Psi_\epsilon^{-1}$ to the identity gives
\[
 \Psi_\epsilon^{-1}(V\cap D_\epsilon)\subset W\cap D
\]
for all sufficiently small $\epsilon$. On the critical collars the flow is the
identity, and on the strictly stable collars only the spatial deformation acts. In
particular neither transition region meets $V\cap D_\epsilon$.

Let $c>0$ be the minimum of the finitely many stable constants of
\eqref{plat:eq:spatmargin} and critical constants $b_S(R_S)^2$ of
\eqref{plat:eq:stopmargin}, omitting regions of a type that does not occur. If
$\mathcal O$ is empty, take $V=\varnothing$ and $c=1$. In each nonempty favorable
region the normalized trace satisfies $\widetilde\beta B_\kappa H_\epsilon\geq
c\epsilon$, and $0<\widetilde\beta\leq1$. Hence
\[
 B_\kappa H_\epsilon\geq c\epsilon\quad\text{on }V\cap D_\epsilon,
 \qquad m(\epsilon)=c\epsilon.
\]
This proves (iii).
\end{proof}
\subsubsection{Localization of the maximizing points}
Let $q\in J^+(\Sigma_s)$. We consider the maximum of
\[
 \overline H_\epsilon(x)+d(x,q)
 \quad\text{on}\quad \overline D_\epsilon\cap J^-(q).
\]
We claim that there is a compact set $K_0\Subset D$, independent of $q$ and of all
sufficiently small $\epsilon$, such that every maximizing point with positive timelike
separation lies in $V\cap D_\epsilon$ or in $K_0$.

First, a point where $\overline H_\epsilon=-\infty$ cannot give a finite maximum. At a
boundary point of finite height, take a maximizing timelike segment to $q$ and fix a
point on its initial portion in a convex normal neighbourhood. The distance to this
intermediate point plus the length of the remaining segment gives a smooth lower
support for $d(\cdot,q)$. Along the inward path in
Proposition~\ref{plat:hyp:deformation}(ii) this support has finite derivative, whereas
the inward difference quotient of the height tends to $+\infty$. Hence the maximum is
attained in the interior.

We next exclude a neighbourhood of the unmarked part of the rim outside $V$. Choose
$V_0$ containing $\mathcal O$ with closure inside $V$ and put $F_0=\partial D\setminus
V_0$. If the marks are empty take both neighborhoods empty. By \eqref{plat:eq:marks},
\[
 Y=J^+(F_0)\cap\Sigma_s\ \subset\ I^+(D)\cap\Sigma_s.
\]
It is compact. Cover it by chronological futures of finitely many fixed points $z_i\in
D$, obtaining an open cover $W_s=\bigcup_i I^+(z_i)\cap\Sigma_s$. Closedness of causal
pairs on the compact slice product yields a buffered ambient neighborhood $E$ of $F_0$
with $J^+(E)\cap\Sigma_s\subset W_s$. Otherwise a sequence of origins tending to $F_0$
with crossings outside $W_s$ would have a causal limiting pair violating the cover. If
$Y$ is empty the same argument excludes all causal crossings near $F_0$ without any
competitors. If $F_0$ is empty no exclusion is needed.

Let $M_s=\max_{\Sigma\times\Sigma_s}d$, finite because the two slices are fixed
compact sets. When $Y$ is nonempty, shrink $E$ so that on the intersection of a
slightly larger neighbourhood with $D$ we have
\[
 U<\min_i U(z_i)-M_s-C_*-5.
\]
This is possible by uniform blow-down. Since $\Psi_\epsilon^{-1}\to\mathrm{id}$
uniformly, \eqref{plat:eq:upper} and the convergence $H_\epsilon(z_i)\to U(z_i)$ give
the following strict inequality. For each $x\in E\cap\overline D_\epsilon$ with a
causal crossing $y\in\Sigma_s$, a competitor $z_i\ll y$ satisfies
\begin{equation}\label{plat:eq:prefix}
 H_\epsilon(z_i)+d(z_i,y)>\overline H_\epsilon(x)+d(x,y)+1.
\end{equation}
To see why this suffices, let a maximizing segment from $x$ to $q$ cross $\Sigma_s$ at
$y$. Both subsegments maximize. Hence
\[
 d(x,q)=d(x,y)+d(y,q),\qquad
 d(z_i,q)\geq d(z_i,y)+d(y,q).
\]
Adding $d(y,q)$ to \eqref{plat:eq:prefix} shows that the weighted distance from $z_i$
is strictly greater than that from $x$. The same finite set of interior points works
for every $q\in J^+(\Sigma_s)$.

The open set $V\cup E$ contains $\partial D$. Choose $\delta>0$ such that the
$2\delta$ spatial neighborhood of $\partial D$ lies in $V\cup E$. For sufficiently
small $\epsilon$, the uniform spatial displacement under $\Psi_\epsilon^{-1}$ is less
than $\delta$. Every remaining retained point $x$ outside $V\cup E$ has distance at
least $2\delta$ to the original rim. Since $\Psi_\epsilon^{-1}x\in D$, a shortest
spatial path of length less than $\delta$ joins it to $x$. Such a path cannot cross
$\partial D$. Hence $x\in D$ and lies in the fixed compact set
\begin{equation}\label{plat:eq:compact-core}
 K_0=\{x\in\overline D:d_h(x,\partial D)\geq\delta\}\Subset D.
\end{equation}
We may enlarge $K_0$ to include the compact portions of the transition regions. The
remaining portions outside $V$ close to the rim have already been excluded by the
comparison on $\Sigma_s$. If $\mathcal O$ is empty the same argument applies with
$V=\varnothing$.

\subsection{Exclusion of a proper cap}\label{plat:mod:13}
Suppose the distance from a compact subset of $D$ to future points were unbounded. We
could then choose the terminal points so far to the future that \eqref{plat:eq:trace}
rules out a weighted maximum in $V$. By the preceding localization, the maxima would
remain in $K_0$. We show that the resulting interior contact is incompatible with the
behaviour of $U$ at the rim.
\begin{proposition}\label{plat:prop:lifetime}For the selected proper cap of
Section~\ref{plat:mod:4}, every compact $C\Subset D$ satisfies
\begin{equation}\label{plat:eq:lifetime}
 \sup_{p\in C,\ q\in J^+(\Sigma_s)}d(p,q)<\infty.
\end{equation}
In particular, future timelike completeness in this orientation excludes such a proper
selected cap.\end{proposition}

\subsubsection{Rigidity at an interior point of contact}\label{plat:mod:12}
We first prove the rigidity statement used in the argument. We have no uniform bound
on the initial velocities of maximizing segments from arbitrary points of $D$. We
therefore take a lower limit of the distance functions and recover the initial
velocities only where we have a smooth function touching this limit from below. In
this step we use global hyperbolicity and the timelike convergence condition.
\begin{proposition}\label{plat:prop:contact}
Let $D\subset\Sigma$ be connected and open, and suppose $U\in C^\infty(D)$ satisfies
$B_\kappa U\geq0$. Let $M_j\to+\infty$ and $B_j(x)=M_j-d(x,q_j)$ for terminal events
$q_j$. Assume $B_j\geq U-o(1)$ uniformly on each compact subset of $D$, and that
$x_j\to x_*\in D$ with $B_j(x_j)\to U(x_*)$. Then the lower relaxed limit $B_*$ equals
$U$ throughout $D$, and $D^2U-W_U\kappa=0$ throughout $D$. In particular, if $D$ is
proper and $U$ blows down uniformly at its boundary, these hypotheses are
impossible.\end{proposition}
\begin{proof}
Put
\[
 B_*(x)=\liminf_{\substack{j\to\infty\\y\to x}}B_j(y).
\]
The lower bound on compact subsets implies $B_*\geq U$, and the given sequence of
contact points yields $B_*(x_*)=U(x_*)$. At this stage the lower semicontinuous
function $B_*$ may take the value $+\infty$ elsewhere.

Let a smooth function $\varphi$ touch $B_*$ from below at a finite point $x_0$.
Subtract a small fourth-order coordinate function to make the contact strict, without
changing its two-jet at $x_0$. On a sufficiently small closed coordinate ball
$K\Subset D$ around $x_0$, take a recovery subsequence and points $z_j\to x_0$ with
$B_j(z_j)\to B_*(x_0)$. Minimize $B_j-\varphi$ over $K$, obtaining $y_j$. For any
accumulation point $\bar y\in K$,
\[
 B_*(\bar y)-\varphi(\bar y)\leq\liminf_j(B_j(y_j)-\varphi(y_j))
 \leq\limsup_j(B_j(z_j)-\varphi(z_j))=0
\]
along the corresponding subsequence. Strict contact forces $\bar y=x_0$. Thus $y_j\to
x_0$, the minimizing points are interior eventually, and $B_j(y_j)\to B_*(x_0)$. Their
separation $\ell_j=M_j-B_j(y_j)$ tends to infinity, so in particular they are timelike
related to $q_j$. The local maximum of $\varphi+d(\cdot,q_j)$ at $y_j$ is admissible
for Section~\ref{plat:mod:1}. Passing to the limit in $\Bop_\kappa\varphi(y_j)\leq
n/\ell_j$ gives
\begin{equation}\label{plat:eq:lowertest}
 \Bop_\kappa\varphi(x_0)\leq0.
\end{equation}
The subsequence used here may depend on the point and on the test function. The
inequality holds for every smooth lower test at every finite point of the same
function $B_*$.

Let $v=B_*-U\geq0$. Its zero set is relatively closed and nonempty. At each finite
point, every smooth lower test $\varphi$ for $v$ satisfies
\begin{equation}\label{plat:eq:comparison}
 \Bop_\kappa(U+\varphi)-\Bop_\kappa U\leq0
\end{equation}
by \eqref{plat:eq:lowertest} and $\Bop_\kappa U\geq0$. On a compact interior chart
this operator difference can be written
$a^{ij}(x,D\varphi)\partial_{ij}\varphi+c^i(x,D\varphi)\partial_i\varphi$. Indeed the
leading matrix is $A(DU+D\varphi)$, and the differences in the coefficients acting on
the fixed two-jet of $U$ and on $\kappa$ are controlled by integration along the slope
segment; Christoffel terms are first order. Thus for $|D\varphi|\leq1$ (in fixed
coordinates) there are uniform positive ellipticity bounds and bounded drift. No
dependence on the value of $\varphi$ occurs.

If the zero set does not fill the connected domain, choose a small closed coordinate
ball $\overline B_R(y)\Subset D$ whose interior lies in $\{v>0\}$ and whose boundary
touches the zero set. Such a ball is obtained near a relative boundary point of the
zero set by taking distance to that closed set from a nearby positive point within a
smaller chart. On $R/2\leq|x-y|\leq R$ set $\psi=\delta(e^{-\alpha |x-y|^2}-e^{-\alpha
R^2})$. For ellipticity bounds $\lambda,\Lambda$ and drift bound $C$, the operator
difference is bounded below by
\[
 \delta e^{-\alpha|x-y|^2}(\alpha^2\lambda R^2-2\alpha n\Lambda-2\alpha CR)>0
\]
when $\alpha$ is fixed large and $\delta>0$ is then sufficiently small to control its
gradient. On the inner sphere, lower semicontinuity on a compact subset of $\{v>0\}$
provides a positive lower bound (including the possibility that all values are
infinite). Decrease $\delta$ so $v\geq\psi$ there. The outer sphere has $\psi=0\leq
v$. If comparison failed inside, $v-\psi$ would attain a negative interior minimum at
a finite point. A constant translate of $\psi$ would be a lower test contradicting
\eqref{plat:eq:comparison}. Hence comparison holds on the annulus. At the tangency
point on the outer sphere $\psi$ itself is a lower test: on the exterior it is
nonpositive and $v\geq0$, while on the interior the annular comparison holds. The same
strict operator inequality contradicts \eqref{plat:eq:comparison}. Thus
\begin{equation}\label{plat:eq:contact}
 B_*=U\qquad\text{on }D.
\end{equation}
In particular, the argument proves finiteness throughout $D$. The ellipticity bounds
used in the comparison involve only the gradients of the smooth barriers on a compact
chart.

We have proved $B_*=U$. To recover the full tensor, we apply the distance estimate a
second time, now on the shifted hypersurfaces of Section~\ref{plat:mod:1}.
Fix $x_0\in D$ and the strict lower test $\varphi=U-|x-x_0|^4$ in a coordinate chart.
Its first and second jets agree with $U$ at $x_0$. Recovery gives $y_j\to x_0$,
$\ell_j\to\infty$ with local weighted maximality for this fixed test. The initial
directions given by \eqref{plat:eq:first} converge. Use the smooth local geodesic tube
for the field of $\varphi$, with a common short nonsingular interval for nearby
labels. For each sufficiently small fixed $a>0$, the shifted section estimate
\eqref{plat:eq:shifttrace} gives $-\theta_j(a)\leq n/(\ell_j-a)$. Here the section
level is chosen separately for each initial label. The expansion at that geodesic
point is the expansion of the same smooth gradient congruence. By smooth local
dependence, $-\theta(a)\leq0$ along the tube from $x_0$. But $-\theta(0)=\Bop_\kappa
U(x_0)\geq0$ and Raychaudhuri makes $-\theta$ nondecreasing. Thus $-\theta$ vanishes
on the short interval, and its derivative at zero implies $|K^{\rm opt}_0|^2=0$. By
\eqref{plat:eq:optshape},
\begin{equation}\label{plat:eq:fulltensor}
 D^2U-W_U\kappa=0\quad\text{at every }x_0\in D.
\end{equation}
 This argument uses bounded gradients only for the recovered smooth tests on fixed interior compacts.

If $D$ is proper, \eqref{plat:eq:fulltensor} implies $D\log W_U=\kappa(P_U,\cdot)$,
bounded throughout $D$. A finite-length shortest spatial path from an interior point
to the closed complement stays in $D$ before its first boundary point. Integration
bounds $W_U$, then $U$, along this path, contradicting the blow-down. \end{proof}

\begin{proof}[Proof of Proposition~\ref{plat:prop:lifetime}]
Let $D_\epsilon,H_\epsilon$ be as in Proposition~\ref{plat:hyp:deformation}. Recall
that the neighbourhood $V$ and the compact set $K_0$ were chosen independently of the
terminal point.

Assume the supremum in \eqref{plat:eq:lifetime} is infinite for some fixed compact
$C$. Choose a sequence of sufficiently small parameters $\epsilon_j\downarrow0$
retaining $C$, and only then choose $p_j\in C$, $q_j\in J^+(\Sigma_s)$ with
$d(p_j,q_j)\geq j(1+1/m(\epsilon_j))$. The maximum
\[
 M_j=\max_{\overline D_{\epsilon_j}\cap J^-(q_j)}(\overline H_{\epsilon_j}(x)+d(x,q_j))
\]
is attained, finite, and tends to infinity by comparison with $p_j$. Since the heights
have a uniform upper bound, every maximizing origin has length $\ell_j\geq
j(1+1/m(\epsilon_j))-O(1)>0$ for large $j$. By the localization in
Section~\ref{plat:mod:11}, such a point belongs to $K_0$ or to $V\cap D_{\epsilon_j}$.
In the latter case Proposition~\ref{plat:hyp:deformation} gives $B_\kappa
H_{\epsilon_j}\geq m(\epsilon_j)>0$. By \eqref{plat:eq:trace}, origins there would
have $\ell_j\leq n/m(\epsilon_j)$, impossible for the chosen endpoints. If $V$ is
empty this last exclusion is unnecessary. Thus all the long maximizing origins $x_j$
belong to the same compact $K_0\Subset D$. Pass to a subsequence with $x_j\to x_*\in
D$.

On the original $D$ set $B_j(x)=M_j-d(x,q_j)$. On each compact of $D$, eventually all
its points are retained. At causal points weighted maximality gives $B_j\geq
H_{\epsilon_j}$. At noncausal points $d=0$ and $M_j\to\infty$ gives the same
inequality eventually on that compact. Consequently $B_j\geq U-o(1)$ locally
uniformly. At the maximizing origins $B_j(x_j)=H_{\epsilon_j}(x_j)\to U(x_*)$.
Proposition~\ref{plat:prop:contact} applies, contradicting blow-down. This proves
\eqref{plat:eq:lifetime}.

Finally a future-complete unit timelike geodesic starting at any fixed $p\in D$ is
future inextendible and eventually crosses the fixed later Cauchy slice. Its endpoints
at proper times $T\to\infty$ satisfy $d(p,q_T)\geq T$, contradicting
\eqref{plat:eq:lifetime} for $C=\{p\}$.\end{proof}

\subsection{Dimension-independent splitting}\label{plat:mod:14}
\begin{theorem}[Dimension-independent splitting by Plateau regularization]\label{plat:thm:unrestricted}
Let $(M^{n+1},g)$ satisfy the Bartnik hypotheses, with $1\le n<\infty$. Then $(M,g)$
is isometric to a Lorentzian product $(\R\times S,-\dd t^2+h_S)$ with compact spatial
factor and $\Ric_{h_S}\geq0$.
\end{theorem}
\begin{proof}
Fix a smooth compact spacelike Cauchy hypersurface $\Sigma$. The construction in
Section~\ref{plat:mod:4} gives a nonempty connected open set $D\subset\Sigma$ and a
smooth height $U$ satisfying \eqref{plat:eq:cap} in the reversed time orientation. If
$D$ were proper, Proposition~\ref{plat:prop:lifetime} would contradict future timelike
completeness in this orientation. Hence $D=\Sigma$.

We can now apply Proposition~\ref{plat:prop:sign} to $U$. Since $B_\kappa U=\lambda
g_0(-U)\geq0$, we obtain $B_\kappa U=0$. Returning to the original time orientation
gives
\[
 F=-U,\qquad B_KF=0\quad\text{on }\Sigma.
\]
Moreover, $g_0(F)=0$ implies $F\geq1$, while $\min G_\tau\leq1$ gives $\min F\leq1$. Thus $\min F=1$.

Proposition~\ref{prop:single-slice} now gives a complete timelike line by comparison
with the future and past Cauchy Busemann functions. The Lorentzian splitting theorem
yields the asserted product. As in Section~\ref{sec:assembly}, projection along its
timelike lines identifies the spatial factor diffeomorphically with $\Sigma$. This
completes the proof of Theorem~\ref{thm:main}.
\end{proof}

\section*{AI disclosure}
The author acknowledges the use of ChatGPT (OpenAI) in the analytical estimates and preparation of the manuscript. The author takes full responsibility for the mathematical content and conclusions of this work.

\end{document}